\documentclass[11pt,english]{article}
\usepackage{lmodern}
\usepackage[T1]{fontenc}
\usepackage[utf8]{inputenc}
\usepackage{color}
\usepackage{babel}
\usepackage{array}
\usepackage{float}
\usepackage{mathtools}
\usepackage{amscd}
\usepackage{tcolorbox}
\usepackage{amsmath}
\usepackage{amsthm}
\usepackage{amssymb}
\usepackage{graphicx}
\usepackage[a4paper]{geometry}
\usepackage{microtype}
\usepackage[bookmarks=true,bookmarksnumbered=false,bookmarksopen=false,
 breaklinks=false,pdfborder={0 0 1},backref=false,colorlinks=true]
 {hyperref}
\hypersetup{pdftitle={Emergence of wave dynamics from Anosov geodesic flows},
 pdfauthor={Frédéric Faure},
 linkcolor=inkblue,citecolor=deepteal,urlcolor=inkblue}

\makeatletter

\providecommand{\tabularnewline}{\\}

\numberwithin{equation}{section}

\definecolor{inkblue}{HTML}{16465C}
\definecolor{deepteal}{HTML}{186F70}
\tcbuselibrary{breakable,skins}
\usepackage{needspace}
\allowdisplaybreaks[2]
\usepackage{tikz-cd}
\usepackage{xr-hyper}

\makeatother

\providecommand\theoremname{Theorem}
\theoremstyle{plain}
\newtheorem{thm}{\protect\theoremname}[section]
\providecommand\definitionname{Definition}
\theoremstyle{definition}
\newtheorem{defn}[thm]{\protect\definitionname}
\providecommand\remarkname{Remark}
\theoremstyle{remark}
\newtheorem{rem}[thm]{\protect\remarkname}
\providecommand\propositionname{Proposition}
\theoremstyle{plain}
\newtheorem{prop}[thm]{\protect\propositionname}
\providecommand\lemmaname{Lemma}
\newtheorem{lem}[thm]{\protect\lemmaname}
\providecommand\corollaryname{Corollary}
\newtheorem{cor}[thm]{\protect\corollaryname}
\begin{document}
\selectlanguage{english}
\global\long\def\eq#1{\underset{(#1)}{=}}%
\global\long\def\ineq#1{\underset{(#1)}{\leq}}%
\global\long\def\ineqs#1{\underset{(#1)}{\geq}}%

\newtcolorbox{cBoxA}[1][]{ enhanced, breakable, frame style=purple!80, interior style=red!0, #1 }

\newtcolorbox{cBoxB}[2][]{ enhanced, breakable, frame style=teal!80, interior style=cyan!0, #1, #2 }

\title{\textbf{Emergence of wave dynamics from Anosov geodesic flows}}
\author{\href{https://www-fourier.univ-grenoble-alpes.fr/~faure/}{Frédéric Faure}{\small}\\
{\small Institut Fourier, UMR 5582, Laboratoire de Mathématiques}\\
{\small Université Grenoble Alpes, CS 40700, 38058 Grenoble cedex 9,
France}\\
{\small\href{mailto:frederic.faure@univ-grenoble-alpes.fr}{frederic.faure@univ-grenoble-alpes.fr}}}
\date{{\small Version: 31 December 2026, 13h46}}
\maketitle
\begin{abstract}
On a closed connected Riemannian manifold $\mathcal{N}$ with Anosov
geodesic flow, assuming that the first Pollicott--Ruelle band is
isolated, we construct a first-order wave generator $A$ on $L^{2}(\mathcal{N})$
that realizes this band at sufficiently large positive frequencies.
This operator is uniquely determined, modulo finite-rank operators
with smooth kernels, by the long-time behavior of the geodesic flow.
We show that 
\[
A=i\sqrt{\Delta_{\mathcal{N}}}-\frac{1}{2}\operatorname{Op}(k)+R,
\]
where $\Delta_{\mathcal{N}}=d^{\dagger}d$ is the Hodge Laplacian
on functions, $k$ is the unstable expansion rate measured on the
base manifold, and $R$ is an operator of negative order in the Sobolev
scale. The resulting damped wave group $e^{tA}$ describes the long-time
fluctuations of spherical means and correlation functions of the geodesic
flow beyond statistical equilibrium, up to finitely many resonant
modes and an exponentially smaller remainder. We also obtain a Gutzwiller
trace formula for the wave group $e^{tA}$, with an exponentially
decaying remainder in time.
\end{abstract}

\medskip{}

\tableofcontents{}

\section{Introduction}\label{sec:dl_introduction}

For an Anosov geodesic flow on a closed Riemannian manifold $\mathcal{N}$,
exponential mixing describes the convergence towards statistical equilibrium
(see Theorem \ref{thm:dl_exponential_mixing}). In this paper, we
seek to describe the fluctuations beyond equilibrium.

We show that, under a spectral gap condition, these fluctuations are
governed, up to finitely many resonant modes and an exponentially
smaller remainder, by a wave dynamics on $L^{2}(\mathcal{N})$. We
compare this emerging wave dynamics with the usual wave equation.

We first present this result for spherical means, which are particular
correlation functions of the geodesic flow and are familiar from the
study of wave propagation since Huygens and Kirchhoff \cite{Huygens1690,Kirchhoff1882}.
For spherical means we can state the result directly on $L^{2}(\mathcal{N})$
without introducing anisotropic Sobolev spaces. The same wave group
describes general correlations of the geodesic flow (Section~\ref{subsec:dl_correlations_intro})
and, through its trace, a weighted sum over periodic orbits (Section~\ref{subsec:dl_trace_intro}).

\subsection{Spherical means and wave dynamics}

Let $(\mathcal{N},g_{\mathcal{N}})$ be a smooth, closed, connected
Riemannian manifold of dimension $d+1\geq2$. We consider the unit
cotangent bundle and its projection 
\[
M=T^{*}_{1}\mathcal{N}:=\left\{ p\in T^{*}\mathcal{N}:\left|p\right|_{g^{-1}_{\mathcal{N}}}=1\right\} ,\qquad\pi:M\longrightarrow\mathcal{N}.
\]
\emph{Notation:} For a smooth map $f:A\to B$, we denote the pull-back
operator by 
\[
f^{\circ}:C^{\infty}(B)\to C^{\infty}(A),\qquad f^{\circ}u:=u\circ f.
\]

Let $X$ be the unit-speed geodesic vector field on $M$ (see \eqref{eq:def_X})
and $\phi^{t}:M\to M$, $t\in\mathbb{R}$, its flow. The geodesic
evolution on functions is the group of operators $e^{tX}=(\phi^{t})^{\circ}$,
$t\in\mathbb{R}$.

\begin{cBoxA}{}

\begin{defn}[Spherical mean]
\label{def:dl_observation} For $q\in\mathcal{N}$, let $S_{q}=\pi^{-1}(q)$
be the unit sphere over $q$, and let $dp$ be its Riemannian spherical
measure. For $u\in C^{\infty}(\mathcal{N})$, $t\in\mathbb{R}$, the
spherical mean operator $\mathcal{L}_{t}:C^{\infty}\left(\mathcal{N}\right)\rightarrow C^{\infty}\left(\mathcal{N}\right)$
is defined by 
\begin{equation}
(\mathcal{L}_{t}u)(q)=\frac{1}{\operatorname{Vol}(S^{d})}\int_{S_{q}}u(\pi(\phi^{t}(p)))\,dp,\qquad q\in\mathcal{N}.\label{eq:dl_observation}
\end{equation}
Equivalently, on $L^{2}(\mathcal{N})$, 
\begin{equation}
\mathcal{L}_{t}=(\pi^{\circ})^{\dagger}e^{tX}\pi^{\circ}.\label{eq:def_L_t}
\end{equation}
\[
\begin{CD}L^{2}(M)@>{e^{tX}}>>L^{2}(M)\\
@A{\pi^{\circ}}AA@VV{(\pi^{\circ})^{\dagger}}V\\
L^{2}(\mathcal{N})@>{\mathcal{L}_{t}}>>L^{2}(\mathcal{N})
\end{CD}
\]
\end{defn}

\end{cBoxA}
 
\begin{figure}[H]
\centering{}{\small\begin{picture}(0,0)%
\includegraphics{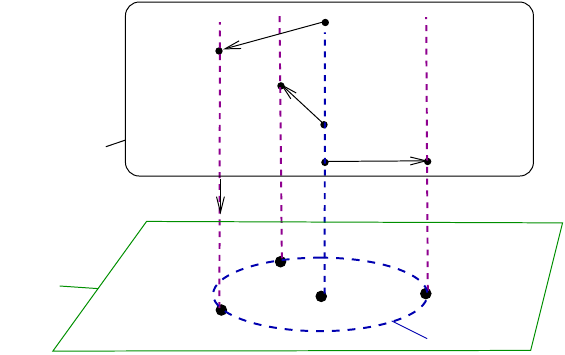}%
\end{picture}%
\setlength{\unitlength}{4144sp}%
\begin{picture}(4299,2695)(2641,-3239)
\put(3961,-2086){\makebox(0,0)[lb]{\smash{\fontsize{12}{14.4}\usefont{T1}{ptm}{m}{n}{\color[rgb]{0,0,0}$\pi$}%
}}}
\put(2656,-2716){\makebox(0,0)[lb]{\smash{\fontsize{12}{14.4}\usefont{T1}{ptm}{m}{n}{\color[rgb]{0,.56,0}$\mathcal{N}$}%
}}}
\put(5221,-2941){\makebox(0,0)[lb]{\smash{\fontsize{12}{14.4}\usefont{T1}{ptm}{m}{n}{\color[rgb]{0,0,0}$q$}%
}}}
\put(4366,-736){\makebox(0,0)[lb]{\smash{\fontsize{12}{14.4}\usefont{T1}{ptm}{m}{n}{\color[rgb]{0,0,0}$\phi^t$}%
}}}
\put(4816,-1141){\makebox(0,0)[lb]{\smash{\fontsize{12}{14.4}\usefont{T1}{ptm}{m}{n}{\color[rgb]{0,0,0}$\phi^t$}%
}}}
\put(5491,-1636){\makebox(0,0)[lb]{\smash{\fontsize{12}{14.4}\usefont{T1}{ptm}{m}{n}{\color[rgb]{0,0,0}$\phi^t$}%
}}}
\put(5941,-3166){\makebox(0,0)[lb]{\smash{\fontsize{12}{14.4}\usefont{T1}{ptm}{m}{n}{\color[rgb]{0,0,.69}$C_{q,t}$}%
}}}
\put(2926,-1816){\makebox(0,0)[lb]{\smash{\fontsize{12}{14.4}\usefont{T1}{ptm}{m}{n}{\color[rgb]{0,0,0}$T^*_1 \mathcal{N}$}%
}}}
\end{picture}%
}\caption{By \eqref{eq:def_L_t}, the value $\left(\mathcal{L}_{t}u\right)\left(q\right)$
is obtained by averaging $u\left(q'\right)$ over $q'\in C_{q,t}=\pi(\phi^{t}(S_{q}))$,
the geodesic sphere centered at $q$ and radius $t$, with the measure
induced from the sphere $S_{q}$.}
\label{fig:dl_icm_spherical}
\end{figure}

\begin{rem}
We have $\mathcal{L}_{0}=I$ and $\mathcal{L}_{t}=\mathcal{L}_{-t}=\mathcal{L}^{\dagger}_{t}$,
but $(\mathcal{L}_{t})_{t\in\mathbb{R}}$ is not a group. In \eqref{eq:def_L_t},
the adjoint $(\pi^{\circ})^{\dagger}$ uses the Riemannian volume
on $\mathcal{N}$ and the normalized spherical density 
\begin{equation}
d\mu_{M}=\operatorname{Vol}(S^{d})^{-1}\,dp\,dq\label{eq:def_d_mu_N}
\end{equation}
on $M$ where $dq$ is the Riemannian density on $\mathcal{N}$. See
Figure~\ref{fig:dl_icm_spherical} for a geometric illustration.
\end{rem}

\begin{figure}[H]
\centering{}\includegraphics[width=0.9\textwidth]{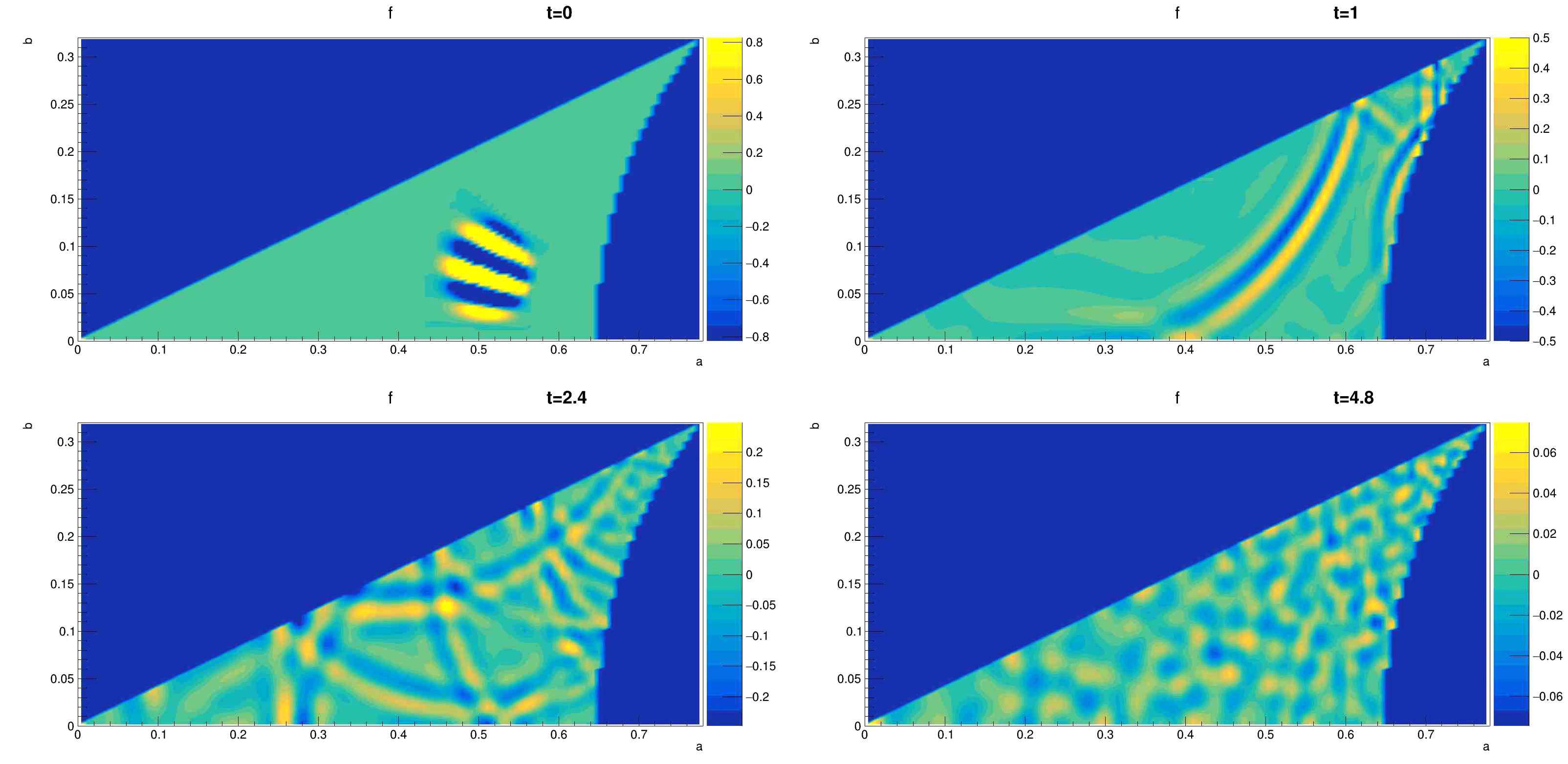}\caption{Numerical spherical means $\mathcal{L}_{t}u$ of a zero-mean function
on the Bolza surface, at $t=0,1,2.4,4.8$. Using the symmetries of
the surface, we restrict the computation to a fundamental domain for
the symmetry reduction in the Poincaré disk, with reflecting sides
(the Bolza billiard). Note the changing colour scale. See the \protect\href{https://www-fourier.univ-grenoble-alpes.fr/~faure/books/gmads/simulations/bolza-spherical-means/}{video on the companion website}.}
\label{fig:dl_bolza_spherical_means}
\end{figure}

We seek an expression for $\mathcal{L}_{t}$ at large times in terms
of a group acting on $\mathcal{N}$. Throughout this paper we assume
that the geodesic vector field $X$ is Anosov.

\begin{cBoxA}{}

\begin{defn}[Anosov geodesic vector field]
\label{def:dl_anosov} The geodesic vector field $X$ is \textbf{Anosov}
if there exist a continuous splitting 
\[
TM=\mathbb{R}X\oplus E_{s}\oplus E_{u},
\]
invariant under the flow, i.e. $d_{p}\phi^{t}(E_{s}(p))=E_{s}(\phi^{t}(p))$
and $d_{p}\phi^{t}(E_{u}(p))=E_{u}(\phi^{t}(p))$ for $p\in M$, $t\in\mathbb{R}$,
and constants $C>0$, $\chi_{0}>0$ such that, for every $p\in M$
and $t\geq0$, 
\[
\left\Vert d_{p}\phi^{t}|_{E_{s}(p)}\right\Vert \leq Ce^{-\chi_{0}t},\qquad\left\Vert d_{p}\phi^{-t}|_{E_{u}(p)}\right\Vert \leq Ce^{-\chi_{0}t},
\]
for a Riemannian metric on $M$. The distributions $E_{s}$ and $E_{u}$
are called \textbf{stable} and \textbf{unstable}.
\end{defn}

\end{cBoxA}

\begin{figure}[H]
\centering{}{\scriptsize\begin{picture}(0,0)%
\includegraphics{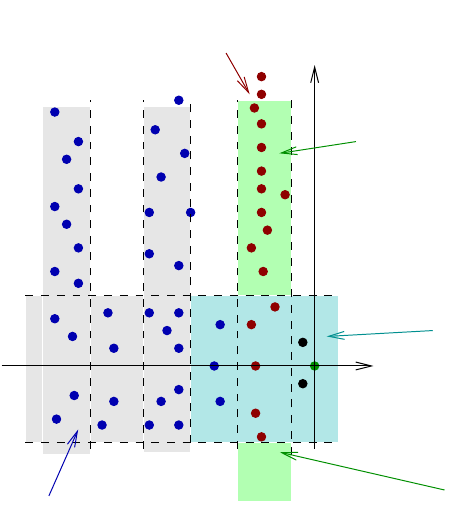}%
\end{picture}%
\setlength{\unitlength}{4144sp}%
\begin{picture}(3438,4024)(2194,-4274)
\put(2746,-3841){\makebox(0,0)[lb]{\smash{\fontsize{12}{14.4}\usefont{T1}{ptm}{m}{n}{\color[rgb]{0,0,0}$\gamma_2^+$}%
}}}
\put(3106,-3841){\makebox(0,0)[lb]{\smash{\fontsize{12}{14.4}\usefont{T1}{ptm}{m}{n}{\color[rgb]{0,0,0}$\gamma_1^-$}%
}}}
\put(3646,-3841){\makebox(0,0)[lb]{\smash{\fontsize{12}{14.4}\usefont{T1}{ptm}{m}{n}{\color[rgb]{0,0,0}$\gamma_1^+$}%
}}}
\put(3916,-3841){\makebox(0,0)[lb]{\smash{\fontsize{12}{14.4}\usefont{T1}{ptm}{m}{n}{\color[rgb]{0,.56,0}$\gamma_0^-$}%
}}}
\put(4366,-3841){\makebox(0,0)[lb]{\smash{\fontsize{12}{14.4}\usefont{T1}{ptm}{m}{n}{\color[rgb]{0,.56,0}$\gamma_0^+$}%
}}}
\put(4186,-3976){\makebox(0,0)[lb]{\smash{\fontsize{12}{14.4}\normalfont {\color[rgb]{0,.69,0}$\mathbf{B}_0$}%
}}}
\put(5086,-3121){\makebox(0,0)[lb]{\smash{\fontsize{12}{14.4}\normalfont {\color[rgb]{0,0,0}$\mathrm{Re}(z)$}%
}}}
\put(4771,-3571){\makebox(0,0)[lb]{\smash{\fontsize{12}{14.4}\normalfont {\color[rgb]{0,0,0}$\mathbf{H}$}%
}}}
\put(2611,-3976){\makebox(0,0)[lb]{\smash{\fontsize{12}{14.4}\normalfont {\color[rgb]{0,0,.56}$\mathbf{B}_2$}%
}}}
\put(3331,-3976){\makebox(0,0)[lb]{\smash{\fontsize{12}{14.4}\normalfont {\color[rgb]{0,0,.56}$\mathbf{B}_1$}%
}}}
\put(4816,-2581){\makebox(0,0)[lb]{\smash{\fontsize{12}{14.4}\usefont{T1}{ptm}{m}{n}{\color[rgb]{0,.56,.56}$b$}%
}}}
\put(2521,-691){\makebox(0,0)[lb]{\smash{\fontsize{12}{14.4}\usefont{T1}{ptm}{m}{n}{\color[rgb]{0,0,.69}Intrinsic}%
}}}
\put(2521,-916){\makebox(0,0)[lb]{\smash{\fontsize{12}{14.4}\usefont{T1}{ptm}{m}{n}{\color[rgb]{0,0,.69}discrete spectrum}%
}}}
\put(3556,-421){\makebox(0,0)[lb]{\smash{\fontsize{12}{14.4}\usefont{T1}{ptm}{m}{n}{\color[rgb]{.56,0,0}Spectrum that controls}%
}}}
\put(3916,-2446){\rotatebox{90.0}{\makebox(0,0)[lb]{\smash{\fontsize{12}{14.4}\usefont{T1}{ptm}{m}{n}{\color[rgb]{0,0,0}unif. bounded resolvent}%
}}}}
\put(3556,-601){\makebox(0,0)[lb]{\smash{\fontsize{12}{14.4}\usefont{T1}{ptm}{m}{n}{\color[rgb]{.56,0,0}emerging wave behavior}%
}}}
\put(4771,-2446){\rotatebox{90.0}{\makebox(0,0)[lb]{\smash{\fontsize{12}{14.4}\usefont{T1}{ptm}{m}{n}{\color[rgb]{0,0,0}unif.bounded resolvent}%
}}}}
\put(4861,-781){\makebox(0,0)[lb]{\smash{\fontsize{12}{14.4}\normalfont {\color[rgb]{0,0,0}$\omega = \mathrm{Im}(z)$}%
}}}
\put(4951,-1321){\makebox(0,0)[lb]{\smash{\fontsize{12}{14.4}\usefont{T1}{ptm}{m}{n}{\color[rgb]{0,.56,0}$P_+$}%
}}}
\put(5581,-4021){\makebox(0,0)[lb]{\smash{\fontsize{12}{14.4}\usefont{T1}{ptm}{m}{n}{\color[rgb]{0,.56,0}$P_-$}%
}}}
\put(5536,-2806){\makebox(0,0)[lb]{\smash{\fontsize{12}{14.4}\usefont{T1}{ptm}{m}{n}{\color[rgb]{0,.56,.56}$P_{low}$}%
}}}
\put(2521,-4201){\makebox(0,0)[lb]{\smash{\fontsize{12}{14.4}\usefont{T1}{ptm}{m}{n}{\color[rgb]{0,0,.69}$P_{out}$}%
}}}
\put(4636,-3256){\makebox(0,0)[lb]{\smash{\fontsize{12}{14.4}\usefont{T1}{ptm}{m}{n}{\color[rgb]{0,.56,.56}$0$}%
}}}
\end{picture}%
}\caption{The points represent the Pollicott--Ruelle spectrum of $X$, which
is invariant under complex conjugation $z\mapsto\overline{z}$, with
leading eigenvalue $z=0$ corresponding to equilibrium. The four spectral
projectors in \eqref{eq:decomp_P} are $P_{+},P_{-},P_{\mathrm{low}},P_{\mathrm{out}}$.
The spectrum of $A$ on $(\ker C)^{\perp}$ coincides with the eigenvalues
selected by the spectral projector $P_{+}$.}\label{fig:dl_icm_bands}
\end{figure}

By compactness of $M$ this condition does not depend on the choice
of the metric. It holds if $g_{\mathcal{N}}$ has negative sectional
curvature \cite{anosov_67}. The geodesic flow is mixing by Anosov's
theorem. Testing against two functions lifted from $\mathcal{N}$
gives weak operator convergence on $L^{2}(\mathcal{N})$ to the orthogonal
projector onto constants, 
\begin{equation}
\mathcal{L}_{t}\underset{t\to+\infty}{\longrightarrow}P_{\mathrm{eq}/\mathcal{N}}=\frac{|\boldsymbol{1}_{\mathcal{N}}\rangle\langle\boldsymbol{1}_{\mathcal{N}}|}{\operatorname{Vol}(\mathcal{N})}.\label{eq:L_t_P_eq}
\end{equation}
Equidistribution of the geodesic sphere $C_{q,t}=\pi(\phi^{t}(S_{q}))$
for each fixed $q$ is a stronger statement. Under the gap assumption
below it also follows from Theorem \ref{thm:dl_mean} for smooth observables
by Sobolev embedding, since all the other terms decay. Uniform approximation
then gives the result for continuous observables. We seek to describe
the fluctuations around this equilibrium. The geometric exponents
$\gamma^{\pm}_{k},k\in\mathbb{N}$, defined in \eqref{eq:dl_band_exponents},
describe the position of the Pollicott--Ruelle bands $B_{k}$. See
Figure \ref{fig:dl_icm_bands}. We always have 
\[
\gamma^{-}_{0}\leq\gamma^{+}_{0}<0.
\]
Throughout this paper, we assume that the first band $B_{0}$ is isolated,
i.e. 
\begin{equation}
\gamma^{+}_{1}<\gamma^{-}_{0}.\label{eq:dl_gap}
\end{equation}
Let $H^{s}(\mathcal{N})$ denote the usual Sobolev space of order
$s\in\mathbb{R}$.

\begin{cBoxB}[breakable]{}

\begin{thm}[Spherical means from a wave group]
\label{thm:dl_mean} Assume the \textbf{spectral gap} \eqref{eq:dl_gap}.
For every sufficiently small $\varepsilon>0$ with $\gamma^{+}_{1}+\varepsilon<\gamma^{-}_{0}-\varepsilon$
and every sufficiently large admissible frequency cutoff $b>0$ (defined
after \eqref{eq:dl_cuts}), there exist operators $A,C$ such that,
for $t\geq0$, 
\begin{equation}
\mathcal{L}_{t}=\mathcal{L}^{\mathrm{low}}_{t}+Ce^{tA}+e^{tA^{\dagger}}C^{\dagger}+R_{t}.\label{eq:dl_mean}
\end{equation}
$\mathcal{L}^{\mathrm{low}}_{t}$ is a finite sum of terms $t^{k}e^{tz_{j}}C_{j,k}$
with $k\in\mathbb{N}$, $|\operatorname{Im}z_{j}|<b$ and finite-rank
coefficients bounded on $L^{2}(\mathcal{N})$. For $s\in\mathbb{R}$,
the strongly continuous group $(e^{tA})_{t\in\mathbb{R}}$ acts on
$H^{s}(\mathcal{N})$ with generator $A$ of domain $H^{s+1}(\mathcal{N})$.
For $t\geq0$, 
\[
\begin{aligned}\|e^{tA}\|_{H^{s}\to H^{s}} & \le C_{s}e^{(\gamma^{+}_{0}+\varepsilon)t},\\
\|e^{-tA}\|_{H^{s}\to H^{s}} & \le C_{s}e^{(-\gamma^{-}_{0}+\varepsilon)t},\\
\|e^{itA}\|_{H^{s}\to H^{s}} & \le C_{s}e^{-bt}.
\end{aligned}
\]
The last estimate concerns the analytic semigroup generated by $iA$.
The spectrum of $A$ lies in
\[
\{z\in\mathbb{C}:\gamma^{-}_{0}-\varepsilon\leq\operatorname{Re}z\leq\gamma^{+}_{0}+\varepsilon,\quad\operatorname{Im}z>b\}.
\]
See Figure~\ref{fig:dl_icm_bands}. The operator $C:H^{s}(\mathcal{N})\to H^{s+d/2}(\mathcal{N})$
is Fredholm, with $\dim\ker C<\infty$ and $\ker C\subset C^{\infty}(\mathcal{N})$.
The group preserves $\ker C$ and $(\ker C)^{\perp}$.

The remainder satisfies 
\[
\|R_{t}\|_{H^{s}\to H^{s+d/2}}\le C_{s,\varepsilon}e^{(\gamma^{+}_{1}+\varepsilon)t}
\]
for all sufficiently large $t$.

The operators $A,C$ are \textbf{uniquely determined} by the family
$(\mathcal{L}_{t})_{t\geq0}$, modulo finite-rank operators with smooth
kernels. For a fixed admissible frequency cutoff $b$, the operator
$C$ and the restriction of $A$ to $(\ker C)^{\perp}$ are uniquely
determined.
\end{thm}

\end{cBoxB}

\begin{rem}
The term $\mathcal{L}^{\mathrm{low}}_{t}$ contains the projector
$P_{\mathrm{eq}/\mathcal{N}}$ onto constant functions in \eqref{eq:L_t_P_eq}
and the contributions of finitely many other Pollicott--Ruelle resonances.
Including $z=0$, the resonances $z_{j}$ satisfy $\gamma^{+}_{1}\leq\operatorname{Re}z_{j}\leq0$
and $|\operatorname{Im}z_{j}|<b$: 
\[
\mathcal{L}^{\mathrm{low}}_{t}=\sum_{j}e^{tz_{j}}\sum^{m_{j}-1}_{k=0}t^{k}C_{j,k},
\]
where $m_{j}$ is the largest Jordan block size at $z_{j}$ and the
$C_{j,k}$ are finite-rank operators.
\end{rem}

\begin{rem}
The uniqueness follows from a general analytic argument, independent
of the geodesic flow. The main difficulty is to establish the existence
of the operators $A$ and $C$. 
\end{rem}

In the next two theorems we describe the leading terms of the operators
$A,C$ that appear in \eqref{eq:dl_mean}.

\begin{cBoxB}{}
\begin{thm}[Wave generator]
\label{thm:dl_generator} The generator $A$ in \eqref{eq:dl_mean}
satisfies
\begin{equation}
A=i\sqrt{\Delta_{\mathcal{N}}}-\frac{1}{2}\operatorname{Op}(k)+R,\label{eq:dl_generator}
\end{equation}
where $\Delta_{\mathcal{N}}=d^{\dagger}d$ is the Hodge Laplacian
on functions hence $\sqrt{\Delta_{\mathcal{N}}}$ has order $1$.
The second term has order $0$. Here $\operatorname{Op}(k)=\mathcal{T}^{\dagger}_{\mathcal{N}}k\mathcal{T}_{\mathcal{N}}$
is the Wick quantization, with the wave packet transform $\mathcal{T}_{\mathcal{N}}$
on $\mathcal{N}$ (Section~\ref{sec:dl_band}), of the Hölder continuous
symbol on $T^{*}\mathcal{N}\backslash\left\{ 0\right\} $,
\begin{equation}
k(\eta):=\left.\partial_{t}\log\left|\mathrm{det}\left(d_{p}\phi^{t}\vert_{E_{u}\left(p\right)}\right)\right|\right|_{t=0},\qquad p=\frac{\eta}{\left|\eta\right|_{g^{-1}_{\mathcal{N}}}}\in T^{*}_{1}\mathcal{N},\label{eq:dl_expansion_rate}
\end{equation}
where $\mathrm{det}\left(.\right)$ of the differential along the
unstable direction is computed with respect to the densities induced
by $d_{p}\pi$ from $g_{\mathcal{N}}$ (see Definition~\ref{def:dl_unstable_jacobian}
and Proposition~\ref{prop:dl_vertical_transversality}).

For some $\alpha>0$ and every $s\in\mathbb{R}$, the remainder $R$
satisfies
\[
R:H^{s}(\mathcal{N})\longrightarrow H^{s+\alpha}(\mathcal{N})\quad\text{is bounded}.
\]
\end{thm}

\end{cBoxB}

\begin{cBoxA}{}

\begin{defn}[Dynamical Laplacian]
We call $A$ the \textbf{dynamical wave generator} and 
\[
\Delta_{{\rm dyn}}:=A^{\dagger}A
\]
the \textbf{dynamical Laplacian}.
\end{defn}

\end{cBoxA}

\begin{rem}
For $u(0)\in H^{2}(\mathcal{N})$ the evolution $u(t)=e^{tA}u(0)$
satisfies the \textbf{damped wave equation}{\bfseries\footnote{Indeed, we have $A^{2}+DA+\Delta_{\mathrm{dyn}}=0$ on $H^{2}(\mathcal{N})$.}}
\[
\frac{\partial^{2}u}{\partial t^{2}}+D\frac{\partial u}{\partial t}+\Delta_{{\rm dyn}}u=0,
\]
with the damping operator
\[
D:=-(A+A^{\dagger}).
\]
We have
\[
D\eq{\ref{eq:dl_generator}}\operatorname{Op}(k)-R-R^{\dagger}.
\]
 The difference of the two Laplacians has order strictly less than
one: for every bounded interval $I\subset\mathbb{R}$ there exists
$\delta>0$ such that 
\[
\Delta_{\mathrm{dyn}}-\Delta_{\mathcal{N}}:H^{s}\to H^{s-1+\delta}
\]
 is bounded for every $s\in I$ (Remark \ref{rem:dl_laplacian_comparison}).
\end{rem}

\begin{figure}[H]
\centering{}{\small\scalebox{0.7}[0.7]{\begin{picture}(0,0)%
\includegraphics{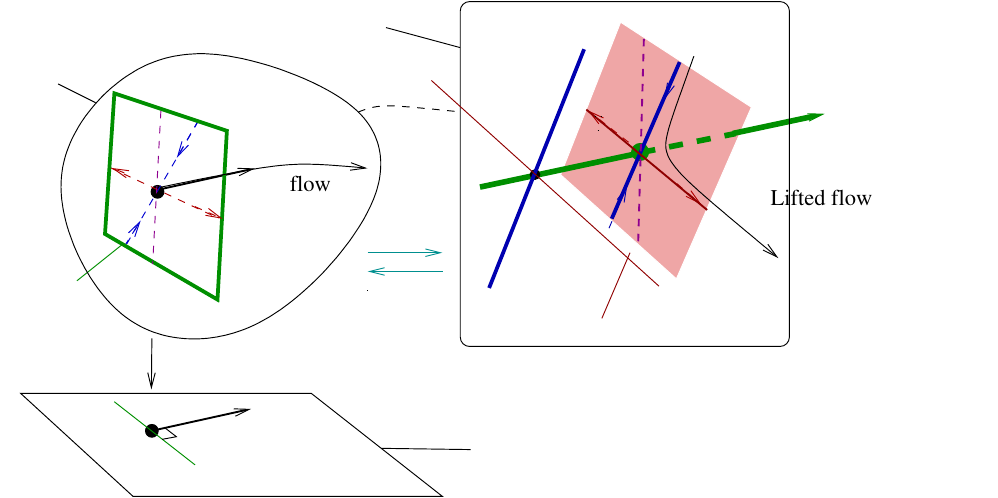}%
\end{picture}%
\setlength{\unitlength}{3947sp}%
\begin{picture}(7970,3983)(586,-8923)
\put(2401,-6211){\makebox(0,0)[lb]{\smash{\fontsize{12}{14.4}\usefont{T1}{ptm}{m}{n}{\color[rgb]{0,0,0}$X$}%
}}}
\put(1501,-6586){\makebox(0,0)[lb]{\smash{\fontsize{12}{14.4}\usefont{T1}{ptm}{m}{n}{\color[rgb]{0,0,0}$p$}%
}}}
\put(2476,-6961){\makebox(0,0)[lb]{\smash{\fontsize{12}{14.4}\usefont{T1}{ptm}{m}{n}{\color[rgb]{.69,0,0}$E_u$}%
}}}
\put(4876,-6511){\makebox(0,0)[lb]{\smash{\fontsize{9}{10.8}\usefont{T1}{ptm}{m}{n}{\color[rgb]{0,0,0}$0$}%
}}}
\put(5776,-6361){\makebox(0,0)[lb]{\smash{\fontsize{9}{10.8}\usefont{T1}{ptm}{m}{n}{\color[rgb]{0,.56,0}$\rho = \omega \mathcal{A}_p$}%
}}}
\put(6977,-5814){\makebox(0,0)[lb]{\smash{\fontsize{12}{14.4}\usefont{T1}{ptm}{m}{n}{\color[rgb]{0,.56,0}$\omega$}%
}}}
\put(7651,-6586){\makebox(0,0)[lb]{\smash{\fontsize{12}{14.4}\usefont{T1}{ptm}{m}{n}{\color[rgb]{0,0,0}$(d\phi^t)^*$}%
}}}
\put(7126,-6211){\makebox(0,0)[lb]{\smash{\fontsize{9}{10.8}\usefont{T1}{ptm}{m}{n}{\color[rgb]{0,.56,0}symplectic Trapped set}%
}}}
\put(826,-7336){\makebox(0,0)[lb]{\smash{\fontsize{12}{14.4}\usefont{T1}{ptm}{m}{n}{\color[rgb]{0,.56,0}$\mathrm{Ker}(\mathcal{A})$}%
}}}
\put(7051,-6061){\makebox(0,0)[lb]{\smash{\fontsize{9}{10.8}\usefont{T1}{ptm}{m}{n}{\color[rgb]{0,.56,0}$\Sigma = (E_u \oplus E_s)^\perp= (\mathrm{Ker}\mathcal{A})^\perp$}%
}}}
\put(601,-5536){\makebox(0,0)[lb]{\smash{\fontsize{12}{14.4}\usefont{T1}{ptm}{m}{n}{\color[rgb]{0,0,0}$M=T^*_1 \mathcal{N}$}%
}}}
\put(3676,-6886){\makebox(0,0)[lb]{\smash{\fontsize{12}{14.4}\usefont{T1}{ptm}{m}{n}{\color[rgb]{0,.56,.56}$\mathcal{T}_M$}%
}}}
\put(3676,-7336){\makebox(0,0)[lb]{\smash{\fontsize{12}{14.4}\usefont{T1}{ptm}{m}{n}{\color[rgb]{0,.56,.56}$\mathcal{T}^\dagger_M$}%
}}}
\put(4305,-6006){\makebox(0,0)[lb]{\smash{\fontsize{12}{14.4}\normalfont {\color[rgb]{.56,0,0}$E_u^*$}%
}}}
\put(1351,-7936){\makebox(0,0)[lb]{\smash{\fontsize{12}{14.4}\usefont{T1}{ptm}{m}{n}{\color[rgb]{0,0,0}$\pi$}%
}}}
\put(4426,-8536){\makebox(0,0)[lb]{\smash{\fontsize{12}{14.4}\usefont{T1}{ptm}{m}{n}{\color[rgb]{0,0,0}$\mathcal{N}$}%
}}}
\put(1426,-8461){\makebox(0,0)[lb]{\smash{\fontsize{12}{14.4}\usefont{T1}{ptm}{m}{n}{\color[rgb]{0,0,0}$q$}%
}}}
\put(2286,-5771){\makebox(0,0)[lb]{\smash{\fontsize{12}{14.4}\usefont{T1}{ptm}{m}{n}{\color[rgb]{0,0,.82}$E_s$}%
}}}
\put(1831,-5690){\makebox(0,0)[lb]{\smash{\fontsize{12}{14.4}\usefont{T1}{ptm}{m}{n}{\color[rgb]{.56,0,.56}$V$}%
}}}
\put(2481,-8475){\makebox(0,0)[lb]{\smash{\fontsize{12}{14.4}\usefont{T1}{ptm}{m}{n}{\color[rgb]{0,0,0}$d\pi(X)$}%
}}}
\put(3303,-6479){\makebox(0,0)[lb]{\smash{\fontsize{12}{14.4}\usefont{T1}{ptm}{m}{n}{\color[rgb]{0,0,0}$\phi^t$}%
}}}
\put(4870,-5302){\makebox(0,0)[lb]{\smash{\fontsize{12}{14.4}\normalfont {\color[rgb]{0,0,.69}$E_s^*$}%
}}}
\put(2966,-5143){\makebox(0,0)[lb]{\smash{\fontsize{12}{14.4}\usefont{T1}{ptm}{m}{n}{\color[rgb]{0,0,0}$T^*M$}%
}}}
\put(6089,-6834){\makebox(0,0)[lb]{\smash{\fontsize{12}{14.4}\normalfont {\color[rgb]{.56,0,0}$N_u(\rho)$}%
}}}
\put(5894,-5355){\makebox(0,0)[lb]{\smash{\fontsize{12}{14.4}\normalfont {\color[rgb]{0,0,.69}$N_s(\rho)$}%
}}}
\put(5611,-5178){\makebox(0,0)[lb]{\smash{\fontsize{12}{14.4}\normalfont {\color[rgb]{.56,0,.56}$N_V(\rho)$}%
}}}
\put(5251,-7636){\makebox(0,0)[lb]{\smash{\fontsize{12}{14.4}\normalfont {\color[rgb]{.56,0,0}$N(\rho)$}%
}}}
\end{picture}%
}}\caption{ Band structure of the Pollicott--Ruelle spectrum. In the vicinity
of the symplectic trapped set $\Sigma\subset T^{*}M$, the hyperbolic
dynamics in the normal directions $N\left(\rho\right)$ determines
the bands, whereas the dynamics tangent to $\Sigma$ gives the effective
wave propagation, i.e. the fine structure within each band.}\label{fig:dl_icm_trapped}
\end{figure}

To explain the next theorem, let 
\begin{equation}
V:=\ker d\pi\label{eq:def_V}
\end{equation}
 be the vertical direction and $\mathcal{A}$ be the contact form
on $M$ defined by 
\begin{equation}
\mathcal{A}_{p}(v)=p(d_{p}\pi(v)),\qquad v\in T_{p}M.\label{eq:dl_contact}
\end{equation}
The geodesic vector field $X$ is the Reeb vector field characterized
by 
\begin{equation}
\mathcal{A}(X)=1,\qquad\iota_{X}d\mathcal{A}=0.\label{eq:def_X}
\end{equation}
For $p\in M$, in the fixed symplectic space $(\ker\mathcal{A}_{p},d\mathcal{A}_{p})$,
we have three Lagrangian subspaces $E_{s}(p),E_{u}(p),V_{p}\subset\ker\mathcal{A}_{p}$.
See left part of Figure~\ref{fig:dl_icm_trapped}. Consider the curve
\begin{equation}
(d_{p}\phi^{t})^{-1}V_{\phi^{t}(p)}=\operatorname{Graph}(L_{p}(t)),\qquad L_{p}(t):E_{s}(p)\longrightarrow E_{u}(p),\quad t\in\mathbb{R}.\label{eq:dl_vertical_curve}
\end{equation}
Using the symplectic pairing $u\mapsto d\mathcal{A}_{p}(\,\cdot\,,u)|_{E_{s}(p)}$,
we identify $E_{u}(p)$ with $E_{s}(p)^{*}$. Then $L_{p}(t)$ and
$\left(-\dot{L}_{p}(t)\right)$ are positive definite symmetric forms
on $E_{s}(p)$, hence 
\[
\left(-L_{p}(0)^{-1}\dot{L}_{p}(0)\right)\in\mathrm{End}\left(E_{s}\left(p\right)\right)
\]
is a positive definite endomorphism of $E_{s}(p)$, self-adjoint for
the metric $L_{p}(0)$ (Proposition~\ref{prop:dl_vertical_curve_metrics}).
This endomorphism describes the infinitesimal variation of the vertical
Lagrangian subspace $V$ under the flow, relative to the stable and
unstable Lagrangian subspaces $E_{s},E_{u}$.

\begin{cBoxB}{}
\begin{thm}[Operator $C$]
\label{thm:dl_C} The operator $C$ in \eqref{eq:dl_mean} satisfies
\[
C=\operatorname{Op}(c)+R'
\]
with the Hölder continuous symbol $c$, defined for $\eta\in T^{*}\mathcal{N}\setminus0$
with $p=\eta/\left|\eta\right|_{g^{-1}_{\mathcal{N}}}$, by
\begin{equation}
c(\eta)=\frac{(2\pi)^{d/2}e^{-i\pi d/4}}{\left|\eta\right|^{d/2}\operatorname{Vol}(S^{d})}\sqrt{\det\big(-L_{p}(0)^{-1}\dot{L}_{p}(0)\big)},\label{eq:dl_C_graph_symbol}
\end{equation}
and for some $\alpha>0$ and every $s\in\mathbb{R}$, the remainder
\[
R':H^{s}(\mathcal{N})\longrightarrow H^{s+\frac{d}{2}+\alpha}(\mathcal{N})\quad\text{is bounded}
\]
(see Corollary \ref{cor:dl_C_wick}).
\end{thm}

\end{cBoxB}

\begin{rem}
In general the functions $k$ in \eqref{eq:dl_expansion_rate} and
$c$ in \eqref{eq:dl_C_graph_symbol} are only Hölder continuous.
We use Wick quantization, which smooths these functions at the scale
of a wave packet. For every $s\in\mathbb{R}$, the operators $\operatorname{Op}(k):H^{s}(\mathcal{N})\to H^{s}(\mathcal{N})$
and $\operatorname{Op}(c):H^{s}(\mathcal{N})\to H^{s+\frac{d}{2}}(\mathcal{N})$
are bounded. Their respective orders are $0$ and $-d/2$. More precisely,
in Hörmander's notation $\Psi^{m}_{\rho,\delta}$ \cite[section 18.1]{hormander_3},
they belong to the critical family $\rho=\delta=\frac{1}{2}$,
\[
\operatorname{Op}(k)\in\Psi^{0}_{1/2,1/2},\quad\operatorname{Op}(c)\in\Psi^{-d/2}_{1/2,1/2}.
\]
See Appendix \ref{app:dl_mixed_estimates} for the local symbol estimate.
\end{rem}

\begin{rem}
In the special and simplest case of a \textbf{closed surface of constant
curvature} $-1$, $d=1$, i.e. hyperbolic surface, formula \eqref{eq:dl_mean}
follows from the spherical function expansion \cite{faure_2026_geodesic_wave}.
In this case, $\gamma^{\pm}_{0}=-\tfrac{1}{2}$ and $\gamma^{\pm}_{1}=-\tfrac{3}{2}$.
The effective wave generator $A$ is, on the oscillatory modes above
the cutoff, 
\[
A=-\tfrac{1}{2}+i\sqrt{\Delta_{\mathcal{N}}-\tfrac{1}{4}},
\]
\[
\Delta_{\mathrm{dyn}}=\Delta_{\mathcal{N}},\quad D=I.
\]
The term $\mathcal{L}^{\mathrm{low}}_{t}$ accounts for the orthogonal
projection onto the constant functions and the other separated low-frequency
modes of the Laplacian. On the high-frequency subspace, the correction
$-\tfrac{1}{4}$ under the square root gives $-\tfrac{i}{8}\Delta^{-1/2}_{\mathcal{N}}$
at order $-1$ in $A$, which is part of the remainder $R$ in \eqref{eq:dl_generator}.
For the operator $C$ on a hyperbolic surface, one has $L_{p}(t)=e^{-2t}L_{p}(0)$
and hence $c(\eta)=\frac{1}{\sqrt{\pi}}e^{-i\pi/4}\left|\eta\right|^{-1/2}$
giving 
\[
C=\frac{1}{\sqrt{\pi}}e^{-i\pi/4}\Delta^{-1/4}_{\mathcal{N}}+R'.
\]
\end{rem}

\begin{rem}
In semiclassical analysis \cite{Zworski2012}, the propagation of
singularities theorem and Egorov's theorem describe wave dynamics
in terms of the geodesic flow in the limit of small wavelength $\lambda$
and fixed time $t$: 
\[
\text{Wave dynamics}\quad\xrightarrow[\ t\ \mathrm{fixed}\ ]{\lambda\to0}\quad\text{Geodesic flow}.
\]
Here the direction is reversed: a wave dynamics emerges from the deterministic
Anosov geodesic flow, 
\[
\text{Anosov geodesic flow}\quad\xrightarrow{t\to+\infty}\quad\text{Wave dynamics}.
\]
From this point of view, the operator $A$ can be regarded as a natural
quantization of the geodesic vector field $X$, uniquely determined,
modulo finite-rank operators with smooth kernels, by the long-time
behavior of the classical dynamics.
\end{rem}

\begin{rem}
Although the proof of \eqref{eq:dl_mean} uses anisotropic Sobolev
spaces, the result is formulated in the usual space $L^{2}(\mathcal{N})$.
The spectrum of $A$ on $(\ker C)^{\perp}$ coincides with the high-frequency
Pollicott--Ruelle spectrum of $X$ in the upper half of the first
band. The generalized eigenfunctions of $A$ are smooth since $\mathrm{Dom}(A^{k})=H^{k}(\mathcal{N})$
for every $k\in\mathbb{N}$. This provides a direct connection between
the theory of dynamical systems, spectral geometry and the analysis
of wave equations.
\end{rem}

\subsection{Correlation functions and fluctuations beyond equilibrium}\label{subsec:dl_correlations_intro}

In Theorem~\ref{thm:dl_propagator} below, we give another formulation
of the main result, directly on the phase space $M=T^{*}_{1}\mathcal{N}$.
For $u,v\in C^{\infty}(M)$, we consider the correlation functions
\[
\langle v\mid e^{tX}u\rangle_{L^{2}(M)}=\int_{M}\overline{v(p)}\,u(\phi^{t}(p))\,d\mu_{M}(p).
\]
We also denote by 
\[
P_{\mathrm{eq}/M}=\frac{|\boldsymbol{1}_{M}\rangle\langle\boldsymbol{1}_{M}|}{\mu_{M}(M)}
\]
the orthogonal projection onto the constants in $L^{2}(M)$.

\begin{cBoxB}{}
\begin{thm}[Exponential mixing, Liverani \cite{liverani_contact_04}]
\label{thm:dl_exponential_mixing} For the Anosov geodesic flow there
exists $\epsilon>0$ such that for every $u,v\in C^{\infty}(M)$,
\begin{equation}
\langle v\mid e^{tX}u\rangle_{L^{2}(M)}=\langle v\mid P_{\mathrm{eq}/M}u\rangle_{L^{2}(M)}+O_{u,v}(e^{-\epsilon t}),\qquad t\to+\infty.\label{eq:dl_exponential_mixing}
\end{equation}
\end{thm}

\end{cBoxB}

The spectral estimates for contact Anosov flows by Tsujii \cite{tsujii_08}
and Nonnenmacher--Zworski \cite{nonenmacher_zworski_2013} refine
this description. In terms of the band exponent $\gamma^{+}_{0}$,
for any small $\epsilon>0$, one has 
\[
\langle v\mid e^{tX}u\rangle=\langle v\mid P_{\mathrm{eq}/M}u\rangle+\sum_{j}p_{j,u,v}(t)e^{tz_{j}}+O_{u,v,\epsilon}(e^{(\gamma^{+}_{0}+\epsilon)t}),\qquad t\to+\infty.
\]
The polynomials $p_{j,u,v}$ allow for Jordan blocks, and the sum
contains a finite number of terms \cite{faure-tsujii_anosov_flows_16}.

\medskip{}
\noindent\textit{What dynamics is contained in the remainder? Can
we describe the fluctuations beyond equilibrium?} \medskip{}

Under the assumption \eqref{eq:dl_gap}, the answer is given by the
wave generator $A$ of \eqref{eq:dl_generator}. 

To state the result we use the anisotropic Sobolev spaces 
\[
C^{\infty}\left(M\right)\subset\mathcal{H}^{s}_{W}\left(M\right)\subset\mathcal{D}'\left(M\right)
\]
 defined in Section~\ref{subsec:dl_bands_intro}. They depend on
an escape weight $W$ on $T^{*}M$; for each bounded interval of Sobolev
orders $s$, the order of $W$ is chosen sufficiently large on an
enlarged interval containing all orders used together, including the
shifts by $d/4$ and the dual orders (Section~\ref{sec:dl_band}).
The four commuting projections $P_{+},P_{-},P_{{\rm low}},P_{{\rm out}}$
are bounded on $\mathcal{H}^{s}_{W}\left(M\right)$ and described
in Figure~\ref{fig:dl_icm_bands}. For sufficiently small $\varepsilon>0$
and sufficiently large admissible frequency cutoff $b>0$, the band
structure of the spectrum established in \cite{faure-tsujii_anosov_flows_16},
which isolates the first band under \eqref{eq:dl_gap}, and the exact
signed spectral projectors constructed below (Proposition \ref{prop:dl_band_input})
give 
\begin{equation}
I=P_{+}+P_{-}+P_{{\rm low}}+P_{{\rm out}},\qquad\|e^{tX}P_{{\rm out}}\|_{\mathcal{H}^{s}_{W}\to\mathcal{H}^{s}_{W}}\leq C_{s,\varepsilon}e^{(\gamma^{+}_{1}+\varepsilon)t},\qquad t\geq0,\label{eq:decomp_P}
\end{equation}
where $P_{+}$ (respect. $P_{-}$) is associated to the first band
with positive (respect. negative) frequencies. $P_{\mathrm{low}}$
is the finite-rank spectral projector onto the low frequencies (including
the equilibrium at $z=0$). The remainder $P_{\mathrm{out}}$ projects
onto the remaining spectral subspace, where the spectrum need not
be discrete.

We define the time reversal map $\mathcal{I}:M\rightarrow M$ by $\mathcal{I}(p)=-p$.
Throughout, $\dagger$ refers to the physical $L^{2}$ pairing. On
the anisotropic scale this pairing identifies the dual of $\mathcal{H}^{s}_{W}(M)$
with $\mathcal{H}^{-s}_{1/W}(M)$. The Hilbert adjoint for the weighted
norm is a different operation.

\begin{cBoxB}[breakable]{}

\begin{thm}[Emergence of wave dynamics from the geodesic flow]
\label{thm:dl_propagator}With the choices of Theorem~\ref{thm:dl_mean},
for every $s\in\mathbb{R}$, the operator
\[
B_{+}:=P_{+}\pi^{\circ}:\quad H^{s}\left(\mathcal{N}\right)\rightarrow\mathrm{Im}\left(P_{+}\vert_{\mathcal{H}^{s+d/4}_{W}\left(M\right)}\right)
\]
is surjective with a finite dimensional kernel $\ker B_{+}\subset C^{\infty}\left(\mathcal{N}\right)$.
The operator $B^{-1}_{+}$ denotes the inverse of $B_{+}$ restricted
to $(\ker B_{+})^{\perp}$. For $t\geq0$, 
\begin{equation}
\begin{aligned}e^{tX}= & F_{t}+B_{+}e^{tA}B^{-1}_{+}P_{+}\\
 & +\mathcal{I}^{\circ}(B_{+}e^{tA}B^{-1}_{+}P_{+})^{\dagger_{L^{2}}}\mathcal{I}^{\circ}+R^{M}_{t},
\end{aligned}
\label{eq:dl_correlations}
\end{equation}
where the term $F_{t}=e^{tX}P_{{\rm low}}$ is generated by a fixed
finite-dimensional dynamics and the remainder $R^{M}_{t}=e^{tX}P_{{\rm out}}$
satisfies 
\[
\|R^{M}_{t}\|_{\mathcal{H}^{s}_{W}\to\mathcal{H}^{s}_{W}}\leq C_{s,\varepsilon}e^{(\gamma^{+}_{1}+\varepsilon)t}.
\]
\end{thm}

\end{cBoxB}

As a consequence for correlation functions, we can improve \eqref{eq:dl_exponential_mixing}
and get for $t\geq0$, 
\begin{equation}
\begin{aligned}\langle v\mid e^{tX}u\rangle_{L^{2}(M)}= & \langle v\mid F_{t}u\rangle\\
 & +\langle v\mid B_{+}e^{tA}B^{-1}_{+}P_{+}u\rangle+\langle B_{+}e^{tA}B^{-1}_{+}P_{+}\mathcal{I}^{\circ}v\mid\mathcal{I}^{\circ}u\rangle\\
 & +O_{u,v,\varepsilon}(e^{(\gamma^{+}_{1}+\varepsilon)t}).
\end{aligned}
\label{eq:dl_intro_correlations}
\end{equation}
The equilibrium projector $P_{\mathrm{eq}/M}$ of Theorem~\ref{thm:dl_exponential_mixing}
is contained in the operator $F_{t}$, together with the other finitely
many resonant modes separated from the wave group. Thus the leading
fluctuations, after removal of finitely many resonant modes, are described
by the wave group $e^{tA}$ on the base manifold $\mathcal{N}$. This
is the sense in which a wave dynamics emerges from the correlations
of the deterministic chaotic flow.

The spherical means in \eqref{eq:def_L_t} and \eqref{eq:dl_mean}
are a particular case: for $u_{0},v_{0}\in C^{\infty}(\mathcal{N})$,
\[
\langle\pi^{\circ}v_{0}\mid e^{tX}\pi^{\circ}u_{0}\rangle_{L^{2}(M)}\eq{\ref{eq:def_L_t}}\langle v_{0}\mid\mathcal{L}_{t}u_{0}\rangle_{L^{2}(\mathcal{N})}.
\]

\subsection{Gutzwiller trace formula for $e^{tA}$}\label{subsec:dl_trace_intro}

As a consequence of the spectral realization of the wave generator
$A$, we obtain a trace formula relating the spectrum of $A$ to the
periodic orbits of the geodesic flow.

Let $\gamma$ denote a periodic orbit of period $T_{\gamma}>0$, not
necessarily primitive, and let $T^{\#}_{\gamma}$ be its primitive
period. For $p\in\gamma$, we denote the linearized Poincaré map and
its restriction to the unstable subspace by 
\[
P_{\gamma}:=d_{p}\phi^{T_{\gamma}}|_{\ker\mathcal{A}_{p}},\qquad P_{\gamma,u}:=d_{p}\phi^{T_{\gamma}}|_{E_{u}(p)}.
\]

\begin{cBoxB}[breakable]{}

\begin{thm}[Gutzwiller trace formula]
\label{thm:dl_gutzwiller} Assume the spectral gap \eqref{eq:dl_gap}
and let $A,C$ be as in Theorem~\ref{thm:dl_mean}, for a fixed admissible
frequency cutoff. For every $\varepsilon>0$, there exist a finite
sum of exponentials $E_{\varepsilon}(t)=\sum_{j}m_{j}e^{tz_{j}}$,
with $m_{j}\in\mathbb{Z}$, and a distribution $R_{\varepsilon}$
such that 
\begin{equation}
\sum_{\gamma}\frac{T^{\#}_{\gamma}|\det P_{\gamma,u}|^{-1/2}}{\sqrt{|\det(I-P_{\gamma})|}}\,\delta_{T_{\gamma}}(t)=2\operatorname{Re}\operatorname{Tr}_{(\ker C)^{\perp}}(e^{tA})+E_{\varepsilon}(t)+R_{\varepsilon}(t)\label{eq:dl_gutzwiller}
\end{equation}
 in $\mathcal{D}'((0,+\infty))$, where the sum runs over the periodic
orbits, including repetitions, and the trace is understood in the
sense of distributions. For every $\psi\in C^{\infty}_{c}(\mathbb{R})$,
we have 
\begin{equation}
\left|\left\langle R_{\varepsilon},\psi(\cdot-T)e^{-i\omega\,\cdot}\right\rangle \right|\leq C_{\varepsilon,\psi}\langle\omega\rangle^{d}e^{(\gamma^{+}_{1}+\varepsilon)T}\label{eq:dl_gutzwiller_remainder}
\end{equation}
 for all sufficiently large $T$ and all $\omega\in\mathbb{R}$.
\end{thm}

\end{cBoxB}

\begin{rem}[Determination of the spectrum by periodic orbits]
The periods and the linearized Poincaré maps of the periodic orbits
determine the spectrum of the wave generator $A$ on $(\ker C)^{\perp}$,
with algebraic multiplicities, except for finitely many eigenvalues.
Indeed, let $\chi$ be a smooth function which vanishes near $t=0$
and equals $1$ for large $t$. On $(\ker C)^{\perp}$ and for $\operatorname{Re}z$
large, 
\[
\int^{\infty}_{0}\chi(t)e^{t(A-z)}\,dt\eq{\text{by parts}}(z-A)^{-1}K(z),\qquad K(z):=\int^{\infty}_{0}\chi'(t)e^{t(A-z)}\,dt.
\]
 The operator $K(z)$ is smoothing by Proposition~\ref{prop:dl_wave_group}
since $\chi'$ has compact support in $(0,\infty)$; it is trace class
and entire in $z$. A partition into translates of a compact time
interval, the same smoothing argument and the forward group bound
of Theorem~\ref{thm:dl_mean} justify taking the trace of the time
integral for $\operatorname{Re}z$ sufficiently large. On the generalized
eigenspace of an eigenvalue $\lambda$ of $A$, of algebraic multiplicity
$m_{\lambda}$, the trace of the right-hand side is 
\[
\frac{m_{\lambda}}{z-\lambda}\int^{\infty}_{0}\chi'(t)e^{t(\lambda-z)}\,dt,
\]
 and the integral equals $1$ at $z=\lambda$. Hence the Laplace transform
of $\chi\operatorname{Tr}_{(\ker C)^{\perp}}(e^{tA})$ is meromorphic,
with simple poles at the eigenvalues $\lambda$ and residues $m_{\lambda}$.
They satisfy $\operatorname{Im}\lambda>0$, and the complex conjugate
trace has its poles at $\overline{\lambda}$. For $\varepsilon$ small,
they lie in $\operatorname{Re}z>\gamma^{+}_{1}+\varepsilon$, where
the contribution of $R_{\varepsilon}$ is holomorphic, by summing
the local estimates of \eqref{eq:dl_gutzwiller_remainder}, with the
uniform Sobolev bound on the test proved in Section~\ref{sec:dl_gutzwiller},
 and $E_{\varepsilon}$ contributes only finitely many poles. The
left-hand side of \eqref{eq:dl_gutzwiller} thus determines the eigenvalues
$\lambda$ and their multiplicities, up to finitely many.

This is the analogue for geodesic flows of the uniqueness of the outer-band
spectrum of the prequantum transfer operator \cite[Proposition 1.5.4]{faure-tsujii_prequantum_maps_12}.
\end{rem}

The orbital amplitude in \eqref{eq:dl_gutzwiller} is the amplitude
of the Duistermaat--Guillemin wave trace formula \cite{duistermaat_guillemin_1975}
(apart from the phase factor), multiplied by the damping factor $|\det P_{\gamma,u}|^{-1/2}$,
in accordance with the term $-\frac{1}{2}\operatorname{Op}(k)$ in
\eqref{eq:dl_generator}. Whereas the classical wave trace formula
describes the singularities of the trace at fixed periods, \eqref{eq:dl_gutzwiller_remainder}
gives an exponentially decaying remainder at large times, with $T$
and $\omega$ independent.

The program of deriving an effective quantum dynamics from long-time
correlations, together with a Gutzwiller trace formula with an exponentially
small remainder, was carried out for prequantized symplectic Anosov
diffeomorphisms in \cite[Sections 1.5–1.6]{faure-tsujii_prequantum_maps_12}.
In that setting, we write $\omega=N$ for the integer Fourier mode,
$T\in\mathbb{N}$ for the number of iterates, and $\gamma^{+}_{1}=\log r^{+}_{1}$.
After a change of the margin $\varepsilon$, the estimate has exactly
the same form as \eqref{eq:dl_gutzwiller_remainder}.

For general smooth Anosov flows, Jin and Zworski \cite[Theorem 1]{jin_zworski_local_trace_14},
with the correction by Jin and Tao \cite[Theorem 1]{jin_tao_flat_trace_22},
obtain a local trace formula for the scalar transfer operator with
an arbitrary spectral cutoff $\operatorname{Re}z>-a$, $a>0$, without
assuming a spectral gap. Their Fourier--Laplace estimate implies,
for a fixed smooth compactly supported test function $\psi$, a bound
on the remainder of the form 
\[
C_{a,\varepsilon,\psi}\langle\omega\rangle^{4d+3+\varepsilon}e^{(-a+\varepsilon)T}.
\]
 This follows by shifting the Fourier--Laplace contour, taking a
slightly smaller margin in their estimate. Their orbital weight is
$T^{\#}_{\gamma}/|\det(I-P_{\gamma})|$, i.e. the weight of the scalar
flat trace. In our proof the improvement of the frequency exponent
to $d$ for this scalar trace uses the geometry of the contact flow.
The passage to the amplitude in \eqref{eq:dl_gutzwiller} then requires
a further argument.

\begin{table}[htbp]
\centering
\setlength{\tabcolsep}{3pt}\renewcommand{\arraystretch}{1.2}%
\begin{tabular}{>{\raggedright}p{0.225\textwidth}|>{\raggedright}p{0.125\textwidth}>{\raggedright}p{0.15\textwidth}>{\raggedright}p{0.125\textwidth}>{\raggedright}p{0.145\textwidth}>{\raggedright}p{0.133\textwidth}}
 & {\small Duistermaat--Guillemin} & {\small The author and Tsujii (2015)} & {\small Jin--Zworski, Jin--Tao} & {\small Jézéquel (2021)} & {\small This paper}\tabularnewline
\hline 
{\small Time dependence of the remainder bound} & {\small$T$ fixed} & {\small$e^{(\gamma^{+}_{1}+\varepsilon)T}$} & {\small$e^{(-a+\varepsilon)T}$} & {\small No remainder} & {\small$e^{(\gamma^{+}_{1}+\varepsilon)T}$}\tabularnewline
{\small Frequency dependence of the remainder bound} & {\small Asymptotic expansion} & {\small$\langle\omega\rangle^{d}$} & {\small$\langle\omega\rangle^{4d+3+\varepsilon}$} & {\small ---} & {\small$\langle\omega\rangle^{d}$}\tabularnewline
{\small Parameters} & {\small$|\omega|\to\infty$} & {\small$T\in\mathbb{N}$, $\omega\geq\omega_{\varepsilon}$ independent} & {\small$T,\omega$ independent} & {\small All resonances} & {\small$T,\omega$ independent}\tabularnewline
{\small Spectral cutoff} & {\small ---} & {\small Isolated outer annulus} & {\small$-a$, any $a>0$} & {\small None} & {\small Isolated first band}\tabularnewline
{\small Dynamics} & {\small Wave group} & {\small Prequantum maps} & {\small Smooth Anosov flows} & {\small Ultra-differentiable Anosov flows} & {\small Anosov geodesic flows}\tabularnewline
\end{tabular}\caption{Comparison of trace formulae and their remainder estimates. The bounds
on the remainder are expressed as the product of a time-dependent
factor and a frequency-dependent factor. Here $d$ is half the dimension
of the symplectic manifold for maps, and $\dim M=2d+1$ for flows
($d=1$ for geodesic flows on surfaces). For maps $\gamma^{+}_{1}=\log r^{+}_{1}$,
whereas for the present flow $\gamma^{+}_{1}$ is defined by \eqref{eq:dl_band_exponents}.
The local scalar flat trace of Jin--Zworski--Tao and the global
scalar trace of Jézéquel have different orbital weights from the wave
trace in this paper. No uniform long-time estimate is asserted in
the fixed-time Duistermaat--Guillemin column.}\label{tab:dl_trace_comparison}
\end{table}

The full global trace formula of Jézéquel \cite{jezequel2021global}
holds in the ultra-differentiable classes $\mathcal{C}^{\kappa,\upsilon}$,
$\kappa>0$, $1<\upsilon<2$, extending the analytic case \cite{fried1995meromorphic}.
Table~\ref{tab:dl_trace_comparison} distinguishes an exact sum over
all resonances from an approximation by the isolated first band. For
comparison, in conventional semiclassical quantization of Anosov maps,
long-time bounds for the error may grow exponentially in time, with
estimates involving the topological entropy; see the discussion in
\cite[Remark 1.5.6]{faure-tsujii_prequantum_maps_12}. The bounds
in \eqref{eq:dl_gutzwiller_remainder} and its discrete-time analogue
allow spectral identification by the preceding remark. They are absolute
bounds, not relative errors uniform in both parameters.

For a closed oriented surface of constant curvature $-1$, the orbital
weight in \eqref{eq:dl_gutzwiller} reduces to $T^{\#}_{\gamma}/(e^{T_{\gamma}}-1)$
and the remainder estimate has rate $-3/2+\varepsilon$. In this case
the Selberg trace formula \cite{selberg_1956} gives an exact relation
with the Laplace spectrum. In the variable $z=s-1$, the spectral
zeros of the Selberg zeta function lie on $\operatorname{Re}z=-1/2$,
except for finitely many low-frequency zeros, and its trivial zeros
are at negative integers (with an overlap at $z=-1$). Thus the higher
oscillatory bands of the scalar Pollicott--Ruelle spectrum do not
occur in the divisor of the Selberg zeta function.

\subsection{More details and idea of the proof}

We build on \cite{faure-tsujii_anosov_flows_16} on the band structure
of the Pollicott--Ruelle spectrum of contact Anosov flows. Here the
contact manifold is the unit cotangent bundle $M=T^{*}_{1}\mathcal{N}$,
i.e. it has an additional vertical distribution $V\subset\mathrm{Ker}\mathcal{A}$
defined in \eqref{eq:def_V}.

\subsubsection{Pollicott--Ruelle spectrum and band structure in anisotropic Sobolev
spaces}\label{subsec:dl_bands_intro}

We recall the main results concerning the discrete Pollicott--Ruelle
spectrum of $X$ and its band structure. For a more detailed overview,
see \cite[Section 5]{Faure_ICM2026}.

Since $X$ is skew-adjoint in $L^{2}(M)$, the resonant states of
$X$ associated with resonances of negative real part do not belong
to $L^{2}\left(M\right)$. They become eigenvectors of $X$ in suitable
anisotropic Sobolev spaces that we define now. For $\rho\in T^{*}M$,
we write 
\[
\langle\rho\rangle:=(1+|\rho|^{2}_{g^{-1}_{M}})^{1/2}\in\mathbb{R}^{+},
\]
where the norm is given by $g^{-1}_{M}$, the dual of a Riemannian
metric on $M$.

We lift the dynamics from $M$ to its cotangent bundle $T^{*}M$ and
follow the evolution of wave packets. The uncertainty principle governs
their simultaneous localization in symplectically conjugate directions.
Section \ref{sec:dl_band} specifies the transform and the escape
weight used below.

\begin{cBoxA}{}

\begin{defn}[Anisotropic Sobolev spaces]
Let 
\[
\mathcal{T}_{M}:C^{\infty}(M)\longrightarrow C^{\infty}(T^{*}M)
\]
be the \textbf{wave packet transform} on $M$, and let $W:T^{*}M\to\mathbb{R}_{+}$
be an adapted \textbf{escape weight}. We set 
\[
\mathcal{H}^{s}_{W}(M)=\overline{C^{\infty}(M)}^{\ \|\cdot\|_{\mathcal{H}^{s}_{W}}},\qquad\|u\|_{\mathcal{H}^{s}_{W}}=\|\langle\rho\rangle^{s}W\mathcal{T}_{M}u\|_{L^{2}(T^{*}M)},
\]
which is the \textbf{anisotropic Sobolev space} with Sobolev order
$s\in\mathbb{R}$.
\end{defn}

\end{cBoxA}

The construction of the wave packet transform relies on the choice
of a metric $g$ on $T^{*}M$ compatible with the canonical symplectic
form, see \cite{faure_tsujii_Ruelle_resonances_density_2016} and
\cite{faure_2026_gma} for a recent geometrical setting. Then the
escape weight $W$ on $T^{*}M$ is chosen such that $W$ decays along
lifted trajectories in $T^{*}M$ away from the trapped set $\Sigma$
given by
\[
\Sigma:=\{\omega\mathcal{A}_{p}:p\in M,\ \omega\neq0\}\quad\subset T^{*}M.
\]

For any $C>0$, the escape weight $W$ can be chosen so that\textbf{
$X$} has discrete spectrum in $\operatorname{Re}z>-C$\textbf{.}
The eigenvalues and generalized eigenspaces in this half-plane are
independent of the admissible choices \cite{liverani_butterley_07,fred_flow_09}.

\begin{cBoxA}{}
\begin{defn}[Pollicott--Ruelle spectrum]
The \textbf{Pollicott--Ruelle spectrum of $X$} is the intrinsic
discrete spectrum of $X$ in the half-planes $\operatorname{Re}z>-C$,
as $C>0$ increases.
\end{defn}

\end{cBoxA}

The Pollicott--Ruelle eigenvalues are traditionally called \textbf{resonances}
because they manifest themselves as discrete exponential mode contributions
in time correlation functions.

For $k\in\mathbb{N}$, as in \cite{faure-tsujii_anosov_flows_16},
consider the vector bundle 
\[
\mathcal{F}_{k}:=|\det E_{s}|^{-1/2}\otimes\mathrm{Pol}_{k}(E_{s})\longrightarrow M,
\]
where $\mathrm{Pol}_{k}$ consists of homogeneous polynomials of degree
$k$. Put $D_{t}(p)=d_{p}\phi^{t}|_{E_{s}(p)}$. In a continuous density
trivialization, the pull-back of a polynomial half-density is
\[
(e^{tX_{\mathcal{F}_{k}}}s)(p)(v)=|\det D_{t}(p)|^{1/2}s(\phi^{t}p)(D_{t}(p)v),\qquad v\in E_{s}(p).
\]

\begin{cBoxA}{}
\begin{defn}[Band exponents]
For $k\in\mathbb{N}$,
\begin{equation}
\gamma^{\pm}_{k}:=\lim_{t\to\pm\infty}\frac{1}{t}\log\|e^{tX_{\mathcal{F}_{k}}}\|_{L^{\infty}\rightarrow L^{\infty}},\qquad B_{k}:=\{z\in\mathbb{C}:\gamma^{-}_{k}\leq\operatorname{Re}z\leq\gamma^{+}_{k}\}.\label{eq:dl_band_exponents}
\end{equation}
We use the operator norm on $L^{\infty}(M;\mathcal{F}_{k})$. Any
two continuous bundle metrics are uniformly equivalent by compactness,
so they give the same exponents.
\end{defn}

\end{cBoxA}
 
\begin{rem}
The spectrum of the generator $X_{\mathcal{F}_{k}}$ on $L^{2}(M;\mathcal{F}_{k})$
is contained in the band $B_{k}$. For a hyperbolic surface, one has
$\gamma^{\pm}_{k}=-\tfrac{1}{2}-k$ \cite{dyatlov_faure_guillarmou_2014,faure_2026_geodesic_wave}.
For a general manifold, we have $\gamma^{-}_{k}\leq\gamma^{+}_{k}$
and the bands move to the left as $k$ increases. For Anosov geodesic
flows, at large $|\operatorname{Im}z|$, the Pollicott--Ruelle spectrum
in a fixed right half-plane $\operatorname{Re}z>-C$ is contained
in arbitrarily small enlargements of these bands $B_{k}$ \cite{faure-tsujii_anosov_flows_16}
and the resolvent $z\mapsto\left(z-X\right)^{-1}$ is uniformly bounded
in the high-frequency gaps between enlarged bands on the anisotropic
space $\mathcal{H}_{W}(M)$ of \cite[Theorem 1.7, estimate (1.16)]{faure-tsujii_anosov_flows_16},
with escape order chosen for the prescribed half-plane and gap margins.
The assumption \eqref{eq:dl_gap} isolates the first band $B_{0}$
from $B_{1}$ as shown in Figure \ref{fig:dl_icm_bands}.
\end{rem}

\subsubsection{Realization of the first band on \texorpdfstring{$\mathcal{N}$}{N}}\label{subsec:dl_realization_intro}

As explained in \cite{faure-tsujii_anosov_flows_16}, the Pollicott--Ruelle
resonant states are microlocalized, in a suitable sense, near the
symplectic trapped set $\Sigma\subset T^{*}M$, which we now describe.
For $\sigma\in\{+1,-1\}$, the two components of the symplectic trapped
cone in $T^{*}M$ are defined by 
\[
\qquad\Sigma_{\sigma}:=\{\rho\in\Sigma:\sigma\omega>0\}.
\]
For the geodesic flow, the two maps 
\[
\Phi_{\sigma}:T^{*}\mathcal{N}\setminus0\longrightarrow\Sigma_{\sigma},\qquad\Phi_{\sigma}(\eta)=\sigma r\mathcal{A}_{\sigma\eta/r},\qquad r=|\eta|_{g^{-1}_{\mathcal{N}}},
\]
are symplectic isomorphisms because $\Phi^{\circ}_{\sigma}\theta_{T^{*}M}=\theta_{T^{*}\mathcal{N}}$
where $\theta_{T^{*}M},\theta_{T^{*}\mathcal{N}}$ are respectively
the canonical Liouville one forms on $T^{*}M,T^{*}\mathcal{N}$. Thus
the Hamiltonian dynamics on $\Sigma_{\sigma}$ induced by the flow
has its natural realization on $T^{*}\mathcal{N}$. We can also realize
this identification at the level of Hilbert spaces, as follows.

A crucial geometric property for the realization of the first band
on the base manifold $\mathcal{N}$ is that the three Lagrangian subspaces
$V_{p}=\ker d_{p}\pi$, $E_{s}(p)$ and $E_{u}(p)$ of $\ker\mathcal{A}_{p}$
are pairwise transverse \cite{klingenberg1974riemannian} (see Section~\ref{sec:dl_triplet}).
This transversality is the key to the following result.

\begin{cBoxB}{}
\begin{thm}[Realization of the first band]
\label{thm:dl_fredholm} For $s\in\mathbb{R}$ and $\sigma\in\{+1,-1\}$,
set 
\[
\mathcal{H}^{s}_{\sigma}(\Sigma):=P_{\sigma}\mathcal{H}^{s}_{W}(M),\qquad B_{\sigma}:=P_{\sigma}\pi^{\circ}.
\]
For every sufficiently large admissible frequency cutoff $b$ (see
Figure~\ref{fig:dl_icm_bands}), the two operators 
\[
H^{s}(\mathcal{N})\xrightarrow{\ B_{\sigma}\ }\mathcal{H}^{s+d/4}_{\sigma}(\Sigma)\xrightarrow{\ (\pi^{\circ})^{\dagger}\ }H^{s+d/2}(\mathcal{N})
\]
are Fredholm. The first is surjective, with $\mathrm{dim}\ker B_{\sigma}<\infty$,
$\ker B_{\sigma}\subset C^{\infty}\left(\mathcal{N}\right)$, and
the second is injective.
\end{thm}

\end{cBoxB}

With the positive sign $\sigma=+1$, set 
\begin{equation}
C:=(\pi^{\circ})^{\dagger}P_{+}\pi^{\circ},\label{eq:dl_def_C}
\end{equation}
so that $(\ker C)^{\perp}=(\ker B_{+})^{\perp}\subset L^{2}(\mathcal{N}).$ 

For the choice of the frequency cutoff $b>0$, let 
\[
P_{b}:L^{2}(\mathcal{N})\to(\ker B_{+})^{\perp}
\]
 be the orthogonal projection onto $(\ker B_{+})^{\perp}$, extended
to the Sobolev scale. We set 
\[
\mathcal{H}^{s}(\mathcal{N}):=P_{b}H^{s}(\mathcal{N})\subset H^{s}(\mathcal{N}).
\]
For a fixed admissible frequency cutoff $b$, the projector $P_{b}$
and the spaces $\mathcal{H}^{s}(\mathcal{N})$ are intrinsic, i.e.
independent of the admissible choices in the construction of the anisotropic
Sobolev spaces.

The preceding theorem gives an isomorphism 
\begin{equation}
B_{+}:\mathcal{H}^{s}(\mathcal{N})\xrightarrow{\sim}\mathcal{H}^{s+d/4}_{+}(\Sigma).\label{eq:dl_state_space}
\end{equation}
On $\mathcal{H}^{s}(\mathcal{N})$ the generator is 
\begin{equation}
A:=B^{-1}_{+}XB_{+},\label{eq:def_A}
\end{equation}
with domain $\mathcal{H}^{s+1}(\mathcal{N})$. To write it on all
of $H^{s}$, extend by a constant $\zeta$ on $\ker C$ with $\operatorname{Im}\zeta>b$
and $\operatorname{Re}\zeta\in[\gamma^{-}_{0},\gamma^{+}_{0}]$. 
\[
\begin{CD}\mathcal{H}^{s+d/4}_{+}(\Sigma)@>{e^{tX}}>>\mathcal{H}^{s+d/4}_{+}(\Sigma)\\
@A{B_{+}}AA@AA{B_{+}}A\\
\mathcal{H}^{s}(\mathcal{N})@>{e^{tA}}>>\mathcal{H}^{s}(\mathcal{N})
\end{CD}
\]

On the base and on the positive band, respectively, we have
\[
B^{-1}_{+}B_{+}=P_{b},\qquad B_{+}B^{-1}_{+}=\mathrm{Id}.
\]
The diagram gives
\[
e^{tX}P_{+}\eq{\ref{eq:def_A}}B_{+}e^{tA}B^{-1}_{+}P_{+}.
\]
We use that the time reversal map $\mathcal{I}$ satisfies $\mathcal{I}^{2}=I$
and
\[
X^{\dagger}=-X,\qquad\mathcal{I}^{\circ}X\mathcal{I}^{\circ}=-X,\qquad P_{-}=\mathcal{I}^{\circ}P^{\dagger}_{+}\mathcal{I}^{\circ}.
\]
Consequently, 
\[
e^{tX}P_{-}\eq{\ref{eq:dl_dual_branch},\ref{eq:dl_time_reversal}}\mathcal{I}^{\circ}e^{-tX}P^{\dagger}_{+}\mathcal{I}^{\circ}\eq{\text{adjunction}}\mathcal{I}^{\circ}(e^{tX}P_{+})^{\dagger}\mathcal{I}^{\circ},
\]
giving \eqref{eq:dl_correlations}.

To recover the spherical means, compress each term by $\pi^{\circ}$
and its adjoint. Since $CP_{b}=C$ and $P_{b}$ commutes with the
group,
\[
(\pi^{\circ})^{\dagger}e^{tX}P_{+}\pi^{\circ}\eq{\ref{eq:dl_wave_group}}Ce^{tA}P_{b}\eq{\text{invariance}}Ce^{tA}.
\]
The negative branch gives $(Ce^{tA})^{\dagger}$ since $\pi\mathcal{I}=\pi$.
Thus in $\mathcal{L}_{t}$ the low term and the remainder are
\[
\mathcal{L}^{\mathrm{low}}_{t}=(\pi^{\circ})^{\dagger}F_{t}\pi^{\circ},\qquad R_{t}=(\pi^{\circ})^{\dagger}R^{M}_{t}\pi^{\circ}.
\]
The gain of $d/2$ Sobolev orders for $R_{t}$ follows from the transversality
of the geodesic flow after a fixed positive time, as explained in
the proof of Theorem~\ref{thm:dl_mean}.

\textbf{Organization of the paper.} In Section~\ref{sec:dl_fibration}
we study the geometry of the pull-back $\pi^{\circ}$ in $T^{*}M$
and obtain the symplectic maps $\Phi_{\sigma}$. Section~\ref{sec:dl_triplet}
concerns the three Lagrangian subspaces $V,E_{s},E_{u}$ and the symbols
$k$ and $c$. In Section~\ref{sec:dl_linear_observation} we compute
the linear model of $B_{\sigma}=P_{\sigma}\pi^{\circ}$ and of the
spherical average. In Section~\ref{sec:dl_band} we construct the
projectors $P_{\pm}$ and the group $e^{tX}$ on the first band. In
Section~\ref{sec:dl_mixed_observation} we obtain the symbols of
$B_{\sigma}$ and $C$ and prove Theorem~\ref{thm:dl_C}. Section
\ref{sec:dl_dynamical_laplacian} relates $X^{2}B_{+}+B_{+}\Delta_{\mathcal{N}}$
to the transverse Laplacian. In Section \ref{sec:dl_effective_generator}
we prove Theorem \ref{thm:dl_fredholm}, transport the group on the
positive part of the first band to $\mathcal{N}$ and compute $A^{2}$.
The spectral location of $A$ determines the choice of square root
in the proof of Theorem \ref{thm:dl_generator}. In Section~\ref{sec:dl_spherical_means}
we prove Theorems~\ref{thm:dl_propagator}, \ref{thm:dl_mean} and
\ref{thm:dl_uniqueness}. Section~\ref{sec:dl_gutzwiller} proves
the Gutzwiller trace formula of Theorem~\ref{thm:dl_gutzwiller}.
Section~\ref{sec:dl_discussion} treats constant curvature. The appendix
contains the proofs of the microlocal estimates.

\subsection{Historical background and related works}

In statistical mechanics, the decay of time correlations describes
the loss of memory of an initial state. The study of dynamical zeta
functions and resonances for hyperbolic systems originates in the
works of Ruelle, Pollicott and Rugh \cite{Ruelle_76,pollicott1986meromorphic,ruelle_86,rugh_92}
(see also \cite{eckmann_ruelle_85}).

The construction of functional spaces adapted to hyperbolic dynamics
was developed in \cite{liverani_02,liverani_04,gouezel_2008,baladi_05,Baladi-Tsujii08}.
For hyperbolic flows, important results on the decay of correlations
were obtained in \cite{dolgopyat_98,liverani_contact_04}. For expanding
maps on Cantor sets, Naud obtained a zero-free strip for the dynamical
zeta function under a non-local integrability condition, with applications
to Fuchsian Schottky groups \cite{naud_expanding_2005}. For smooth
Anosov flows, anisotropic spaces give a realization of the discrete
spectrum of resonances \cite{liverani_butterley_07,tsujii_08}.

The microlocal point of view adopted in this paper comes from the
study of simple models, which we recommend as an introduction. For
real analytic expanding maps of the circle and hyperbolic maps of
the torus, the Pollicott--Ruelle resonances are the eigenvalues of
a trace class operator, obtained from the transfer operator by a conjugation
similar to the one which reveals quantum resonances \cite{fred-RP-06}.
This indicated the role of anisotropic Sobolev spaces and of microlocal
analysis, developed for Anosov diffeomorphisms in \cite{fred-roy-sjostrand-07}.
Following a suggestion of C.~Liverani in 2006 to add a neutral direction,
the model of partially expanding maps \cite{fred_expanding_09} showed
that the spectral gap comes from a trapped set of the dynamics lifted
to the cotangent bundle. In this model one observes a semiclassical
spectrum, which suggests an emergent quantum dynamics on the trapped
set, a fractal set of Cantor type.

The microlocal approach interprets the decay of correlations in terms
of the escape of frequencies in the cotangent bundle \cite{fred-roy-sjostrand-07,fred_flow_09}.
It gives upper bounds on the number of resonances \cite{dyatlov_Ruelle_resonances_2012},
and estimates on the decay of correlations for normally hyperbolic
trapping \cite{nonenmacher_zworski_2013}. Giulietti, Liverani and
Pollicott proved meromorphic continuation of the dynamical zeta function
for smooth Anosov flows \cite{giulietti_liverani_pollicott_2013}.
Dyatlov and Zworski gave a microlocal proof \cite{dyatlov_zworski_zeta_2013}.
The dynamical trace formula, originating in the work of Guillemin
\cite{guillemin1977lectures}, was developed for smooth Anosov flows
by Jin and Zworski \cite{jin_zworski_local_trace_14}, with a subsequent
correction \cite{jin_tao_flat_trace_22}. For analytic flows, see
Fried \cite{fried1995meromorphic}, and for ultra-differentiable flows,
the global trace formula of Jézéquel \cite{jezequel2021global}. The
analysis of dynamical determinants in Gevrey classes was developed
in \cite{bonthonneau2020fbi}. The comparison with the long-time trace
formula for prequantum maps \cite[Sections 1.5–1.6]{faure-tsujii_prequantum_maps_12}
is given in Table~\ref{tab:dl_trace_comparison}. Related developments
concern resonance projectors for normally hyperbolic trapped sets
\cite{dyatlov_resonance_band_2013}, the spectral theory of open hyperbolic
systems \cite{dyatlov_guillarmou_2014}, resonance counting for Axiom
A flows \cite{jin2025counting}, Morse--Smale flows \cite{dang2020spectralI,dang2020spectralII}
and the perturbation of resonances \cite{bonthonneau2018flow}. For
a recent account of microlocal methods in hyperbolic dynamics and
geometry, see \cite{lefeuvre2025microlocal}.

In constant negative curvature, harmonic analysis on symmetric spaces
already relates geodesic dynamics to the Laplace spectrum \cite{Helgason1984,selberg_1956}.
On compact hyperbolic surfaces, Anantharaman and Zelditch related
Wigner and Patterson--Sullivan distributions \cite{AnantharamanZelditch2007}
and constructed an exact intertwining operator between the geodesic
flow and the Schrödinger evolution on observables \cite{anantharaman2012intertwining}.
The relation between the Pollicott--Ruelle resonances of the geodesic
flow and the spectrum of tensor Laplacians on compact hyperbolic manifolds
was developed in \cite{dyatlov_faure_guillarmou_2014}; see also the
classical--quantum correspondence on hyperbolic surfaces in \cite{guillarmou_weich_resonances_16,faure_2026_geodesic_wave}.

For the prequantum cat map, the quantum map appears in the resonance
spectrum \cite{fred-PreQ-06}. For prequantized symplectic Anosov
diffeomorphisms, the author and Tsujii showed that the restriction
of the transfer operator to the isolated outer band governs long-time
correlations and has the properties of a quantum map \cite{faure-tsujii_prequantum_maps_12}.
For contact Anosov flows, the wave packets that contribute at long
times concentrate near the symplectic trapped set. The band structure
was announced in \cite{faure_tsujii_band_CRAS_2013}. The wave packets
adapted to the Hölder regularity of the trapped set give a fractal
Weyl upper bound for Anosov flows \cite{faure_tsujii_Ruelle_resonances_density_2016}.
For contact flows, the normal Taylor expansion gives the band structure
and the approximation of the propagator \cite{faure-tsujii_anosov_flows_16}.
The present article continues this program in the case of geodesic
flows. The spherical mean formula on hyperbolic surfaces \cite{faure_2026_geodesic_wave}
provides a constant-curvature model.

For a smooth contact Anosov flow on a closed $(2d+1)$-manifold, let
$\chi_{0}>0$ be a uniform contraction rate on $E_{s}$ forward and
$E_{u}$ backward. The author and Tsujii proved meromorphic continuation
of the semiclassical (Gutzwiller--Voros) zeta function \cite{faure-tsujii_anosov_flows_13}
(Theorem 1.2). For arbitrarily small $0<\tau<\chi_{0}/2$, all but
finitely many zeros satisfy
\[
|\operatorname{Re}z|<\tau\qquad\text{or}\qquad\operatorname{Re}z<-\chi_{0}+\tau.
\]
There are only finitely many poles to the right of $-\chi_{0}+\tau$.
In the first strip, the number of zeros with imaginary part in $[\omega,\omega+|\omega|^{\delta}]$
is bounded above and below by positive multiples of $|\omega|^{d+\delta}$
for each $0<\delta<1$ and sufficiently large $|\omega|$. This weak
Weyl law concerns the zeros of the semiclassical zeta function.

For a fixed admissible frequency cutoff $b$, the spherical means
themselves determine $C$ and the wave group on $(\ker C)^{\perp}$
(Theorem \ref{thm:dl_uniqueness}). This makes the wave dynamics independent
of the auxiliary microlocal choices. Here the new point is to realize
the first band on the base manifold also in variable curvature, using
the projected pull-back $B_{+}$. The effective wave group acts on
ordinary Sobolev spaces, and its generator is determined by the geometry
of the metric and of the unstable distribution, up to the remainder
in \eqref{eq:dl_generator}. This describes the dynamics of the leading
fluctuations of the classical correlation functions.

A preliminary version of the main results of this paper, including
the emergence and uniqueness of the effective wave dynamics, was announced
in a lecture at the Collège de France on February 2, 2024 \cite{faure_2024_college_de_france}.

\section{Geometry of the fibration $T^{*}_{1}\mathcal{N}\rightarrow\mathcal{N}$}\label{sec:dl_fibration}

In this section we study the geometry of the fibration $\pi:M=T^{*}_{1}\mathcal{N}\to\mathcal{N}$.
It will be used to understand the pull-back operator $\pi^{\circ}$,
which enters the definition of the operator $B_{+}=P_{+}\pi^{\circ}$
(Theorem~\ref{thm:dl_fredholm}). This operator is at the heart of
the definition $A=B^{-1}_{+}XB_{+}$ of the wave generator \eqref{eq:def_A}.

Let $(\mathcal{N},g_{\mathcal{N}})$ be a smooth, closed, connected
Riemannian manifold of dimension $d+1\geq2$, with unit cotangent
bundle and projection 
\[
M=T^{*}_{1}\mathcal{N}=\left\{ p\in T^{*}\mathcal{N}:\left|p\right|_{g^{-1}_{\mathcal{N}}}=1\right\} ,\qquad\pi:M\longrightarrow\mathcal{N},
\]
and let $S_{q}=\pi^{-1}(q)$ be the unit sphere over $q\in\mathcal{N}$.
The Anosov assumption is not used in this section.

\begin{cBoxA}{}

\begin{defn}[Contact form, geodesic vector field, vertical distribution]
\label{def:dl_contact_structure} For $p\in M$ and $q=\pi(p)$,
we have $p\in T^{*}_{q}\mathcal{N}$. The \textbf{contact form} $\mathcal{A}$
on $M$ is 
\[
\mathcal{A}_{p}(v)=p(d_{p}\pi(v)),\qquad v\in T_{p}M.
\]
The \textbf{geodesic vector field} $X$ is its Reeb vector field,
defined by 
\[
\mathcal{A}(X)=1,\qquad\iota_{X}d\mathcal{A}=0,
\]
and $\phi^{t}:M\to M$, $t\in\mathbb{R}$, is its flow. The \textbf{vertical
distribution} is 
\[
V=\ker d\pi\subset\ker\mathcal{A},\qquad V_{p}=T_{p}S_{q}.
\]
\end{defn}

\end{cBoxA}

These are the objects of \eqref{eq:dl_contact}, \eqref{eq:def_X}
and \eqref{eq:def_V}. For every $p\in M$, $(\ker\mathcal{A}_{p},d\mathcal{A}_{p})$
is a symplectic vector space of dimension $2d$, in which $V_{p}$
is a Lagrangian subspace (Proposition~\ref{prop:dl_symplectic_sections}).
\begin{rem}
We have $\mathcal{A}=\theta_{T^{*}\mathcal{N}}|_{M}$, where $\theta_{T^{*}\mathcal{N}}$
is the Liouville form on $T^{*}\mathcal{N}$. For the symplectic form
$\Omega_{T^{*}\mathcal{N}}=d\theta_{T^{*}\mathcal{N}}$, the Hamiltonian
vector field $X_{H}$ of the kinetic energy $H(p)=\frac{1}{2}|p|^{2}_{g^{-1}_{\mathcal{N}}}$
on $T^{*}\mathcal{N}$ satisfies $\iota_{X_{H}}\Omega_{T^{*}\mathcal{N}}=-dH$
and $X_{H}|_{M}=X$. Indeed, in polar coordinates $p\mapsto rp$,
the Liouville form is $r\mathcal{A}$ and $H=r^{2}/2$. Consequently
$X_{H}$ is the homogeneous extension of $X$: for $p\in M$ and $r>0$,
\[
X_{H}(rp)=r\,d_{p}s_{r}(X(p)),\qquad s_{r}(p)=rp.
\]
The smooth vector field $X_{H}$ extends across the zero section.
By Hamilton's equations, 
\begin{equation}
d_{p}\pi(X(p))=\check{g}^{-1}_{\mathcal{N}}p,\label{eq:dl_geodesic_velocity}
\end{equation}
 where $\check{g}_{\mathcal{N}}(v)=g_{\mathcal{N}}(v,\cdot)$: the
curves $t\mapsto\pi(\phi^{t}(p))$ are the unit-speed geodesics of
$\mathcal{N}$. We study $X$ in Section~\ref{sec:dl_triplet}. 
\end{rem}

The section is organized as follows. We first compute the adjoint
of $\pi^{\circ}$, which is the spherical average (Proposition~\ref{prop:dl_observation}).
We then study the set $V^{\perp}\subset T^{*}M$ of the covectors
which vanish on the vertical distribution $V$. It contains the differentials
$d(\pi^{\circ}u)$, $u\in C^{\infty}(\mathcal{N})$, and the trapped
set $\Sigma=\{\omega\mathcal{A}_{p}:\ p\in M,\ \omega\neq0\}$ of
Section~\ref{subsec:dl_bands_intro}. We show that $V^{\perp}$ is
a coisotropic submanifold of $T^{*}M$ (Proposition~\ref{prop:dl_coisotropic}).
From its geometry we obtain the two symplectic maps $\Phi_{\sigma}:T^{*}\mathcal{N}\setminus0\to\Sigma_{\sigma}$,
$\sigma=\pm1$, of Section~\ref{subsec:dl_realization_intro} (Proposition~\ref{prop:dl_symplectic_sections}),
and, at each point $\rho\in\Sigma$, a Lagrangian subspace of the
symplectic orthogonal of $T_{\rho}\Sigma$ (Proposition~\ref{prop:dl_vertical_normal}).

\subsection{The pull-back $\pi^{\circ}$ and the spherical average $(\pi^{\circ})^{\dagger}$}

Let $dq$ be the Riemannian density on $\mathcal{N}$ and $dp$ the
Riemannian density on the sphere $S_{q}$. The contact density on
$M$ is 
\begin{equation}
dm=\frac{1}{d!}|\mathcal{A}\wedge(d\mathcal{A})^{d}|=dp\,dq.
\end{equation}
In other words, 
\begin{equation}
\int_{M}f\,dm=\int_{\mathcal{N}}\int_{S_{q}}f(p)\,dp\,dq.\label{eq:dl_disintegration}
\end{equation}
Indeed, in polar coordinates $\eta=rp$, $r>0$, the Liouville form
on $T^{*}\mathcal{N}\setminus0$ is $r\mathcal{A}$. Its symplectic
density is $r^{d}\,dr\,dm$, and in an orthonormal cotangent frame
it is $r^{d}\,dr\,dp\,dq$. With $c_{d}:=\operatorname{Vol}(S^{d})^{-1}$,
the normalized density \eqref{eq:def_d_mu_N} is $d\mu_{M}=c_{d}\,dm$.

\begin{cBoxB}{}

\begin{prop}[Normalized pull-back]
\label{prop:dl_observation} With the densities $dq$ and $d\mu_{M}$,
the pull-back $\pi^{\circ}$ extends to an isometry $L^{2}(\mathcal{N})\to L^{2}(M)$.
Its Hilbert adjoint is the \textbf{spherical average} 
\begin{equation}
((\pi^{\circ})^{\dagger}f)(q)=c_{d}\int_{S_{q}}f(p)\,dp,\qquad q\in\mathcal{N}.\label{eq:dl_spherical_average}
\end{equation}
 In particular 
\begin{equation}
(\pi^{\circ})^{\dagger}\pi^{\circ}=\operatorname{Id}.\label{eq:dl_observation_identity}
\end{equation}
\end{prop}

\end{cBoxB}
 
\begin{proof}
Disintegrate the scalar product to read off the adjoint. For smooth
data, 
\begin{align*}
\langle\pi^{\circ}u|f\rangle_{L^{2}(M)} & \eq{\ref{eq:dl_disintegration}}\int_{\mathcal{N}}\overline{u(q)}\,c_{d}\int_{S_{q}}f\,dp\,dq\\
 & \eq{\ref{eq:dl_spherical_average}}\langle u|(\pi^{\circ})^{\dagger}f\rangle_{L^{2}(\mathcal{N})}.
\end{align*}
Since $c_{d}\int_{S_{q}}dp=1$, \eqref{eq:dl_observation_identity}
follows, as well as the bounded extensions by density. 
\end{proof}

The pull-back transports a covector by the dual of $d_{p}\pi$. Allowing
$p$ to vary above $q$ gives the following geometry. 

\subsection{The coisotropic submanifold $V^{\perp}$ and its characteristic spheres}

\begin{figure}[H]
\centering{}\includegraphics[width=0.88\columnwidth]{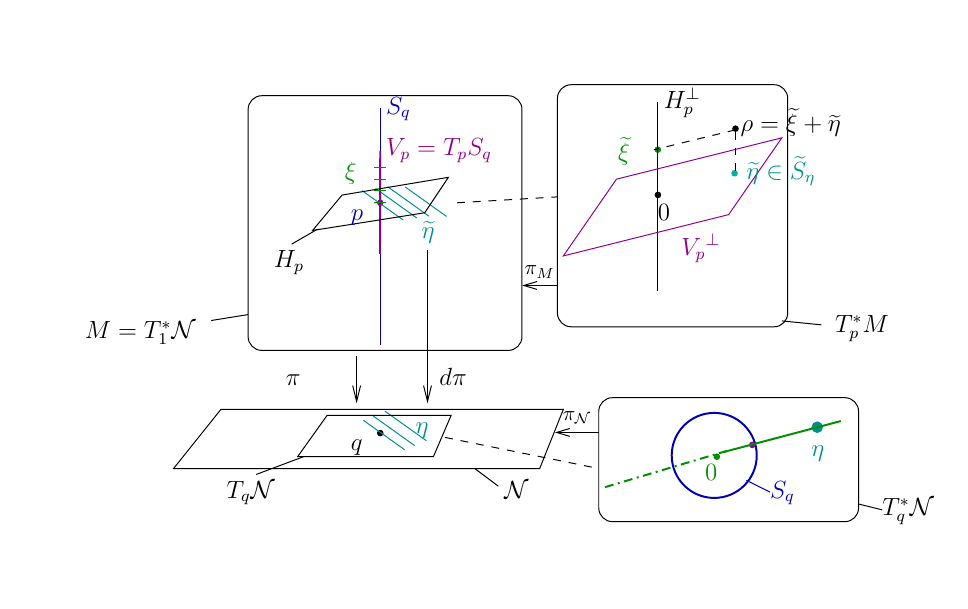}
\caption{The lifted covector $\widetilde{\eta}=(d_{p}\pi)^{*}\eta$ belongs
to the characteristic sphere $\widetilde{S}_{\eta}$. The drawing
also shows a complement $H_{p}$ of $V_{p}$ in $T_{p}M$, for instance
the horizontal space of the Levi-Civita connection (in Section~\ref{sec:dl_triplet},
$H_{p}$ denotes its intersection with $\ker\mathcal{A}_{p}$), and
the associated decomposition $\rho=\widetilde{\xi}+\widetilde{\eta}$
of a covector $\rho\in T^{*}_{p}M$, with $\widetilde{\eta}\in V^{\perp}_{p}$
and $\widetilde{\xi}\in H^{\perp}_{p}$.}
\label{fig:dl_phi2}
\end{figure}

Recall the projection $\pi:M\to\mathcal{N}$. We denote the canonical
projections by 
\[
\pi_{M}:T^{*}M\to M,\qquad\pi_{\mathcal{N}}:T^{*}\mathcal{N}\to\mathcal{N}.
\]
As in Section~\ref{subsec:dl_realization_intro}, $\theta_{T^{*}M}$
and $\theta_{T^{*}\mathcal{N}}$ are the Liouville forms. We write
$\theta=\theta_{T^{*}M}$, $\Omega=d\theta$ and $\Omega_{T^{*}\mathcal{N}}=d\theta_{T^{*}\mathcal{N}}$.
\begin{cBoxA}{}

\begin{defn}[Characteristic spheres]
\label{def:dl_characteristic_spheres} Let 
\[
V^{\perp}=\{\rho\in T^{*}_{p}M:\rho|_{V_{p}}=0,\ p\in M\}
\]
be the annihilator of $V$. Since $d_{p}\pi$ is surjective, every
$\rho\in V^{\perp}$ has the form $\rho=(d_{p}\pi)^{*}\eta$ for a
unique $\eta\in T^{*}_{\pi(p)}\mathcal{N}$. We define 
\begin{equation}
\Pi:V^{\perp}\to T^{*}\mathcal{N},\qquad\Pi((d_{p}\pi)^{*}\eta)=\eta.\label{eq:dl_reduction_map}
\end{equation}
For $\eta\in T^{*}_{q}\mathcal{N}$, let 
\begin{equation}
\begin{gathered}i_{\eta}:S_{q}\to T^{*}M,\quad p\mapsto(d_{p}\pi)^{*}\eta,\\
\widetilde{S}_{\eta}=i_{\eta}(S_{q})=\Pi^{-1}(\eta).
\end{gathered}
\label{eq:dl_isotropic_sphere}
\end{equation}
\end{defn}

\end{cBoxA}
 The square below identifies $V^{\perp}$ with the fiber product.
In particular $\Pi$ is a submersion and each $i_{\eta}$ an embedding.
See Figure~\ref{fig:dl_phi2}. 
\begin{equation}
\begin{CD}V^{\perp}@>{\Pi}>>T^{*}\mathcal{N}\\
@V{\pi_{M}}VV@VV{\pi_{\mathcal{N}}}V\\
M@>{\pi}>>\mathcal{N}
\end{CD}\label{eq:dl_fiber_square}
\end{equation}

\begin{cBoxB}{}

\begin{prop}[Symplectic reduction of the vertical annihilator]
\label{prop:dl_coisotropic} Let $j:V^{\perp}\hookrightarrow T^{*}M$
be the inclusion. Then 
\begin{equation}
j^{\circ}\theta=\Pi^{\circ}\theta_{T^{*}\mathcal{N}},\qquad j^{\circ}\Omega=\Pi^{\circ}\Omega_{T^{*}\mathcal{N}}.\label{eq:dl_reduction_forms}
\end{equation}
The submanifold $V^{\perp}$ is coisotropic, with characteristic distribution
\begin{equation}
(T_{\rho}V^{\perp})^{\perp_{\Omega}}=\ker d_{\rho}\Pi=T_{\rho}\widetilde{S}_{\eta},\qquad\rho\in\widetilde{S}_{\eta}.\label{eq:dl_characteristic}
\end{equation}
Its leaves are the $d$-spheres $\widetilde{S}_{\eta}$, with $i^{\circ}_{\eta}\theta=0$.
The map $[\rho]\mapsto\Pi(\rho)$ identifies the symplectic quotient
with $(T^{*}\mathcal{N},\Omega_{T^{*}\mathcal{N}})$.
\end{prop}

\end{cBoxB}
 
\begin{proof}
Use the naturality of the Liouville form in the above diagram. For
$\rho=(d_{p}\pi)^{*}\eta$ and $U\in T_{\rho}V^{\perp}$, 
\begin{align*}
(j^{\circ}\theta)_{\rho}(U) & \eq{\text{Liouville form}}\rho(d_{\rho}(\pi_{M}\circ j)U)\\
 & \eq{\ref{eq:dl_reduction_map}}\eta(d_{p}\pi\,d_{\rho}(\pi_{M}\circ j)U)\\
 & \eq{\ref{eq:dl_fiber_square}}\eta(d_{\eta}\pi_{\mathcal{N}}\,d_{\rho}\Pi U)\eq{\text{Liouville form}}(\Pi^{\circ}\theta_{T^{*}\mathcal{N}})_{\rho}(U).
\end{align*}
Taking $d$ gives \eqref{eq:dl_reduction_forms}. Since $\Pi$ is
a submersion onto a symplectic manifold, $\ker(j^{\circ}\Omega)=\ker d\Pi$
has dimension $d=\operatorname{codim}_{T^{*}M}V^{\perp}$. This proves
\eqref{eq:dl_characteristic}. By \eqref{eq:dl_isotropic_sphere},
the spheres are precisely the fibers of the surjective map $\Pi$.
They are connected ($d\geq1$), so they are the characteristic leaves.
The quotient is identified with $T^{*}\mathcal{N}$ by $\Pi$, and
\eqref{eq:dl_reduction_forms} identifies the reduced symplectic form
with $\Omega_{T^{*}\mathcal{N}}$. Finally, 
\[
i^{\circ}_{\eta}\theta\eq{\ref{eq:dl_reduction_forms}}(\Pi\circ i_{\eta})^{\circ}\theta_{T^{*}\mathcal{N}}\eq{\ref{eq:dl_isotropic_sphere}}0.
\]
\end{proof}

\subsection{The two symplectic maps $\Phi_{\sigma}:T^{*}\mathcal{N}\setminus0\rightarrow\Sigma_{\sigma}$}

The pull-back by $\pi$ sends a covector $\eta\in T^{*}\mathcal{N}\setminus0$
to a sphere $\widetilde{S}_{\eta}$ of covectors on $M$, which meets
the trapped set $\Sigma$ at exactly two points, one in each component
$\Sigma_{\sigma}$, $\sigma=\pm1$. This gives two symplectic identifications
$\Phi_{\sigma}:T^{*}\mathcal{N}\setminus0\to\Sigma_{\sigma}$ (Proposition
\ref{prop:dl_symplectic_sections}). The trapped set $\Sigma$ is
the symplectization of the contact manifold $M$, a symplectic submanifold
of $T^{*}M$ \cite[Section~3.1]{faure-tsujii_anosov_flows_16}.

\begin{cBoxA}{}

\begin{defn}[Flow frequency and trapped set]
For $\rho\in T^{*}M$ put $\boldsymbol{\omega}(\rho)=\rho(X)$. The
trapped set of Section~\ref{subsec:dl_bands_intro} and its two components
are 
\[
\Sigma=\{\omega\mathcal{A}_{p}:p\in M,\ \omega\in\mathbb{R}^{*}\},\qquad\Sigma_{\sigma}=\{\rho\in\Sigma:\sigma\boldsymbol{\omega}(\rho)>0\},\quad\sigma=\pm1.
\]
\end{defn}

\end{cBoxA}
 
\begin{figure}[H]
\centering{}\includegraphics[width=0.88\columnwidth]{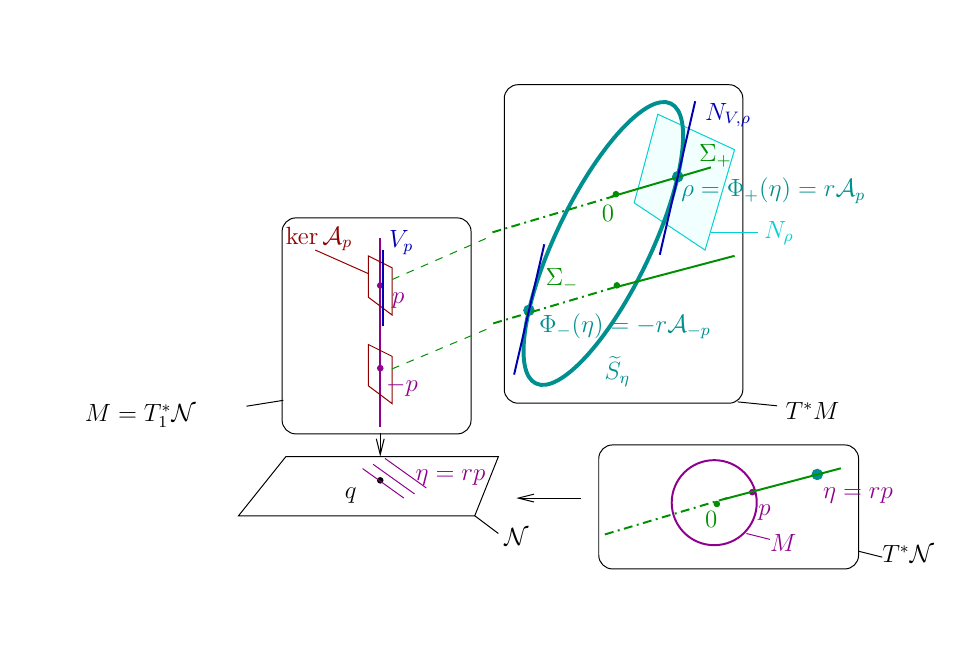}
\caption{For $\eta=rp$, $r=|\eta|_{g^{-1}_{\mathcal{N}}}>0$, the sphere $\widetilde{S}_{\eta}$
meets $\Sigma_{\pm}$ at $\Phi_{\pm}(\eta)$. At $\rho=\Phi_{+}(\eta)$
its tangent space $N_{V,\rho}$ lies in the symplectic normal space
$N_{\rho}$.}
\label{fig:dl_phi}
\end{figure}

\begin{cBoxB}{}

\begin{prop}[The cotangent bundle as symplectization]
\label{prop:dl_symplectic_sections} The vertical space $V_{p}$
is Lagrangian in $(\ker\mathcal{A}_{p},d\mathcal{A}_{p})$, and $\Sigma\subset V^{\perp}$.
For $\sigma=\pm1$, the map 
\begin{equation}
\begin{aligned}\Phi_{\sigma}:T^{*}\mathcal{N}\setminus0 & \longrightarrow\Sigma_{\sigma},\\
\eta & \longmapsto\sigma|\eta|_{g^{-1}_{\mathcal{N}}}\mathcal{A}_{p_{\sigma}(\eta)},\qquad p_{\sigma}(\eta)=\sigma\eta/|\eta|_{g^{-1}_{\mathcal{N}}}
\end{aligned}
\label{eq:dl_phi_sigma}
\end{equation}
is inverse to $\Pi|_{\Sigma_{\sigma}}$ and satisfies 
\begin{equation}
\Phi^{\circ}_{\sigma}\theta=\theta_{T^{*}\mathcal{N}},\qquad\Phi^{\circ}_{\sigma}\Omega=\Omega_{T^{*}\mathcal{N}}.\label{eq:dl_exact_symplecto}
\end{equation}
In particular, for $\eta\ne0$, 
\begin{equation}
\widetilde{S}_{\eta}\cap\Sigma_{\sigma}=\{\Phi_{\sigma}(\eta)\},\qquad\boldsymbol{\omega}(\Phi_{\sigma}(\eta))=\sigma|\eta|_{g^{-1}_{\mathcal{N}}}.\label{eq:dl_sphere_intersection}
\end{equation}
See Figure~\ref{fig:dl_phi}. These are precisely the two critical
points of $f_{\eta}=\boldsymbol{\omega}\circ i_{\eta}$ on $S_{q}$,
via $i_{\eta}$. With $r=|\eta|_{g^{-1}_{\mathcal{N}}}$ and the round
metric $g_{S_{q}}$, 
\begin{equation}
|df_{\eta}|^{2}=r^{2}-f^{2}_{\eta},\qquad\nabla^{2}_{S_{q}}f_{\eta}=-f_{\eta}\,g_{S_{q}}.\label{eq:dl_height}
\end{equation}
\end{prop}

\end{cBoxB}
 
\begin{proof}
The two sections correspond to the two polar representations of a
nonzero cotangent vector. By \eqref{eq:dl_contact}, $\mathcal{A}|_{V}=0$.
Also $d\mathcal{A}|_{V\times V}=0$ since cotangent fibers are Lagrangian.
As $\dim V_{p}=\frac{1}{2}\dim\ker\mathcal{A}_{p}$, $V_{p}$ is Lagrangian.
For $\rho=\omega\mathcal{A}_{p}$, 
\[
\rho\eq{\ref{eq:dl_contact}}(d_{p}\pi)^{*}(\omega p),\qquad\Pi(\rho)\eq{\ref{eq:dl_reduction_map}}\omega p.
\]
This gives $\Sigma\subset V^{\perp}$ and the inverse maps on each
sign. Consequently 
\[
\Phi^{\circ}_{\sigma}\theta\eq{\ref{eq:dl_reduction_forms}}(\Pi\circ\Phi_{\sigma})^{\circ}\theta_{T^{*}\mathcal{N}}\eq{\text{inverse maps}}\theta_{T^{*}\mathcal{N}}.
\]
Taking $d$ gives the symplectic identity. For the frequency, 
\[
f_{\eta}(p)\eq{\ref{eq:dl_isotropic_sphere}}\eta(d_{p}\pi X)\eq{\ref{eq:dl_geodesic_velocity}}g^{-1}_{\mathcal{N}}(\eta,p).
\]
Projecting $\eta$ orthogonally to $T_{p}S_{q}$ gives the gradient.
On any unit speed great circle the second derivative of this linear
function is its negative. This proves \eqref{eq:dl_height} and singles
out the two poles $p_{\sigma}(\eta)$, with values $\sigma r$. 
\end{proof}

\begin{rem}
Let $\Phi^{t}(\rho)=((d_{p}\phi^{t})^{-1})^{*}\rho$ be the cotangent
lift, the Hamiltonian flow of $\boldsymbol{\omega}$. It preserves
each $\Sigma_{\sigma}$ since $\phi^{t}$ preserves $\mathcal{A}$.
Write $g^{t}$ for the Hamiltonian flow of $r$ on $T^{*}\mathcal{N}\setminus0$.
By \eqref{eq:dl_exact_symplecto} and \eqref{eq:dl_sphere_intersection}
the following diagram commutes for the packet transport $\Psi_{t}=\Phi^{-t}$
of the pull-back $e^{tX}$. 
\[
\begin{CD}T^{*}\mathcal{N}\setminus0@>{g^{-\sigma t}}>>T^{*}\mathcal{N}\setminus0\\
@V{\Phi_{\sigma}}VV@VV{\Phi_{\sigma}}V\\
\Sigma_{\sigma}@>{\Psi_{t}}>>\Sigma_{\sigma}
\end{CD}
\]
The inverse time here comes from pull-back. The restricted Hamiltonian
of the forward lift is $H_{\sigma}=\sigma r$. 
\end{rem}

\subsection{The vertical Lagrangian in the symplectic normal space $N_{\rho}$}

At the point $\rho=\Phi_{\sigma}(\eta)$, the tangent space of the
sphere $\widetilde{S}_{\eta}$ is a Lagrangian subspace of the symplectic
normal space $N_{\rho}$ \cite[Section~3.2]{faure-tsujii_anosov_flows_16},
and it is a complement of $T_{\rho}\Sigma_{\sigma}$ in $T_{\rho}V^{\perp}$.
It is the normal polarization of the pull-back (Figure~\ref{fig:dl_phi}).

\begin{cBoxB}{}

\begin{prop}[Vertical normal polarization]
\label{prop:dl_vertical_normal} Let $\rho=\Phi_{\sigma}(\eta)=\omega\mathcal{A}_{p}$
and $N_{\rho}=(T_{\rho}\Sigma)^{\perp_{\Omega}}$. The space $N_{V,\rho}:=T_{\rho}\widetilde{S}_{\eta}$
is Lagrangian in $N_{\rho}$. More precisely, 
\begin{equation}
N_{V,\rho}=N_{\rho}(V_{p}),\qquad T_{\rho}V^{\perp}=T_{\rho}\Sigma_{\sigma}\oplus N_{V,\rho},\label{eq:dl_vertical_normal}
\end{equation}
where $N_{\rho}(\cdot)$ is the inverse image under $d_{\rho}\pi_{M}|_{N_{\rho}}$.
The symplectic isomorphism 
\begin{equation}
S_{\rho}=\sqrt{|\omega|}\,d_{\rho}\pi_{M}|_{N_{\rho}}:(N_{\rho},\Omega)\longrightarrow(\ker\mathcal{A}_{p},-\sigma d\mathcal{A}_{p})\label{eq:dl_normal_identification}
\end{equation}
takes $N_{V,\rho}$ onto $V_{p}$.
\end{prop}

\end{cBoxB}
 
\begin{proof}
The characteristic directions of $V^{\perp}$ are orthogonal to its
symplectic section. By \eqref{eq:dl_characteristic}, $T_{\rho}\widetilde{S}_{\eta}\subset(T_{\rho}\Sigma)^{\perp_{\Omega}}=N_{\rho}$.
Its dimension is $d=\frac{1}{2}\dim N_{\rho}$, hence it is Lagrangian.
The direct sum follows since $d\Pi$ restricts to an isomorphism on
$T_{\rho}\Sigma_{\sigma}$ and has kernel $T_{\rho}\widetilde{S}_{\eta}$.
Moreover 
\[
d_{\rho}\pi_{M}(T_{\rho}\widetilde{S}_{\eta})\eq{\ref{eq:dl_isotropic_sphere}}V_{p}.
\]
For the remaining assertions use the local splitting of a covector
as $\omega\mathcal{A}_{p}+\nu$, with $\nu(X)=0$. At $\nu=0$, a
tangent vector to $T^{*}M$ is represented by $(z,\dot{\omega},\dot{\nu})$,
with $z\in T_{p}M$, $\dot{\nu}(X)=0$. The canonical form is $d(\omega\mathcal{A}+\nu)$.
Orthogonality to variations of $\omega$ and to all base variations
in $T_{\rho}\Sigma$ gives 
\begin{equation}
\mathcal{A}_{p}(z)\eq{\partial_{\omega}}0,\qquad\dot{\omega}\eq X0,\qquad\dot{\nu}\eq{\ker\mathcal{A}}-\omega d\mathcal{A}_{p}(z,\cdot).\label{eq:dl_normal_equations}
\end{equation}
Thus $d_{\rho}\pi_{M}|_{N_{\rho}}$ is an isomorphism onto $\ker\mathcal{A}_{p}$.
For two such normal vectors with base components $z,w$, evaluation
of $d(\omega\mathcal{A}+\nu)$ gives 
\begin{align*}
\Omega|_{N_{\rho}}(Z,W) & \eq{\text{canonical form}}\omega d\mathcal{A}_{p}(z,w)+\dot{\nu}_{Z}(w)-\dot{\nu}_{W}(z)\\
 & \eq{\ref{eq:dl_normal_equations}}-\omega d\mathcal{A}_{p}(z,w).
\end{align*}
This proves \eqref{eq:dl_normal_identification}. 
\end{proof}

The factor $\sqrt{|\omega|}$ in \eqref{eq:dl_normal_identification}
converts angular deviations of order $r^{-1/2}$ at a pole into normal
displacements of order one. We next compare the vertical directions
with the directions selected by the dynamics. 

\section{The vertical, stable and unstable Lagrangians $(V,E_{s},E_{u})$}\label{sec:dl_triplet}

In this section we study the three Lagrangian subspaces $V_{p}$,
$E_{s}(p)$, $E_{u}(p)$ of $\ker\mathcal{A}_{p}$ and the curve $L_{p}(t)$
of \eqref{eq:dl_vertical_curve}. They will be used to compute the
symbol $k$ \eqref{eq:dl_expansion_rate} of the order-zero term of
the wave generator $A$ \eqref{eq:dl_generator} and the symbol $c$
of the operator $C$ \eqref{eq:dl_C_graph_symbol}, through the identities
\eqref{eq:dl_curve_k} and \eqref{eq:dl_curve_metric_identities}.

We keep the setting of Definition~\ref{def:dl_contact_structure}:
$M=T^{*}_{1}\mathcal{N}$ with the contact form $\mathcal{A}$, the
geodesic vector field $X$, its flow $\phi^{t}$ and the vertical
distribution $V=\ker d\pi$. From now on we assume that $X$ is Anosov,
with stable and unstable distributions $E_{s}$, $E_{u}$ (Definition~\ref{def:dl_anosov}).
The gap assumption \eqref{eq:dl_gap} is not used in this section.

\begin{cBoxB}{}

\begin{lem}[Stable and unstable Lagrangians]
\label{lem:dl_anosov_lagrangians} We have 
\[
\ker\mathcal{A}=E_{s}\oplus E_{u},
\]
and for every $p\in M$ the subspaces $E_{s}(p)$ and $E_{u}(p)$
are Lagrangian in $(\ker\mathcal{A}_{p},d\mathcal{A}_{p})$. They
depend Hölder continuously on $p$ \cite{Hasselblatt1994,KatokHasselblatt1995}.
\end{lem}

\end{cBoxB}

\begin{proof}
The flow preserves $\mathcal{A}$ and $d\mathcal{A}$, and it contracts
$E_{s}$ in the future and $E_{u}$ in the past. For $u,u'\in E_{s}(p)$
and $t\geq0$, 
\[
\mathcal{A}_{p}(u)\eq{\text{invariance}}\mathcal{A}_{\phi^{t}(p)}(d_{p}\phi^{t}u),\qquad d\mathcal{A}_{p}(u,u')\eq{\text{invariance}}d\mathcal{A}_{\phi^{t}(p)}(d_{p}\phi^{t}u,d_{p}\phi^{t}u').
\]
Both right-hand sides tend to $0$ as $t\to+\infty$. Hence $E_{s}\subset\ker\mathcal{A}$
and $E_{s}(p)$ is isotropic. The same holds for $E_{u}$, with $t\to-\infty$.
Since $\mathcal{A}(X)=1$, the sum $E_{s}\oplus E_{u}$ has the dimension
of $\ker\mathcal{A}$, hence it is equal to $\ker\mathcal{A}$. Two
complementary isotropic subspaces of a symplectic vector space are
Lagrangian.
\end{proof}

We first fix Jacobi coordinates on $\ker\mathcal{A}$. We then recall
that the three Lagrangians are pairwise transverse (Proposition~\ref{prop:dl_vertical_transversality})
and we prove the properties of the curve $L_{p}(t)$ stated in the
introduction (Proposition~\ref{prop:dl_vertical_curve_metrics}).
Finally we give the time reversal identities (Proposition~\ref{prop:dl_time_reversal})
and two identities for the expansion rate $k$ (Proposition~\ref{prop:dl_volumes}).

\subsection{Jacobi coordinates on $\ker\mathcal{A}$}

We use Jacobi coordinates to relate the intrinsic geometric quantities
to the classical Riccati endomorphisms. The Levi-Civita connection
gives the horizontal distribution on $T^{*}\mathcal{N}$. Parallel
transport preserves the unit spheres. For $p\in M$, write $q=\pi(p)$
and $v=\check{g}^{-1}_{\mathcal{N}}p$, where $\check{g}_{\mathcal{N}}(v)=g_{\mathcal{N}}(v,\cdot)$.
Then $\ker p=v^{\perp}\subset T_{q}\mathcal{N}$. Since $\mathcal{A}_{p}=p\circ d_{p}\pi$
and $d_{p}\pi$ is surjective, 
\[
d_{p}\pi(\ker\mathcal{A}_{p})=\ker p.
\]
Let $H_{p}$ be the horizontal lift of $\ker p$. The connection yields
\[
\ker\mathcal{A}_{p}=H_{p}\oplus V_{p}\simeq\ker p\oplus\ker p,\qquad U\longmapsto(h,a).
\]
Here $h=d_{p}\pi(U)$ and the vertical component $a$ is identified
with $\ker p$ by the metric. In these coordinates the symplectic
form is \cite[Chapter~1]{Paternain1999} 
\begin{equation}
V_{p}=0\oplus\ker p,\qquad d\mathcal{A}_{p}((h,a),(k,b))=\langle a,k\rangle-\langle b,h\rangle.\label{eq:dl_jacobi_coordinates}
\end{equation}

\subsection{Transversality of the three Lagrangians and the curve $L_{p}(t)$}

By Klingenberg's theorem \cite{klingenberg1974riemannian,assouline_mazzucchelli_2026},
a closed Riemannian manifold with Anosov geodesic flow has no conjugate
points. The transversality and positivity below follow from the theory
of Green bundles.

\begin{cBoxA}{}

\begin{defn}[Quadratic form of the Lagrangian triplet]
\label{def:dl_triplet} For the pairwise transverse Lagrangians $V_{p},E_{s}(p),E_{u}(p)$
(see Proposition~\ref{prop:dl_vertical_transversality}), let $u_{s}(v)\in E_{s}(p)$,
for $v\in V_{p}$, be the unique vector such that $v+u_{s}(v)\in E_{u}(p)$.
Set 
\begin{equation}
\mathcal{Q}_{p}(v,w):=d\mathcal{A}_{p}(w,u_{s}(v)),\qquad v,w\in V_{p}.\label{eq:dl_triplet_form}
\end{equation}
We write $\det\mathcal{Q}_{p}$ for its determinant in the Riemannian
metric of the sphere $S_{\pi(p)}$.
\end{defn}

\end{cBoxA}

\begin{cBoxB}{}

\begin{prop}[{Green bundles {\cite{Eberlein1973,ContrerasIturriaga1999}, see also
\cite[Lemma~6.5 and Theorem~6.6]{PaternainSaloUhlmann2015}}}]
\label{prop:dl_vertical_transversality} \label{prop:dl_triplet_positive}
The Lagrangians $V_{p},E_{s}(p),E_{u}(p)$ in $(\ker\mathcal{A}_{p},d\mathcal{A}_{p})$
are pairwise transverse. The form $\mathcal{Q}_{p}$ of Definition~\ref{def:dl_triplet}
is symmetric, Hölder continuous and uniformly positive definite.
\end{prop}

\end{cBoxB}
 
\begin{proof}
The classical Green-bundle result gives transversality and positivity
of the difference of the two graph maps. We use this result to identify
the form of the Lagrangian triplet with the inverse of that difference.

In the Jacobi coordinates of \eqref{eq:dl_jacobi_coordinates}, the
cited Green-bundle theorem gives symmetric Hölder continuous Riccati
endomorphisms $U_{j}(p):\ker p\to\ker p$, $j=s,u$, with 
\begin{equation}
E_{j}(p)=\{(h,U_{j}(p)h):h\in\ker p\},\qquad U_{u}(p)-U_{s}(p)>0.\label{eq:dl_riccati_graphs}
\end{equation}
Write $K_{p}=U_{u}(p)-U_{s}(p)$ in this calculation. A vertical displacement
$v$ is the difference of the two graph vectors with the same horizontal
component $h$: thus $v=K_{p}h$ and $u_{s}(v)=(h,U_{s}h)$. By \eqref{eq:dl_jacobi_coordinates},
\begin{equation}
\mathcal{Q}_{p}(v,w)\eq{\ref{eq:dl_triplet_form}}\langle w,h\rangle\eq{\ref{eq:dl_riccati_graphs}}\langle K^{-1}_{p}v,w\rangle.\label{eq:dl_riccati_gap}
\end{equation}
The assertion follows from the positivity and Hölder regularity of
$K_{p}$ and compactness of $M$. 
\end{proof}

\begin{rem}
For constant curvature $-\kappa^{2}$, the form $\mathcal{Q}_{p}$
is $(2\kappa)^{-1}$ times the Riemannian metric on $V_{p}$, by the
constant-curvature Jacobi equation. 
\end{rem}

\begin{cBoxA}{}

\begin{defn}[Projected unstable Jacobian]
\label{def:dl_unstable_jacobian} By Proposition~\ref{prop:dl_vertical_transversality},
$d_{p}\pi:E_{u}(p)\to\ker p$ is an isomorphism. We equip $E_{u}(p)$
with the \emph{projected metric}, pull-back of $g_{\mathcal{N}}$
by $d_{p}\pi$, and denote by 
\[
J_{u}(t,p):=\left|\det\left(d_{p}\phi^{t}|_{E_{u}(p)}\right)\right|,\qquad t\in\mathbb{R},\ p\in M,
\]
the Jacobian of $d_{p}\phi^{t}:E_{u}(p)\to E_{u}(\phi^{t}(p))$ for
the projected densities. The expansion rate \eqref{eq:dl_expansion_rate}
is $k(p)=\partial_{t}\log J_{u}(t,p)|_{t=0}$, with $k(\eta)=k(\eta/|\eta|_{g^{-1}_{\mathcal{N}}})$
for $\eta\in T^{*}\mathcal{N}\setminus0$.
\end{defn}

\end{cBoxA}

\begin{cBoxA}{}

\begin{defn}[Curve of the vertical Lagrangian]
\label{def:dl_vertical_curve} For $p\in M$ and $t\in\mathbb{R}$,
let $L_{p}(t):E_{s}(p)\to E_{u}(p)$ be the linear map whose graph
is the transported vertical space, 
\[
(d_{p}\phi^{t})^{-1}V_{\phi^{t}(p)}=\operatorname{Graph}(L_{p}(t)),
\]
as in \eqref{eq:dl_vertical_curve}. It is well defined since $V$
is transverse to $E_{u}$ and $E_{u}$ is invariant (Proposition~\ref{prop:dl_vertical_transversality}).
We identify $E_{u}(p)$ with $E_{s}(p)^{*}$ by the symplectic pairing
$u\mapsto d\mathcal{A}_{p}(\,\cdot\,,u)|_{E_{s}(p)}$, so that $L_{p}(t)$
is a bilinear form on $E_{s}(p)$.
\end{defn}

\end{cBoxA}

\begin{cBoxB}[breakable]{}

\begin{prop}[Position and velocity of the vertical Lagrangian]
\label{prop:dl_vertical_curve_metrics} The curve $L_{p}(t)$ of
Definition~\ref{def:dl_vertical_curve} is smooth in $t$, and $L_{p}(t)$
and $-\dot{L}_{p}(t)$ are positive definite symmetric forms on $E_{s}(p)$.
Moreover, 
\begin{equation}
\begin{aligned}(\det\mathcal{Q}_{\phi^{t}(p)})^{-1} & =\det\big(-L_{p}(t)^{-1}\dot{L}_{p}(t)\big),\\
J_{u}(t,p) & =\det\big(\dot{L}_{p}(0)^{-1}\dot{L}_{p}(t)\big)^{-1/2}.
\end{aligned}
\label{eq:dl_curve_metric_identities}
\end{equation}
In particular, 
\begin{equation}
k(p)=-\frac{1}{2}\operatorname{tr}\big(\dot{L}_{p}(0)^{-1}\ddot{L}_{p}(0)\big).\label{eq:dl_curve_k}
\end{equation}
\end{prop}

\end{cBoxB}
 
\begin{proof}
We pull both the triplet form and the vertical metric back to the
fixed stable space. The former gives the position of the graph and
the latter its negative velocity. Symplectic duality then gives the
projected unstable volume.

Write $\Omega=d\mathcal{A}_{p}$, and use the graph isomorphism 
\[
G_{t}:E_{s}(p)\longrightarrow V_{\phi^{t}(p)},\qquad G_{t}s:=d_{p}\phi^{t}(s+L_{p}(t)s),
\]
where the map into $E_{u}(p)$ is understood via the symplectic pairing
following \eqref{eq:dl_vertical_curve}. The Green-bundle transversality
and invariance of $E_{s},E_{u}$ make this graph well defined for
every $t$. Smoothness in $t$ follows from the smooth vertical bundle
and flow, in the fixed splitting at $p$. The graph is Lagrangian,
hence $L_{p}(t)$ is symmetric. For $s,s'\in E_{s}(p)$, 
\[
\mathcal{Q}_{\phi^{t}(p)}(G_{t}s,G_{t}s')\eq{\ref{eq:dl_triplet_form}}\Omega(s,L_{p}(t)s')\eq{\text{Def. }\ref{def:dl_vertical_curve}}L_{p}(t)(s,s').
\]
Here the stable vector in \eqref{eq:dl_triplet_form} is $-d_{p}\phi^{t}s$.
Thus the triplet form pulls back to $L_{p}(t)$.

To compute the pull-back of the vertical metric, extend a vertical
vector to a smooth vertical vector field $Z$ near $\phi^{t}(p)$.
The identity $\mathcal{A}=p\circ d\pi$ gives the canonical pairing
$d\mathcal{A}(v,Y)=v(d\pi Y)$ for a vertical covector $v$ and $Y\in\ker\mathcal{A}$.
Since $d\pi X=\check{g}^{-1}_{\mathcal{N}}p$, differentiation in
a vertical direction gives 
\begin{equation}
d\pi[X,Z]\eq{\text{verticality}}-\check{g}^{-1}_{\mathcal{N}}Z,\qquad d\mathcal{A}(v,[X,Z])\eq{\text{pairing}}-g_{V}(v,Z).\label{eq:dl_bracket_identity}
\end{equation}
Here $g_{V}$ denotes the Riemannian metric on each unit cotangent
sphere. The bracket is in $\ker\mathcal{A}$ since $X$ preserves
$\mathcal{A}$. The tangent to the transported vertical Lagrangian
is represented by the derivative of $(d_{p}\phi^{t})^{-1}Z(\phi^{t}p)$,
namely $(d_{p}\phi^{t})^{-1}[X,Z]_{\phi^{t}p}$. This representative
can be changed by a vector in the transported vertical Lagrangian
without changing its symplectic pairing with that Lagrangian. We may
therefore compute this pairing using the graph section $s'+L_{p}(t)s'$.
It follows that 
\[
\begin{aligned}g_{V}(G_{t}s,G_{t}s') & \eq{\ref{eq:dl_bracket_identity}}-\Omega(s+L_{p}(t)s,\dot{L}_{p}(t)s')\\
 & \eq{\text{Lemma }\ref{lem:dl_anosov_lagrangians}}-\Omega(s,\dot{L}_{p}(t)s')\\
 & \eq{\text{Def. }\ref{def:dl_vertical_curve}}-\dot{L}_{p}(t)(s,s').
\end{aligned}
\]
This proves positivity of $-\dot{L}_{p}(t)$. Alternatively to the
Green-bundle positivity of $\mathcal{Q}$, hyperbolicity and uniform
transversality imply $L_{p}(t)\to0$ as $t\to+\infty$: the graph
maps at $\phi^{t}(p)$ are uniformly bounded, and the transported
map is their composition on the right with the stable forward differential
and on the left with the unstable backward differential. Consequently
\[
L_{p}(t)\eq{\text{limit}}\int^{+\infty}_{t}-\dot{L}_{p}(\tau)\,d\tau
\]
is positive definite. Taking the relative determinant of the two pulled-back
forms gives the first identity in \eqref{eq:dl_curve_metric_identities}.

Finally, $d_{p}\phi^{t}:E_{u}(p)\to E_{u}(\phi^{t}(p))$ is paired
with $G_{t}$ by the invariant symplectic form: 
\[
d\mathcal{A}_{\phi^{t}(p)}(G_{t}s,d_{p}\phi^{t}u)\eq{\text{invariance}}\Omega(s+L_{p}(t)s,u)\eq{\text{Lemma }\ref{lem:dl_anosov_lagrangians}}\Omega(s,u).
\]
On each fiber, the canonical pairing between $V$ and $E_{u}$ is
the duality between vertical covectors and the projected unstable
vectors. Thus the unstable projected metric pulled back by $d_{p}\phi^{t}$
is dual to $-\dot{L}_{p}(t)$ under this fixed pairing. The ratio
of its volume densities at $t$ and $0$ is the inverse square root
of the relative determinant of $-\dot{L}_{p}(t)$ and $-\dot{L}_{p}(0)$.
This gives the second identity in \eqref{eq:dl_curve_metric_identities},
and logarithmic differentiation gives \eqref{eq:dl_curve_k}. 
\end{proof}

In constant curvature $-\kappa^{2}$, the Jacobi equation gives $L_{p}(t)=e^{-2\kappa t}L_{p}(0)$:
the stable and unstable differentials are isometries of their projected
metrics times $e^{-\kappa t}$ and $e^{\kappa t}$, respectively,
and the vertical graph is preserved by simultaneous parallel identification
of its two factors. In particular \eqref{eq:dl_curve_k} gives $k=d\kappa$.

\subsection{Time reversal $\mathcal{I}$}

The time reversal map $\mathcal{I}:M\to M$, $\mathcal{I}(p)=-p$,
of Section~\ref{subsec:dl_correlations_intro} reverses the geodesic
flow and exchanges the stable and unstable directions. It relates
the two signs $\sigma=\pm1$ of the frequency.

\begin{cBoxB}{}

\begin{prop}[Time reversal identities]
\label{prop:dl_time_reversal} We have 
\begin{align}
\mathcal{I}^{\circ}\mathcal{A} & =-\mathcal{A},\qquad\mathcal{I}\circ\phi^{t}=\phi^{-t}\circ\mathcal{I},\\
d\mathcal{I}(V) & =V,\qquad d\mathcal{I}(E_{s})=E_{u},\qquad d\mathcal{I}(E_{u})=E_{s}.
\end{align}
Moreover, 
\[
\mathcal{Q}_{-p}(d_{p}\mathcal{I}\,v,d_{p}\mathcal{I}\,w)=\mathcal{Q}_{p}(v,w),\qquad\det\mathcal{Q}_{-p}=\det\mathcal{Q}_{p}.
\]
The pull-back $\mathcal{I}^{\circ}$ is unitary for $dm$ and 
\begin{equation}
e^{tX}\mathcal{I}^{\circ}=\mathcal{I}^{\circ}e^{-tX},\qquad\mathcal{I}^{\circ}\pi^{\circ}=\pi^{\circ},\qquad(\pi^{\circ})^{\dagger}\mathcal{I}^{\circ}=(\pi^{\circ})^{\dagger}.\label{eq:dl_time_reversal}
\end{equation}
\end{prop}

\end{cBoxB}
 
\begin{proof}
The reversal negates the contact form and its Reeb field. Indeed,
$\pi\circ\mathcal{I}=\pi$, and for $Z\in T_{p}M$, 
\[
(\mathcal{I}^{\circ}\mathcal{A})_{p}(Z)\eq{\ref{eq:dl_contact}}-p(d_{-p}\pi\,d_{p}\mathcal{I}Z)\eq{\text{same base point}}-\mathcal{A}_{p}(Z).
\]
The Reeb identities give $d\mathcal{I}(X)=-X$ and hence the reversed
flow relation. Differentiating it gives the exchange of stable and
unstable bundles. Since $\pi\circ\mathcal{I}=\pi$, the vertical bundle
is preserved. For $v'=d_{p}\mathcal{I}\,v$ the stable vector at $-p$
entering Definition~\ref{def:dl_triplet} is $u_{s}(v')=-d_{p}\mathcal{I}(v+u_{s}(v))$,
by the exchange of the two Lagrangians. Therefore 
\[
\mathcal{Q}_{-p}(d_{p}\mathcal{I}\,v,d_{p}\mathcal{I}\,w)\eq{\text{time reversal}}d\mathcal{A}_{p}(w,v+u_{s}(v))\eq{\text{Prop. }\ref{prop:dl_symplectic_sections}}\mathcal{Q}_{p}(v,w).
\]
Since $\mathcal{I}$ is a fiber isometry, the determinants coincide.
Finally, $dm$ is invariant under $\mathcal{I}$, so $\mathcal{I}^{\circ}$
is a unitary involution. The identities \eqref{eq:dl_time_reversal}
follow by pull-back and by taking the Hilbert adjoint of $\mathcal{I}^{\circ}\pi^{\circ}=\pi^{\circ}$. 
\end{proof}

\subsection{The expansion rate $k$}

The expansion rate $k$ gives the damping operator $D$ of the wave
dynamics, at leading order \eqref{eq:dl_generator}, whereas the form
$\mathcal{Q}_{p}$ gives the symbol $c$ of the operator $C$ \eqref{eq:dl_C_graph_symbol}.
\begin{cBoxB}{}

\begin{prop}[Two volume identities]
\label{prop:dl_volumes} With the quantities of \eqref{eq:dl_expansion_rate}
and \eqref{eq:dl_triplet_form}, 
\begin{equation}
\partial_{t}\log J_{u}(t,p)=k(\phi^{t}p),\qquad X\log\det\mathcal{Q}_{p}=k(p)-k(-p).\label{eq:dl_volumes}
\end{equation}
The function $k$ is Hölder continuous. Only derivatives along the
flow occur here.
\end{prop}

\end{cBoxB}
 
\begin{proof}
The Jacobian cocycle gives the first identity. For the second, compare
the invariant symplectic pairing of $E_{u}$ and $E_{s}$ with the
two projected volume densities.

Equip $E_{s}$ with the projected metric in the same way as $E_{u}$,
and denote the corresponding Jacobian by $J_{s}(t,p)$. Let $D(p)$
be the absolute determinant of $d\mathcal{A}_{p}|_{E_{u}(p)\times E_{s}(p)}$
in bases of unit projected density. For $v\in V_{p}$, the vectors
$u_{s}(v)$ and $v+u_{s}(v)$ have the same projection. By the canonical
cotangent pairing, the map $v\mapsto d_{p}\pi\,u_{s}(v)$ is represented
by $\mathcal{Q}_{p}$ in the metric identifications. Moreover, 
\[
d\mathcal{A}_{p}(v+u_{s}(v),u_{s}(w))\eq{\text{Lemma }\ref{lem:dl_anosov_lagrangians}}\mathcal{Q}_{p}(w,v).
\]
Taking determinants in these two bases gives $D(p)=(\det\mathcal{Q}_{p})^{-1}$.
Invariance of $d\mathcal{A}$ gives 
\[
D(\phi^{t}p)J_{u}(t,p)J_{s}(t,p)\eq{\text{invariance}}D(p).
\]
Time reversal identifies the stable projected Jacobian with the unstable
Jacobian for reversed time: $J_{s}(t,p)=J_{u}(-t,-p)$. Taking the
logarithmic derivative at zero gives the second identity.

For the relation to the classical Riccati formula, in parallel orthonormal
frames let $Y_{u}(t)$ be the horizontal Jacobi map on the unstable
graph in \eqref{eq:dl_riccati_graphs}, with $Y_{u}(0)=I$. The graph
relation gives $Y'_{u}(t)=U_{u}(\phi^{t}p)Y_{u}(t)$, and $J_{u}(t,p)=|\det Y_{u}(t)|$.
Consequently 
\begin{equation}
k(p)\eq{\ref{eq:dl_expansion_rate}}\operatorname{tr}Y'_{u}(0)\eq{\text{Jacobi equation}}\operatorname{tr}U_{u}(p).\label{eq:dl_riccati_expansion}
\end{equation}
In particular the Hölder regularity follows from that of the Green
bundles. This equality is used only in the local computations below. 
\end{proof}

\section{Linear model of the operators $B_{\sigma}$ and $C$}\label{sec:dl_linear_observation}

In this section we study the linear model of the operators $B_{\sigma}=P_{\sigma}\pi^{\circ}$
and $(\pi^{\circ})^{\dagger}P_{\sigma}$ of Theorem~\ref{thm:dl_fredholm},
at a point $\rho=\Phi_{\sigma}(\eta)$ of the trapped set, on the
symplectic normal space $N_{\rho}$. It will be used in Section~\ref{sec:dl_mixed_observation}
to obtain the symbols of these operators. In this model the pull-back
$\pi^{\circ}$ becomes a function which is constant along the vertical
Lagrangian, the \emph{vertical state}, and the spectral projection
$P_{\sigma}$ becomes the first normal Taylor projector $T_{0}$ of
\cite{faure-tsujii_anosov_flows_16}. Each map contributes a factor
$r^{-d/4}$. With the spherical normalization $c_{d}=1/\operatorname{Vol}(S^{d})$,
their composition is multiplication by $c_{d}r^{-d/2}\overline{F_{\sigma}(\sigma\eta/r)}$,
where $r=|\eta|_{g^{-1}_{\mathcal{N}}}$ and $F_{\sigma}$ is the
Fresnel factor \eqref{eq:dl_fresnel} (Proposition \ref{prop:dl_normal_observation}).
For $\sigma=+1$ this gives the symbol $c$ of $C$ in \eqref{eq:dl_C_graph_symbol}.

Throughout this section we fix $\sigma\in\{+1,-1\}$ and $\eta\in T^{*}\mathcal{N}\setminus0$,
and we write $r=|\eta|_{g^{-1}_{\mathcal{N}}}$, $p=\sigma\eta/r\in M$
and $\rho=\Phi_{\sigma}(\eta)=\sigma r\mathcal{A}_{p}\in\Sigma_{\sigma}$.
The symplectic normal space $N_{\rho}=(T_{\rho}\Sigma)^{\perp_{\Omega}}$
is identified with $(\ker\mathcal{A}_{p},-\sigma d\mathcal{A}_{p})$
by the map $S_{\rho}$ of \eqref{eq:dl_normal_identification}. By
Proposition~\ref{prop:dl_vertical_normal}, the linear relation of
the pull-back splits into the graph of $d\Phi_{\sigma}$ and a Lagrangian
subspace of $N_{\rho}$, which $S_{\rho}$ takes to the vertical space
$V_{p}$. In $\ker\mathcal{A}_{p}$ the three Lagrangians $V_{p}$,
$E_{s}(p)$, $E_{u}(p)$ are pairwise transverse (Proposition~\ref{prop:dl_vertical_transversality});
$V_{p}$ is the graph of the positive form $L_{p}(0)$ on $E_{s}(p)$
defined in \eqref{eq:dl_vertical_curve}, and $\mathcal{Q}_{p}$ is
the triplet form on $V_{p}$ (Definition~\ref{def:dl_triplet}).
The computations of this section are linear algebra in $\ker\mathcal{A}_{p}$.

\subsection{The vertical state $\psi_{\sigma}$}

Put $V=V_{p}$, $E=E_{s}(p)$, $E'=E_{u}(p)$. The projection parallel
to $E'$ restricts to an isomorphism $\pi_{E}:V\to E$. Choose the
density $dx$ on $E$ by $\pi^{\circ}_{E}dx=dv$, where $dv$ is the
metric density on $V$.

\begin{cBoxB}{}

\begin{prop}[Vertical graph in the stable polarization]
\label{prop:dl_vertical_graph} In the cotangent coordinates on $T^{*}E$
given by 
\begin{equation}
s+u\longmapsto(s,\xi_{u}),\qquad\xi_{u}(s')=-\sigma d\mathcal{A}_{p}(u,s'),\quad s,s'\in E,\ u\in E',\label{eq:dl_stable_coordinates}
\end{equation}
the Lagrangian $V$ is the graph of $\sigma L_{p}(0):E\to E^{*}$,
where $L_{p}(0)$ is the positive definite symmetric form on $E=E_{s}(p)$
defined in \eqref{eq:dl_vertical_curve}, at $t=0$. Moreover 
\begin{equation}
L_{p}(0)(\pi_{E}v,\pi_{E}w)=\mathcal{Q}_{p}(v,w),\quad v,w\in V.\label{eq:dl_graph_Q}
\end{equation}
The symmetric form $\sigma L_{p}(0)$ has signature $\sigma d$, and
$\det L_{p}(0)=\det\mathcal{Q}_{p}$ in bases of unit density for
$dx,dv$.
\end{prop}

\end{cBoxB}

\begin{proof}
By \eqref{eq:dl_vertical_curve} at $t=0$, $V=\{s+L_{p}(0)s:\ s\in E\}$,
hence $\pi_{E}(s+L_{p}(0)s)=s$. With the identification of $E'$
with $E^{*}$ which follows \eqref{eq:dl_vertical_curve}, the cotangent
coordinate of $L_{p}(0)s\in E'$ is 
\[
\xi_{L_{p}(0)s}(s')\eq{\ref{eq:dl_stable_coordinates}}\sigma d\mathcal{A}_{p}(s',L_{p}(0)s)\eq{\text{Def. }\ref{def:dl_vertical_curve}}\sigma L_{p}(0)(s',s),\qquad s,s'\in E.
\]
Thus $V$ is the graph of $\sigma L_{p}(0)$, and $L_{p}(0)$ is positive
definite by Proposition~\ref{prop:dl_vertical_curve_metrics}. The
identity \eqref{eq:dl_graph_Q} is the pull-back of the triplet form
computed in the proof of that proposition, at $t=0$, where $G_{0}=\pi^{-1}_{E}$.
Since $\pi^{\circ}_{E}dx=dv$, taking determinants in \eqref{eq:dl_graph_Q}
gives the last assertion.
\end{proof}

\begin{cBoxA}{}

\begin{defn}[Linear vertical state]
\label{def:dl_vertical_state} In the two cotangent polarizations
$V\oplus E'$ and $E\oplus E'$, represent half-densities relative
to $dv$ and $dx$. Set 
\begin{equation}
\begin{aligned}(\mathcal{D}_{r}f)(v) & =r^{d/4}f(\sqrt{r}\,v),\\
(\mathcal{M}_{\sigma}f)(x) & =e^{\frac{i\sigma}{2}L_{p}(0)(x,x)}f(\pi^{-1}_{E}x),\\
\psi_{\sigma} & =\mathcal{M}_{\sigma}\boldsymbol{1}_{V}.
\end{aligned}
\label{eq:dl_vertical_state}
\end{equation}
Here $\boldsymbol{1}_{V}$ and $\boldsymbol{1}_{E}$ denote constant
half-densities in these representatives. Define the Fresnel factor
\begin{equation}
F_{\sigma}(p)=\lim_{\tau\downarrow0}\int_{V}e^{i\sigma\mathcal{Q}_{p}(v,v)/2-\tau|v|^{2}}\,dv.\label{eq:dl_fresnel}
\end{equation}
\end{defn}

\end{cBoxA}
 The two maps $\mathcal{D}_{r}$ and $\mathcal{M}_{\sigma}$ are unitary
by change of variables. $\mathcal{M}_{\sigma}$ implements the linear
change of polarization $(v,\zeta)\mapsto(\pi_{E}v,\sigma L_{p}(0)\pi_{E}v+(\pi^{-1}_{E})^{*}\zeta)$
\cite{folland-88}. In the stable polarization the first normal Taylor
projector \cite[Section~4.4.1 and Appendix~C.10]{faure-tsujii_anosov_flows_16}
is 
\begin{equation}
T_{0}=|\boldsymbol{1}_{E}\rangle\langle\delta_{0}|,\qquad T_{0}f=f(0)\boldsymbol{1}_{E}.\label{eq:dl_normal_T0}
\end{equation}
Write $\mathcal{F}_{0,\rho}=\mathbb{C}\boldsymbol{1}_{E}$.

\subsection{The two coefficients of the linear model and the symbol $c$}

We compute the two scalar coefficients of the linear model: the pull-back
creates the vertical state $\psi_{\sigma}$, whose component on the
Taylor line has the coefficient $a_{{\rm in}}=1$, and the spherical
average pairs with $\psi_{\sigma}$, with the coefficient $a_{{\rm out}}=\overline{F_{\sigma}(p)}$.

\begin{cBoxB}{}

\begin{prop}[Coefficients of the pull-back and of the spherical average]
\label{prop:dl_normal_observation} In the stable polarization, the
linear models of the projected pull-back and of the spherical average
are the isomorphisms 
\begin{equation}
\begin{aligned}\mathbb{C} & \longrightarrow\mathcal{F}_{0,\rho}, & c & \longmapsto r^{-d/4}a_{{\rm in}}c\boldsymbol{1}_{E},\\
\mathcal{F}_{0,\rho} & \longrightarrow\mathbb{C}, & c\boldsymbol{1}_{E} & \longmapsto c_{d}r^{-d/4}a_{{\rm out}}c,
\end{aligned}
\label{eq:dl_normal_observations}
\end{equation}
where $c_{d}=\operatorname{Vol}(S^{d})^{-1}$ and 
\begin{equation}
\begin{aligned}a_{{\rm in}} & =\langle\delta_{0}|\psi_{\sigma}\rangle=1,\\
a_{{\rm out}} & =\langle\psi_{\sigma}|\boldsymbol{1}_{E}\rangle_{{\rm osc}}=\overline{F_{\sigma}(p)}.
\end{aligned}
\label{eq:dl_normal_coefficients}
\end{equation}
In particular 
\begin{equation}
\quad a_{{\rm out}}a_{{\rm in}}=\overline{F_{\sigma}(p)}=(2\pi)^{d/2}(\det\mathcal{Q}_{p})^{-1/2}e^{-i\sigma\pi d/4}.\quad\label{eq:dl_normal_product}
\end{equation}
Both compositions in \eqref{eq:dl_normal_observations} equal the
scalar $c_{d}r^{-d/2}\overline{F_{\sigma}(p)}$ times the identity.
The norms and inverse norms of the two maps are respectively $O(r^{-d/4})$
and $O(r^{d/4})$, uniformly in $p$.
\end{prop}

\end{cBoxB}
 
\begin{proof}
The pull-back is constant along the vertical direction. The dilation
accounts for the radial factors, and $T_{0}$ evaluates the resulting
quadratic phase at zero. More precisely, 
\begin{align*}
\mathcal{D}^{-1}_{r}\boldsymbol{1}_{V} & \eq{\ref{eq:dl_vertical_state}}r^{-d/4}\boldsymbol{1}_{V},\\
c_{d}\langle\boldsymbol{1}_{V}|\mathcal{D}_{r}f\rangle & \eq{\text{change of variables}}c_{d}r^{-d/4}\langle\boldsymbol{1}_{V}|f\rangle,\\
T_{0}\psi_{\sigma} & \eq{\ref{eq:dl_normal_T0}}\boldsymbol{1}_{E},\\
\langle\psi_{\sigma}|\boldsymbol{1}_{E}\rangle_{{\rm osc}} & \eq{\ref{eq:dl_vertical_state},\ref{eq:dl_graph_Q}}\lim_{\tau\downarrow0}\int_{V}e^{-i\sigma\mathcal{Q}_{p}(v,v)/2-\tau|v|^{2}}\,dv\\
 & \eq{\ref{eq:dl_fresnel}}\overline{F_{\sigma}(p)}.
\end{align*}
If $q_{j}>0$ are the eigenvalues of $\mathcal{Q}_{p}$ in the metric
of $V$, 
\begin{align*}
F_{\sigma}(p) & \eq{\text{Gaussian integral}}\lim_{\tau\downarrow0}\prod^{d}_{j=1}\sqrt{\pi}(\tau-i\sigma q_{j}/2)^{-1/2}\\
 & \eq{\text{limit}}(2\pi)^{d/2}(\det\mathcal{Q}_{p})^{-1/2}e^{i\sigma\pi d/4}.
\end{align*}
The square root is continued from positive real arguments. Uniform
positivity of $\mathcal{Q}_{p}$ and compactness of $M$ give the
estimates and Hölder continuity of the scalar. This also proves the
two compositions. 
\end{proof}

\begin{rem}
In the normalized physical density one can put $\sqrt{c_{d}}$ on
each side. A change of basis on the Taylor line multiplies the two
maps by reciprocal factors. A common metaplectic phase cancels in
the pairing. By \eqref{eq:dl_normal_product} the scalar at the pole
over $\eta$ is 
\begin{equation}
c_{d}(2\pi/r)^{d/2}(\det\mathcal{Q}_{\eta/r})^{-1/2}\ e^{-i\sigma\pi d/4}.\label{eq:dl_geometric_amplitude}
\end{equation}
The two amplitudes are conjugate since $\det\mathcal{Q}_{-p}=\det\mathcal{Q}_{p}$.
At fixed $r$, the logarithmic derivative of their modulus along the
forward unit geodesic flow at $p=\eta/r$ is $(k(-p)-k(p))/2$ by
\eqref{eq:dl_volumes}. For curvature $-\kappa^{2}$ the modulus is
$c_{d}(4\pi\kappa/r)^{d/2}$. 
\end{rem}

\subsection{Magnetic representation of the pairings}

Choose the normalized centered Gaussian windows of the same compatible
metric on $N_{\rho}$, related by $\mathcal{M}_{\sigma}$. Write $\mathcal{B}_{V}$
and $\mathcal{B}_{E}$ for their flat magnetic transforms with Liouville
density $d\nu_{N_{\rho}}=|\Omega^{d}/d!|/(2\pi)^{d}$. 
\begin{cBoxB}{}

\begin{prop}[Magnetic pairings]
\label{prop:dl_normal_magnetic_pairings} With the phase-space arguments
identified in $N_{\rho}$, $\mathcal{B}_{V}=\mathcal{B}_{E}\mathcal{M}_{\sigma}$,
and 
\begin{equation}
\begin{aligned}a_{{\rm in}} & =\int_{N_{\rho}}\overline{\mathcal{B}_{E}\delta_{0}}\,\mathcal{B}_{V}\boldsymbol{1}_{V}\,d\nu_{N_{\rho}},\\
a_{{\rm out}} & =\int_{N_{\rho}}\overline{\mathcal{B}_{V}\boldsymbol{1}_{V}}\,\mathcal{B}_{E}\boldsymbol{1}_{E}\,d\nu_{N_{\rho}}.
\end{aligned}
\label{eq:dl_normal_magnetic_pairings}
\end{equation}
Both integrals converge absolutely.
\end{prop}

\end{cBoxB}
 
\begin{proof}
Use metaplectic covariance of the Gaussian transform and transversality.
The change of polarization intertwines the Weyl translations, and
the windows are related by this same unitary map. The transforms of
the constant on $V$, of $\delta_{0}$ and of the constant on $E$
have Gaussian decay transverse to $V,E',E$, respectively. The paired
Lagrangians are transverse, so the sum of their quadratic decay forms
is positive definite. Apply the flat resolution of identity to the
vertical state regularized by $e^{-\tau|v|^{2}}$. Its transforms
have a uniform Gaussian bound transverse to $V$ for $0<\tau\leq1$
(complete the square in the Gaussian integral). Dominated convergence
gives the two pairings. On the real side their limits are the evaluation
and the Fresnel integral in \eqref{eq:dl_normal_coefficients}. 
\end{proof}

These are exact identities of the linear model. Section~\ref{sec:dl_mixed_observation}
quantizes them to obtain the symbols of $B_{\sigma}$ and of $(\pi^{\circ})^{\dagger}P_{\sigma}$,
and Section~\ref{sec:dl_effective_generator} deduces the Fredholm
property of these two maps on the band $\mathcal{H}^{s}_{\sigma}(\Sigma)$
(Theorem~\ref{thm:dl_fredholm}).

\section{The first Pollicott--Ruelle band: spectral projectors $P_{\sigma}$
and geodesic evolution $e^{tX}$}\label{sec:dl_band}

In this section we construct the spectral projectors $P_{+},P_{-},P_{{\rm low}},P_{{\rm out}}$
of \eqref{eq:decomp_P} and the spaces $\mathcal{H}^{s}_{\sigma}(\Sigma)=P_{\sigma}\mathcal{H}^{s}_{W}(M)$
of Theorem~\ref{thm:dl_fredholm}. They will be used in the definition
of the operator $B_{+}=P_{+}\pi^{\circ}$ and of the wave generator
$A=B^{-1}_{+}XB_{+}$ \eqref{eq:def_A}, and in the decomposition
\eqref{eq:dl_correlations} of the geodesic evolution $e^{tX}$. We
need two properties. First, on each space $\mathcal{H}^{s+d/4}_{\sigma}(\Sigma)$
the geodesic evolution $e^{tX}$ extends to a group (Proposition \ref{prop:dl_band_input}).
For $\sigma=+1$, the map $B_{+}$ intertwines this group with $e^{tA}$
on $\mathcal{H}^{s}(\mathcal{N})$ (Proposition \ref{prop:dl_wave_group}).
Time reversal and duality give the negative-frequency contribution
in \eqref{eq:dl_correlations}. Second, the difference between $P_{\sigma}$
and the quantized normal Taylor projector gains radial regularity
(Proposition~\ref{prop:dl_projector_gain}). This second property
relates $P_{\sigma}$ to the linear model of Section~\ref{sec:dl_linear_observation}.

We assume that $X$ is Anosov and, from the choice of the cuts \eqref{eq:dl_cuts}
on, that the first band is isolated \eqref{eq:dl_gap}. On $T^{*}M$
we use the flow frequency $\boldsymbol{\omega}(\rho)=\rho(X)$, the
two components $\Sigma_{\sigma}=\{\omega\mathcal{A}_{p}:\ p\in M,\ \sigma\omega>0\}$
of the trapped set $\Sigma$, and the symplectic normal space $N_{\rho}=(T_{\rho}\Sigma)^{\perp_{\Omega}}$
at $\rho\in\Sigma$ (Section~\ref{sec:dl_fibration}). The pull-back
$e^{tX}$ transports wave packets along $\Psi_{t}=\Phi^{-t}$, where
$\Phi^{t}(\rho)=((d_{p}\phi^{t})^{-1})^{*}\rho$ is the cotangent
lift of the flow. In the linear model on $N_{\rho}$, $T_{0}$ is
the first normal Taylor projector \eqref{eq:dl_normal_T0}. The time
reversal is $\mathcal{I}(p)=-p$.

We recall the origin of the microlocal tools used below. The wave
packet transform and its symbolic calculus in \cite[Sections~4.1 and~4.2]{faure_tsujii_Ruelle_resonances_density_2016}
and \cite[Sections~2.4 and~2.5]{faure-tsujii_anosov_flows_16} are
developed in the chapter \emph{Geometric microlocal analysis} of \cite{faure_2026_ruelle_book},
using the magnetic Laplacian \cite{faure_2026_gma}. The approximation
of the propagator by the linearized cotangent flow \cite[Section~4.3]{faure_tsujii_Ruelle_resonances_density_2016},
\cite[Section~2.6.3]{faure-tsujii_anosov_flows_16} is developed in
\emph{Microlocal analysis of vector fields} (MVF). The symplectic
normal bundle and the tangential and normal factorization \cite[Sections~3.2 and~3.4]{faure-tsujii_anosov_flows_16}
are treated in \emph{Contact vector fields}.

The construction of anisotropic spaces and the discreteness of the
Ruelle spectrum \cite[Sections~5.1--5.3 and Appendix~A]{faure_tsujii_Ruelle_resonances_density_2016},
\cite[Section~4.2]{faure-tsujii_anosov_flows_16} are developed in
\emph{Anosov vector fields} (AV). The normal Taylor projectors and
their quantization \cite[Sections~4.3--4.5]{faure-tsujii_anosov_flows_16},
the band structure and the effective dynamics \cite[Sections~5 and~6]{faure-tsujii_anosov_flows_16}
are developed in \emph{Contact Anosov vector fields} (CAV). The linear
model underlying these constructions is recalled in \emph{Linear microlocal
analysis} (see \cite[Appendix~C]{faure-tsujii_anosov_flows_16}).

Here we use isotropic wave packets, with $a_{g}=b_{g}=1/2$ in the
notation of \cite{faure_2026_ruelle_book}. The letter $b$ in our
spectral statements denotes the frequency cutoff. Besides the band
structure, we need the group on each signed band, the domains of its
generator and powers, and the approximation of the exact spectral
projectors by the quantized Taylor projectors with a gain of radial
regularity (Propositions \ref{prop:dl_band_input} and \ref{prop:dl_projector_gain}
below). We give the spectral arguments for this first band below,
starting from the microlocal estimates of \cite{faure_2026_ruelle_book}.
In particular the comparison at fixed time in \cite{faure-tsujii_anosov_flows_16}
(Theorem 1.5) does not by itself give an exact invariant space on
each component of $\Sigma$.

\subsection{Adapted metrics and wave packet transforms $\mathcal{T}_{M}$, $\mathcal{T}_{\mathcal{N}}$}

Let $g_{\ker\mathcal{A}}$ be the compatible metric $|h|^{2}+|a|^{2}$
on $\ker\mathcal{A}$ in the splitting of Section~\ref{sec:dl_triplet}.
On $M$ we use the Riemannian metric $g_{M}$ given by $g_{M}(X,X)=1$,
$g_{M}(X,\ker\mathcal{A})=0$, $g_{M}|_{\ker\mathcal{A}}=g_{\ker\mathcal{A}}/2$.
On $T^{*}M$ choose a homogeneous Lagrangian horizontal distribution
preserving $\boldsymbol{\omega}$ and, at $\rho=\omega\mathcal{A}_{p}$,
obtained by taking the half-sum of the tangent and normal lifts of
each vector in $\ker\mathcal{A}_{p}$, together with the cotangent
lift of $X$. See \cite{faure_2026_ruelle_book}, Proposition 6.3.5,
Corollary 6.3.7 and Proposition 6.4.2.
Choose this horizontal distribution invariant under $\mathcal{I}$.
Indeed one may average its torsion-free connection with its transform
by $\mathcal{I}$: the torsion-free condition and the prescribed lifts
are affine conditions on the connection, preserved by the reversal,
which changes both $X$ and $\mathcal{A}$ by a sign. In the horizontal--vertical
coordinates the tangent and normal lifts of $u\in\ker\mathcal{A}_{p}$
are respectively $(u,\tfrac{\omega}{2}\iota_{u}d\mathcal{A})$ and
$(u,-\tfrac{\omega}{2}\iota_{u}d\mathcal{A})$.

\begin{cBoxA}{}

\begin{defn}[Magnetic metrics and transforms]
Fix a sufficiently small $h_{{\rm sc}}>0$ and a smooth positive
nondecreasing profile $r_{0}(s)$ equal to one for $s\leq1$ and to
$s$ for $s\geq2$. For $i\in\{M,\mathcal{N}\}$, of dimension $n_{i}$
and with Riemannian metric $g_{i}$, put on $T^{*}i$ 
\[
Q_{i}(\rho)=r_{0}(h_{{\rm sc}}|\rho|_{g^{-1}_{i}})/h_{{\rm sc}},\qquad g_{T^{*}i}=Q_{i}\,g_{i}\oplus Q^{-1}_{i}g^{-1}_{i},
\]
in the preceding splitting for $M$ and in the Levi-Civita splitting
for $\mathcal{N}$. As in Section~\ref{subsec:dl_bands_intro} we
write $g=g_{T^{*}M}$. With the Liouville form $\theta_{T^{*}i}$
and the canonical projection $\pi_{i}:T^{*}i\to i$, let 
\[
D_{i}=d-i\theta_{T^{*}i},\qquad P_{T^{*}i}=\mathbf{1}_{[n_{i},n_{i}+1]}(D^{\dagger}_{i}D_{i}),\qquad\mathcal{T}^{0}_{i}=P_{T^{*}i}\,\pi^{n_{i}/4}Q^{-n_{i}/4}_{i}\pi^{\circ}_{i}.
\]
The magnetic density $\nu_{i}$ on $T^{*}i$ is the symplectic density
divided by $(2\pi)^{n_{i}}$; we write $\nu=\nu_{M}$. For the physical
densities $dq$ and $d\mu_{M}$ set 
\[
\mathcal{T}_{\mathcal{N}}=\mathcal{T}^{0}_{\mathcal{N}},\qquad\mathcal{T}_{M}=(2^{d}c_{d})^{1/2}\mathcal{T}^{0}_{M}.
\]
\end{defn}

\end{cBoxA}
 The normalization uses $d\mathrm{vol}_{g_{M}}=2^{-d}dm$. At high
frequency 
\begin{equation}
g_{T^{*}\mathcal{N}}=rg_{\mathcal{N}}\oplus r^{-1}g^{-1}_{\mathcal{N}},\qquad r=|\eta|_{g^{-1}_{\mathcal{N}}}.\label{eq:dl_base_metric}
\end{equation}
The two opposite graphs above are orthogonal for $g$ and $\Omega$,
and both have induced metric $rg_{\ker\mathcal{A}}$. Indeed their
mixed metric pairing is $(r/2-r/2)g_{\ker\mathcal{A}}$. The neutral
directions $\widetilde{X},\partial_{\omega}$ have scales $r,r^{-1}$.
Differentiating $\eta=\sigma rp$ in the Levi-Civita splitting now
gives 
\begin{equation}
\Phi^{\circ}_{\sigma}(g|_{\Sigma_{\sigma}})=g_{T^{*}\mathcal{N}},\qquad T_{\rho}\Sigma_{\sigma}\perp_{g}N_{\rho}.\label{eq:dl_metric_match}
\end{equation}
The two magnetic tangent Landau spaces are thus canonically identified.

For the remaining assertions we use the magnetic band and resolution
of identity theorems \cite[Theorems 6.2 and 10.3]{faure_2026_gma}
with the regularized radial profile as in \cite{faure_2026_ruelle_book},
Proposition 5.3.5 and Theorem 5.4.4.
For small fixed $h_{{\rm sc}}$, each of the transforms $\mathcal{T}_{i}$,
$i\in\{\mathcal{N},M\}$, is an isomorphism onto the first magnetic
range. With $G^{{\rm err}}_{i}=\mathcal{T}_{i}\mathcal{T}^{\dagger}_{i}-P_{T^{*}i}$,
the Gram defect and the inverse Gram defect gain one radial order,
with arbitrary distance moments. Indeed, on the range the inverse
defect is $-(\mathcal{T}_{i}\mathcal{T}^{\dagger}_{i})^{-1}G^{{\rm err}}_{i}$.
Use the localized inverse of \cite{faure_2026_ruelle_book}, (5.6.13)
in the chapter Microlocal analysis of vector fields and (7.4.5)
in the chapter Anosov vector fields. The projector kernels have arbitrary
distance moments and the frozen kernels are the flat Landau kernels.
Fixed-time propagation with a rapid graph bound and the tangent-normal
metaplectic factorization are the results Theorem 5.8.13
(chapter Microlocal analysis of vector fields), Proposition 6.6.2
(chapter Contact vector fields), and Proposition 8.4.9
(chapter Contact Anosov vector fields) of \cite{faure_2026_ruelle_book}.

\subsection{Wave packets, Sobolev norms and the escape weight $W$}

We record the regularity needed for differentiating a mixed kernel
and for comparing magnetic and spectral radii. 
\begin{cBoxB}{}

\begin{lem}[Differentiated packet approximation]
\label{lem:dl_packet_derivatives} Let $e_{\rho}=\mathcal{T}^{\dagger}_{i}\delta_{\rho}$
on either physical manifold of dimension $n_{i}$. In a fixed local
chart at its center remove the linear central phase, dilate positions
by $Q_{i}(\rho)^{-1/2}$, and multiply by $Q_{i}(\rho)^{-n_{i}/4}$,
using metric half-densities. With a fixed physical cutoff equal to
one near the center, the resulting envelope $\varphi_{\rho}$ has
bounded Schwartz seminorms, and its difference from the frozen normalized
Gaussian $\varphi^{0}_{\rho}$ (including the quadratic phase of the
chosen cotangent chart) satisfies, for every $N,j\in\mathbb{N}_{0}$,
\begin{equation}
\sup_{z}\langle z\rangle^{N}|\partial^{j}_{z}(\varphi_{\rho}-\varphi^{0}_{\rho})(z)|\le C_{N,j}Q_{i}(\rho)^{-1/2}.\label{eq:dl_packet_derivatives}
\end{equation}
Outside the fixed chart the packet has arbitrarily small radial tails,
including any fixed number of normalized centered derivatives in $L^{2}$.
\end{lem}

\end{cBoxB}
 The proof is given in Appendix~\ref{app:dl_mixed_estimates}.

\begin{cBoxB}{}

\begin{lem}[Sobolev norms in the magnetic representation]
\label{lem:dl_magnetic_sobolev} For every $s\in\mathbb{R}$ the
transform $\mathcal{T}_{\mathcal{N}}$ is an isomorphism from $H^{s}(\mathcal{N})$
onto $P_{T^{*}\mathcal{N}}L^{2}(T^{*}\mathcal{N},Q^{2s}_{\mathcal{N}}d\nu_{\mathcal{N}})$,
with 
\begin{equation}
\|u\|_{H^{s}}\asymp\|Q^{s}_{\mathcal{N}}\mathcal{T}_{\mathcal{N}}u\|_{2}.\label{eq:dl_magnetic_sobolev}
\end{equation}
The statement holds on any compact Riemannian manifold with the isotropic
magnetic transform of this section.
\end{lem}

\end{cBoxB}
 The proof is given in Appendix~\ref{app:dl_mixed_estimates}.

\begin{cBoxA}{}

\begin{defn}[Escape weight and radial orders]
We use the escape weight of AV (Definition 7.3.2). Since
the neutral form $\mathcal{A}$ is smooth, we may take its Hölder
exponent to be $\alpha=1$. The wave packet exponents remain $a_{g}=b_{g}=1/2$.
Write $u,v$ for the adapted lengths of the expanding and contracting
covector components under $\Psi_{t}$, respectively, after removing
$\boldsymbol{\omega}\mathcal{A}$. Set 
\begin{equation}
\Theta=(1+\boldsymbol{\omega}^{2}+u^{2}+v^{2})^{1/4},\quad S=\sqrt{u^{2}+v^{2}}/\Theta,\qquad W=\langle S/S_{0}\rangle^{R(v^{2}-u^{2})/(v^{2}+u^{2})}.\label{eq:dl_weight}
\end{equation}
Here $R>0$ is the escape order, $S_{0}\ge1$ and $W=1$ on $S=0$.
Use the same adapted norms with the roles exchanged for $-X$, giving
$W^{-1}$. They can be chosen compatible with $\mathcal{I}$ by the
symmetric finite-time construction of AV (7.3.3).
Since $Q_{M}\asymp\langle\rho\rangle$, the anisotropic Sobolev space
$\mathcal{H}^{s}_{W}(M)$ of Section~\ref{subsec:dl_bands_intro}
has a norm equivalent to $\|Q^{s}_{M}W\mathcal{T}_{M}f\|_{L^{2}}$.
We write $H^{s}=H^{s}(\mathcal{N})$ for the usual Sobolev scale.
An operator has radial order $m$ if it is bounded from order $s$
to order $s-m$ on the indicated scales. Write $\mathcal{O}_{{\rm rad}}(m)$
for such operators. Statements are on bounded intervals of $s$, with
escape order chosen sufficiently large on an enlarged interval.
\end{defn}

\end{cBoxA}
 No decay in tangential phase-space distance is implied by radial
order.

\subsection{The anisotropic spaces $\mathcal{H}^{s}_{W}(M)$ and the dynamics
on the first band}

Assume \eqref{eq:dl_gap} and let $0<\varepsilon<(\gamma^{-}_{0}-\gamma^{+}_{1})/2$.
Choose three real numbers 
\begin{equation}
\gamma^{+}_{1}<c_{{\rm out}}<\gamma^{+}_{1}+\varepsilon,\qquad\gamma^{-}_{0}-\varepsilon<c_{-}<\gamma^{-}_{0}\leq\gamma^{+}_{0}<c_{+}<\min(\gamma^{+}_{0}+\varepsilon,0),\label{eq:dl_cuts}
\end{equation}
different from the real parts of the Pollicott--Ruelle resonances
(see Figure~\ref{fig:dl_icm_bands}). For such a \emph{cut} $c$,
we denote by $P_{<c}$ the Riesz projection of the operator $e^{X}$
on $\mathcal{H}^{s}_{W}(M)$ for the part of its spectrum in the disc
$|\mu|<e^{c}$. A frequency cutoff $b>0$ is called \textbf{admissible}
if $|\operatorname{Im}z|\neq b$ for every resonance $z$ with $\operatorname{Re}z>c_{{\rm out}}$,
and if $|\operatorname{Im}z|<b$ for those which are outside the strip
$c_{-}<\operatorname{Re}z<c_{+}$. The latter are finitely many, as
shown in the proof below, so that every sufficiently large $b$ outside
a discrete set is admissible.

\begin{cBoxB}[breakable]{}

\begin{prop}[Dynamics on the first band]
\label{prop:dl_band_input} Let $I\subset\mathbb{R}$ be a bounded
interval. If the escape order $R$, and then $S_{0}$, in \eqref{eq:dl_weight}
are sufficiently large, the following holds on $\mathcal{H}^{s}_{W}(M)$,
$s\in I$, for every admissible frequency cutoff $b$.
\begin{enumerate}
\item The circles $|\mu|=e^{c}$, $c\in\{c_{{\rm out}},c_{-},c_{+}\}$,
are in the resolvent set of $e^{X}$. There exist projections $P_{+},P_{-}$
such that, with $P_{{\rm out}}:=P_{<c_{{\rm out}}}$ and $P_{{\rm low}}:=I-P_{+}-P_{-}-P_{{\rm out}}$,
the four projections $P_{+},P_{-},P_{{\rm low}},P_{{\rm out}}$ commute
with each other and with $e^{tX}$, $t\geq0$, annihilate each other
pairwise, and 
\[
P_{+}+P_{-}+P_{{\rm ann,low}}=P_{{\rm ann}}:=P_{<c_{+}}-P_{<c_{-}},
\]
where $P_{{\rm ann,low}}$ is the sum of the Riesz projections of
$X$ for the resonances $z$ with $c_{-}<\operatorname{Re}z<c_{+}$
and $|\operatorname{Im}z|<b$. The projection $P_{{\rm low}}$ has
finite rank, and 
\[
\|e^{tX}P_{{\rm out}}\|_{\mathcal{H}^{s}_{W}\to\mathcal{H}^{s}_{W}}\leq C_{s,\varepsilon}e^{(\gamma^{+}_{1}+\varepsilon)t},\qquad t\geq0.
\]
\item For $\sigma=\pm1$, the evolution $e^{tX}$ restricted to $\mathcal{H}^{s}_{\sigma}(\Sigma):=P_{\sigma}\mathcal{H}^{s}_{W}(M)$
is a strongly continuous group, $t\in\mathbb{R}$. For $t\geq0$,
\[
\|e^{tX}\|_{\mathcal{H}^{s}_{\sigma}(\Sigma)\to\mathcal{H}^{s}_{\sigma}(\Sigma)}\leq C_{s}e^{(\gamma^{+}_{0}+\varepsilon)t},\qquad\|e^{-tX}\|_{\mathcal{H}^{s}_{\sigma}(\Sigma)\to\mathcal{H}^{s}_{\sigma}(\Sigma)}\leq C_{s}e^{(-\gamma^{-}_{0}+\varepsilon)t}.
\]
Its generator is $X$ with domain $\mathcal{H}^{s+1}_{\sigma}(\Sigma)$.
For every integer $m\geq1$ with $[s,s+m]\subset I$, the domain of
$X^{m}$ is $\mathcal{H}^{s+m}_{\sigma}(\Sigma)$.
\item The spectrum of $X$ on $\mathcal{H}^{s}_{\sigma}(\Sigma)$ is discrete.
It consists of the resonances $z$ with $c_{-}<\operatorname{Re}z<c_{+}$
and $\sigma\operatorname{Im}z>b$. For every $\delta>0$ there exists
$C_{\delta}>0$ such that 
\[
\|(z-X)^{-1}\|_{\mathcal{H}^{s}_{\sigma}(\Sigma)\to\mathcal{H}^{s}_{\sigma}(\Sigma)}\leq C_{\delta}|z|^{-1}
\]
if $\operatorname{dist}(z,i\sigma[0,\infty))\geq\delta|z|$ and $|z|$
is sufficiently large.
\item For $s,-s\in I$, the physical $L^{2}$ pairing identifies the dual
of $\mathcal{H}^{s}_{W}(M)$ with $\mathcal{H}^{-s}_{1/W}(M)$. The
projections constructed for $-X$ on $\mathcal{H}^{-s}_{1/W}(M)$
are the adjoints $P^{\dagger}_{\sigma}$, with reversed frequency
signs, and 
\[
P_{-}=\mathcal{I}^{\circ}P^{\dagger}_{+}\mathcal{I}^{\circ}.
\]
\item For $s<s'$ in $I$, the inclusion $\mathcal{H}^{s'}_{\sigma}(\Sigma)\subset\mathcal{H}^{s}_{\sigma}(\Sigma)$
is compact and dense. The projections $P_{\sigma}$ on $C^{\infty}(M)$
and the spaces $\mathcal{H}^{s}_{\sigma}(\Sigma)\subset\mathcal{D}'(M)$,
up to equivalence of norms, do not depend on the admissible choices
of the escape weight $W$ and of the metric $g$.
\end{enumerate}
\end{prop}

\end{cBoxB}

The proof is given in Section~\ref{subsec:dl_spectral_proof}, together
with that of Proposition~\ref{prop:dl_projector_gain}. The last
estimate of item 1 follows from the choice of the cut $c_{{\rm out}}$.
Indeed, the spectral radius of $e^{X}$ on $\operatorname{Ran}P_{{\rm out}}$
is strictly less than $e^{c_{{\rm out}}}$. For $t=n+t_{0}$, with
$n$ a nonnegative integer and $0\le t_{0}<1$, the spectral radius
formula and local boundedness of the semigroup give 
\begin{align*}
\|e^{tX}P_{{\rm out}}\| & \ineq{\text{semigroup}}\sup_{0\le u\le1}\|e^{uX}\|\,\|(e^{X})^{n}P_{<c_{{\rm out}}}\|\\
 & \ineq{\text{spectral radius}}Ce^{c_{{\rm out}}n}\\
 & \ineq{\ref{eq:dl_cuts}}C'e^{(\gamma^{+}_{1}+\varepsilon)t}.
\end{align*}

All these statements hold on a bounded interval $I$ of orders. In
the sequel we take $I$ large enough to contain all the orders used
together: the opposite orders, the shifts by $d/4$ and $d/2$ which
come from the pull-back and the spherical average, two domain orders,
and two extra orders on either side used in the proof of Proposition~\ref{prop:dl_projector_gain}.
We choose first the escape order $R$ sufficiently large for this
interval and for the concentration estimates, then the scale parameter
$S_{0}$. No single weight for the entire real scale is assumed, and
we need no resolvent bound between the resonances of the first band.

\subsection{Approximation of $P_{\sigma}$ by the normal Taylor projector}

Let $\mathfrak{e}_{N}(\rho,v)=\operatorname{Exp}_{\rho}(v)$ be the
normal cotangent chart of the adapted horizontal, for $v\in N_{\rho}$.
More precisely, if $e_{p}$ is the exponential of its corresponding
torsion-free connection and $v=(u,k)$, then 
\[
\operatorname{Exp}_{\rho}(u,k)=(e_{p}(u),((d_{u}e_{p})^{-1})^{*}(\rho+k)).
\]
The derivative at the zero section is the tangent--normal sum. The
chart is injective for $\|v\|_{g}<c\sqrt{|\omega|}$ at high frequency
by homogeneity and compactness. Its density relative to the product
symplectic density is $1+O(r^{-1/2}\|v\|_{g})$. The radial magnetic
gauge of this cotangent chart is $\rho(u)+k(u)/2$. It vanishes on
$N_{\rho}$, since $u\in\ker\mathcal{A}$ and $k=-\omega\iota_{u}d\mathcal{A}/2$.

\begin{cBoxA}{}

\begin{defn}[Normal quantization]
Choose a smooth cutoff $\chi_{N}$, zero below the homogeneous region
and the injectivity threshold of the chart, supported in $\|v\|_{g}\leq2r^{\mu/2}$,
equal to one for $\|v\|_{g}\leq r^{\mu/2}$ at sufficiently high frequency,
where $0<\mu<\min(1/2,\beta/(1+\beta))$ and $\beta$ is a Hölder
exponent common to the invariant bundles $E_{s},E_{u}$ and to all
the Hölder profiles and scalar symbols used below; we decrease $\beta$
if necessary. Define 
\[
\mathcal{T}_{N}=\chi_{N}\mathfrak{e}^{\circ}_{N}\mathcal{T}_{M},\qquad\mathcal{T}^{\Delta}_{N}=\mathcal{T}^{-1}_{M}P_{T^{*}M}\mathfrak{e}^{-\circ}_{N}\chi_{N}.
\]
Push-forward by the chart includes extension by zero. For a family
of normal Landau operators $a_{\rho}$, extended by the flat normal
Landau projector $P_{N}$ on the right, set $\operatorname{Op}_{\Sigma_{\sigma}}(a)=\mathcal{T}^{\Delta}_{N}a\mathcal{T}_{N}$
on the sign $\sigma$, extended by zero on the other sign. In particular
$\Pi^{\sigma}_{0}=\operatorname{Op}_{\Sigma_{\sigma}}(T_{0})$.
\end{defn}

\end{cBoxA}
 By \cite{faure_2026_ruelle_book}, Proposition 8.5.2
and Theorem 8.5.10, $\mathcal{T}_{N}$
and $\mathcal{T}^{\Delta}_{N}$ are bounded between the ambient anisotropic
and the product weighted spaces on $N$. Write $W_{N}$ for the frozen
weight. In Proposition 8.2.3 of the same
reference, it is $\Theta/\sqrt{|\omega|}$ that tends to one at a
high-frequency normal foot. The radial ratio is $Q_{M}/|\omega|$.
On the tube $W_{N}$ is comparable to $W\circ\mathfrak{e}_{N}$. The
logarithmic error on a scaled ball of radius $L$ is bounded by $C(r^{-1/2}L^{2}+r^{-\beta/2}L^{1+\beta})$,
which explains the restriction on $\mu$. The radial weights are comparable
on the tube and the density is bounded above and below. This gives
the elementary continuity of normal quantization, including the radial
shifts.

\begin{cBoxB}{}

\begin{prop}[Approximation of the signed projections]
\label{prop:dl_projector_gain} For each bounded radial interval
and sufficiently large escape order, there exists $\alpha_{0}>0$
such that
\begin{equation}
P_{\sigma}-\Pi^{\sigma}_{0}=\mathcal{O}_{{\rm rad}}(-\alpha_{0}).\label{eq:dl_projector_gain}
\end{equation}
\end{prop}

\end{cBoxB}

\subsection{Proof of the first band estimates}\label{subsec:dl_spectral_proof}

We prove Propositions \ref{prop:dl_band_input} and \ref{prop:dl_projector_gain}.
How can one separate the two components of the first band? The time-one
map $e^{X}$ separates the first band by modulus, but the argument
of an eigenvalue only gives its frequency modulo $2\pi$. We recover
the sign by following the evolution during a short interval of time.
The key point is to prove a gain of radial regularity first for the
whole band. We can then read the sign on the two Taylor terms.
\begin{proof}
\emph{The annular projection.} We follow the proof of the band structure
in \cite{faure-tsujii_anosov_flows_16}, Theorems 1.7 and 1.8 and
Section 5. We work at the isotropic scale and keep track of the projection
itself. In this proof the numbered results on the microlocal construction
refer to \cite{faure_2026_ruelle_book}.

Write $Q=Q_{M}$, $W_{s}=Q^{s}W$ and $T(t)=e^{tX}$. Propositions
7.4.3 and 7.4.5, Lemma 7.5.1
and Theorem 7.5.3 give the weighted magnetic range,
the strongly continuous semigroup, the centered frequency estimate
and discreteness in a prescribed half-plane containing our cuts. We
use only the estimates for the weights and kernels in the proof of
Proposition 8.10.2 to pass to radial
orders. Indeed $Q^{s}$ is moderate, its ratio along the lifted flow
is bounded by $e^{C_{0}|s|t}$ for $t\geq0$, and its leading value
$|\omega|^{s}$ on the normal tube is conserved. We take $R$ large
enough for that half-plane and $cR-C_{0}|s|>-\gamma^{+}_{1}$ throughout
the enlarged interval, with $c$ the escape rate in Theorem 8.5.22,
then $S_{0}$ sufficiently large. On the generator domain we have,
locally in frequency,
\[
\mathcal{T}_{M}Xu=i\boldsymbol{\omega}f+\sqrt{Q}\,\mathcal{E}f,\qquad f=\mathcal{T}_{M}u.
\]
Here $\mathcal{E}$ is bounded on each $L^{2}(W^{2}_{s}d\nu)$ by
the rapid kernel bounds in Lemma 7.5.1 and moderation.
The identity can be used after any bounded frequency truncation.

Put $\Pi=\Pi^{+}_{0}+\Pi^{-}_{0}$. Denote by $\Pi(t)$ the normal
quantization of the transport of the Taylor line at time $t$ (Corollary
8.5.31, $k=0$). Thus $\Pi(0)=\Pi$. The identification
\eqref{eq:dl_normal_identification} takes the expanding normal position
space for $\Psi_{t}$ to $E_{s}$ over the backward flow. The inverse
position map in the half-density transport is precisely $D_{t}$ of
Section \ref{subsec:dl_bands_intro}. Since the base volume is invariant,
the operator norm on sections in $L^{2}$ is the essential supremum
of the fiber norms, just as in $L^{\infty}$.

Use brackets for classes modulo compact operators. By the same corollary,
Theorem 8.5.22 and Lemma 8.7.2,
for $t\geq0$, $v,w\in\mathbb{R}$ and $\delta>0$,
\[
\begin{aligned}\left[T(t)\Pi\right] & \eq{8.5.31}[\Pi(t)]\eq{8.5.31}[\Pi T(t)],\\
\left[\Pi(v)\Pi(w)\right] & \eq{8.5.31}[\Pi(v+w)],\\
\|[T(t)-\Pi(t)]\| & \ineq{8.5.22}C_{\delta}e^{(\gamma^{+}_{1}+\delta)t},\\
\|[\Pi(\pm t)]\| & \ineq{8.7.2}C_{\delta}e^{(\pm\gamma^{\pm}_{0}+\delta)t}.
\end{aligned}
\]
Thus $[\Pi]$ is an idempotent commuting with $[T(1)]$. On this part
the powers and inverse powers are $[\Pi(n)]$ and $[\Pi(-n)]$. On
the complementary part the powers are $[T(n)-\Pi(n)]$. Taking $n$-th
roots locates the spectrum on the Taylor line modulo compact operators
in $e^{\gamma^{-}_{0}}\leq|\mu|\leq e^{\gamma^{+}_{0}}$ and the spectrum
on the complementary part in $|\mu|\leq e^{\gamma^{+}_{1}}$.

Why can we choose entire circles in the resolvent set? In a compact
interval of real parts in a gap, high frequency generator eigenvalues
are impossible. Otherwise normalized eigenvectors $u_{j}$ with eigenvalues
$z_{j}$ and $|\operatorname{Im}z_{j}|\to\infty$ tend weakly to zero
by testing against the dense adjoint domain. After extraction $e^{z_{j}}\to\mu$
in the gap. Then $(T(1)-\mu)u_{j}\to0$, contradicting invertibility
modulo compact operators. The same argument applies to normalized
approximate eigenvectors with unbounded frequencies by the integrated
semigroup identity
\[
(e^{z}-T(1))u\eq{\text{integration}}\int^{1}_{0}e^{(1-t)z}T(t)(z-X)u\,dt,
\]
and gives the uniform resolvent bound there by discreteness. To the
far right use the Laplace integral.

Choose each cut avoiding the real parts of the remaining poles. If
$\mu$ on its circle were spectral, the Fredholm operator $T(1)-\mu$
or its adjoint would have a nonzero finite-dimensional kernel invariant
under the corresponding semigroup. In this Fredholm argument we use
the Hilbert adjoint on the chosen anisotropic space. Restriction to
this kernel gives a matrix exponential, hence a generator eigenvalue
on the cut, impossible also for the adjoint by conjugacy of spectra.
At an exceptional radius the same argument leaves only the exponentials
of finitely many poles, so these points are isolated and their Riesz
projections have finite rank by the quotient calculus. This proves
the assertions about the two finite blocks. Taking the difference
of the two circle integrals in the quotient gives
\[
[P_{\mathrm{ann}}]\eq{\text{Riesz calculus}}[\Pi].
\]
On the annular range $T(1)$ is invertible. For $0\leq t\leq1$ the
inverse of $T(t)$ there is $T(1)^{-1}T(1-t)$. This extends $T(t)$
to a strongly continuous group on this range, $t\in\mathbb{R}$, with
the two bounds from the spectral radii of $T(1)$ and its inverse
on this range. Its generator has discrete spectrum in the strip by
restriction of the resolvent there and the two Laplace formulas outside.
The inverse group agrees with distributional pull-back, since the
forward pull-back is invertible on distributions.

\emph{The approximation of the annular projection.} Put $P=P_{\mathrm{ann}}$.
We first compare the cuts on two admissible spaces. For data in their
intersection the generator resolvents agree as distributions, first
by the Laplace formula, then by meromorphic continuation against smooth
test functions. This also identifies finite Riesz projections. For
a cut $c$, the function
\[
t\longmapsto\begin{cases}
e^{-ct}T(t)P_{<c}u, & t>0,\\
-e^{-ct}T(t)(I-P_{<c})u, & t<0
\end{cases}
\]
is integrable by the two spectral radius bounds. On the outer range
we use the inverse group as above. Its Fourier transform is $(c+i\tau-X)^{-1}u$
by the two Laplace formulas. Fourier inversion in distributions and
continuity from the right at zero identify $P_{<c}u$ on both spaces.
In particular $P$ is compatible. Finite pole projections gain any
order within the chosen interval, since on smooth data their images
lie in a common finite-dimensional space at the highest order, and
smooth data are dense.

We say here that a difference gains $\alpha$ if it maps $\mathcal{H}^{s}_{W}$
continuously to $\mathcal{H}^{s+\alpha}_{W}$ on the interval under
consideration. Such differences form an ideal among compatible operators
bounded at both orders. We may decrease $\alpha>0$ finitely many
times. Radial truncation of the magnetic range is compact by the square
integrable kernel on a bounded output region and the rapid decay of
the projector. The complementary tail of the embedding from order
$s+\alpha$ to order $s$ is bounded by $Q^{-\alpha}_{0}$ on $Q>Q_{0}$.
Thus a gain implies compactness at the initial order.

The microlocal estimate needed here is Lemma 8.10.9
of \cite{faure_2026_ruelle_book} at time one. For $\Pi^{2}-\Pi$
and $[T(1),\Pi]$, on an input shell $Q\asymp2^{j}$ it gives a factor
$2^{-j\eta}$ in norm for some $\eta>0$. Apply it at order $s+\alpha$,
with $0<\alpha<\min(\eta,1/2)$. The cost on that shell is $O(2^{j\alpha})$,
so summation gives the gain. The shell indicators act before magnetic
compression. Also $\Pi^{+}_{0}\Pi^{-}_{0}$ and $\Pi^{-}_{0}\Pi^{+}_{0}$
gain arbitrary fixed radial orders. Indeed the two normal cutoffs
at high frequency are separated by a distance at least a constant
times the larger square root of the radii, by the Lipschitz bound
for $\sqrt{Q}$ and the disjoint directions on the unit slice. The
intermediate magnetic kernel therefore absorbs any fixed weights by
Schur's test. The normal factors preserve the foot and are bounded
there by Proposition 8.4.5 of the same reference.

We next transfer the commutator estimate to the exact projection.
The commutator with $P$ has the same gain. Indeed, on either circle
put $\mathcal{R}_{\mu}=(\mu-T(1))^{-1}$. Uniqueness on the weaker
space gives compatibility and
\[
[\mathcal{R}_{\mu},\Pi]\eq{\text{inverse}}\mathcal{R}_{\mu}[T(1),\Pi]\mathcal{R}_{\mu}.
\]
Integrate along the circles. This settles both off-diagonal entries
of $\Pi$ relative to $P$. For the diagonal entries put $K_{1}=P\Pi P-P$
and $K_{2}=(I-P)\Pi(I-P)$. Both are compact at both orders. Expanding
$\Pi^{2}-\Pi$ on the diagonal shows that $K_{1}+K^{2}_{1}$ and $K^{2}_{2}-K_{2}$
gain $\alpha$.

For $K=K_{1}$ or $-K_{2}$, let $F_{\leq Q_{0}}$ be multiplication
by $\mathbf{1}_{\{Q\leq Q_{0}\}}$ followed by $P_{T^{*}M}$ in the
magnetic representation. It gains $\alpha$ and tends strongly to
the identity at both orders. By compactness, $(I-F_{\leq Q_{0}})K$
tends to zero in both operator norms. For $Q_{0}$ large,
\[
K\eq{\text{algebra}}(I+(I-F_{\leq Q_{0}})K)^{-1}(K+K^{2}-F_{\leq Q_{0}}K^{2}).
\]
The Neumann series is compatible at the two orders. Hence $K$ gains
$\alpha$, proving the same for $P-\Pi$.

\emph{The two signs of the frequency.} We now use the sign of the
Fourier variable in time. Choose a real $\chi\in C^{\infty}_{c}((0,1))$
with $\int\chi^{2}=1$. For the Fourier convention $e^{-it\tau}$
denote by $S_{t}$ the multiplier $\operatorname{sgn}\tau$. Set
\[
\mathcal{J}_{\chi}u(t)=\chi(t)T(t)Pu,\qquad\mathcal{J}'_{\chi}v=\int^{1}_{0}\chi(t)T(-t)Pv(t)\,dt,\qquad\mathcal{S}=\mathcal{J}'_{\chi}S_{t}\mathcal{J}_{\chi}.
\]
These maps are bounded at each order, with $L^{2}$ in time for the
intermediate space. We have $\mathcal{J}'_{\chi}\mathcal{J}_{\chi}=P$,
and $\mathcal{S}$ commutes with the group on the band since the group
acts pointwise in time and commutes with the Fourier multiplier. On
the complementary space $\mathcal{S}$ vanishes.

We claim that $\mathcal{S}-(\Pi^{+}_{0}-\Pi^{-}_{0})$ gains $\alpha$.
In $\mathcal{J}_{\chi}$ we may replace $P$ by $\Pi$ and use the
forward semigroup, since the error gains $\alpha$ in $L^{2}$ in
time. For each sign write
\[
f(t)=\chi(t)\mathcal{T}_{M}T(t)\Pi^{\sigma}_{0}u,\qquad\Gamma_{\sigma}=\{\sigma\boldsymbol{\omega}\geq c_{\Gamma}Q\}
\]
with $c_{\Gamma}>0$ small. Off $\Gamma_{\sigma}$, $f$ gains any
fixed radial order, uniformly on the support of $\chi$. In fact,
before the final magnetic projection in $\Pi^{\sigma}_{0}$ the output
lies in the normal cutoff tube. Its image under $\Psi_{t}$ at radius
$r$ has $Q\asymp r$ and $\sigma\boldsymbol{\omega}/r\to1$ uniformly,
since the tube radius divided by the square root of the frequency
tends to zero and $\boldsymbol{\omega}$ is conserved. The distance
to the complementary cone is at least $c\sqrt{r}$. Apply the rapid
graph bound of \cite{faure_2026_ruelle_book}, Corollary 5.6.7,
to the propagator with its input magnetic projection. Polynomial moderation,
the escape inequality (Proposition 7.3.3) and Schur's
test absorb the extra power of $Q$. The constants are uniform on
this compact time interval by the bounded derivatives of the flow
and its inverse. The same argument applies to $\mathcal{T}_{M}\Pi^{\sigma}_{0}$
alone.

On $\Gamma_{\sigma}$ use the centered frequency estimate. With $\|\cdot\|_{W_{s}}$
denoting the ambient weighted norm, Plancherel gives
\[
\begin{aligned}\|\mathbf{1}_{\Gamma_{\sigma}}\sqrt{Q}(S_{t}-\sigma)f\|_{L^{2}_{t}(W_{s})} & \ineq{\text{opposite signs}}\frac{2}{c_{\Gamma}}\|Q^{-1/2}(\partial_{t}-i\boldsymbol{\omega})f\|_{L^{2}_{t}(W_{s})}\\
 & \ineq{7.5.1}C_{s}\|u\|_{\mathcal{H}^{s}_{W}}.
\end{aligned}
\]
Indeed $|\tau-\boldsymbol{\omega}|\geq c_{\Gamma}Q$ on the opposite
half-line. The derivative of $\chi$ costs only a bounded term. One
can first truncate the output frequency and approximate the initial
state of the forward semigroup by generator domain data. At fixed
truncation the centered identity passes to the limit in time distributions
by boundedness. Then use monotone convergence. This gives a half-order
on the good cone. On its complement $S_{t}$ acts only in time. Applying
$\mathcal{J}'_{\chi}$ thus gives $P(\Pi^{+}_{0}-\Pi^{-}_{0})$ up
to a gain. This proves the claim since $\Pi^{2}-\Pi$ and the cross
products gain $\alpha$. Indeed, multiplying the defect by the indicator
of one cone on the output isolates the defect of that Taylor term
up to a gain, by the off-cone estimate. Thus each Taylor term is idempotent
up to a gain.

It follows that $\mathcal{S}^{2}-P$ gains $\alpha$. On the band
the spectrum of $\mathcal{S}$ away from $\pm1$ therefore consists
of isolated eigenvalues of finite multiplicity by polynomial spectral
mapping for $\mathcal{S}^{2}-I$. Take disjoint circles about $\pm1$
of radii less than $1/2$ avoiding that spectrum at both orders. The
remaining projection has finite rank since $\mathcal{S}^{2}-I$ is
compact and invertible on its range. For $w$ on the circles we have
\[
(w-\mathcal{S})^{-1}P-\frac{wP+\mathcal{S}}{w^{2}-1}\eq{\text{product}}(w-\mathcal{S})^{-1}\frac{\mathcal{S}^{2}-P}{w^{2}-1}.
\]
The inverse on the right is bounded at the higher order and agrees
there with the inverse at the lower order by uniqueness. Thus the
two circle projections differ from $(P\pm\mathcal{S})/2$, hence from
$\Pi^{\pm}_{0}$, by operators gaining $\alpha$.

To place the cuts exactly, consider a generator eigenvector with eigenvalue
$z$. The scalar by which $\mathcal{S}$ acts is
\[
b_{\chi}(z)=\int\chi(t)e^{-tz}S_{t}(\chi(\cdot)e^{(\cdot)z})(t)\,dt.
\]
It tends to $\pm1$ as $\operatorname{Im}z\to\pm\infty$ in the strip,
by translation of the rapidly decreasing Fourier transform of $\chi(t)e^{t\operatorname{Re}z}$.
On each generalized eigenspace the same scalar occurs on every successive
quotient of the Jordan filtration. Thus only finitely many Riesz spaces
need to be reassigned to obtain precisely $\pm\operatorname{Im}z>b$
and the central block. The finite complementary range is invariant
under the group and is exhausted by its matrix generator. The corrections
preserve the gain. This proves the estimate of Proposition \ref{prop:dl_projector_gain}
and the exact decomposition, without assuming completeness of the
resonant states.

\emph{Intrinsic spaces and duality.} On the intersection of two realizations,
$\mathcal{S}$ agrees as a distribution by the intrinsic group formula.
Indeed the time multiplier can be approximated strongly in both spaces
by smooth compactly supported Fourier multipliers bounded by one.
The resolvents of $\mathcal{S}$ agree first near infinity by their
series, then by continuation, since the common regular set outside
$0,\pm1$ and the two discrete exceptional sets is connected. Common
circles and the intrinsic finite corrections therefore give the same
$P_{\sigma}$. The choice of $\chi$ is immaterial. Two such operators
commute, since each commutes with the group and hence with the construction
of the other. The corrected projections commute and differ by a compact
operator by the gain just proved. Their two mismatched ranges are
finite dimensional (the difference acts there by $\pm1$) and invariant.
A nonzero such range would contain a generator eigenvector assigned
differently by the same cutoff.

For the norm on the band it suffices to keep a fixed large tube $S(\rho)\leq S_{1}$,
where $S(\rho)$ denotes the normal radius in the weight. Indeed the
norm of the omitted part of $\mathcal{T}_{M}P_{\sigma}$ tends to
zero. This follows for the compact difference by strong convergence
of the tail indicators. For the Taylor term, truncate the normal column
first by the weighted tail estimate \eqref{eq:dl_normal_tail}, proved
in Section~\ref{sec:dl_mixed_observation} directly from the two
normal states of the linear model. At fixed truncation radius the
remaining leakage tends to zero by the rapid magnetic kernel and the
comparison of normal radius with distance to $\Sigma$ (Lemma 8.5.16
in \cite{faure_2026_ruelle_book}). Absorb the tail on the range.
On the fixed tube both $W$ and $1/W$ are bounded.

The common set $P_{\sigma}C^{\infty}(M)$ is dense in either range.
To compare two admissible magnetic metrics at the same small parameter,
use the change of representation in Theorem 5.6.1
of \cite{faure_2026_ruelle_book}. Its kernel decreases rapidly in
the distance between the two centers. On the second output tube the
first weight and its inverse are bounded since the metrics are uniformly
equivalent. Thus the ratio of output radial weight to the full input
weight grows at most polynomially in this distance by moderation.
Schur's test in both directions gives equivalent norms on the common
dense set. Completion in distributions identifies the ranges. The
higher orders embed compactly by radial truncation and densely by
compatibility.

The dual weight is $W^{-1}_{s}$. Indeed a functional on the magnetic
range extends by composition with $P_{T^{*}M}$ and its representative
in the reciprocal weight can be compressed by the same projector.
The physical pairing inserts the inverse of $\mathcal{T}_{M}\mathcal{T}^{\dagger}_{M}$
on that range, an isomorphism in both weights by the Gram estimates
above. Invariance of volume gives the adjoint semigroup for $-X$
and hence the adjoint annular projection. Taking the adjoint of $\mathcal{S}$
reverses the Fourier sign. To see this, regularize the multiplier
by real odd smooth compactly supported multipliers converging boundedly
to the sign. Their convolution kernels are purely imaginary, and in
the double integral the group factor $T(v-t)$ becomes the dual group
at the same time $v-t$. Thus the adjoint is minus the corresponding
operator for $-X$. Passing to the circles and the conjugate finite
poles gives
\[
P_{\sigma}(X)^{\dagger_{L^{2}}}=P_{-\sigma}(-X).
\]
Conjugation by $\mathcal{I}^{\circ}$ identifies the two constructions,
since it exchanges the adapted weights and reverses the flow.

\emph{The generator on the band.} Denote the generator of the restricted
group by $X_{\sigma}$. Let $u=P_{\sigma}u$ and $f=\mathcal{T}_{M}u$.
We only need a small gain off $\Gamma_{\sigma}$. For every order
$s$ under consideration,
\begin{equation}
\|\mathbf{1}_{\Gamma^{c}_{\sigma}}Q^{\alpha}f\|_{W_{s}}\ineq{\text{Prop. }\ref{prop:dl_projector_gain}}C_{s}\|f\|_{W_{s}},\label{eq:dl_off_cone_gain}
\end{equation}
by the Taylor localization proved above. Whenever $f$ belongs to
the next weighted order the state belongs to that band order too,
by the magnetic range description and compatibility of the projections.

Suppose that $u$ belongs to the generator domain at order $s$. If
$u$ already has order $s+r$ with $0\leq r<1$, put $r'=\min(1,r+\alpha)$.
Off the cone apply the preceding bound at $s+r$. On the cone the
centered identity gives
\[
\|\mathbf{1}_{\Gamma_{\sigma}}Q^{r'}f\|_{W_{s}}\ineq{7.5.1}c^{-1}_{\Gamma}(\|\mathcal{T}_{M}Xu\|_{W_{s}}+\|\mathcal{E}f\|_{W_{s+r'-1/2}}).
\]
This follows first on bounded frequency sets and then by exhaustion.
Since $r'-1/2\leq r$, iteration gives order $s+1$ with its graph
norm estimate. Conversely $|\boldsymbol{\omega}|\leq CQ$ and the
same identity give boundedness of $X$ from ambient order $s+1$ to
$s$ on smooth functions. Density and closedness give the domain inclusion,
and commutation restricts it to the band. Thus
\[
D(X^{m}_{\sigma})=\mathcal{H}^{s+m}_{\sigma}(\Sigma),\qquad m=1,2,\ldots,
\]
by induction on the compatible generators, choosing the enlarged interval
to include $[s,s+m]$. In particular the resolvent is compact.

Finally suppose $\operatorname{dist}(z,i\sigma[0,\infty))\geq\delta|z|$.
For large $|z|$ this is in the resolvent set by the signed strip.
On $U=\Gamma_{\sigma}\cup\{Q\leq Q_{0}\}$ we have $|z-i\boldsymbol{\omega}|\geq c_{\delta}(|z|+Q)$
for $|z|$ sufficiently large depending on $Q_{0}$, by separating
$|\boldsymbol{\omega}|>2|z|$ from its complement. For $v=(z-X)u$,
\[
\begin{aligned}\|f\|_{W_{s}} & \ineq{\ref{eq:dl_off_cone_gain}}\|\mathbf{1}_{U}f\|_{W_{s}}+C_{s}Q^{-\alpha}_{0}\|f\|_{W_{s}}\\
 & \ineq{7.5.1}C_{\delta}|z|^{-1}\|\mathcal{T}_{M}v\|_{W_{s}}+(C_{s,\delta}|z|^{-1/2}+C_{s}Q^{-\alpha}_{0})\|f\|_{W_{s}}.
\end{aligned}
\]
Choose $Q_{0}$ large and then $|z|$ large to absorb the last term.
The graph estimate with $Xu=zu-v$ also gives uniform boundedness
into order $s+1$. This completes the proof of Proposition \ref{prop:dl_band_input}.
\end{proof}

\section{The projected pull-back \texorpdfstring{$B_{\sigma}$}{B} and
the operator \texorpdfstring{$C$}{C}}\label{sec:dl_mixed_observation}

In this section we study the projected pull-back $B_{\sigma}=P_{\sigma}\pi^{\circ}$
and the spherical average $(\pi^{\circ})^{\dagger}P_{\sigma}$ on
the band, which are the two maps of Theorem~\ref{thm:dl_fredholm}.
Their symbols will be used in Section~\ref{sec:dl_effective_generator}
to prove this theorem and to compute the wave generator $A=B^{-1}_{+}XB_{+}$
\eqref{eq:def_A}. Proposition~\ref{prop:dl_mixed} identifies them,
up to a radial gain, with the quantization of the linear models computed
in Section~\ref{sec:dl_linear_observation}. As a consequence we
obtain the symbol $c$ of the operator $C=(\pi^{\circ})^{\dagger}P_{+}\pi^{\circ}$
(Corollary~\ref{cor:dl_C_wick}). For $u\in H^{s}(\mathcal{N})$,
we first transport $\pi^{\circ}u$ for a sufficiently large fixed
time $\tau>0$. The tilt estimate \eqref{eq:dl_tilt} gives $e^{\tau X}\pi^{\circ}u\in\mathcal{H}^{s+d/4}_{W}(M)$
(Proposition \ref{prop:dl_observation_orders}). We then project and
undo the transport on the band, where the inverse evolution is bounded.
Thus $B_{\sigma}u=e^{-\tau X}P_{\sigma}e^{\tau X}\pi^{\circ}u$.

We assume the gap condition \eqref{eq:dl_gap} and take the escape
order sufficiently large, as in Proposition~\ref{prop:dl_band_input}.
We work in the magnetic representation of Section~\ref{sec:dl_band}:
an operator is described by its kernel between wave packets, through
the transforms $\mathcal{T}_{M}$ and $\mathcal{T}_{\mathcal{N}}$,
and its size is measured by its radial order $\mathcal{O}_{{\rm rad}}(m)$.
The linear model at a point $\rho=\Phi_{\sigma}(\eta)$ is that of
Section~\ref{sec:dl_linear_observation}, with the vertical state
$\psi_{\sigma}$ and the Taylor projector $T_{0}$.

\subsection{The pull-back after a fixed time $e^{\tau X}\pi^{\circ}$}

After a fixed time, the canonical relation of the pull-back $e^{tX}\pi^{\circ}$
is tilted towards the unstable direction, where the escape weight
is small \eqref{eq:dl_tilt}. This is the source of the Sobolev gains
below.

\begin{cBoxA}{}

\begin{defn}[Transported pull-back]
For $t\in\mathbb{R}$, let $f_{t}=\pi\circ\phi^{t}:M\to\mathcal{N}$.
Its pull-back is $f^{\circ}_{t}=e^{tX}\pi^{\circ}$ and its canonical
relation is 
\[
\mathcal{R}_{t}=\{((d_{p}f_{t})^{*}\eta,\eta):p\in M,\ \eta\in T^{*}_{f_{t}(p)}\mathcal{N}\}.
\]
\end{defn}

\end{cBoxA}
 At time zero the transverse part of $(d_{p}\pi)^{*}\eta$ acts on
$(h,a)$ by $\eta(h)$. Its restrictions to the two invariant graphs
are the same functional on $\ker p$, of norm $r\sin\vartheta_{0}$,
where $\cos\vartheta_{0}=\langle p,\eta/r\rangle_{g^{-1}_{\mathcal{N}}}$,
by \eqref{eq:dl_height}. Thus the two adapted component lengths are
uniformly comparable. After a sufficiently large fixed time $\tau>0$
under $\Psi_{\tau}$, the contracting length $v$ satisfies $\sqrt{3}\,v\leq u$.
Consequently on $\mathcal{R}_{\tau}$, for $r>0$, 
\begin{equation}
W(\rho)\leq C\langle\sqrt{r}\sin\vartheta\rangle^{-R/2},\qquad\cos\vartheta=\langle\phi^{\tau}(p),\eta/r\rangle_{g^{-1}_{\mathcal{N}}},\quad(\rho,\eta)\in\mathcal{R}_{\tau}.\label{eq:dl_tilt}
\end{equation}
Here $r=|\eta|_{g^{-1}_{\mathcal{N}}}$. Indeed, off the poles the
exponent in \eqref{eq:dl_weight} is at most $-R/2$, and $S\asymp\sqrt{r}\sin\vartheta$
for $r\ge1$ by bounded distortion at fixed time. At either pole $W=1$.
The argument for $-X$ uses $W^{-1}$.

\subsection{Sobolev orders of $B_{\sigma}$, $(\pi^{\circ})^{\dagger}P_{\sigma}$
and $C_{\sigma}$}

Let $e^{M}_{\rho}=\mathcal{T}^{\dagger}_{M}\delta_{\rho}$ and $e^{\mathcal{N}}_{\eta}=\mathcal{T}^{\dagger}_{\mathcal{N}}\delta_{\eta}$.
\begin{cBoxB}{}

\begin{lem}[Overlap for a submersion]
\label{lem:dl_overlap} For a fixed smooth submersion $F:M\to\mathcal{N}$,
its mixed kernel is 
\[
\langle\delta_{\rho}|\mathcal{T}_{M}F^{\circ}\mathcal{T}^{\dagger}_{\mathcal{N}}\delta_{\eta}\rangle=\langle e^{M}_{\rho}|F^{\circ}e^{\mathcal{N}}_{\eta}\rangle.
\]
Using the packet estimates recalled in Section~\ref{sec:dl_band},
at comparable large radii and within a fixed coordinate neighborhood,
put 
\[
L=\sqrt{r}\,d(F(p),q)+r^{-1/2}|\rho-(d_{p}F)^{*}\eta_{p}|,\quad q=\pi_{\mathcal{N}}(\eta),\ p=\pi_{M}(\rho),
\]
where $\eta_{p}$ is parallel transported from $q$ to $F(p)$. The
mixed overlap estimate is 
\begin{equation}
|\langle e^{M}_{\rho}|F^{\circ}e^{\mathcal{N}}_{\eta}\rangle|\leq C_{N}r^{-d/4}(1+L)^{-N},\quad N\geq0.\label{eq:dl_mixed_overlap}
\end{equation}
At noncomparable radii (with comparability constants depending on
$F$) or separated base points, the overlaps decay rapidly in the
largest radius.
\end{lem}

\end{cBoxB}
 The proof is given in Appendix~\ref{app:dl_mixed_estimates}.

\begin{cBoxB}{}

\begin{prop}[Orders of the pull-back and of the spherical average]
\label{prop:dl_observation_orders} For sufficiently large escape
order, the following operators are bounded, where $B_{\sigma}=P_{\sigma}\pi^{\circ}$
and $C_{\sigma}:=(\pi^{\circ})^{\dagger}P_{\sigma}\pi^{\circ}$. 
\begin{align*}
f^{\circ}_{\tau}=e^{\tau X}\pi^{\circ} & :H^{s}\longrightarrow\mathcal{H}^{s+d/4}_{W},\\
B_{\sigma} & :H^{s}\longrightarrow\mathcal{H}^{s+d/4}_{\sigma}(\Sigma),\\
(\pi^{\circ})^{\dagger}P_{\sigma} & :\mathcal{H}^{s}_{W}\longrightarrow H^{s+d/4},\\
(\pi^{\circ})^{\dagger}e^{\tau X} & :\mathcal{H}^{s}_{W}\longrightarrow H^{s+d/4},\\
C_{\sigma} & :H^{s}\longrightarrow H^{s+d/2}.
\end{align*}
For $\sigma=+1$, $C=C_{+}$ is the operator of Theorem~\ref{thm:dl_mean}.
\end{prop}

\end{cBoxB}

\begin{proof}
The tilt makes the mixed kernel integrable. The group on the band
then removes the tilt. Multiply \eqref{eq:dl_mixed_overlap} by the
radial weights and use moderation of $W$ with \eqref{eq:dl_tilt}.
Schur's test reduces the extra fiber integral to 
\[
\int_{S_{q}}r^{d/2}\langle\sqrt{r}\sin\vartheta\rangle^{-R/2}\,dp\ineq{\text{polar charts}}C,\qquad R/2>d.
\]
The two poles of the sphere are the only regions where the weight
is not small. In their scaled coordinates the integral is bounded
by the integral of $\langle v\rangle^{-R/2}$ on $\mathbb{R}^{d}$.
Elsewhere the decay is uniform. More explicitly, on the comparable
frequency region of a column, integrate the $2d+1$ momentum mismatch
variables at scale $\sqrt{r}$ and the $d+1$ variables of $f_{\tau}(p)$
at scale $r^{-1/2}$. Their volumes leave the factor $r^{d/2}$ above.
In the coordinates $\phi^{\tau}(p)$ the remaining variables are precisely
the unit sphere. Its angular center varies smoothly with the base
center. For a row, at fixed $\rho$ the $d+1$ base momentum variables
are localized at scale $\sqrt{r}$, because $(d_{p}f_{\tau})^{*}$
is uniformly injective. The same number of base position variables
has scale $r^{-1/2}$. Their volume factors cancel and the angular
weight is at most one. Taking $N$ large makes both mismatch integrals
finite. Noncomparable frequencies have arbitrary radial decay, which
absorbs the polynomial volumes and weights. The inverse base Gram
acts boundedly at order $s$. This proves the first assertion. On
smooth inputs, 
\[
B_{\sigma}\eq{\text{Prop. }\ref{prop:dl_band_input}}e^{-\tau X}P_{\sigma}f^{\circ}_{\tau}.
\]
Apply the first bound and the group bound at the shifted order. For
the spherical average use the estimate of the pull-back for the reversed
field $-X$ on the dual scale of order $-s-d/4$, and take the adjoint.
The same argument for the dual tilt gives the bound of $(\pi^{\circ})^{\dagger}e^{\tau X}$.
Composition gives the last bound. 
\end{proof}

Each map therefore contributes exactly one of the two factors $r^{-d/4}$
predicted by the normal model at the level of the bound. Ellipticity
will follow from the product.

\subsection{Quantization of the linear model}

We quantize scalar symbols on $T^{*}\mathcal{N}$ and families of
normal columns and rows along $\Sigma_{\sigma}$, and compare the
projected pull-back and the spherical average with these quantizations
of the linear model \eqref{eq:dl_mixed_comparison}.

\begin{cBoxA}{}

\begin{defn}[Mixed quantization]
For a scalar symbol $f$ on $T^{*}\mathcal{N}$ set 
\[
\operatorname{Op}_{T^{*}\mathcal{N}}(f)=\mathcal{T}^{-1}_{\mathcal{N}}P_{T^{*}\mathcal{N}}f\mathcal{T}_{\mathcal{N}}.
\]
We call it the magnetic quantization of $f$. It differs from the
Wick quantization $\operatorname{Op}(f)=\mathcal{T}^{\dagger}_{\mathcal{N}}f\mathcal{T}_{\mathcal{N}}$
of the introduction by the Gram defect of $\mathcal{T}_{\mathcal{N}}$
(see the proof of Corollary~\ref{cor:dl_C_wick}). For a family of
normal columns $a_{\rho}$ and rows $\ell_{\rho}$, in the normal
Landau representations of Section~\ref{sec:dl_band}, set 
\begin{equation}
\begin{aligned}J_{\sigma}(a) & =\mathcal{T}^{\Delta}_{N}a\Phi^{-\circ}_{\sigma}\mathcal{T}_{\mathcal{N}},\\
K_{\sigma}(\ell) & =\mathcal{T}^{-1}_{\mathcal{N}}P_{T^{*}\mathcal{N}}\Phi^{\circ}_{\sigma}\ell\mathcal{T}_{N}.
\end{aligned}
\label{eq:dl_mixed_quantization}
\end{equation}
Here the column multiplies a scalar by a normal vector, the row contracts
the normal factor, and both are extended by zero off the sign $\sigma$.
A homogeneous profile of order $m$ is $r^{m}$ times a bounded family
on the normalized unit-frequency slice. We use smooth radial cutoffs
at bounded frequency.
\end{defn}

\end{cBoxA}
 Write the normal Taylor projector in the magnetic representation
as $T_{0}=|u\rangle\lambda$, with $\lambda u=1$. We need only columns
$a=r^{m}fu$ and rows $\ell=r^{m'}g\lambda$, with bounded $\beta$-Hölder
homogeneous coefficients $f,g$. In the magnetic normal fibers, let
$h_{\Lambda}(v)=h(\|v\|_{g}/\Lambda)$, where $h$ is smooth, one
on $[0,1]$ and zero on $[2,\infty)$. Put 
\[
u_{\Lambda}=P_{N}h_{\Lambda}u,\quad\lambda_{\Lambda}=\lambda h_{\Lambda}P_{N},\quad T_{0,\Lambda}=|u_{\Lambda}\rangle\lambda_{\Lambda},\quad a_{\Lambda}=P_{N}h_{\Lambda}a,\quad\ell_{\Lambda}=\ell h_{\Lambda}P_{N}.
\]
The Gaussian transforms of the constant and evaluation states have
Gaussian decay transverse to the two invariant Lagrangians. The normal
escape weight decays polynomially on the Lagrangian of the constant
state. Its inverse decays on the Lagrangian of evaluation. By moderation
from these axes, Gaussian integration in the transverse variables
and polynomial integration in the $d$ longitudinal variables give,
for sufficiently large $R$ and $\kappa=R-d/2>0$, 
\begin{equation}
\|u-u_{\Lambda}\|_{W_{N}}+\|\lambda-\lambda_{\Lambda}\|_{W^{*}_{N}}\leq C\Lambda^{-\kappa}.\label{eq:dl_normal_tail}
\end{equation}
Indeed, before compression the squared tail is bounded by an integral
of $C\langle x\rangle^{-2R}$ in $d$ variables times a polynomially
weighted transverse Gaussian. Compression by $P_{N}$ is bounded in
the two weights. The estimates are uniform by transversality and compactness
of the reference slice. The chart continuity of Section~\ref{sec:dl_band}
and preservation of the base symplectic density by $\Phi_{\sigma}$
imply that $J_{\sigma}(a)$ and $K_{\sigma}(\ell)$ are of radial
orders $m,m'$. Replacing their profiles by $a_{\Lambda},\ell_{\Lambda}$
costs $O(\Lambda^{-\kappa})$ in the respective shifted norms. The
same holds for the quantizations of products of these profiles.

\subsection{Uniform estimates for the mixed kernels}

The next three lemmas will be used both for the mixed composition
and for the pull-back and the spherical average, with or without the
transverse Hessian of Section~\ref{sec:dl_dynamical_laplacian}.
Their purpose is to compare kernels at a fixed time on a growing ball
in packet units. No approximation at logarithmic time is needed.

\begin{cBoxB}{}

\begin{lem}[Graph volumes]
\label{lem:dl_graph_volume} For fixed $t\in\mathbb{R}$ put $\iota_{t}=\Psi_{t}\circ\Phi_{\sigma}$
on the homogeneous region of $T^{*}\mathcal{N}$. There are constants
$C,M$ such that, for $L\ge1$, 
\begin{align}
\sup_{\eta}\nu\{y:d_{g}(y,\iota_{t}(\eta))\le L\} & \le C(1+L)^{M},\nonumber \\
\sup_{y}\nu_{\mathcal{N}}\{\eta:d_{g}(y,\iota_{t}(\eta))\le L\} & \le C(1+L)^{M}.\label{eq:dl_graph_volume}
\end{align}
The same bound holds for diagonal graphs in either cotangent bundle.
For $x,y$ in the homogeneous part of $\Sigma_{\sigma}$, the intrinsic
base distance between their preimages is bounded by $C(1+d_{g}(x,y))$.
\end{lem}

\end{cBoxB}
 The proof is given in Appendix~\ref{app:dl_mixed_estimates}.

\begin{cBoxB}{}

\begin{lem}[Truncated graph kernels]
\label{lem:dl_truncated_graph} Let the normal profiles be truncated
at radius $\Lambda\ge1$ as above. In the magnetic representation,
conjugate each kernel by its input and output weights, including its
indicated homogeneous radial order. For the truncated column, row
and normal Taylor operator, each resulting operator $K$ satisfies
\begin{equation}
|\langle\delta_{y}|K\delta_{x}\rangle|\le C_{N}\Lambda^{p}(1+D(y,x)/\Lambda)^{-N},\quad N\ge0,\label{eq:dl_scaled_graph}
\end{equation}
with $p$ independent of $N$. Here $D$ is the graph distance for
a column or row, and for the normal operator it includes both endpoint
normal distances in addition to the ambient diagonal distance. Fixed-time
propagation replaces the graph by the transported graph. For products
of finitely many of these kernels and scalar magnetic kernels, any
exterior or intermediate graph distance greater than $L\ge\Lambda$
costs at most 
\begin{equation}
C_{N}\Lambda^{p'}(1+L/\Lambda)^{-N}\label{eq:dl_graph_tail}
\end{equation}
in operator norm, with $p'$ independent of $N$. The same tail estimate
holds for a truncated normal projector composed with a tilted map
satisfying the weighted Schur bound of Proposition~\ref{prop:dl_observation_orders},
with any fixed additional angular power absorbed by the escape weight.
\end{lem}

\end{cBoxB}
 The proof is given in Appendix~\ref{app:dl_mixed_estimates}.

\begin{cBoxB}{}

\begin{lem}[Comparison on growing balls]
\label{lem:dl_growing_balls} Consider the products of Lemma~\ref{lem:dl_truncated_graph},
on an input shell $Q\asymp r\gg1$. Suppose that every pull-back or
spherical average factor in such a product has, on retained normalized
balls of radius $CL$, its flat kernel approximation with normalized
error $O(r^{-1/2}(1+L)^{p})+O_{N}(L^{-N})$ in the common gauge. For
the other factors take the projector, normal profiles, and fixed-time
propagator of Sections~\ref{sec:dl_linear_observation}--\ref{sec:dl_mixed_observation}.
For $1\le\Lambda\le L$ with $CL$ inside the growing chart cutoffs,
replace the kernels in a product by their flat kernels in the same
centered gauges. The resulting error on the shell, in the two Schur
bounds and after removal of the radial orders, is at most 
\begin{equation}
Cr^{-\beta/2}(1+L)^{p}+C_{N}\Lambda^{p}(1+L/\Lambda)^{-N}.\label{eq:dl_frozen_error}
\end{equation}
The exponent $p$ is finite and independent of $N$. Compare two such
products. Suppose that removing normal truncations from the actual
operators costs $O(\Lambda^{-\kappa})$ in shifted norm. If their
flat kernels agree up to $O(\Lambda^{-\kappa})$ in the same operator
norm on the shell for $L=\Lambda^{2}$, the difference gains a positive
radial order. It suffices to check this last condition on the difference
of the contractions, keeping a common outer cutoff.
\end{lem}

\end{cBoxB}
 The proof is given in Appendix~\ref{app:dl_mixed_estimates}.

\begin{cBoxB}{}

\begin{prop}[Mixed composition]
\label{prop:dl_mixed_composition} For homogeneous Hölder profiles
as above, and a homogeneous $\beta$-Hölder scalar symbol $f_{0}$
of order $m''$, there is $\alpha>0$ such that 
\begin{align}
K_{\sigma}(\ell)J_{\sigma}(a) & =\operatorname{Op}_{T^{*}\mathcal{N}}(\Phi^{\circ}_{\sigma}(\ell a))+\mathcal{O}_{{\rm rad}}(m+m'-\alpha),\label{eq:dl_mixed_rowcolumn}\\
J_{\sigma}(a)K_{\sigma}(\ell) & =\operatorname{Op}_{\Sigma_{\sigma}}(a\ell)+\mathcal{O}_{{\rm rad}}(m+m'-\alpha),\label{eq:dl_mixed_columnrow}\\
J_{\sigma}(a)\operatorname{Op}_{T^{*}\mathcal{N}}(f_{0}) & =J_{\sigma}(a\Phi^{-\circ}_{\sigma}f_{0})+\mathcal{O}_{{\rm rad}}(m+m''-\alpha),\label{eq:dl_mixed_scalar}\\
\Pi^{\sigma}_{0}J_{\sigma}(a) & =J_{\sigma}(a)+\mathcal{O}_{{\rm rad}}(m-\alpha).\label{eq:dl_mixed_projection}
\end{align}
The analogous row identity holds on the right. Scalar magnetic symbols
of orders $m,m'$ also compose modulo order $m+m'-\alpha$.
\end{prop}

\end{cBoxB}
 
\begin{proof}
The frozen tangent factor is the common Landau projector. Hence its
composition is the identity on that range, and the remaining product
is the normal product. Lemmas~\ref{lem:dl_graph_volume}--\ref{lem:dl_growing_balls}
apply directly (there is no pull-back or spherical average factor).
For the four identities the truncated products are respectively $\ell_{\Lambda}a_{\Lambda}$,
$a_{\Lambda}\ell_{\Lambda}$, $a_{\Lambda}f_{0}$ and $T_{0,\Lambda}a_{\Lambda}$.
The tail estimate \eqref{eq:dl_normal_tail} permits removal of the
truncations in shifted norms. Since $T_{0}a=a$, the untruncated frozen
difference vanishes in each case. Lemma~\ref{lem:dl_growing_balls},
with the scales chosen in its proof, proves the assertions. For scalar
products use the commutator kernel $\langle\delta_{\eta}|P_{T^{*}\mathcal{N}}\delta_{\eta'}\rangle(f_{0}(\eta')-f_{0}(\eta))$.
On comparable radii the Hölder difference gives $r^{-\beta/2}$ relative
to the order, times a fixed power of the normalized distance. Arbitrary
projector moments absorb this power and the other radii. The transposed
row identity follows in the same way. 
\end{proof}

\subsection{Symbols of $B_{\sigma}$ and of $(\pi^{\circ})^{\dagger}P_{\sigma}$}

We now identify the two profiles to be used in the composition law.
In the normalized magnetic representation at $\rho=\Phi_{\sigma}(\eta)$,
write $\psi_{\rho}$ for the vertical state of the exact flat pull-back,
with its homogeneous radial factor removed. Its phase is fixed by
the mixed magnetic kernel at zero tangent displacement. Thus, relative
to the real representatives of Section~\ref{sec:dl_linear_observation},
its modulus has the additional factor $c^{1/2}_{d}$. We use 
\begin{equation}
a_{\sigma}=r^{-d/4}T_{0}\psi_{\rho},\qquad\ell_{\sigma}=r^{-d/4}\langle\psi_{\rho}|T_{0}.\label{eq:dl_mixed_symbols}
\end{equation}
This symmetric density convention is unitarily equivalent to \eqref{eq:dl_normal_observations}
and leaves their product unchanged. The row is a multiple of $\lambda$
on the entire weighted normal space. Only its scalar factor requires
the transverse pairing \eqref{eq:dl_normal_magnetic_pairings}.

\begin{cBoxB}{}

\begin{lem}[Projection after a fixed time]
\label{lem:dl_column_rule} Let $Z:C^{\infty}(\mathcal{N})\to C^{\infty}(M)$
be a continuous linear operator with the following properties for
a fixed sufficiently large $\tau$.
\begin{itemize}
\item Its transported kernel satisfies \eqref{eq:dl_mixed_overlap} for
$f_{\tau}$ with $r^{m}$ in place of $r^{-d/4}$ and an extra factor
$\langle\sqrt{r}\sin\vartheta\rangle^{\ell}$ with $\ell\ge0$, $R/2>d+\ell$.
It has the same rapid decay off the comparable region.
\item Its normalized local model at each pole is $I\otimes|w_{\rho}\rangle$,
with $w_{\rho}$ a polynomial times the vertical state in magnetic
coordinates, with bounded Hölder coefficients of fixed degree. After
transport this model acquires the common tangent propagator and normal
transport, with the local error of Lemma~\ref{lem:dl_growing_balls}.
\end{itemize}
Then, for some $\alpha>0$, 
\begin{equation}
P_{\sigma}Z=J_{\sigma}(r^{m}T_{0}w_{\rho})+\mathcal{O}_{{\rm rad}}(m-\alpha).\label{eq:dl_column_rule}
\end{equation}
\end{lem}

\end{cBoxB}

\begin{proof}
Keep the two transported columns together until after evaluation on
the Taylor line. The projected profile is Hölder by the transverse
Gaussian pairing of Section~\ref{sec:dl_linear_observation} with
a polynomial insertion. Write $j_{\rho}=r^{m}T_{0}w_{\rho}$ for this
column, $P=P_{\sigma}$ and $\Pi=\Pi^{\sigma}_{0}$. It suffices to
gain on 
\begin{equation}
\Pi e^{\tau X}(Z-J_{\sigma}(j)).\label{eq:dl_tilt_defect}
\end{equation}
Indeed $e^{\tau X}Z$ has order $m$ by the assumed Schur bound, as
does $e^{\tau X}J_{\sigma}(j)$ by bounded propagation. On smooth
data the exact identity is 
\begin{align*}
PZ-J_{\sigma}(j) & \eq{\text{Prop. }\ref{prop:dl_band_input}}e^{-\tau X}P^{2}e^{\tau X}(Z-J_{\sigma}(j))\\
 & \quad+(P-I)J_{\sigma}(j).
\end{align*}
The last term gains relative to $m$ by \eqref{eq:dl_mixed_projection}
and \eqref{eq:dl_projector_gain}. In the first term one may now replace
the inner $P$ by $\Pi$ by \eqref{eq:dl_projector_gain} before applying
$e^{-\tau X}P$, keeping the outer $P$.

Replace $\Pi$ by its normal truncation $\Pi_{\Lambda}$ with profile
$T_{0,\Lambda}$ and $j$ by its truncated profile $j_{\Lambda}$.
This costs $O(\Lambda^{-\kappa})$ in the shifted norm by \eqref{eq:dl_normal_tail}
and boundedness of the tilted raw map. The raw mismatch estimate and
the signed graph relation \eqref{eq:dl_graph_relation} give the tails
\eqref{eq:dl_graph_tail} by Lemma~\ref{lem:dl_truncated_graph}.
The inverse base Gram may be replaced by $P_{T^{*}\mathcal{N}}$ at
the cost of one radial order, since it is used with the bounded tilted
map. The assumed local comparison supplies the remaining hypothesis
of Lemma~\ref{lem:dl_growing_balls}. Apply that lemma to the two
truncated terms of \eqref{eq:dl_tilt_defect}. The untruncated normal
terms cancel since 
\[
T_{0,\rho_{\tau}}\mathcal{U}_{N,\tau,\rho}(I-T_{0,\rho})w_{\rho}\eq{\text{equivariance}}0.
\]
Here $\rho_{\tau}=\Psi_{\tau}\rho$, and the identity follows from
invariance of $T_{0}$ under the normal transport $\mathcal{U}_{N}$.
This holds on the linear-model distributions. In the stable real polarization
the normal transport is a scalar times a linear pull-back, and evaluation
at the origin commutes with it. It does not require the raw vertical
state to belong to the weighted normal Hilbert space. For the truncated
terms the outer state $u_{\Lambda}$ at $\rho_{\tau}$ is common.
In each scalar contraction, let $v_{0},\ldots,v_{m}$ be its normal
integration variables in packet units, using the fixed-time linear
normal maps to transport them to the same fiber. The absolute Gaussian
majorant is a polynomial times $e^{-cQ(v_{0},\ldots,v_{m})}$, where
$Q$ is the sum of squared mismatches of successive variables and
the squared distances of the endpoint variables to their respective
Lagrangians. At the two endpoints these are the transported vertical
and evaluation Lagrangians, or the constant and evaluation Lagrangians.
They are transverse. In particular $Q=0$ forces all successive variables
to agree in the transported coordinates, and then their common value
is zero. By compactness of the reference slice and transversality,
$Q\ineqs{\text{compactness}}c_{0}\sum_{j}|v_{j}|^{2}$ uniformly.
The linear metaplectic and Gaussian compression kernels have exactly
these mismatch majorants. Consequently removing any scalar cutoff
at radius $\Lambda$ costs, for every $N$, 
\begin{align*}
\int_{\max_{j}|v_{j}|>\Lambda}(1+{\textstyle \sum_{j}}|v_{j}|)^{p}e^{-cQ(v)}\,dv & \ineq{\text{positive quadratic form}}Ce^{-c'\Lambda^{2}}\\
 & \ineq{\text{Gaussian tail}}C_{N}\Lambda^{-N}.
\end{align*}
The same bound applies if a fixed polynomial is inserted in the vertical
state. The outer common cutoff state need not have rapid tail, but
its norm is bounded by \eqref{eq:dl_normal_tail}. On the retained
balls the remaining pointwise factors and integration volumes cost
at most $(1+L)^{p}$. With $L=\Lambda^{2}$ their product with $e^{-c'\Lambda^{2}}$
is $O(\Lambda^{-\kappa})$ even in the Schur bounds. Lemma~\ref{lem:dl_growing_balls}
now gives a positive radial gain for \eqref{eq:dl_tilt_defect}. The
exact identity above, which uses the inverse group on the band, proves
the assertion. 
\end{proof}

\begin{cBoxB}{}

\begin{prop}[Symbols of the pull-back and of the spherical average on the band]
\label{prop:dl_mixed} On the radial scales of Proposition~\ref{prop:dl_observation_orders},
for some $\alpha>0$, 
\begin{equation}
B_{\sigma}=J_{\sigma}(a_{\sigma})+\mathcal{O}_{{\rm rad}}(-d/4-\alpha),\qquad(\pi^{\circ})^{\dagger}P_{\sigma}=K_{\sigma}(\ell_{\sigma})+\mathcal{O}_{{\rm rad}}(-d/4-\alpha).\label{eq:dl_mixed_comparison}
\end{equation}
\end{prop}

\end{cBoxB}

\begin{proof}
To apply Lemma~\ref{lem:dl_column_rule} we need to identify the
normal state, including its phase. We determine it by two linear changes
of coordinates which fix the vertical constant. Duality will then
give the row.

\emph{Raw freezing.} Use local submersion coordinates $(q,z)$ on
$M$ with $\pi(q,z)=q$, orthonormal at the matched pair, using a
local orthonormal frame parallel to first order at the base point
to parametrize the unit sphere. Remove the matching central phases
and scale both physical coordinates by $r^{-1/2}$. The pull-back
is independent of $z$ in these coordinates. For the two packet kernels
on a ball of radius $CL$, the normalized Gaussian envelopes have
errors $O(r^{-1/2}(1+L)^{C})$, by the centered packet estimates of
Section~\ref{sec:dl_band} and recentering in the common affine charts.
Changing centers uses smooth metric variation $O(r^{-1/2}L)$ and
coordinate variation $O(r^{-1/2}L^{2})$. The magnetic flux error
is as in the proof of Lemma~\ref{lem:dl_growing_balls}. Integration
outside an enlarged physical ball costs $O_{N}(L^{-N})$ by the uniform
intrinsic packet seminorms, including derivatives when needed. Multiplication
of the two normalization factors and integration in $2d+1$ variables
give $r^{-d/4}$.

In the scaled affine cotangent coordinates $(Q,Z;P,\Xi)$, omit the
unchanged longitudinal pair. Take the coordinates of the base and
of the sphere orthonormal in their physical metrics, not in $g_{M}|_{\ker\mathcal{A}}=g_{\ker\mathcal{A}}/2$.
The tangent section is $Z=\sigma P_{\perp}$, $\Xi=0$. The metric
at the matched pair, from the two graphs in Section~\ref{sec:dl_band},
is 
\begin{align*}
\tfrac{1}{2}(|Q|^{2}+|Z|^{2})+2|P-\sigma Z/2|^{2}+2|\Xi-\sigma Q/2|^{2} & \eq{\text{expansion}}|Q-\sigma\Xi|^{2}+|P|^{2}\\
 & \quad+|Z-\sigma P|^{2}+|\Xi|^{2}.
\end{align*}
Thus the symplectic change 
\[
(Q,Z;P,\Xi)\longmapsto(Q-\sigma\Xi,Z-\sigma P;P,\Xi)
\]
splits the compatible metric and the symplectic form into the base
and normal factors. Its metaplectic action in Fourier variables is
the multiplier $e^{i\sigma P\cdot\Xi}$. It fixes the pull-back distribution
whose normal momentum is $\Xi=0$. In the resulting normal coordinates
$(v_{0},\zeta)=(Z-\sigma P,\Xi)$ the contact coordinates are $(h,a)=(\sigma\zeta,v_{0})$.
To use precisely the complementary Lagrangian $E_{u}$ of Section~\ref{sec:dl_linear_observation},
write its graph in the Jacobi coordinates as in \eqref{eq:dl_riccati_graphs}
and make the second change 
\[
(v_{0},\zeta)\longmapsto(v_{0}-\sigma U_{u}\zeta,\zeta).
\]
Its multiplier is $e^{i\sigma\langle U_{u}\zeta,\zeta\rangle/2}$,
so it also fixes the constant. The Gaussian window transformed by
this unitary may acquire a phase since its value at zero is proportional
to $\det(I-i\sigma U_{u})^{-1/2}$ with the branch continued from
$U_{u}=0$. Use the transported window, not a separately rephased
one. This phase is Hölder on the compact slice, since the eigenvalues
of $U_{u}$ are real and the determinant is nonzero (use the sum of
the continuous logarithms of $1-i\sigma u_{j}$). The conjugate phase
occurs in the adjoint map. In the first shear the inverse image of
the product Gaussian has transverse envelope proportional to $e^{-(|Q|^{2}+|Z|^{2})/4+i\sigma Q\cdot Z/2}$,
by Gaussian Fourier integration. These two changes and metaplectic
covariance therefore identify the frozen operator with the common
tangent identity times $|\psi_{\rho}\rangle$, including the phase
prescribed by the actual magnetic windows. The normalized physical
half-densities supply the factor $c^{1/2}_{d}$ and dilation supplies
$r^{-d/4}$, with no residual tangent determinant. Lemma~\ref{lem:dl_packet_derivatives}
and the common chart Taylor estimates give the normalized raw freezing
error $O(r^{-1/2}(1+L)^{p})+O_{N}(L^{-N})$ stated above. After a
fixed time $\tau$, compose with the physical propagator. If $y$
is in the retained ball about $\iota_{\tau}(\eta)$ and $x$ is an
intermediate point, put $d_{t}=d_{g}(y,\Psi_{\tau}x)$. Then $d_{g}(x,\Phi_{\sigma}(\eta))\le C_{\tau}(L+d_{t})$.
At comparable radii, the mismatch estimate and the normalized chart
show that the angular factor of the raw kernel is bounded by $C(1+L+d_{t}+L_{{\rm mix}})$
in packet units. Thus, for the raw column (and also for one with two
transverse derivatives), the contribution of $d_{t}>cL$ to the normalized
local integral is bounded, for every $N$, by 
\begin{align*}
C_{k}\int_{d_{t}>cL}(1+d_{t})^{-k}(1+L+d_{t})^{2}\,d\nu(x) & \ineq{\ref{eq:dl_graph_volume}}C_{N}L^{-N},
\end{align*}
by choosing $k>N+M+2$ and using arbitrary mismatch decay to absorb
its extra powers. At noncomparable radii use the arbitrary radial
decay of the raw kernel and the graph bound. On the retained intermediate
ball use the exact tangent-normal metaplectic factorization, with
the same scalar phase in both terms. The same telescoping product
estimate used in the proof of Lemma~\ref{lem:dl_growing_balls},
here only on the retained local ball, gives the normalized local error
$O(r^{-1/2}(1+L)^{p})+O_{N}(L^{-N})$ for these smooth propagator
and raw factors, with constants depending on the fixed time $\tau$.

The hypotheses of Lemma~\ref{lem:dl_column_rule} now hold by \eqref{eq:dl_mixed_overlap}
with $m=-d/4$, angular power zero and $w_{\rho}=\psi_{\rho}$. This
proves the column formula.

\emph{Spherical average.} Apply the result for the pull-back to $-X$
on the opposite weighted scale and take the physical adjoint. The
general duality of signed projections in Section~\ref{sec:dl_band}
identifies the reversed projection with $P^{\dagger}_{\sigma}$ on
that scale. Its frozen normal projection is $T^{\dagger}_{0}$. Therefore
the adjoint column has normal row $\ell_{\sigma}$ of \eqref{eq:dl_mixed_symbols}.
To compare it with $K_{\sigma}$, let $J_{{\rm mag}}$ be the magnetic
matrix of the reversed column. The physical adjoint has magnetic matrix
\[
(\mathcal{T}_{\mathcal{N}}\mathcal{T}^{\dagger}_{\mathcal{N}})J^{\dagger}_{{\rm mag}}(\mathcal{T}_{M}\mathcal{T}^{\dagger}_{M})^{-1}P_{T^{*}M}.
\]
The Gram and inverse Gram defects each gain one radial order, so the
leading matrix is the ordinary magnetic adjoint. In \eqref{eq:dl_column_kernel}
its only difference from the row formula is $\operatorname{Jac}_{N}$,
which on the full support of $\chi_{N}$ differs from one by $O(r^{-(1-\mu)/2})$.
The chart continuity estimate gives the corresponding positive gain.
This proves the row assertion. 
\end{proof}

\subsection{The operator $C$ and its symbol $c$}

The operator $C_{\sigma}=(\pi^{\circ})^{\dagger}P_{\sigma}\pi^{\circ}$
on $\mathcal{N}$ has order $-d/2$ and is elliptic at high frequency.
Its symbol is the product of the two coefficients of the linear model.
For $\sigma=+1$ this gives the formula for $C$ stated in the introduction
(Corollary~\ref{cor:dl_C_wick}).

\begin{cBoxB}{}

\begin{prop}[Symbol and ellipticity of $C_{\sigma}$]
\label{prop:dl_observed_elliptic} For some $\alpha>0$, the operator
$C_{\sigma}=(\pi^{\circ})^{\dagger}P_{\sigma}\pi^{\circ}$ satisfies
\[
C_{\sigma}=\operatorname{Op}_{T^{*}\mathcal{N}}(c_{\sigma})+\mathcal{O}_{{\rm rad}}(-d/2-\alpha),
\]
with the symbol, for $r=|\eta|_{g^{-1}_{\mathcal{N}}}$ at high frequency,
\begin{equation}
c_{\sigma}(\eta)=c_{d}r^{-d/2}\overline{F_{\sigma}(p_{\sigma}(\eta))},\qquad p_{\sigma}(\eta)=\sigma\eta/r.\label{eq:dl_observed_symbol}
\end{equation}
The operator $C_{\sigma}$ is Fredholm from $H^{s}$ to $H^{s+d/2}$.
\end{prop}

\end{cBoxB}

\begin{proof}
The mixed product reduces the calculation to \eqref{eq:dl_normal_product}.
Thus 
\[
C_{\sigma}\eq{\ref{eq:dl_mixed_rowcolumn}}\operatorname{Op}_{T^{*}\mathcal{N}}(c_{\sigma})+\mathcal{O}_{{\rm rad}}(-d/2-\alpha).
\]
By \eqref{eq:dl_geometric_amplitude} and the first identity in \eqref{eq:dl_curve_metric_identities},
for $\sigma=+1$ it is the symbol $c$ of \eqref{eq:dl_C_graph_symbol}.
The symbol is uniformly nonzero after removal of its radial factor
by \eqref{eq:dl_normal_product}. Quantize $c^{-1}_{\sigma}$ at high
frequency and apply the scalar product law on both sides. The errors
have strictly negative radial order and are compact by Rellich. 
\end{proof}

\begin{cBoxB}{}

\begin{cor}[Wick quantization of $C$]
\label{cor:dl_C_wick}Let $T=\mathcal{T}_{\mathcal{N}}$ and let
$\operatorname{Op}(c)=T^{\dagger}cT$ be the Wick quantization of
the symbol $c=c_{+}$ of \eqref{eq:dl_C_graph_symbol}. At the admissible
cutoffs of Theorem \ref{thm:dl_mean}, the operator $C=C_{+}$ satisfies
\begin{equation}
C=\operatorname{Op}(c)+R',\qquad R':H^{s}(\mathcal{N})\longrightarrow H^{s+d/2+\alpha}(\mathcal{N})\quad\text{bounded},\label{eq:dl_C_wick}
\end{equation}
 for some $\alpha>0$ and every $s\in\mathbb{R}$. This proves Theorem~\ref{thm:dl_C}.
\end{cor}

\end{cBoxB}

\begin{proof}
Proposition \ref{prop:dl_observed_elliptic} gives the magnetic quantization
of $c$ on bounded radial intervals. The Gram defect of the transform
replaces it by the Wick quantization, and an interpolation at a fixed
operator makes the gain independent of $s$, as for the generator.

Write $P=P_{T^{*}\mathcal{N}}$. We may cut off $c$ near the zero
section in the following calculation. Indeed, $|\eta|^{-d/2}$ is
locally integrable in fibre dimension $d+1$, and the packets over
a compact set have uniformly bounded Sobolev norms of every order.
Thus the discarded part of the Wick integral has a smooth kernel.
For the cut-off symbol, on the positive branch, 
\begin{equation}
T^{-1}PcT-T^{\dagger}cT\eq{\text{range identity}}T^{-1}(P-TT^{\dagger})PcT.\label{eq:dl_range_identity}
\end{equation}
 Here $T^{-1}$ acts on the magnetic range. By the magnetic Sobolev
norm equivalence (Lemma \ref{lem:dl_magnetic_sobolev}), $PcT$ gains
$d/2$ radial orders, and the Gram defect $TT^{\dagger}-P$ gains
one more order by the Gram estimate of Section \ref{sec:dl_band}.
Hence Proposition \ref{prop:dl_observed_elliptic} gives, for some
$\alpha_{0}>0$, 
\[
R'=C-\operatorname{Op}(c):H^{0}(\mathcal{N})\longrightarrow H^{d/2+\alpha_{0}}(\mathcal{N}).
\]
 For each $s\in\mathbb{R}$, the bounds of Proposition \ref{prop:dl_observation_orders}
and the Wick formula give $R':H^{2s}\to H^{2s+d/2}$. The base transform
$T$ and the cutoff $b$ are fixed. For each estimate we choose the
auxiliary weights on an enlarged bounded interval, as after Proposition
\ref{prop:dl_band_input}. If an intermediate argument removes more
poles, the corresponding Riesz projections, which are regular on the
enlarged interval, are restored before comparing the operators. The
signed projections agree on smooth inputs at the fixed cuts, so these
estimates concern the same operator $C$. Interpolation at parameter
$1/2$ gives $R':H^{s}\to H^{s+d/2+\alpha_{0}/2}$ for every $s$.
This proves \eqref{eq:dl_C_wick} with $\alpha=\alpha_{0}/2$. The
constants may depend on $s$.
\end{proof}

For the Fredholm property of $B_{\sigma}$ we also need the product
in the other order. Both symbols follow from the identities 
\begin{equation}
\ell_{\sigma}a_{\sigma}=c_{\sigma},\qquad a_{\sigma}c^{-1}_{\sigma}\ell_{\sigma}=T_{0}.\label{eq:dl_two_products}
\end{equation}
Here and below identify the cone and the punctured cotangent bundle
by $\Phi_{\sigma}$. Indeed $a_{\sigma}$ spans the Taylor line and
$\ell_{\sigma}=\ell_{\sigma}T_{0}$. This explains why the same scalar
inverse works on both sides.
\begin{rem}[Comparison with functions of the Laplacian]
By \eqref{eq:dl_geometric_amplitude}, the leading symbol of $C=C_{+}$
is, for $p=\eta/r$, $r=|\eta|_{g^{-1}_{\mathcal{N}}}>0$, 
\begin{equation}
c_{+}(\eta)=\frac{(2\pi)^{d/2}e^{-i\pi d/4}}{\operatorname{Vol}(S^{d})}r^{-d/2}(\det\mathcal{Q}_{p})^{-1/2}.\label{eq:dl_C_amplitude_comparison}
\end{equation}
For constant curvature $-\kappa^{2}$, $\mathcal{Q}_{p}=(2\kappa)^{-1}g_{V_{p}}$,
so this is the leading symbol of 
\[
c_{d}(4\pi\kappa)^{d/2}e^{-i\pi d/4}\Delta^{-d/4}_{\mathcal{N}}
\]
on the high-frequency subspace.

For a surface of constant curvature $-1$, the exact spherical function
expansion \cite{faure_2026_geodesic_wave} gives, on the positive
oscillatory frequencies above the cutoff, 
\[
C=\frac{\Gamma(i\nu)}{\sqrt{\pi}\,\Gamma(\frac{1}{2}+i\nu)}\quad\text{on }\ker\big(\Delta_{\mathcal{N}}-\tfrac{1}{4}-\nu^{2}\big),\qquad\nu>b.
\]
Indeed, the Harish-Chandra coefficient of the outgoing spherical function
is $\Gamma(i\nu)/(\sqrt{\pi}\,\Gamma(\frac{1}{2}+i\nu))$ for spectral
parameter $\nu>0$. By Stirling's formula this scalar coefficient
is 
\[
\frac{\Gamma(i\nu)}{\sqrt{\pi}\,\Gamma(\frac{1}{2}+i\nu)}\eq{\text{Stirling}}\frac{e^{-i\pi/4}}{\sqrt{\pi\nu}}\big(1+O(\nu^{-1})\big).
\]
Thus its leading term agrees with \eqref{eq:dl_C_amplitude_comparison},
including the phase and normalization.

In variable curvature the factor $(\det\mathcal{Q}_{p})^{-1/2}$ need
not be constant. Consequently the leading symbol is in general not
that of a function of the Laplacian with a homogeneous leading term.
On a surface, write $u_{u}(p),u_{s}(p)$ for the scalar Riccati endomorphisms
of \eqref{eq:dl_riccati_graphs}. By \eqref{eq:dl_riccati_gap}, 
\[
c_{+}(\eta)=\frac{e^{-i\pi/4}}{\sqrt{2\pi r}}\sqrt{u_{u}(p)-u_{s}(p)}.
\]
In this dimension the leading coefficient is constant on $M$ only
in constant curvature. Indeed, if the positive difference $D:=u_{u}-u_{s}$
is constant, the Riccati equations $Xu_{j}+u^{2}_{j}+K_{\mathcal{N}}\circ\pi=0$,
$j=s,u$, give 
\[
0\eq{\text{Riccati}}XD\eq{\text{Riccati}}-(u_{u}+u_{s})D.
\]
Here $K_{\mathcal{N}}$ denotes the Gaussian curvature. Hence $u_{s}=-u_{u}$
and $u_{u}=D/2$ is constant. The same equations imply $K_{\mathcal{N}}=-D^{2}/4$.
Thus, in variable curvature on a surface, the leading coefficient
of $C$ cannot be reduced to a function of the Laplace frequency alone. 
\end{rem}

\section{The transverse Laplacian $\Delta_{\perp}$}\label{sec:dl_dynamical_laplacian}

In this section we study the transverse Laplacian $\Delta_{\perp}$,
which satisfies $X^{2}\pi^{\circ}+\pi^{\circ}\Delta_{\mathcal{N}}=\Delta_{\perp}\pi^{\circ}$
\eqref{eq:dl_transverse_identity}. It will be used in Section~\ref{sec:dl_effective_generator}
to compute the square $A^{2}$ of the wave generator, hence the term
$-\frac{1}{2}\operatorname{Op}(k)$ in \eqref{eq:dl_generator}. Indeed
the wave generator $A=B^{-1}_{+}XB_{+}$ has order one, but its symbol
is not directly visible in this formula. Its square is more accessible:
on functions pulled back from $\mathcal{N}$, the operator $X^{2}$
is the Hessian along the geodesic. For data pulled back from $\mathcal{N}$,
the leading term of $P_{\sigma}\Delta_{\perp}\pi^{\circ}$ is $B_{\sigma}\operatorname{Op}_{T^{*}\mathcal{N}}(\beta_{\sigma})$,
where $\beta_{\sigma}(\eta)=-i\sigma rk(\sigma\eta/r)$ and $r=|\eta|_{g^{-1}_{\mathcal{N}}}$
(Proposition~\ref{prop:dl_transverse_comparison}).

Recall that $B_{\sigma}=P_{\sigma}\pi^{\circ}:H^{s}(\mathcal{N})\to\mathcal{H}^{s+d/4}_{\sigma}(\Sigma)$
is bounded (Proposition~\ref{prop:dl_observation_orders}) and that
$k$ is the expansion rate of the projected unstable Jacobian (Definition~\ref{def:dl_unstable_jacobian}).
In the Jacobi coordinates $(h,a)$ of \eqref{eq:dl_jacobi_coordinates},
$\ker\mathcal{A}_{p}=H_{p}\oplus V_{p}$, the unstable space $E_{u}(p)$
is the graph of the Riccati endomorphism $U_{u}(p)$ \eqref{eq:dl_riccati_graphs},
and $k=\operatorname{tr}U_{u}$ \eqref{eq:dl_riccati_expansion}.
We write $\Delta_{\mathcal{N}}=d^{\dagger}d=-\operatorname{tr}_{g_{\mathcal{N}}}\nabla^{2}$.

\subsection{The identity $X^{2}\pi^{\circ}+\pi^{\circ}\Delta_{\mathcal{N}}=\Delta_{\perp}\pi^{\circ}$}

The Laplacian $\Delta_{\mathcal{N}}$ and the square of the geodesic
vector field $X$ are related by the exact identity $X^{2}\pi^{\circ}+\pi^{\circ}\Delta_{\mathcal{N}}=\Delta_{\perp}\pi^{\circ}$,
where $\Delta_{\perp}$ is the transverse Laplacian defined below
(Proposition \ref{prop:dl_transverse}).

\begin{cBoxA}{}

\begin{defn}[Transverse Laplacian]
Take $\Delta_{\mathcal{N}}=-\operatorname{tr}_{g_{\mathcal{N}}}\nabla^{2}$.
For $p\in M$, $v=\check{g}^{-1}_{\mathcal{N}}p$ and $q=\pi(p)$,
let 
\[
(\mathcal{D}u)(p):=(\Delta_{\mathcal{N}}u)(q)+(\nabla^{2}u)_{q}(v,v),\qquad u\in C^{\infty}(\mathcal{N}).
\]
For a function $f$ on $M$, let $\nabla^{{\rm hor}}f(p)$ be the
covector on $T_{q}\mathcal{N}$ obtained by differentiating $f$ along
the Levi-Civita parallel transport of $p$ over curves through $q$.
With the density $d\mu_{M}$ and the metric $g_{\mathcal{N}}$, set
\[
\Delta_{\perp}:=(\nabla^{{\rm hor}})^{\dagger}\nabla^{{\rm hor}}+X^{2}.
\]
\end{defn}

\end{cBoxA}
 
\begin{cBoxB}{}

\begin{prop}[Exact longitudinal-transverse identity]
\label{prop:dl_transverse} On smooth functions, 
\begin{equation}
X^{2}\pi^{\circ}+\pi^{\circ}\Delta_{\mathcal{N}}=\mathcal{D}=\Delta_{\perp}\pi^{\circ}.\label{eq:dl_transverse_identity}
\end{equation}
Consequently, 
\begin{equation}
X^{2}B_{\sigma}+B_{\sigma}\Delta_{\mathcal{N}}=P_{\sigma}\mathcal{D}.\label{eq:dl_squared_intertwining}
\end{equation}
The principal symbol $q_{\perp}$ of $\Delta_{\perp}$ vanishes to
second order on $\Sigma$.
\end{prop}

\end{cBoxB}
 
\begin{proof}
The geodesic equation identifies the longitudinal Hessian, while the
horizontal connection lifts the base Laplacian. Along the unit-speed
geodesic issued from $p$, 
\[
(X^{2}\pi^{\circ}u)(p)\eq{\text{geodesic equation}}\nabla^{2}u(q)(v,v).
\]
Subtract the full trace to get the first equality of \eqref{eq:dl_transverse_identity}.
In Jacobi coordinates the full horizontal distribution is $\mathbb{R}X\oplus H$
orthogonally. Write $d_{H}f=df|_{H}$. Parallel transport preserves
the fiber density, so the divergence of a horizontal lift of a base
field is the pull-back of its divergence. Hence the full horizontal
Laplacian lifts $\Delta_{\mathcal{N}}$. Its longitudinal part is
$X^{\dagger}X\eq{\text{invariant density}}-X^{2}$. This gives the
second identity and the auxiliary expression $\Delta_{\perp}=d^{\dagger}_{H}d_{H}$.
Apply the commuting projector to obtain \eqref{eq:dl_squared_intertwining}.
Locally $q_{\perp}(\rho)=\sum_{j}|\rho(h_{j})|^{2}$ for an orthonormal
frame of $H$. Each factor vanishes on $\Sigma$. 
\end{proof}

\subsection{Linear model of $\Delta_{\perp}$ and the expansion rate $k$}

Use the normal identification $S_{\rho}$ of \eqref{eq:dl_normal_identification}
with $\ker\mathcal{A}_{p}$. 
\begin{cBoxB}{}

\begin{prop}[Normal quadratic symbol]
\label{prop:dl_quadratic} At $\rho=\sigma r\mathcal{A}_{p}$, denote
the normalized normal Hessian of $q_{\perp}$ by 
\begin{equation}
q^{(2)}_{\sigma}(S_{\rho}Z):=\frac{1}{2r}d^{2}q_{\perp}(\rho)(Z,Z),\qquad Z\in N_{\rho}.\label{eq:dl_normal_quadratic}
\end{equation}
In the frozen linear model the leading operator of $r^{-1}\Delta_{\perp}$
is the tangent identity times $\operatorname{Op}^{{\rm W}}(q^{(2)}_{\sigma})$
at Weyl parameter one.
\end{prop}

\end{cBoxB}
 
\begin{proof}
Each horizontal momentum vanishes at the central covector. Its normal
differential therefore determines the quadratic symbol. In the splitting
$\rho=\omega\mathcal{A}+\nu$ used in Section~\ref{sec:dl_fibration},
for $Z\in N_{\rho}$ with $z=S_{\rho}Z$, 
\[
r^{-1/2}d(\rho(h_{j}))(Z)\eq{\ref{eq:dl_normal_identification}}-\sigma d\mathcal{A}_{p}(z,h_{j}).
\]
In the Jacobi coordinates $z=(h,a)$ the sum of squares is 
\[
q^{(2)}_{\sigma}(z)\eq{\ref{eq:dl_jacobi_coordinates}}|a|^{2}.
\]
For the operator, write the horizontal Laplacian on half-densities
as a sum of squares of the symmetric first-order momenta $-i(h_{j}+\tfrac{1}{2}\operatorname{div}h_{j})$
plus a smooth order-zero term. Removing the central phase and scaling
physical coordinates by $r^{-1/2}$ leaves, after division by $r$,
the squares of the linear Weyl momenta. The square of a linear Weyl
momentum is the Weyl quantization of its square, so no additional
scalar term appears at this order. The statement concerns the frozen
model. Uniform control of the remainder is addressed separately. 
\end{proof}

\begin{cBoxB}{}

\begin{prop}[Compression by the first Taylor projector]
\label{prop:dl_compression} For the vertical state of Definition~\ref{def:dl_vertical_state},
\begin{equation}
T_{0}\operatorname{Op}^{{\rm W}}(q^{(2)}_{\sigma})\psi_{\sigma}=-i\sigma k(p)\,T_{0}\psi_{\sigma}.\label{eq:dl_compression}
\end{equation}
\end{prop}

\end{cBoxB}
 
\begin{proof}
A linear form vanishing on the vertical Lagrangian kills the incoming
state on the right. One vanishing on the unstable Lagrangian kills
evaluation on the left. Commuting them past each other leaves a scalar,
identified with the projected unstable expansion rate by \eqref{eq:dl_riccati_expansion}.

Use hats for linear Weyl operators in the Jacobi coordinates $(h,a)$
of \eqref{eq:dl_jacobi_coordinates}, and write $E_{u}$ as the graph
of $U_{u}$ as in \eqref{eq:dl_riccati_graphs}. The two annihilation
relations and the commutator are 
\begin{equation}
\widehat{h}\,\psi_{\sigma}\eq V0,\qquad T_{0}(\widehat{a}-U_{u}\widehat{h})\eq{E_{u}}0,\qquad[\widehat{h}_{i},\widehat{a}_{j}]\eq{\ref{eq:dl_jacobi_coordinates},\ref{eq:dl_normal_identification}}-i\sigma\delta_{ij}.\label{eq:dl_annihilation}
\end{equation}
Indeed, in coordinates with position $a$ and momentum $\sigma h$
the vertical state is constant up to a scalar. These are Darboux coordinates
by \eqref{eq:dl_jacobi_coordinates} and \eqref{eq:dl_normal_identification},
which also fixes the sign. In the stable polarization $E_{u}$ is
the momentum axis. Each component of $a-U_{u}h$ is a linear function
of position alone and vanishes at the origin. Linear covariance transfers
both identities to the same representation. All evaluations act on
smooth quadratic phases times polynomials.

Since $q^{(2)}_{\sigma}(h,a)=|a|^{2}$ by the preceding calculation,
\begin{align*}
T_{0}\operatorname{Op}^{{\rm W}}(q^{(2)}_{\sigma})\psi_{\sigma} & \eq{\text{Weyl quantization}}\sum_{j}T_{0}\widehat{a}^{2}_{j}\psi_{\sigma}\\
 & \eq{\ref{eq:dl_annihilation}}\sum_{j,l}(U_{u})_{jl}T_{0}\widehat{h}_{l}\widehat{a}_{j}\psi_{\sigma}\\
 & \eq{\ref{eq:dl_annihilation}}\sum_{j,l}(U_{u})_{jl}T_{0}[\widehat{h}_{l},\widehat{a}_{j}]\psi_{\sigma}\\
 & \eq{\ref{eq:dl_annihilation}}-i\sigma\operatorname{tr}U_{u}(p)T_{0}\psi_{\sigma}\\
 & \eq{\ref{eq:dl_riccati_expansion}}-i\sigma k(p)T_{0}\psi_{\sigma}.
\end{align*}
\end{proof}

\subsection{The transverse Laplacian $\Delta_{\perp}$ on the first band}

The projection of the transverse operator $\mathcal{D}$ on the first
band is, at leading order, $B_{\sigma}\operatorname{Op}_{T^{*}\mathcal{N}}(\beta_{\sigma})$
with the symbol $\beta_{\sigma}(\eta)=-i\sigma rk(p_{\sigma}(\eta))$,
where $k$ is the function of \eqref{eq:dl_expansion_rate} (Proposition
\ref{prop:dl_transverse_comparison}).

\begin{cBoxA}{}

\begin{defn}[Transverse effective symbol]
At high frequency set 
\begin{equation}
\beta_{\sigma}(\eta)=-i\sigma rk(p_{\sigma}(\eta)),\qquad r=|\eta|.\label{eq:dl_transverse_symbol}
\end{equation}
Use a smooth radial cutoff near zero.
\end{defn}

\end{cBoxA}
 The factor $r$ restores the scale in \eqref{eq:dl_normal_quadratic}.
We must justify the compression before inverting the compressed operator.
\begin{cBoxB}{}

\begin{prop}[Transverse comparison]
\label{prop:dl_transverse_comparison} For some $\alpha>0$ on each
bounded interval of orders, 
\begin{equation}
P_{\sigma}\mathcal{D}-B_{\sigma}\operatorname{Op}_{T^{*}\mathcal{N}}(\beta_{\sigma}):H^{s+1-\alpha}\longrightarrow\mathcal{H}^{s+d/4}_{\sigma}(\Sigma)\label{eq:dl_transverse_comparison}
\end{equation}
is bounded.
\end{prop}

\end{cBoxB}

\begin{proof}
Apply Lemma~\ref{lem:dl_column_rule} directly to the transverse
Hessian. We check its two hypotheses at order $1-d/4$, keeping the
transverse projection inside the packet estimate.

\emph{Tilted bound.} Fix the time $\tau$ of \eqref{eq:dl_tilt} and
let $a=\sqrt{r}\sin\vartheta$ in the notation of Section~\ref{sec:dl_mixed_observation},
with the central covector parallel transported to $f_{\tau}(p)$ when
necessary. In local scaled coordinates, a packet on the base has central
phase with momentum $\eta$ and an envelope with uniformly bounded
Schwartz seminorms. At $f_{\tau}(p)$ the transverse part of the central
covector has size at most $\sqrt{r}\,a$. Over a physical displacement
of size $r^{-1/2}|z|$ the direction of the transverse projection
varies by $O(r^{-1/2}|z|)$. The differential of the central phase
and the projection therefore give transverse phase gradients bounded
by $C\sqrt{r}(1+a+|z|+L)$, where $L$ is the mismatch in \eqref{eq:dl_mixed_overlap}.
Two transverse derivatives of the packet cost $Cr(1+a)^{2}$ in the
scaled envelope seminorms, up to polynomial factors in $|z|+L$. Indeed
a derivative of the phase gradient costs at most $Cr$ before scaling.
A derivative of the envelope costs $\sqrt{r}$, and differentiation
of the smooth coefficients in scaled variables does not increase these
bounds. Apply the overlap proof of \eqref{eq:dl_mixed_overlap} to
this modified envelope, retaining enough moments for the polynomial
factors. For every $N$ we obtain 
\begin{equation}
\left|\langle\delta_{\rho}|\mathcal{T}_{M}e^{\tau X}\mathcal{D}\mathcal{T}^{\dagger}_{\mathcal{N}}\delta_{\eta}\rangle\right|\ineq{\ref{eq:dl_mixed_overlap}}C_{N}r^{1-d/4}(1+a)^{2}(1+L)^{-N}.\label{eq:dl_transverse_overlap}
\end{equation}
Away from comparable frequencies and nearby positions, the two ordinary
derivatives cost only a fixed radial power, absorbed by the arbitrary
packet moments and phase mismatch. As in Proposition~\ref{prop:dl_observation_orders},
after multiplication by the output weight of order $s+d/4$ and the
inverse input weight of order $s+1$, the Schur majorant is $C_{N}(1+L)^{-N}\langle a\rangle^{-R/2+2}$.
The angular integral is uniformly bounded for $R/2>d+2$. The inverse
base Gram is bounded at the input order. Consequently 
\begin{equation}
e^{\tau X}\mathcal{D}:H^{s+1}\longrightarrow\mathcal{H}^{s+d/4}_{W}\quad\text{is bounded}.\label{eq:dl_transverse_tilt}
\end{equation}
Using the group on the band gives the same bound for $P_{\sigma}\mathcal{D}$.

\emph{Frozen insertion.} At a matched pair on $\Sigma_{\sigma}$,
use exactly the affine submersion coordinates and central phase of
the raw pull-back in Section~\ref{sec:dl_mixed_observation}. Write
$\Delta_{\perp}$ locally as a sum of squares of symmetric momenta
$D_{j}=-i(h_{j}+\operatorname{div}h_{j}/2)$ plus a smooth order-zero
term, with $h_{j}$ a local orthonormal frame of $H$. Since $\rho(h_{j})=0$
at the matched pair, conjugation by the central phase and dilation
of positions by $r^{-1/2}$ give 
\[
r^{-1/2}D_{j}\eq{\text{Taylor}}\operatorname{Op}^{{\rm W}}(\ell_{j})+E_{j},
\]
in the scaled coordinates, with $\ell_{j}$ the linear normal momentum
of Proposition~\ref{prop:dl_quadratic}. Here $E_{j}$ is a first-order
differential operator whose coefficients and any prescribed finite
number of scaled derivatives on balls of radius $CL$ are $O(r^{-1/2}(1+L)^{C})$.
This follows by the first Taylor expansion of $h_{j}$ in the central
phase term and the zeroth expansion in the centered derivative term.
The divergence term divided by $\sqrt{r}$ has the same bound. Writing
$L_{j}=\operatorname{Op}^{{\rm W}}(\ell_{j})$, the difference of
the squares divided by $r$ is explicitly 
\begin{align*}
\sum_{j}(L_{j}+E_{j})^{2}-\operatorname{Op}^{{\rm W}}(q^{(2)}_{\sigma}) & \eq{\text{Weyl square}}\sum_{j}(L_{j}E_{j}+E_{j}L_{j}+E^{2}_{j}).
\end{align*}
The coefficients of $L_{j}$ are affine in the scaled coordinates.
Leibniz's rule and the bounds on $E_{j}$ prove that the right side
is a second-order differential operator with the same type of coefficient
bounds, after increasing the polynomial exponent. Lemma~\ref{lem:dl_packet_derivatives}
controls its differentiated action on the retained packets. Outside
the retained physical ball the uniform packet moments absorb all polynomial
factors, including those from the two derivatives. The normalized
mixed kernel therefore freezes with error $O(r^{-1/2}(1+L)^{C})+O_{N}(L^{-N})$
to 
\[
r^{1-d/4}I\otimes|\operatorname{Op}^{{\rm W}}(q^{(2)}_{\sigma})\psi_{\rho}\rangle,
\]
with the same density and magnetic phase as the pull-back. At fixed
time $\tau$ the same conclusion follows by the graph-centered propagator
comparison since the polynomial angular cost of \eqref{eq:dl_transverse_overlap}
is absorbed by the propagator's arbitrary graph moments outside the
retained intermediate ball.

\emph{Projection.} The magnetic image of the inserted state is a quadratic
polynomial (of degree at most two) times the vertical Gaussian, by
differentiating its Gaussian integral. The coefficients are Hölder
since all changes of polarization are Hölder on the compact slice.
Equations \eqref{eq:dl_transverse_overlap} and \eqref{eq:dl_transverse_tilt}
and the preceding freezing argument verify Lemma~\ref{lem:dl_column_rule}
with angular power two. With $a_{1,\sigma}=r^{1-d/4}T_{0}\operatorname{Op}^{{\rm W}}(q^{(2)}_{\sigma})\psi_{\rho}$,
we get 
\begin{equation}
P_{\sigma}\mathcal{D}\eq{\ref{eq:dl_column_rule}}J_{\sigma}(a_{1,\sigma})+\mathcal{O}_{{\rm rad}}(1-d/4-\alpha).\label{eq:dl_inserted_column}
\end{equation}
Finally Proposition~\ref{prop:dl_compression} gives $a_{1,\sigma}=a_{\sigma}\Phi^{-\circ}_{\sigma}\beta_{\sigma}$.
Hence 
\begin{align*}
P_{\sigma}\mathcal{D} & \eq{\ref{eq:dl_inserted_column}}J_{\sigma}(a_{1,\sigma})+\mathcal{O}_{{\rm rad}}(1-d/4-\alpha)\\
 & \eq{\ref{eq:dl_mixed_scalar}}J_{\sigma}(a_{\sigma})\operatorname{Op}_{T^{*}\mathcal{N}}(\beta_{\sigma})+\mathcal{O}_{{\rm rad}}(1-d/4-\alpha)\\
 & \eq{\ref{eq:dl_mixed_comparison}}B_{\sigma}\operatorname{Op}_{T^{*}\mathcal{N}}(\beta_{\sigma})+\mathcal{O}_{{\rm rad}}(1-d/4-\alpha),
\end{align*}
after decreasing $\alpha$ if necessary. This proves \eqref{eq:dl_transverse_comparison}. 
\end{proof}

\section{The wave generator $A$}\label{sec:dl_effective_generator}

In this section we prove Theorem~\ref{thm:dl_fredholm}, which realizes
the first band on $\mathcal{N}$, we define the wave generator $A=B^{-1}_{+}XB_{+}$
and its group $e^{tA}$, and we prove Theorem~\ref{thm:dl_generator}.
These results will be used in Section~\ref{sec:dl_spherical_means}
to prove the decomposition \eqref{eq:dl_correlations} of the geodesic
evolution and the decomposition \eqref{eq:dl_mean} of the spherical
means. There are three steps. Two parametrices show that $B_{\sigma}$
is Fredholm, and increasing the frequency cutoff $b$ removes its
cokernel. The conjugation by $B_{+}$ then transports the group $e^{tX}$
on the first band to the wave group $e^{tA}$ on $\mathcal{N}$ (Proposition~\ref{prop:dl_wave_group}).
Finally we compute $A^{2}$ with the transverse Laplacian of Section~\ref{sec:dl_dynamical_laplacian}
and we take a square root.

We assume the gap condition \eqref{eq:dl_gap}. We use the group $e^{tX}$
on the bands $\mathcal{H}^{s}_{\sigma}(\Sigma)$ (Proposition~\ref{prop:dl_band_input}),
the symbols of $B_{\sigma}$, of the spherical average and of $C_{\sigma}=(\pi^{\circ})^{\dagger}P_{\sigma}\pi^{\circ}$
(Propositions~\ref{prop:dl_mixed} and~\ref{prop:dl_observed_elliptic}),
and the comparison of the transverse Laplacian on the band (Proposition~\ref{prop:dl_transverse_comparison}).

\subsection{The operator $B_{\sigma}$ is Fredholm}

We fix an initial admissible frequency cutoff $b_{0}$ and a sign
$\sigma\in\{+1,-1\}$.

\begin{cBoxB}{}

\begin{prop}[Two parametrices]
\label{prop:dl_two_parametrices} For every admissible frequency
cutoff, the two maps 
\[
H^{s}\xrightarrow{\ B_{\sigma}\ }\mathcal{H}^{s+d/4}_{\sigma}(\Sigma)\xrightarrow{\ (\pi^{\circ})^{\dagger}\ }H^{s+d/2}
\]
are Fredholm. More precisely, let 
\[
B^{\sharp}_{\sigma}:=\operatorname{Op}_{T^{*}\mathcal{N}}(c^{-1}_{\sigma})(\pi^{\circ})^{\dagger}P_{\sigma},
\]
with $c^{-1}_{\sigma}$ cut off at low frequency. Then $B^{\sharp}_{\sigma}B_{\sigma}-I$
on $H^{s}$ and $B_{\sigma}B^{\sharp}_{\sigma}-I$ on $\mathcal{H}^{s+d/4}_{\sigma}(\Sigma)$
gain a positive radial order.
\end{prop}

\end{cBoxB}

\begin{proof}
Use the scalar inverse $\operatorname{Op}_{T^{*}\mathcal{N}}(c^{-1}_{\sigma})$
between the pull-back and the spherical average. The two possible
products control the kernel and the cokernel separately. By Proposition~\ref{prop:dl_observed_elliptic},
both $\operatorname{Op}_{T^{*}\mathcal{N}}(c^{-1}_{\sigma})C_{\sigma}$
and $C_{\sigma}\operatorname{Op}_{T^{*}\mathcal{N}}(c^{-1}_{\sigma})$
equal the identity modulo a positive gain. Since $P^{2}_{\sigma}=P_{\sigma}$,
the first product is $B^{\sharp}_{\sigma}B_{\sigma}$. In the reverse
order, writing $a=a_{\sigma}$ and $\ell=\ell_{\sigma}$ for the profiles
\eqref{eq:dl_mixed_symbols}, 
\begin{align*}
B_{\sigma}B^{\sharp}_{\sigma} & \eq{\ref{eq:dl_mixed_comparison}}J_{\sigma}(a)\operatorname{Op}_{T^{*}\mathcal{N}}(c^{-1}_{\sigma})K_{\sigma}(\ell)+\mathcal{O}_{{\rm rad}}(-\alpha)\\
 & \eq{\ref{eq:dl_mixed_scalar},\ref{eq:dl_mixed_columnrow}}\operatorname{Op}_{\Sigma_{\sigma}}(ac^{-1}_{\sigma}\ell)+\mathcal{O}_{{\rm rad}}(-\alpha)\\
 & \eq{\ref{eq:dl_two_products}}\Pi^{\sigma}_{0}+\mathcal{O}_{{\rm rad}}(-\alpha)\\
 & \eq{\ref{eq:dl_projector_gain}}P_{\sigma}+\mathcal{O}_{{\rm rad}}(-\alpha).
\end{align*}
For $y\in\mathcal{H}^{s+d/4}_{\sigma}(\Sigma)$, $B_{\sigma}B^{\sharp}_{\sigma}y-y$
remains in the band at the higher order by compatibility of $P_{\sigma}$.
The compact embedding on the band (Proposition~\ref{prop:dl_band_input})
and Rellich's theorem on $\mathcal{N}$ prove that $B_{\sigma}$ is
Fredholm. The same identities make $B_{\sigma}\operatorname{Op}_{T^{*}\mathcal{N}}(c^{-1}_{\sigma})$
a parametrix for the restriction of $(\pi^{\circ})^{\dagger}$ to
the band. They also show that the defects and the parametrices are
compatible on the scale.
\end{proof}

\subsection{Surjectivity of $B_{\sigma}$}

We show that the cokernel of $B_{\sigma}$ disappears when finitely
many low frequencies are removed, by counting the singular values
of the band resolvent.

\begin{cBoxB}{}

\begin{lem}[Singular values of the resolvent on the band]
\label{lem:dl_surj_count} At the initial cutoff $b_{0}$, let $z_{0}$
be in the resolvent set of $X$ on $\mathcal{H}^{d/4}_{\sigma}(\Sigma)$.
The singular values $\mu_{j}$ of the resolvent $(z_{0}-X)^{-1}$
on this space satisfy $\mu_{j}=O(j^{-1/n})$, where $n=\dim M=2d+1$.
\end{lem}

\end{cBoxB}

\begin{proof}
Use the gain of one radial order of the resolvent and count the directions
of bounded radial cost. Write $w=Q^{d/4}_{M}W$ and $P_{w}=wP_{T^{*}M}w^{-1}$
for the conjugated magnetic projector. If $u_{1},\ldots,u_{N}$ are
orthonormal in a subspace of $\mathcal{H}^{1+d/4}_{\sigma}(\Sigma)$
on which the norm of order $1+d/4$ is at most $Q_{0}$ times the
norm of order $d/4$, their transforms $f_{j}=w\mathcal{T}_{M}u_{j}$
are orthonormal in $L^{2}(T^{*}M)$ (we use the norm $\|w\mathcal{T}_{M}u\|_{L^{2}(T^{*}M)}$
on $\mathcal{H}^{d/4}_{\sigma}(\Sigma)$), $P_{w}f_{j}=f_{j}$ and
$\|Q_{M}f_{j}\|\le Q_{0}$. Put $\chi=\mathbf{1}_{\{Q_{M}\le2Q_{0}\}}$.
Then 
\[
\tfrac{3}{4}N\ineq{\text{tail}}\sum_{j}\|\chi f_{j}\|^{2}\ineq{\text{Bessel}}\|\chi P_{w}\|^{2}_{{\rm HS}}\ineq{7.5.19}CQ^{n}_{0}.
\]
The last bound is the bounded row norm of the conjugated magnetic
projector and the volume of the radial ball (AV, (7.5.19));
the weight is moderate. Apply this estimate to the image by the resolvent
of the span of its right singular vectors with singular values larger
than $\mu>0$. The domain estimate of Proposition~\ref{prop:dl_band_input}
gives $Q_{0}=C/\mu$, hence there are at most $C'\mu^{-n}$ such singular
values. The claimed bound follows.
\end{proof}

\begin{cBoxB}{}

\begin{lem}[Spectral completeness for a group]
\label{lem:dl_surj_complete} Let $G$ generate a strongly continuous
group on a Hilbert space $Y$, with resolvent in $\mathfrak{S}_{q}$
for some finite $q$. The span of its generalized eigenspaces is dense
in $Y$.
\end{lem}

\end{cBoxB}
 
\begin{proof}
Make the inverse of the shifted negative square almost positive by
averaging the Hilbert norm along the group. On the orthogonal of the
generalized eigenspaces its adjoint has no nonzero eigenvalue, and
a trace estimate shows that it vanishes.

Choose an integer $q$ at least as large as the given Schatten exponent,
$p=q+1$, and $\gamma$ larger than the two-sided growth exponent.
Use the equivalent scalar product 
\[
\langle u\mid v\rangle_{\gamma}=\int_{\mathbb{R}}e^{-2\gamma|t|}\langle e^{tG}u\mid e^{tG}v\rangle\,dt.
\]
Equivalence follows from the group bounds and the local bound for
the inverse. Integration by parts on the two half-lines gives for
$u\in\operatorname{Dom}G^{2}$ 
\[
|\langle-G^{2}u\mid u\rangle_{\gamma}-\|Gu\|^{2}_{\gamma}|\ineq{\text{integration by parts}}2\gamma\|Gu\|_{\gamma}\|u\|_{\gamma}\ineq{\text{Young}}\theta(c\|u\|^{2}_{\gamma}+\|Gu\|^{2}_{\gamma}),\qquad\theta=\gamma/\sqrt{c}.
\]
For $\sqrt{c}>\gamma$, $\sqrt{c}\pm G$ are invertible. Substituting
$x=(c-G^{2})u$ and taking the adjoint gives for $T=((c-G^{2})^{-1})^{\dagger}$
\[
|\operatorname{Im}\langle x\mid Tx\rangle_{\gamma}|\le\varepsilon\operatorname{Re}\langle x\mid Tx\rangle_{\gamma},\qquad\varepsilon=\theta/(1-\theta).
\]
Choose $c$ so large that $\delta=2-(1+\varepsilon)^{p}>0$. By factorization
$T\in\mathfrak{S}_{q}$.

Let $S$ be the orthogonal, for this scalar product, of the span of
the generalized eigenspaces of $G$. It is invariant under $T$, and
$T|_{S}$ has no nonzero eigenvalue. Indeed, suppose $Tv=\overline{\mu}v$
with $v\in S$ and $\mu\neq0$, and let $\Pi$ be the Riesz projection
of $(c-G^{2})^{-1}$ at $\mu$. Its image is finite dimensional and
invariant under $G$, hence contained in this span. Thus $v=\Pi^{\dagger}v=0$.
Since $T|_{S}$ is compact, its spectral radius is $\rho(T|_{S})=0$.
For any finite orthogonal compression $M=H+iJ$ of $T|_{S}$, $H\ge0$
and $-\varepsilon H\le J\le\varepsilon H$. Write $J=H^{1/2}LH^{1/2}$
with $\|L\|\le\varepsilon$. Schatten Hölder gives $\|J\|_{p}\le\varepsilon\|H\|_{p}$,
and each word with $k$ factors $J$ in the expansion of $M^{p}$
has trace bounded by $\varepsilon^{k}\operatorname{tr}H^{p}$. Consequently
\begin{align*}
\frac{\delta}{(1+\varepsilon)^{p}}\|M\|^{p} & \ineq{\text{triangle}}\delta\operatorname{tr}H^{p}\ineq{\text{expansion}}|\operatorname{tr}M^{p}|\\
 & \ineq{\text{Schur}}\rho(M)\sum_{j}|\lambda_{j}(M)|^{q}\ineq{\text{diagonal}}\rho(M)\|T\|^{q}_{q}.
\end{align*}
The diagonal in a Schur basis contracts Schatten norms, as does compression.
Exhausting $S$ by finite orthogonal compressions gives norm convergence
by compactness, and $\rho(M)\to0$ by upper semicontinuity of the
spectral radius. Hence $T|_{S}=0$. Since $T$ is injective (the domain
of $G^{2}$ is dense), $S=0$.
\end{proof}

\begin{proof}[Proof of Theorem~\ref{thm:dl_fredholm}]
Apply the preceding lemmas to $G=X$ on $Y=\mathcal{H}^{d/4}_{\sigma}(\Sigma)$,
at the initial cutoff $b_{0}$. Indeed, by Lemma~\ref{lem:dl_surj_count}
the resolvent is in the Schatten class $\mathfrak{S}_{q}$ for $q>n$.
Write $B=B_{\sigma}$ and $B^{\sharp}=B^{\sharp}_{\sigma}$ at the
cutoff $b_{0}$. Increasing the cutoff from $b_{0}$ to an admissible
$b>b_{0}$ replaces $P_{\sigma}$ by $(I-P_{\leq b})P_{\sigma}$,
where $P_{\leq b}$ is the sum of the Riesz projections of $X$ for
the eigenvalues with $|\operatorname{Im}z|\leq b$. This replaces
$B$ by $B_{b}:=(I-P_{\leq b})B$. The criterion is 
\[
B_{b}\text{ is onto }(I-P_{\leq b})\mathcal{H}^{d/4}_{\sigma}(\Sigma)\quad\Longleftrightarrow\quad\operatorname{Ran}B+\operatorname{Ran}P_{\leq b}=\mathcal{H}^{d/4}_{\sigma}(\Sigma).
\]
The sum is closed since $B$ is Fredholm. The increasing images of
$\operatorname{Ran}P_{\leq b}$ in the finite-dimensional cokernel
of $B$ have dense union by Lemma~\ref{lem:dl_surj_complete}, hence
fill it at some finite cutoff. Take the larger threshold for the two
signs.

The same parametrix $B^{\sharp}$, restricted to the new target, has
defects $B^{\sharp}B-I-B^{\sharp}P_{\leq b}B$ and $(I-P_{\leq b})(BB^{\sharp}-I)$
on the retained band. The finite blocks are regular at all radial
orders by the domains of the powers of $X$ in Proposition~\ref{prop:dl_band_input}.
Thus the defects still gain a positive order. The equation $u=B^{\sharp}y-(B^{\sharp}B_{b}-I)u$
raises the regularity of solutions at nonnegative orders; at negative
orders use the closed image containing the dense target of order zero.
The same iteration identifies the kernels, which are smooth. This
proves surjectivity with one threshold at all compatible orders.

For the injectivity of the spherical average $(\pi^{\circ})^{\dagger}$
on the positive band, use the opposite sign and the physical duality.
For $y\in\mathcal{H}^{s+d/4}_{+}(\Sigma)$ and $v\in H^{-s-d/2}$,
\[
\langle v\mid(\pi^{\circ})^{\dagger}y\rangle\eq{\text{duality}}\langle P^{\dagger}_{+}\pi^{\circ}v\mid y\rangle\eq{\text{Prop. }\ref{prop:dl_band_input}}\langle\mathcal{I}^{\circ}B_{-}v\mid y\rangle.
\]
The second equality uses $P^{\dagger}_{+}=\mathcal{I}^{\circ}P_{-}\mathcal{I}^{\circ}$
and $\mathcal{I}^{\circ}\pi^{\circ}=\pi^{\circ}$. Surjectivity of
$B_{-}$ at order $-s-d/2$ and time reversal identify these tests
with the entire continuous dual of $\mathcal{H}^{s+d/4}_{+}(\Sigma)$.
Hence $(\pi^{\circ})^{\dagger}$ is injective on $\mathcal{H}^{s+d/4}_{+}(\Sigma)$.
The same argument applies to the negative band. Fredholmness follows
from Proposition~\ref{prop:dl_two_parametrices}.
\end{proof}

\subsection{The wave generator $A$ and its group $e^{tA}$}\label{subsec:dl_wave_group}

From now on we take the sign $\sigma=+1$ and an admissible frequency
cutoff $b$ above the threshold of Theorem~\ref{thm:dl_fredholm}.
Recall from Section~\ref{subsec:dl_realization_intro} the operator
$C=(\pi^{\circ})^{\dagger}P_{+}\pi^{\circ}=(\pi^{\circ})^{\dagger}B_{+}$,
the orthogonal projection $P_{b}$ onto $(\ker C)^{\perp}=(\ker B_{+})^{\perp}$
in $L^{2}(\mathcal{N})$ and the spaces $\mathcal{H}^{s}(\mathcal{N})=P_{b}H^{s}(\mathcal{N})$.
Since $\ker B_{+}$ is finite dimensional and contained in $C^{\infty}(\mathcal{N})$,
the projection $I-P_{b}$ has a smooth kernel. Hence $P_{b}$ is bounded
on $H^{s}(\mathcal{N})$ and $\mathcal{H}^{s}(\mathcal{N})$ is a
closed subspace of finite codimension. By Theorem~\ref{thm:dl_fredholm}
and the open mapping theorem, $B_{+}:\mathcal{H}^{s}(\mathcal{N})\to\mathcal{H}^{s+d/4}_{+}(\Sigma)$
in \eqref{eq:dl_state_space} is an isomorphism, compatible on the
scale.

\begin{cBoxB}[breakable]{}

\begin{prop}[Wave group]
\label{prop:dl_wave_group} For $s\in\mathbb{R}$, the operators
\begin{equation}
e^{tA}:=B^{-1}_{+}e^{tX}B_{+},\qquad t\in\mathbb{R},\label{eq:dl_wave_group}
\end{equation}
form a strongly continuous group on $\mathcal{H}^{s}(\mathcal{N})$.
Its generator is $A=B^{-1}_{+}XB_{+}$ with domain $\mathcal{H}^{s+1}(\mathcal{N})$,
and the domain of $A^{m}$ is $\mathcal{H}^{s+m}(\mathcal{N})$ for
every integer $m\geq1$. Extend $A$ to $H^{s}(\mathcal{N})$ by a
constant $\zeta$ on $\ker C$, with $\operatorname{Im}\zeta>b$ and
$\operatorname{Re}\zeta\in[\gamma^{-}_{0},\gamma^{+}_{0}]$. Then:
\begin{enumerate}
\item The group $e^{tA}$ on $H^{s}(\mathcal{N})$ preserves $\ker C$ and
$(\ker C)^{\perp}$, and for $t\geq0$, 
\[
\begin{aligned}\|e^{tA}\|_{H^{s}\to H^{s}} & \le C_{s}e^{(\gamma^{+}_{0}+\varepsilon)t},\\
\|e^{-tA}\|_{H^{s}\to H^{s}} & \le C_{s}e^{(-\gamma^{-}_{0}+\varepsilon)t},\\
\|e^{itA}\|_{H^{s}\to H^{s}} & \le C_{s}e^{-bt}.
\end{aligned}
\]
\item The spectrum of $A$ on $(\ker C)^{\perp}$ is discrete. It consists
of the Pollicott--Ruelle resonances $z$ of $X$ with $c_{-}<\operatorname{Re}z<c_{+}$
and $\operatorname{Im}z>b$.
\item For every $\delta>0$ there exists $C_{\delta}>0$ such that $\|(z-A)^{-1}\|_{H^{s}\to H^{s}}\leq C_{\delta}|z|^{-1}$
if $\operatorname{dist}(z,i[0,\infty))\geq\delta|z|$ and $|z|$ is
sufficiently large.
\end{enumerate}
\end{prop}

\end{cBoxB}

\begin{proof}
We transport the properties of the group $e^{tX}$ on the band $\mathcal{H}^{s+d/4}_{+}(\Sigma)$,
given by Proposition~\ref{prop:dl_band_input}, by the isomorphism
$B_{+}$. At the orders $s,\ldots,s+m$ this isomorphism gives the
group, its generator and the domains of its powers. The spaces $\ker C$
and $(\ker C)^{\perp}$ are invariant by construction. The scalar
extension by $\zeta$ on the finite-dimensional space $\ker C\subset C^{\infty}(\mathcal{N})$
satisfies the same bounds. This gives the first two estimates of item
1, item 2 and item 3.

For the third estimate of item 1, put $H=-iA$, so that $e^{itA}=e^{-tH}$.
The identity 
\[
(w-H)^{-1}\eq{\text{rotation}}i(iw-A)^{-1},\qquad iw\notin\operatorname{Spec}(A),
\]
transfers item 3 to a sectorial estimate for $H$ about the positive
real axis. Since $\operatorname{Im}z>b$ for every spectral value
$z$ of $A$, and the spectrum is discrete with bounded real parts,
the spectrum of $H$ lies in $\operatorname{Re}w\geq b'$ for some
$b'>b$. The shifted operator $H-b$ is therefore invertible and sectorial
of angle less than $\pi/2$: at large spectral parameter this follows
from the sectorial resolvent estimate for $H$, and on bounded sets
one enlarges the sector using the spectral separation from the line
$\operatorname{Re}w=b$. The bounded analytic semigroup generated
by $-(H-b)$ gives 
\[
\|e^{itA}\|_{H^{s}\to H^{s}}\eq{\text{scalar shift}}e^{-bt}\|e^{-t(H-b)}\|_{H^{s}\to H^{s}}\ineq{\text{sectoriality}}C_{s}e^{-bt}.
\]
\end{proof}

In particular the spectrum of $A$ lies in $\{\gamma^{-}_{0}-\varepsilon\leq\operatorname{Re}z\leq\gamma^{+}_{0}+\varepsilon,\ \operatorname{Im}z>b\}$
by \eqref{eq:dl_cuts}, and $e^{tX}P_{+}=B_{+}e^{tA}B^{-1}_{+}P_{+}$.

\subsection{The square $A^{2}$}

We compute $A^{2}$ with the exact identity \eqref{eq:dl_squared_intertwining}.
The generator $A$ will then be recovered from $-A^{2}$ by a sectorial
square root.

\begin{cBoxB}{}

\begin{prop}[The square of the generator]
\label{prop:dl_square} With the homogeneous symbol $rk$, $r=|\eta|_{g^{-1}_{\mathcal{N}}}$,
$k=k(\eta/r)$, at high frequency, there exists $\alpha>0$ such that
\begin{equation}
-A^{2}=P_{b}\Delta_{\mathcal{N}}P_{b}+iP_{b}\operatorname{Op}_{T^{*}\mathcal{N}}(rk)P_{b}+\mathcal{O}_{{\rm rad}}(1-\alpha)\quad\text{on }\mathcal{H}^{s+2}(\mathcal{N}).\label{eq:dl_square}
\end{equation}
For the extended operator $A$ on $H^{s}(\mathcal{N})$, there exists
$\alpha>0$ such that, for every $s\in\mathbb{R}$, 
\begin{equation}
R_{2}:=-A^{2}-\Delta_{\mathcal{N}}-i\operatorname{Op}(rk):H^{s}(\mathcal{N})\longrightarrow H^{s-1+\alpha}(\mathcal{N})\quad\text{is bounded}.\label{eq:dl_dyn_laplacian}
\end{equation}
\end{prop}

\end{cBoxB}

\begin{proof}
Use the exact transverse identity before inverting $B_{+}$. For $u\in\mathcal{H}^{s+2}(\mathcal{N})$,
since $B^{-1}_{+}B_{+}=P_{b}$, 
\begin{align*}
A^{2}u+P_{b}\Delta_{\mathcal{N}}u & \eq{\text{Prop. }\ref{prop:dl_wave_group}}B^{-1}_{+}(X^{2}B_{+}u+B_{+}\Delta_{\mathcal{N}}u)\\
 & \eq{\ref{eq:dl_squared_intertwining}}B^{-1}_{+}P_{+}\mathcal{D}u\\
 & \eq{\ref{eq:dl_transverse_comparison}}P_{b}\operatorname{Op}_{T^{*}\mathcal{N}}(-irk)u+\mathcal{O}_{{\rm rad}}(1-\alpha)u.
\end{align*}
This gives \eqref{eq:dl_square}.

For \eqref{eq:dl_dyn_laplacian}, the terms introduced by $I-P_{b}$
and by the scalar extension have smooth finite-rank kernels: $I-P_{b}$
projects onto $\ker C\subset C^{\infty}(\mathcal{N})$, and the operators
in \eqref{eq:dl_square} and their adjoints act on the Sobolev scale.
We pass from the magnetic quantization to the Wick quantization of
the order-one symbol $rk$. With $T=\mathcal{T}_{\mathcal{N}}$ and
$P=P_{T^{*}\mathcal{N}}$, 
\[
\operatorname{Op}_{T^{*}\mathcal{N}}(rk)-\operatorname{Op}(rk)\eq{\ref{eq:dl_range_identity}}T^{-1}(P-TT^{\dagger})P(rk)T\in\mathcal{O}_{{\rm rad}}(0),
\]
by the Gram defect of order $-1$ (Section~\ref{sec:dl_band}). Consequently
the fixed operator $R_{2}$ has order at most $1$ at every Sobolev
order, and maps $H^{0}$ to $H^{-1+\alpha_{0}}$ for some $\alpha_{0}>0$.
Interpolating this bound with $R_{2}:H^{2s}\to H^{2s-1}$ at parameter
$1/2$ gives \eqref{eq:dl_dyn_laplacian}, with a uniform gain $\alpha=\alpha_{0}/2$.
\end{proof}

\subsection{From $A^{2}$ to $A$: comparison of square roots}

Why does the leading term of $A$ have the sign $+i$? On the positive-frequency
band the spectrum of $H=-iA$ lies in the right half-plane. The sectorial
estimates of Proposition~\ref{prop:dl_wave_group} allow us to recover
$H$ as the principal square root of $-A^{2}$. We first give a comparison
of square roots that also applies to the change from magnetic to spectral
frequency on $\mathcal{N}$.

\begin{cBoxB}{}

\begin{prop}[Square roots on two scales]
\label{prop:dl_sqrt} Let $\mathcal{X}^{s},\mathcal{Z}^{s}$ be Hilbert
scales defined by positive self-adjoint reference operators bounded
below by one. Equivalent scale norms are allowed. Let $H_{0},H$ act
respectively on these scales. Assume compatible invertible sectorial
realizations of angle less than $\pi/2$, with domains of order one
and square domains of order two. For $S=H^{2}_{0},H^{2}$ suppose
that, for $\lambda\ge0$, 
\begin{equation}
\|(\lambda+S)^{-1}\|_{t\to t}\le C_{t}(1+\lambda)^{-1},\qquad\|(\lambda+S)^{-1}\|_{t\to t+2}\le C_{t}.\label{eq:dl_square_bounds}
\end{equation}
Let $U:\mathcal{X}^{t}\to\mathcal{Z}^{t}$ be bounded and compatible.
For $0<m<2$, 
\begin{equation}
H^{2}U-UH^{2}_{0}=\mathcal{O}_{{\rm rad}}(m)\quad\Longrightarrow\quad HU-UH_{0}=\mathcal{O}_{{\rm rad}}(m-1).\label{eq:dl_sqrt_mixed}
\end{equation}
At order $s$ it suffices to assume these hypotheses on the enlarged
interval $[s-2,s+2]$, with the indicated domain and target orders.
The defect of the squares is first defined on the square domain and
assumed to extend at the stated orders.
\end{prop}

\end{cBoxB}
 
\begin{proof}
Integrate the resolvent identity on one input shell at a time. Two
choices of Sobolev order will give summable decay between different
shells, with no loss in the exponent.

Write $Y=HU-UH_{0}$, $F=H^{2}U-UH^{2}_{0}$, $R_{\lambda}=(\lambda+H^{2})^{-1}$
and $R^{0}_{\lambda}=(\lambda+H^{2}_{0})^{-1}$. On data of sufficiently
high order the sectorial square-root formula gives 
\begin{align*}
Y & \eq{\text{square root}}\frac{1}{\pi}\int^{\infty}_{0}\lambda^{-1/2}(H^{2}R_{\lambda}U-UH^{2}_{0}R^{0}_{\lambda})\,d\lambda\\
 & \eq{\text{resolvent identity}}\frac{1}{\pi}\int^{\infty}_{0}\lambda^{1/2}R_{\lambda}FR^{0}_{\lambda}\,d\lambda.
\end{align*}
Indeed the principal square root of the square is the original operator
by the angle condition. The first integral converges on the square
domain at zero by boundedness and at infinity by moving the square
onto the data. The resolvent identity is legitimate since $U$ takes
the square domain into the square domain.

Let $E_{k}$ and $F_{j}$ denote the spectral projections of the input
and output \emph{reference} operators on $[2^{k},2^{k+1})$ and $[2^{j},2^{j+1})$.
For $t=s$ or $s+2$, apply \eqref{eq:dl_square_bounds} on the right
at $t$ and at $t-2$. Then 
\begin{align*}
\|R^{0}_{\lambda}E_{k}\|_{0\to t} & \ineq{\ref{eq:dl_square_bounds}}C2^{kt}\min\big((1+\lambda)^{-1},2^{-2k}\big),\\
\|YE_{k}\|_{0\to t-m} & \ineq{\text{integral}}C2^{kt}\int^{\infty}_{0}\frac{\lambda^{1/2}}{1+\lambda}\min\big((1+\lambda)^{-1},2^{-2k}\big)\,d\lambda\\
 & \ineq{\text{split at }2^{2k}}C'2^{k(t-1)}.
\end{align*}
The left resolvent acts at $t-m$. Compute the identity first at the
lower order. Compatibility identifies the integrals there, and the
norm estimate gives convergence at the higher order as well. No commutation
with either reference operator was used. Projecting on the output
gives 
\begin{align*}
2^{j(s+1-m)-ks}\|F_{j}YE_{k}\|_{0\to0} & \ineq{\text{shell norms}}C2^{(j-k)(s+1-t)}\\
 & \ineq{\text{choose }t}C2^{-|j-k|},
\end{align*}
using $t=s$ for $j\le k$ and $t=s+2$ otherwise. Schur's test and
density of finite spectral sums give \eqref{eq:dl_sqrt_mixed}. 
\end{proof}

\begin{cBoxB}{}

\begin{prop}[Radial frequency on the base]
\label{prop:dl_base_frequency} For $c>0$ and a smooth positive
extension of $r=|\eta|$ at bounded frequency, one has 
\begin{equation}
\sqrt{c+\Delta_{\mathcal{N}}}-\operatorname{Op}_{T^{*}\mathcal{N}}(r)=\mathcal{O}_{{\rm rad}}(1/2).\label{eq:dl_base_frequency}
\end{equation}
Consequently, if $G=\operatorname{Op}_{T^{*}\mathcal{N}}(k)$ with
$k$ a homogeneous Hölder symbol of order zero, then for some $\alpha>0$
\begin{equation}
\sqrt{c+\Delta_{\mathcal{N}}}G+G\sqrt{c+\Delta_{\mathcal{N}}}=2\operatorname{Op}_{T^{*}\mathcal{N}}(rk)+\mathcal{O}_{{\rm rad}}(1-\alpha).\label{eq:dl_base_product}
\end{equation}
\end{prop}

\end{cBoxB}
 
\begin{proof}
Compare before compressing to the magnetic range. Multiplication by
the positive function $r$ on the full magnetic space has an explicit
resolvent. Put $T=\mathcal{T}_{\mathcal{N}}$. The kernel of the squared
defect, apart from the harmless constant $c$, is 
\[
\langle\delta_{\eta}|(\mathcal{T}_{\mathcal{N}}\Delta_{\mathcal{N}}-r^{2}\mathcal{T}_{\mathcal{N}})\mathcal{T}^{\dagger}_{\mathcal{N}}\delta_{\eta'}\rangle\eq{\text{adjunction}}\langle(\Delta_{\mathcal{N}}-r^{2}(\eta))e^{\mathcal{N}}_{\eta}|e^{\mathcal{N}}_{\eta'}\rangle.
\]
The first packet, divided by $\langle r\rangle^{3/2}$, has uniformly
bounded centered seminorms. Indeed subtracting the central squared
frequency leaves coefficient variation $O(r^{3/2})$, one centered
momentum times a central momentum, or two centered momenta. The packet
overlap estimate therefore bounds this kernel by $C_{N}\langle r(\eta)\rangle^{3/2}(1+d_{g_{T^{*}\mathcal{N}}}(\eta,\eta'))^{-N}$.
At bounded frequency the extension changes the bound by a fixed constant.
Use the inverse Gram on the right, the resolution of identity and
weighted Schur. For $\Lambda_{c}=\sqrt{c+\Delta_{\mathcal{N}}}$ this
gives 
\[
r^{2}T-T\Lambda^{2}_{c}\in\mathcal{O}_{{\rm rad}}(3/2)\quad\text{from }H^{s}\text{ to the full magnetic scale}.
\]
Apply Proposition~\ref{prop:dl_sqrt} with $U=T$, $H_{0}=\Lambda_{c}$
and $H$ multiplication by $r$. The reference operators are $(1+\Delta_{\mathcal{N}})^{1/2}$
and multiplication by $Q_{\mathcal{N}}$ (taken at least one). Both
bounds \eqref{eq:dl_square_bounds} follow from the spectral theorem
since $r\asymp Q_{\mathcal{N}}$. By Lemma~\ref{lem:dl_magnetic_sobolev},
$T$ and $T^{-1}P_{T^{*}\mathcal{N}}$ have order zero. Thus 
\begin{align*}
\Lambda_{c}-\operatorname{Op}_{T^{*}\mathcal{N}}(r) & \eq{\text{resolution}}T^{-1}P_{T^{*}\mathcal{N}}(T\Lambda_{c}-rT)\\
 & \in\mathcal{O}_{{\rm rad}}(1/2).
\end{align*}
The scalar product law of Proposition~\ref{prop:dl_mixed_composition}
now gives \eqref{eq:dl_base_product} in both orders of multiplication,
decreasing $\alpha$ to at most $1/2$ if necessary. 
\end{proof}

\subsection{The term of order zero of $A$}

We prove Theorem \ref{thm:dl_generator}. The square root of the comparison
of Proposition \ref{prop:dl_square} gives $A=i\sqrt{\Delta_{\mathcal{N}}}-\frac{1}{2}\operatorname{Op}(k)+R$,
where the term of order zero is the Wick quantization of $k$.
\begin{proof}[Proof of Theorem~\ref{thm:dl_generator}]
Compare the two squares on the base, using the extension of $A$
on the smooth finite-dimensional kernel. Put 
\[
H=-iA,\quad H_{0}=\Lambda_{c}+\tfrac{i}{2}G,\quad\Lambda_{c}=\sqrt{c+\Delta_{\mathcal{N}}},\quad G=\operatorname{Op}_{T^{*}\mathcal{N}}(k).
\]
The spectrum of $H$ is in a sector of angle strictly less than $\pi/2$
about the positive ray, by Proposition~\ref{prop:dl_wave_group}
and the cutoff $b>0$. The identity
\[
(w-H)^{-1}\eq{\text{rotation}}i(iw-A)^{-1},\qquad iw\notin\operatorname{Spec}(A),
\]
transfers the high-frequency resolvent estimates from the positive
imaginary ray to the positive real ray. For $H_{0}$, take $c$ sufficiently
large on the enlarged radial interval. Outside a fixed sector of positive
angle less than $\pi/2$, 
\[
\|G(\Lambda_{c}-z)^{-1}\|_{t\to t}\ineq{\text{spectral theorem}}C_{t}(\sqrt{c}+|z|)^{-1}.
\]
The Neumann series gives invertibility and the sector bounds. The
domains of both squares are $H^{s+2}$ by Proposition~\ref{prop:dl_wave_group}
and boundedness of $G$ at successive orders. For $T=H,H_{0}$ the
two resolvents at $z=\pm i\sqrt{\lambda}$ are $O((1+\sqrt{\lambda})^{-1})$
at fixed order and $O(1)$ into the next order by the graph norm.
Factor $\lambda+T^{2}$ at these two points to obtain \eqref{eq:dl_square_bounds}.

By Proposition~\ref{prop:dl_square}, the difference between $H^{2}=-A^{2}$
and $\Delta_{\mathcal{N}}+i\operatorname{Op}_{T^{*}\mathcal{N}}(rk)$
has order $1-\alpha$ on the whole scale: the compressions by $P_{b}$
and the scalar extension contribute smooth finite-rank terms. Indeed
$\ker C$ is smooth and the other operators act at every order, including
negative orders. On the other hand 
\begin{align*}
H^{2}_{0} & \eq{\text{expansion}}\Lambda^{2}_{c}+\tfrac{i}{2}(\Lambda_{c}G+G\Lambda_{c})-\tfrac{1}{4}G^{2}\\
 & \eq{\ref{eq:dl_base_product}}\Delta_{\mathcal{N}}+i\operatorname{Op}_{T^{*}\mathcal{N}}(rk)+\mathcal{O}_{{\rm rad}}(1-\alpha_{1}).
\end{align*}
Take $\alpha_{*}=\min(\alpha,\alpha_{1},1/2)>0$. Proposition~\ref{prop:dl_sqrt}
with $U=I$ gives 
\[
H-H_{0}\in\mathcal{O}_{{\rm rad}}(-\alpha_{*}).
\]
Multiplying by $i$ gives the comparison of $A$ with $i\Lambda_{c}-G/2$.
Finally $\Lambda_{c}-\sqrt{\Delta_{\mathcal{N}}}$ has order $-1$
by spectral calculus. Thus the remainder for the magnetic quantization
gains a positive order on each bounded radial interval.

To use the Wick quantization of the introduction, write $T=\mathcal{T}_{\mathcal{N}}$,
$P=P_{T^{*}\mathcal{N}}$ and $\operatorname{Op}(k)=T^{\dagger}kT$.
On the magnetic range, $TT^{\dagger}-P$ has order $-1$ by the Gram
estimate of Section~\ref{sec:dl_band}. Hence 
\[
T^{-1}PkT-T^{\dagger}kT\eq{\ref{eq:dl_range_identity}}T^{-1}(P-TT^{\dagger})PkT\in\mathcal{O}_{{\rm rad}}(-1).
\]
Here $PkT$ is bounded at each radial order by boundedness of $k$,
the magnetic Sobolev norm equivalence, and the localized projector
estimates. The same remainder $R=A-i\sqrt{\Delta_{\mathcal{N}}}+\tfrac{1}{2}\operatorname{Op}(k)$
therefore gains some positive order at each $s$.

To make this gain independent of $s$, choose $\alpha_{0}>0$ with
$R:H^{0}\to H^{\alpha_{0}}$ bounded. At every $s\in\mathbb{R}$,
$R:H^{2s}\to H^{2s}$ is bounded. Interpolating these two bounds at
parameter $1/2$ gives $R:H^{s}\to H^{s+\alpha_{0}/2}$. The same
operator acts on the entire compatible Sobolev scale. This proves
\eqref{eq:dl_generator} with $\alpha=\alpha_{0}/2$. 
\end{proof}

The formula does not imply a full pseudodifferential expansion or
rapid off-diagonal decay of the remainder.
\begin{rem}
\label{rem:dl_laplacian_comparison}(Dynamical Laplacian.) The dynamical
Laplacian $\Delta_{\mathrm{dyn}}=A^{\dagger}A=-A^{2}-DA$ and the
damping operator $D=-(A+A^{\dagger})$ are derived from the wave generator
$A$. The term of order one $i\operatorname{Op}(rk)$ of $-A^{2}$
in \eqref{eq:dl_dyn_laplacian} is cancelled by $DA$, so that $\Delta_{\mathrm{dyn}}-\Delta_{\mathcal{N}}$
has order strictly less than one. Indeed, on any bounded interval
of Sobolev orders, take $0<\delta\leq1/2$ no larger than the gains
in the generator expansion and the scalar product law. With $G$ as
above, the Wick comparison gives $D=G+\mathcal{O}_{\mathrm{rad}}(-\delta)$.
Hence
\[
\begin{aligned}DA & \eq{\ref{eq:dl_generator}}iG\sqrt{\Delta_{\mathcal{N}}}+\mathcal{O}_{\mathrm{rad}}(1-\delta)\\
 & \eq{\ref{eq:dl_base_frequency}}iG\operatorname{Op}_{T^{*}\mathcal{N}}(r)+\mathcal{O}_{\mathrm{rad}}(1-\delta)\\
 & \eq{\text{Prop. }\ref{prop:dl_mixed_composition}}i\operatorname{Op}_{T^{*}\mathcal{N}}(rk)+\mathcal{O}_{\mathrm{rad}}(1-\delta).
\end{aligned}
\]
Subtracting from $-A^{2}$ and using the order-zero magnetic-to-Wick
error for $rk$ gives, after decreasing $\delta$ if necessary,
\[
\Delta_{\mathrm{dyn}}-\Delta_{\mathcal{N}}\eq{\ref{eq:dl_dyn_laplacian}}\mathcal{O}_{\mathrm{rad}}(1-\delta).
\]
This estimate concerns the Sobolev scale. It does not assert that
the difference has order zero.
\end{rem}

\section{Emergence and uniqueness of the wave dynamics}\label{sec:dl_spherical_means}

In this section we prove the theorems of the introduction: the emergence
of the wave group $e^{tA}$ in the geodesic evolution $e^{tX}$ (Theorem~\ref{thm:dl_propagator})
and in the spherical means (Theorem~\ref{thm:dl_mean}), and the
uniqueness of the operators $A$ and $C$ (Theorem~\ref{thm:dl_uniqueness}).
Time reversal and duality exchange the two bands, $P_{-}=\mathcal{I}^{\circ}P^{\dagger}_{+}\mathcal{I}^{\circ}$,
so that the negative band contributes the adjoint $e^{tA^{\dagger}}C^{\dagger}$
of the term $Ce^{tA}$ of the positive band in \eqref{eq:dl_mean}.

Recall from Section~\ref{sec:dl_effective_generator} that, for an
admissible frequency cutoff $b$ above the threshold of Theorem~\ref{thm:dl_fredholm},
the operator $B_{+}=P_{+}\pi^{\circ}$ is an isomorphism from $\mathcal{H}^{s}(\mathcal{N})=P_{b}H^{s}(\mathcal{N})$
onto $\mathcal{H}^{s+d/4}_{+}(\Sigma)$, that $e^{tA}=B^{-1}_{+}e^{tX}B_{+}$
is a strongly continuous group on $\mathcal{H}^{s}(\mathcal{N})$
with generator $A=B^{-1}_{+}XB_{+}$ (Proposition~\ref{prop:dl_wave_group}),
and that $C=(\pi^{\circ})^{\dagger}B_{+}$.

\subsection{Correlation functions}
\begin{proof}[Proof of Theorem~\ref{thm:dl_propagator}]
The first assertion is Theorem~\ref{thm:dl_fredholm} for $\sigma=+1$.
Time reversal and physical duality identify the negative band with
the dual positive band. Proposition~\ref{prop:dl_band_input} gives
\begin{equation}
P_{-}=\mathcal{I}^{\circ}P^{\dagger}_{+}\mathcal{I}^{\circ}.\label{eq:dl_dual_branch}
\end{equation}
The isomorphism \eqref{eq:dl_state_space} gives 
\[
e^{tX}P_{+}\eq{\ref{eq:dl_wave_group}}B_{+}e^{tA}B^{-1}_{+}P_{+}.
\]
Using $\mathcal{I}^{\circ}X\mathcal{I}^{\circ}=-X$ and $X^{\dagger}=-X$,
we obtain, with the physical duality, 
\begin{align*}
e^{tX}P_{-} & \eq{\ref{eq:dl_dual_branch}}e^{tX}\mathcal{I}^{\circ}P^{\dagger}_{+}\mathcal{I}^{\circ}\\
 & \eq{\ref{eq:dl_time_reversal}}\mathcal{I}^{\circ}e^{-tX}P^{\dagger}_{+}\mathcal{I}^{\circ}\\
 & \eq{\text{adjunction}}\mathcal{I}^{\circ}(e^{tX}P_{+})^{\dagger}\mathcal{I}^{\circ}.
\end{align*}
The positive branch at order $-s$ acts through $\mathcal{H}^{-s-d/4}(\mathcal{N})$;
its physical adjoint therefore acts through $\mathcal{H}^{s+d/4}(\mathcal{N})$.
Insert the four commuting projections to obtain \eqref{eq:dl_correlations}.
Pair with the opposite weighted dual to obtain \eqref{eq:dl_intro_correlations}. 
\end{proof}

\subsection{Spherical means $\mathcal{L}_{t}$}
\begin{proof}[Proof of Theorem~\ref{thm:dl_mean}]
We compress the four spectral blocks of the geodesic evolution by
$\pi^{\circ}$ and its adjoint. For the Sobolev gain in the remainder
we use the transport during a fixed time $\tau$ of the pull-back
and of the spherical average. For $0<\varepsilon<(\gamma^{-}_{0}-\gamma^{+}_{1})/2$,
choose the cuts \eqref{eq:dl_cuts} and an admissible frequency cutoff
$b$ above the threshold of Theorem~\ref{thm:dl_fredholm}.

First on smooth data, the positive branch is 
\[
(\pi^{\circ})^{\dagger}e^{tX}P_{+}\pi^{\circ}\eq{\ref{eq:dl_wave_group}}(\pi^{\circ})^{\dagger}B_{+}e^{tA}P_{b}\eq{\ref{eq:dl_def_C}}Ce^{tA}P_{b}\eq{\text{invariance}}Ce^{tA}.
\]
The last equality uses that $P_{b}$ commutes with the group and $CP_{b}=C$.
By time reversal and \eqref{eq:dl_dual_branch}, 
\[
(\pi^{\circ})^{\dagger}e^{tX}P_{-}\pi^{\circ}\eq{\ref{eq:dl_dual_branch},\ref{eq:dl_time_reversal}}(\pi^{\circ})^{\dagger}P^{\dagger}_{+}e^{-tX}\pi^{\circ}\eq{\text{adjunction}}e^{tA^{\dagger}}C^{\dagger}.
\]
At order $s$ the adjoint uses the branch at order $-s-d/2$. The
operator $C=C_{+}$ is Fredholm by Proposition~\ref{prop:dl_observed_elliptic},
and its kernel $\ker C=\ker B_{+}$ is finite dimensional and smooth
by Theorem~\ref{thm:dl_fredholm}. The properties of the group $e^{tA}$,
of its generator and of its spectrum are Proposition~\ref{prop:dl_wave_group}.

For $t\ge2\tau$, 
\[
R_{t}\eq{\text{Prop. }\ref{prop:dl_band_input}}(\pi^{\circ})^{\dagger}e^{\tau X}(e^{(t-2\tau)X}P_{{\rm out}})e^{\tau X}\pi^{\circ}.
\]
The two transported maps $e^{\tau X}\pi^{\circ}$ and $(\pi^{\circ})^{\dagger}e^{\tau X}$
(Proposition~\ref{prop:dl_observation_orders}) gain $d/4$ each
and the middle factor has norm $O(e^{(\gamma^{+}_{1}+\varepsilon)(t-2\tau)})$.
The equilibrium resonance is simple by exponential mixing (Theorem~\ref{thm:dl_exponential_mixing}),
and its compression is $P_{\mathrm{eq}/\mathcal{N}}$ on $L^{2}(\mathcal{N})$
by normalization of the density $d\mu_{M}$. Every other resonance
in $P_{{\rm low}}$ has strictly negative real part by the same mixing
estimate and intrinsic resonant projectors. Let $P_{z_{j}}$ denote
the individual Riesz projections of all resonances in $P_{{\rm low}}$,
including zero, and $N_{j}=(X-z_{j})P_{z_{j}}$ the nilpotent parts,
with $N^{m_{j}}_{j}=0$. On smooth data, 
\begin{align*}
\mathcal{L}^{\mathrm{low}}_{t} & \eq{\text{spectral decomposition}}(\pi^{\circ})^{\dagger}e^{tX}P_{{\rm low}}\pi^{\circ}\\
 & \eq{\text{Jordan expansion}}\sum_{j}e^{tz_{j}}\sum^{m_{j}-1}_{k=0}t^{k}C_{j,k},\qquad C_{j,k}=\frac{1}{k!}(\pi^{\circ})^{\dagger}N^{k}_{j}P_{z_{j}}\pi^{\circ}.
\end{align*}
The fixed-time factorization on the finite low range, with its inverse
group compensating the time shifts, gives bounded factors at every
compatible Sobolev order. In particular these coefficients have finite
rank and smooth kernels. For bounded $t\ge0$, the spherical mean
is locally uniformly bounded at constant Sobolev order by the smooth
pull-back and the spherical average. Subtracting the branches and
finite term shows that $R_{t}$ extends as a strongly continuous family
at that order. This also supplies the bounded-time estimate used in
the uniqueness argument. The uniqueness statement follows from Theorem~\ref{thm:dl_uniqueness},
proved next. 
\end{proof}

\subsection{Uniqueness of $A$ and $C$}

What can we recover from the spherical means alone? The Laplace transform
of \eqref{eq:dl_mean} contains $C(z-A)^{-1}$ together with its reflection.
Separating their frequencies recovers $Ce^{tA}$ up to finitely many
modes. At a common cutoff, evaluation at $t=0$ then determines $C$,
and injectivity on $(\ker C)^{\perp}$ determines the group there.

\begin{cBoxB}[breakable]{}

\begin{thm}[Uniqueness of the wave dynamics]
\label{thm:dl_uniqueness} Suppose that two decompositions of the
same family $(\mathcal{L}_{t})_{t\geq0}$ as in \eqref{eq:dl_mean}
satisfy the domain, Fredholm, invariance, evolution and remainder
conditions of Theorem~\ref{thm:dl_mean}, with common exponents $\gamma^{+}_{1},\gamma^{-}_{0},\gamma^{+}_{0}$
and $\varepsilon>0$ such that $\gamma^{+}_{1}+\varepsilon<\gamma^{-}_{0}-\varepsilon$,
and possibly different frequency cutoffs $b_{1},b_{2}>0$. The finite
terms have the stated exponential-polynomial form with $|\operatorname{Im}z_{j}|<b_{i}$
in decomposition $i$.

Then $A_{1}-A_{2}$ and $C_{1}-C_{2}$ are finite-rank operators with
smooth kernels. If $b_{1}=b_{2}$, then 
\[
C_{1}=C_{2}=C,\qquad A_{1}=A_{2}\quad\text{on }(\ker C)^{\perp}.
\]
\end{thm}

\end{cBoxB}

\begin{proof}[Proof of Theorem~\ref{thm:dl_uniqueness}]
The mean couples a transfer function to its reflection. Subtract
the two descriptions of the same mean. Across the common gap the difference
on one side determines the difference on the other, with poles supplied
only by the finite blocks.

\emph{Continuation.} The analytic semigroup estimate on $e^{itA_{j}}$
in Theorem~\ref{thm:dl_mean} gives 
\begin{equation}
(z-A_{j})^{-1}\eq{\text{Laplace}}i\int^{\infty}_{0}e^{-itz}e^{itA_{j}}\,dt,\qquad\operatorname{Im}z<b_{j}.\label{eq:dl_rotated_resolvent}
\end{equation}
Indeed, $i(z-A_{j})$ is the resolvent denominator for the generator
$iA_{j}$ at $iz$, with $\operatorname{Re}(iz)=-\operatorname{Im}z$.
In particular the norm is bounded by $C/(b_{j}-\operatorname{Im}z)$.
Choose real numbers $\gamma^{+}_{1}+\varepsilon<\ell<\gamma^{-}_{0}-\varepsilon$
and $h>\gamma^{+}_{0}+\varepsilon$, with $\ell$ avoiding the real
parts of the finite-block poles and $h$ to the right of them all.
Put $T_{j}(z)=C_{j}(z-A_{j})^{-1}$, $\mathcal{U}=T_{1}-T_{2}$, and
write $\delta\mathcal{L}^{\mathrm{low}}_{t}=\mathcal{L}^{\mathrm{low}}_{2,t}-\mathcal{L}^{\mathrm{low}}_{1,t}$,
$\delta R_{t}=R_{2,t}-R_{1,t}$. For $\operatorname{Re}z$ near $h$,
subtraction gives in $\mathcal{B}(L^{2}(\mathcal{N}))$ 
\begin{equation}
\mathcal{U}(z)+\mathcal{U}(\bar{z})^{\dagger}\eq{\ref{eq:dl_mean},\text{Laplace}}\widehat{\delta\mathcal{L}^{\mathrm{low}}}(z)+\widehat{\delta R}(z),\label{eq:dl_laplace_difference}
\end{equation}
where hats denote forward Laplace transforms. The finite blocks give
$\widehat{\delta\mathcal{L}^{\mathrm{low}}}$ as a rational function
with finite-rank coefficients. The difference $\delta R_{t}$ is strongly
continuous by the two decompositions and the growth bounds imply that
$\widehat{\delta R}$ is bounded and holomorphic on a neighborhood
of $\ell\le\operatorname{Re}z\le h$.

On a thin neighborhood of the real segment $[\ell,h]$ the left-hand
side is already defined by \eqref{eq:dl_rotated_resolvent}. Thus
\eqref{eq:dl_laplace_difference} holds there by meromorphic continuation
from the right, with any real poles removable. In the upper half of
the strip define $\mathcal{U}$ by subtracting $\mathcal{U}(\bar{z})^{\dagger}$
from the right-hand side. This agrees across the real segment and
with both original resolvent differences near the vertical edges,
by uniqueness of continuation on each edge. The resulting function
has only finitely many poles, all with finite-rank principal parts.

\emph{Liouville's theorem.} The function $\mathcal{U}$ is bounded
outside a compact set: for $\operatorname{Re}z\geq h$ and $\operatorname{Re}z\leq\ell$
by the forward and backward Laplace integrals of the groups; for $\ell\leq\operatorname{Re}z\leq h$
by \eqref{eq:dl_rotated_resolvent} if $\operatorname{Im}z\leq0$,
and then by \eqref{eq:dl_laplace_difference} if $\operatorname{Im}z\geq0$.
Let 
\[
\mathcal{Q}(z)=\sum_{\lambda,k}\frac{\mathcal{U}_{\lambda,k}}{(z-\lambda)^{k}}
\]
 be the finite sum of its principal parts, with coefficients of finite
rank. The function $\mathcal{U}-\mathcal{Q}$ is entire and bounded,
and tends to zero as $z\to+\infty$, hence $\mathcal{U}=\mathcal{Q}$.
For $\operatorname{Re}z\geq h$, $\mathcal{U}$ is the Laplace transform
of $C_{1}e^{tA_{1}}-C_{2}e^{tA_{2}}$. Uniqueness of the Laplace transform
gives 
\begin{equation}
C_{1}e^{tA_{1}}-C_{2}e^{tA_{2}}=\sum_{\lambda,k}\frac{t^{k-1}}{(k-1)!}e^{\lambda t}\mathcal{U}_{\lambda,k},\qquad t\geq0.\label{eq:dl_uniqueness}
\end{equation}

\emph{Groups.} Set $Y_{t}=e^{tA_{1}}-e^{tA_{2}}$ and let $\mathcal{V}_{0}=\sum_{\lambda,k}\operatorname{Ran}\mathcal{U}_{\lambda,k}$,
a finite-dimensional space. At time zero, \eqref{eq:dl_uniqueness}
shows that $C_{1}-C_{2}$ has image in $\mathcal{V}_{0}$, so 
\[
C_{2}Y_{t}\eq{\text{algebra}}C_{1}e^{tA_{1}}-C_{2}e^{tA_{2}}-(C_{1}-C_{2})e^{tA_{1}}
\]
has image in $\mathcal{V}_{0}$ for $t\ge0$. The space $\mathcal{V}=\operatorname{span}_{t\ge0}\operatorname{Ran}Y_{t}$
is contained in $C^{-1}_{2}(\mathcal{V}_{0})$, which is finite dimensional
since $C_{2}$ is Fredholm. For $s,t\ge0$, 
\[
e^{sA_{1}}Y_{t}\eq{\text{group}}Y_{s+t}-Y_{s}e^{tA_{2}}.
\]
Hence $e^{sA_{1}}\mathcal{V}=\mathcal{V}$ by injectivity and finite
dimension; the same holds for $e^{sA_{2}}$ since $Y_{s}$ has image
in $\mathcal{V}$. Inverting the groups gives invariance at negative
times and equality of the two groups on the quotient by $\mathcal{V}$.
Differentiating on the common domain shows that $A_{1}-A_{2}$ has
image in $\mathcal{V}$. If both generators act at all Sobolev orders,
the image on smooth inputs is spanned by smooth vectors by the positive
orders. The finite-rank difference $C_{1}-C_{2}$ has a smooth kernel
by the same regularity argument, using its boundedness at all positive
and negative Sobolev orders. Pairing with a basis of this image gives
functionals continuous at every negative order, hence smooth representing
vectors. The differences $A_{1}-A_{2}$ and $C_{1}-C_{2}$ thus have
smooth finite-rank kernels.

\emph{Fixed cutoff.} If $b_{1}=b_{2}=b$, choose $0<b'<b$ above the
absolute imaginary parts of all the finite-block poles. By \eqref{eq:dl_rotated_resolvent},
$\mathcal{U}$ is holomorphic below height $b'$. Above it the reflected
term and the right-hand side of \eqref{eq:dl_laplace_difference}
are holomorphic. Hence $\mathcal{Q}=0$, and \eqref{eq:dl_uniqueness}
at time zero gives $C_{1}=C_{2}$. On the invariant orthogonal complement
of the kernel, injectivity of $C$ gives equality of the groups for
positive times and by inversion for all times. Differentiating gives
equality of the generators on the common domain. 
\end{proof}

\section{Proof of the Gutzwiller trace formula}\label{sec:dl_gutzwiller}

In this section we study the trace of the geodesic flow and of the
wave group $e^{tA}$. We prove Theorem~\ref{thm:dl_gutzwiller}.
The two factors in \eqref{eq:dl_gutzwiller_remainder} have different
origins: the localization in frequency gives $\langle\omega\rangle^{d}$,
whereas the escape outside the first band gives $e^{(\gamma^{+}_{1}+\varepsilon)T}$.

We assume the spectral gap \eqref{eq:dl_gap} and use the magnetic
representation of Section~\ref{sec:dl_band} and the escape weight
$W$ of \eqref{eq:dl_weight} at radial order zero. We follow the
method of separating a part of the propagator which escapes, and therefore
has no closed cycles, from a part whose trace norm can be estimated.
See \cite{Baladi-Tsujii08}, \cite[Chapter 9]{faure-tsujii_prequantum_maps_12}
and \cite{faure-tsujii_anosov_flows_13}. For flows, two time integrations
make the escape-subtracted propagator trace class. To obtain the orbital
weight of \eqref{eq:dl_gutzwiller}, we construct auxiliary transports
on the smooth contact distribution, without using a Grassmannian extension.

Throughout this section, the results of MVF, AV and CAV cited by their
labels refer to the corresponding chapters of \cite{faure_2026_ruelle_book},
as in Section~\ref{subsec:dl_spectral_proof}. The estimates specific
to the trace argument are proved below.

\subsection{Temporal localization of the propagator}\label{subsec:dl_trace_filter}

The scalar transport gives the flat trace weight. To obtain the weight
of the theorem we also consider transports with coefficients. Let
$\mathcal{V}$ be a separable Hilbert space and consider 
\begin{equation}
V(t)f(p)=b_{t}(p)f(\phi^{t}(p)),\qquad b_{t+s}(p)=b_{t}(p)b_{s}(\phi^{t}(p)).\label{eq:dl_trace_transport}
\end{equation}
 Fix $t_{*}>0$. We assume that this identity holds for all $t,s\ge t_{*}$,
that $b_{t}$ is smooth in $(t,p)$ with values in the trace class
$\mathfrak{S}_{1}(\mathcal{V})$ for $t\ge t_{*}$, with bounded jets
on compact time intervals. The scalar case $b_{t}=1$, $\mathcal{V}=\mathbb{C}$,
gives $V(t)=e^{tX}$. Strong continuity follows by factoring the transport
into the scalar semigroup tensored with the identity and the coefficient
multiplier, continuous in norm on compact time intervals by the packet
bounds and Schur's test.

Write $\mathcal{T}=\mathcal{T}_{M}$ and $P_{g}=P_{T^{*}M}$. All
scalar magnetic operators act on the base variable of $\mathcal{V}$-valued
functions. The exact weighted lift on the ambient space $L^{2}(T^{*}M,d\nu;\mathcal{V})$
is 
\begin{equation}
U(t):=W\mathcal{T}V(t)\mathcal{T}^{-1}P_{g}W^{-1}.\label{eq:dl_trace_lift}
\end{equation}
 This expression means the bounded extension of the operator on compactly
supported magnetic data. It preserves products by \eqref{eq:dl_trace_transport}.
The exact range inverse is $\mathcal{T}^{\dagger}\mathcal{B}^{-1}_{g}P_{g}$,
where $\mathcal{B}_{g}=\mathcal{T}\mathcal{T}^{\dagger}+1-P_{g}$
(AV, (7.4.4)). The lift acts as zero on the kernel
of $WP_{g}W^{-1}$.

Fix an integer $\tau\ge t_{*}+1$. Choose a real, even, nonnegative
$\chi_{0}\in C^{\infty}_{c}(\mathbb{R})$ with integral one, supported
in a sufficiently short interval about zero. Let $l$ vary in a fixed
interval of length $\tau/2$, sufficiently far to the right of $t_{*}$.

\begin{cBoxA}[breakable]{}

\begin{defn}[Temporal filter $F$]
For $\omega\in\mathbb{R}$, let 
\begin{equation}
F=F_{l,\omega}:=\int\chi_{0}(s)e^{-is\omega}U(l+s)\,ds,\qquad\kappa:=\chi_{0}*\chi_{0}.\label{eq:dl_trace_filter}
\end{equation}
 The integral is taken in the strong operator topology.
\end{defn}

\end{cBoxA}

The time filter is bounded but need not be compact: it localizes the
frequency $\boldsymbol{\omega}(\rho)=\rho(X)$ without localizing
the transverse covector. We estimate its kernel with a transverse
weight. Write $q_{\rho}=Q_{M}(\rho)^{1/2}\asymp\langle\rho\rangle^{1/2}$
and set 
\[
r_{s}=d_{g}(\rho',\Psi_{l+s}\rho),\qquad r=\min_{s\in\operatorname{supp}\chi_{0}}r_{s}.
\]
 Here $\Psi_{t}=\Phi^{-t}$ is the packet transport of Section~\ref{sec:dl_fibration}.

\begin{cBoxB}[breakable]{}

\begin{lem}[Column estimate for $F$]
\label{lem:dl_trace_columns}For every $N\ge0$, uniformly in $\omega,\rho$
and $l$ in the fixed interval, 
\begin{equation}
\int(1+r)^{N}\|\langle\delta_{\rho'}|F\delta_{\rho}\rangle\|^{2}_{\mathfrak{S}_{2}(\mathcal{V})}\,d\nu(\rho')\le C_{N}q^{-1}_{\rho}\left\langle \frac{\omega-\boldsymbol{\omega}(\rho)}{q_{\rho}}\right\rangle ^{-N}.\label{eq:dl_trace_columns}
\end{equation}
\end{lem}

\end{cBoxB}

\begin{proof}
The time integration gives a frequency localization of width $q_{\rho}$.
Squaring the kernel and using the overlap of packets at two different
times gives a factor $q^{-1}_{\rho}$, which compensates this width.

Put $\lambda=\boldsymbol{\omega}(\rho)$. On a compact interval of
positive times the centered time derivatives of the lifted kernel
satisfy, for all $j,L$, 
\begin{equation}
\left\Vert \partial^{j}_{t}\left(e^{-it\lambda}\langle\delta_{\rho'}|U(t)\delta_{\rho}\rangle\right)\right\Vert _{\mathfrak{S}_{2}(\mathcal{V})}\le C_{j,L}q^{j}_{\rho}(1+d_{g}(\rho',\Psi_{t}\rho))^{-L}.\label{eq:dl_trace_centered}
\end{equation}
 To see this, first omit the inverse Gram factor in \eqref{eq:dl_trace_lift}.
Differentiating the centered kernel puts $X-i\lambda$ on the input
packet or differentiates the coefficient. In a centered chart, one
derivative on the envelope costs $q_{\rho}$; the variation of $X$
on the packet has size $O(q^{-1}_{\rho})$ and multiplies a covector
of size $O(q^{2}_{\rho})$. The differentiated packet estimates \eqref{eq:dl_packet_derivatives}
and the wave packet and mixed Gram estimates (MVF, Lemmas~5.6.4
and~5.6.5) give for these packets the
rapid graph bound of the scalar propagator (MVF, Corollary~5.6.7).
For the coefficient, test against a unit-norm functional on $\mathfrak{S}_{2}(\mathcal{V})$,
apply the scalar estimate to its jets, and take the supremum. This
gives the Hilbert--Schmidt norm, with no dependence on fiber dimension.
To restore the inverse Gram factor, use its rapidly decreasing kernel
(AV, (7.5.6)). At the intermediate center $\zeta$
use 
\[
\partial_{t}-i\boldsymbol{\omega}(\rho)=(\partial_{t}-i\boldsymbol{\omega}(\zeta))+i(\boldsymbol{\omega}(\zeta)-\boldsymbol{\omega}(\rho)).
\]
 The scale ratio $q_{\zeta}/q_{\rho}$ and the frequency difference
divided by $q_{\rho}$ are polynomially bounded in $1+d_{g}(\rho,\zeta)$
(MVF, (5.6.3), (5.6.4),
(5.6.6)); separate variation of the
covector and variation of $X$. Outside a common chart the base distance
already bounds $q_{\rho}$ polynomially. The weighted kernel has the
additional ratio $W(\rho')/W(\rho)$, of polynomial growth in the
distance to the graph by the moderateness and the escape estimates
of AV, (7.3.20), (7.3.10). All these factors
are absorbed by increasing the initial distance exponent. This proves
\eqref{eq:dl_trace_centered}.

Integrating by parts in \eqref{eq:dl_trace_filter} when $|\omega-\lambda|>q_{\rho}$,
and taking the modulus otherwise, gives for arbitrary $N,L$ 
\begin{equation}
\|\langle\delta_{\rho'}|F\delta_{\rho}\rangle\|_{\mathfrak{S}_{2}}\le C_{N,L}\left\langle \frac{\omega-\lambda}{q_{\rho}}\right\rangle ^{-N}\int_{\operatorname{supp}\chi_{0}}(1+r_{s})^{-L}\,ds.\label{eq:dl_trace_filter_kernel}
\end{equation}
 For $L$ large, the polynomial bound on magnetic ball volumes (MVF,
(5.6.5)) and the triangle inequality give 
\[
\begin{aligned} & \int(1+r)^{N}(1+r_{s})^{-L}(1+r_{v})^{-L}\,d\nu(\rho')\\
 & \qquad\le C_{N}(1+d_{g}(\Psi_{l+s}\rho,\Psi_{l+v}\rho))^{-6}.
\end{aligned}
\]
 Indeed, $1+r\le1+r_{s},1+r_{v}$ and at least one of $r_{s},r_{v}$
is at least half the distance between the two transported centers.
The remaining factors are uniformly integrable. Since $X$ is nonvanishing
on the compact manifold $M$, the base distance along a sufficiently
short orbit arc is at least $c|s-v|$. The scales at bounded times
are comparable to $q_{\rho}$. The base distance estimate of MVF,
(5.6.4), therefore bounds the last expression
by $C(1+q_{\rho}|s-v|)^{-3}$. Its integral over $s,v$ in the fixed
support interval is $O(q^{-1}_{\rho})$. Combining this with \eqref{eq:dl_trace_filter_kernel}
proves \eqref{eq:dl_trace_columns}.
\end{proof}

Let $S$ be the transverse scale in \eqref{eq:dl_weight}. For a fixed
$m>4d+4$ put $w=\langle S\rangle^{-m}$, acting by multiplication
on the ambient magnetic space. The weight $w$ provides integrability
in the transverse variables. At fixed bounded times $S(\Psi_{t}\rho)\asymp S(\rho)$,
and 
\begin{equation}
\frac{\langle S(\rho')\rangle}{\langle S(\rho)\rangle}+\frac{\langle S(\rho)\rangle}{\langle S(\rho')\rangle}\le C(1+r).\label{eq:dl_trace_w_ratio}
\end{equation}
 This is the global transverse distance estimate of AV (the proof
of (7.3.16), with $\alpha=1$).

\begin{cBoxB}[breakable]{}

\begin{lem}[Trace scale $\langle\omega\rangle^{d}$]
\label{lem:dl_trace_scale}For the filter \eqref{eq:dl_trace_filter},
\begin{equation}
\|Fw\|_{2}+\|wF\|_{2}+\|w^{2}Fw^{-1}\|_{2}\le C\langle\omega\rangle^{d/2}.\label{eq:dl_trace_scale}
\end{equation}
 The norms here and below are Schatten norms on the ambient weighted
magnetic representation.
\end{lem}

\end{cBoxB}

\begin{proof}
By \eqref{eq:dl_trace_w_ratio}, the three extra kernel factors are
bounded by $C(1+r)^{2m}w(\rho)$, so only the column estimate is needed.
By \eqref{eq:dl_trace_columns}, the squares of the norms are bounded
by a constant times 
\begin{equation}
\int w(\rho)q^{-1}_{\rho}\left\langle \frac{\omega-\boldsymbol{\omega}(\rho)}{q_{\rho}}\right\rangle ^{-N}\,d\nu(\rho).\label{eq:dl_trace_volume}
\end{equation}
 We used $w^{2}\le w$. In the decomposition $\rho=\lambda\mathcal{A}_{p}+\eta$,
$\eta(X)=0$, one has $q_{\rho}\asymp(\langle\lambda\rangle+|\eta|)^{1/2}$
and $S\asymp|\eta|/q_{\rho}$. The density is equivalent in these
variables to $dp\,d\lambda\,d\eta$. On $|\eta|>\langle\lambda\rangle$,
the integrand in \eqref{eq:dl_trace_volume}, even without the frequency
factor, is bounded by $C\langle\eta\rangle^{-(m+1)/2}$ and the allowed
$\lambda$-interval has length $O(\langle\eta\rangle)$. Integration
in the $2d$ transverse variables is finite since $m>4d+4$. On the
other region, integration in $\eta$ gives $C\langle\lambda\rangle^{d}$.
Thus the remaining integral is bounded by 
\[
C\int_{\mathbb{R}}\langle\lambda\rangle^{d-1/2}\left\langle \frac{\omega-\lambda}{\sqrt{\langle\lambda\rangle}}\right\rangle ^{-N}d\lambda\le C_{N}\langle\omega\rangle^{d}.
\]
 For comparable $\langle\lambda\rangle$ and $\langle\omega\rangle$,
the last profile has integral $O(\sqrt{\langle\omega\rangle})$. Elsewhere
$|\omega-\lambda|$ is comparable to the larger frequency, and a sufficiently
large $N$ gives the same bound. Taking square roots proves the claim.
\end{proof}

\subsection{The local trace formula}\label{subsec:dl_local_trace}

We obtain a local trace formula by removing the part of the propagator
whose escape prevents closed cycles. Fix $a_{0}>\gamma^{+}_{1}$,
the transport, $\tau$ and the interval of filter centers. Choose
$\delta\in(0,1)$ so that $C_{\tau}\delta<e^{a_{0}\tau}$, where $C_{\tau}$
is the unweighted Schur bound of the time-$\tau$ kernel. Then fix
$R$ sufficiently large and $S_{0}$ in \eqref{eq:dl_weight} for
the escape estimates below and the spectral estimates of Section~\ref{subsec:dl_spectral_proof}.
On this fixed realization choose $a>a_{0}$ such that the circle of
radius $e^{a\tau}$ lies in the resolvent set and separates the spectrum
of $U:=U(\tau)$, with exterior Riesz projection $P$. It follows
from the spectral radius formula that, writing $L=U(I-P)$ and $U_{P}=U|_{\operatorname{Ran}P}$,
\begin{equation}
\|L^{n}\|\le Ce^{an\tau},\qquad\|U^{-n}_{P}P\|\le Ce^{-an\tau},\qquad n\ge0.\label{eq:dl_trace_spectral_split}
\end{equation}
 For the scalar propagator, regular cuts in the gap follow from the
annular Fredholm argument in Section~\ref{subsec:dl_spectral_proof}
and spectral mapping for the integer power of $e^{X}$. For auxiliary
transports, Lemma~\ref{lem:dl_trace_aux_radius} will give regular
cuts above $\gamma^{+}_{1}$. On the exterior range the evolution
is a group: for any real $s$, define it there by $U(k\tau+s)U^{-k}_{P}$
for $k$ sufficiently large. The composition rule \eqref{eq:dl_trace_transport}
shows independence of $k$ and the group property. It is strongly
continuous, by the local boundedness and strong continuity of the
transports at admissible times.

\begin{cBoxA}[breakable]{}

\begin{defn}[Flat trace $\Phi_{b}$]
For $t>t_{*}$ define the distribution 
\begin{equation}
\Phi_{b}(t):=\sum_{\gamma}\frac{{\displaystyle \int^{T^{\#}_{\gamma}}_{0}\operatorname{Tr}b_{T_{\gamma}}(\phi^{s}(p_{\gamma}))\,ds}}{|\det(I-P_{\gamma})|}\,\delta_{T_{\gamma}}(t).\label{eq:dl_trace_flat_b}
\end{equation}
 Here $p_{\gamma}\in\gamma$, and the sum includes repetitions with
$T_{\gamma}>t_{*}$. In the scalar case we write $\Phi=\Phi_{1}$.
This is the flat trace, with the time variable included in the restriction
to the diagonal.
\end{defn}

\end{cBoxA}

\begin{cBoxA}[breakable]{}

\begin{defn}[Exterior spectral trace $Z_{b,P}$]
Define the exterior spectral trace $Z_{b,P}$ by 
\[
\langle Z_{b,P},f\rangle:=\operatorname{Tr}\left(\int f(t)U(t)P\,dt\right)
\]
 for smooth compactly supported time tests, using the group on the
exterior range for all real times. The trace class property of the
time integral is proved below.
\end{defn}

\end{cBoxA}

\begin{cBoxB}[breakable]{}

\begin{prop}[Local trace formula at long times]
\label{prop:dl_trace_local}For every fixed compact interval $I\subset\mathbb{R}$,
every $\psi\in C^{\infty}_{c}(I)$, all sufficiently large $T$ and
every $\omega\in\mathbb{R}$, 
\begin{equation}
\left|\langle\Phi_{b}-Z_{b,P},\psi(\cdot-T)e^{-i\omega\,\cdot}\rangle\right|\le C_{a,I}\|\psi\|_{H^{d+1}(\mathbb{R})}\langle\omega\rangle^{d}e^{aT}.\label{eq:dl_trace_local}
\end{equation}
\end{prop}

\end{cBoxB}

We prove the proposition by estimating the two-filter remainder, identifying
its trace, and recomposing arbitrary time tests.

With these fixed parameters, restrict the weighted kernel of $U$
to the set 
\begin{equation}
W(\rho')<\delta W(\rho).\label{eq:dl_trace_mask}
\end{equation}
 Denote the corresponding operator by $D$ and put $B=U-D$. Likewise
let $D_{F}$ be the restriction of the kernel of $F$ to \eqref{eq:dl_trace_mask},
and put $J=F-D_{F}$. All the restrictions are made on the exact ambient
kernels, not on the physical propagator.

The unweighted kernel of $U$ is rapidly decreasing away from the
graph. The ratio of weights in \eqref{eq:dl_trace_lift} is at most
$\delta$ on the mask. Hence Schur's test gives 
\begin{equation}
\|D\|\le C_{\tau}\delta<e^{a_{0}\tau}.\label{eq:dl_trace_D}
\end{equation}
 The constant before $\delta$ is independent of the weight. The same
test bounds $D_{F}$. On the compact interval of positive propagation
times used by the filter and at time $\tau$, AV, (7.3.21),
gives a uniform escape bound $e^{-c_{*}Rt}$ for sufficiently large
$S$. We chose $R$ so that $e^{-c_{*}Rt_{\min}}<\delta/2$, with
$t_{\min}>0$ the least propagation time, and then $S_{0}$ as required
by the weight estimates. At distance $\ell\le\sqrt{S}$ from a graph
point of large transverse scale $S$, AV, (7.3.18), bounds
the logarithmic variation by $C_{R}S^{-\beta/2}\log(2+S)$, where
$\beta>0$ is a common Hölder exponent of the invariant distributions.
Consequently the complement of the mask satisfies 
\begin{equation}
S(\rho)+S(\rho')\le C(1+r)^{2}\label{eq:dl_trace_mask_support}
\end{equation}
 for the filter; for $U$ the same assertion holds with $r=d_{g}(\rho',\Psi_{\tau}\rho)$.
In fact, a sufficiently large $S(\rho)$ and $r\le c\sqrt{S(\rho)}$
would imply \eqref{eq:dl_trace_mask}, and the other endpoint is then
controlled by the global transverse distance estimate. The same mask
works at every time in the filter.

\begin{cBoxB}[breakable]{}

\begin{lem}[Two time integrations]
\label{lem:dl_trace_two_filters}The operators $F^{2}-D^{2}_{F}$
and $BF^{2}$ are trace class and satisfy 
\begin{equation}
\|F^{2}-D^{2}_{F}\|_{1}+\|BF^{2}\|_{1}\le C\langle\omega\rangle^{d}.\label{eq:dl_trace_nuclear}
\end{equation}
\end{lem}

\end{cBoxB}

\begin{proof}
The part of the kernel outside the mask is localized transversely.
We use this property on one factor, and the column estimate on the
two time-integrated factors. From \eqref{eq:dl_trace_mask_support}
any inverse power of $w$ on the support of $B$ or $J$ is bounded
by a power of the distance to the graph or to the union of graphs.
Hence 
\begin{equation}
\|Bw^{-2}\|\le C,\qquad\|Jw^{-1}\|_{2}+\|w^{-1}J\|_{2}\le C\langle\omega\rangle^{d/2}.\label{eq:dl_trace_mask_norms}
\end{equation}
 The first bound uses Schur's test and the fixed-time graph bound.
For the second, on the complementary mask both $w(\rho)^{-1}$ and
$w(\rho')^{-1}$ are bounded by $C(1+r)^{4m}w(\rho)$, by \eqref{eq:dl_trace_mask_support}.
Apply \eqref{eq:dl_trace_columns} and integrate as in \eqref{eq:dl_trace_volume}.
Restricting the kernel of $Fw$ also gives $\|D_{F}w\|_{2}\le\|Fw\|_{2}$.
The exact identities are 
\begin{equation}
\begin{aligned}H_{0}:=F^{2}-D^{2}_{F} & =(Jw^{-1})(wF)+(D_{F}w)(w^{-1}J),\\
BF^{2} & =(Bw^{-2})(w^{2}Fw^{-1})(wF).
\end{aligned}
\label{eq:dl_trace_factorizations}
\end{equation}
 For the cancellations of unbounded multipliers, one may first insert
compact magnetic cutoffs at the interfaces and then remove them, using
convergence in $\mathfrak{S}_{2}$ for the Hilbert--Schmidt factors
and strong convergence for the bounded factors. By the Schatten inequalities,
\[
\begin{aligned}\|H_{0}\|_{1} & \ineq{\ref{eq:dl_trace_factorizations}}\|Jw^{-1}\|_{2}\|wF\|_{2}+\|D_{F}w\|_{2}\|w^{-1}J\|_{2},\\
\|BF^{2}\|_{1} & \ineq{\ref{eq:dl_trace_factorizations}}\|Bw^{-2}\|\|w^{2}Fw^{-1}\|_{2}\|wF\|_{2}.
\end{aligned}
\]
 Equations \eqref{eq:dl_trace_scale} and \eqref{eq:dl_trace_mask_norms}
give \eqref{eq:dl_trace_nuclear}.
\end{proof}

For the spectral part we obtain a trace class estimate without assuming
a kernel localization for $P$.

\begin{cBoxB}[breakable]{}

\begin{prop}[Trace norm of the spectral remainder]
\label{prop:dl_trace_spectral_remainder}For $n\ge1$, the operators
$F^{2}P$ and $H_{n}:=U^{n}F^{2}-D^{n}D^{2}_{F}$ are trace class,
and 
\begin{equation}
\|F^{2}P\|_{1}\le C\langle\omega\rangle^{d},\qquad\|H_{n}-U^{n}F^{2}P\|_{1}\le C\langle\omega\rangle^{d}e^{an\tau}.\label{eq:dl_trace_spectral_remainder}
\end{equation}
\end{prop}

\end{cBoxB}

\begin{proof}
We use two expansions in powers of $D$, which has strictly smaller
spectral radius than the cut. In particular no factor $n$ is lost.
Since the filter commutes with $U,P,L$, iteration of $F^{2}P=UF^{2}U^{-1}_{P}P$
gives 
\begin{equation}
F^{2}P=\sum_{j\ge0}D^{j}BF^{2}U^{-j-1}_{P}P.\label{eq:dl_trace_series_P}
\end{equation}
 The identity follows in operator norm: after $k$ terms the remaining
term is $D^{k}F^{2}U^{-k}_{P}P$, which tends to zero by \eqref{eq:dl_trace_spectral_split}
and \eqref{eq:dl_trace_D}. The series also converges in trace norm,
since 
\[
\begin{aligned}\sum_{j\ge0}\|D^{j}BF^{2}U^{-j-1}_{P}P\|_{1} & \ineq{\ref{eq:dl_trace_spectral_split},\ref{eq:dl_trace_nuclear}}C\langle\omega\rangle^{d}e^{-a\tau}\sum_{j\ge0}(\|D\|e^{-a\tau})^{j}\\
 & \ineq{\ref{eq:dl_trace_D}}C'\langle\omega\rangle^{d}.
\end{aligned}
\]
 This proves the first assertion.

For $n\ge1$, telescoping the difference of $L^{n}$ and $D^{n}$
and using $L-D=B-UP$ gives 
\begin{equation}
H_{n}-U^{n}F^{2}P=L^{n}F^{2}-D^{n}D^{2}_{F}=D^{n}H_{0}+\sum^{n-1}_{j=0}D^{j}(BF^{2}-UF^{2}P)L^{n-1-j}.\label{eq:dl_trace_telescope}
\end{equation}
 The bounds already proved give 
\[
\begin{aligned}\|H_{n}-U^{n}F^{2}P\|_{1} & \ineq{\ref{eq:dl_trace_telescope},\ref{eq:dl_trace_spectral_split}}C\langle\omega\rangle^{d}\left(\|D\|^{n}+e^{a(n-1)\tau}\sum^{n-1}_{j=0}(\|D\|e^{-a\tau})^{j}\right)\\
 & \ineq{\ref{eq:dl_trace_D}}C'\langle\omega\rangle^{d}e^{an\tau}.
\end{aligned}
\]
 As $U^{n}$ is bounded for each $n$, $H_{n}$ is trace class as
well.
\end{proof}

We identify $\operatorname{Tr}H_{n}$ with the flat trace of the transport.
This requires some care: the operator $D^{n}D^{2}_{F}$ need not be
trace class, so one cannot take its ordinary trace and declare it
to be zero.

\begin{cBoxB}[breakable]{}

\begin{lem}[Identification of the trace]
\label{lem:dl_trace_flat_identification}For $n\ge1$, $T=n\tau+2l$,
and $T+\operatorname{supp}\kappa\subset(t_{*},+\infty)$, 
\begin{equation}
\operatorname{Tr}H_{n}=\langle\Phi_{b},\kappa(\cdot-T)e^{-i\omega(\cdot-T)}\rangle.\label{eq:dl_trace_flat_identification}
\end{equation}
\end{lem}

\end{cBoxB}

\begin{proof}
We regularize only the first physical propagator, before applying
the mask. The absence of cycles then identifies the trace through
bounded conjugations on strips of the escape weight.

Choose a smoothing approximate identity $J_{\eta}$ on the physical
base, $\eta\downarrow0$, obtained in charts by Fourier multipliers
$\widehat{h}(\eta D)$, with real even $h\in C^{\infty}_{c}$, $\int h=1$,
and a quadratic partition of unity. Act on half-densities in these
charts and conjugate back to the physical density. Let $U_{\eta}$
be the lift of $J_{\eta}V(\tau)$, and $D_{\eta},B_{\eta}$ the masked
and complementary parts. These kernels obey the fixed-time graph bound
uniformly for $0<\eta\le1$. Indeed, on a demodulated packet of central
covector $\xi$ and scale $q$, regularization acts by a multiplier
of the form $\widehat{h}(\eta(\xi+qv))$. Its derivatives of order
$j$ are bounded by $C_{j}q^{j}\langle\xi+qv\rangle^{-j}$, uniformly
in $\eta$. For $|\xi|\asymp q^{2}$ and $|v|\le cq$, this is uniformly
bounded; outside this region it grows at most polynomially in $v$.
The uniform Schwartz seminorms of Lemma~\ref{lem:dl_packet_derivatives}
are therefore preserved. The same is true for packets away from the
chart cutoff, using their arbitrary tails. The inverse Gram and weight
ratios are handled as in \eqref{eq:dl_trace_centered}. In particular
the complementary kernel again satisfies \eqref{eq:dl_trace_mask_support}
uniformly.

The pointwise convergence of the kernels, domination on compact magnetic
inputs, Schur's test and density give 
\begin{equation}
D_{\eta}\longrightarrow D,\qquad B_{\eta}w^{-2}\longrightarrow Bw^{-2}\quad\text{strongly, with uniform operator bounds}.\label{eq:dl_trace_regularization}
\end{equation}
 Let 
\[
H_{n,\eta}:=U_{\eta}U^{n-1}F^{2}-D_{\eta}D^{n-1}D^{2}_{F}.
\]
 Then 
\begin{equation}
H_{n,\eta}=D_{\eta}H_{n-1}+(B_{\eta}w^{-2})(w^{2}Fw^{-1})(wF)U^{n-1}.\label{eq:dl_trace_Hregularized}
\end{equation}
 For $n=1$ we use $H_{0}$ of \eqref{eq:dl_trace_factorizations}.
All variable factors in \eqref{eq:dl_trace_Hregularized} act to the
left of a fixed trace class operator. By finite rank approximation,
\eqref{eq:dl_trace_regularization} therefore implies $\|H_{n,\eta}-H_{n}\|_{1}\to0$,
at fixed $n,l,\omega$.

Let $V^{\mathrm{mag}}_{\eta}$ be the unweighted magnetic lift of
the whole regularized product $J_{\eta}V(\tau)$ followed by the other
factors. It is trace class: the regularized physical operator has
a smooth kernel with values in $\mathfrak{S}_{1}(\mathcal{V})$, whose
matrix of local Fourier coefficients is absolutely summable in trace
norm. The other physical factors are bounded on unweighted $L^{2}$.
The unweighted lift preserves its trace by the exact range inverse
and cyclicity.

For each $j\in\mathbb{Z}$ let $E_{j}$ be the orthogonal projection
by multiplication on the strip 
\[
j\le\log W/|\log\delta|<j+1.
\]
 Every masked kernel maps a strip only to strips of strictly lower
index, by \eqref{eq:dl_trace_mask}. Thus its finite products have
zero diagonal strip compressions. The weight and its inverse are bounded
on each individual strip. Inserting compact cutoffs at all intermediate
interfaces in the kernel products and then removing them by strong
convergence gives 
\[
E_{j}H_{n,\eta}E_{j}=(W|_{E_{j}})E_{j}V^{\mathrm{mag}}_{\eta}E_{j}(W|_{E_{j}})^{-1}.
\]
 The two trace class operators have absolutely summable diagonal strip
traces, as seen by choosing an orthonormal basis adapted to the strips.
Cyclicity on each strip proves 
\begin{equation}
\operatorname{Tr}H_{n,\eta}=\operatorname{Tr}V^{\mathrm{mag}}_{\eta}.\label{eq:dl_trace_strip}
\end{equation}

By the composition rule and the convolution of the two filters, the
right-hand side of \eqref{eq:dl_trace_strip} is the trace of 
\[
J_{\eta}\int\kappa(t-T)e^{-i\omega(t-T)}V(t)\,dt.
\]
 As $\eta\downarrow0$, it tends to the right-hand side of \eqref{eq:dl_trace_flat_identification}.
Here is the local calculation. In the convention output then input,
the diagonal of $J_{\eta}V(t)$ gives 
\[
\operatorname{Tr}(J_{\eta}V(t))\eq{\ref{eq:dl_trace_transport}}\int_{M}\langle\delta_{\phi^{t}(p)}|J_{\eta}\delta_{p}\rangle\operatorname{Tr}b_{t}(p)\,d\mu_{M}(p).
\]
 The return defect in local coordinates is $\phi^{t}(p)-p$. Near
a periodic orbit, in flow coordinates $(s,z)$, the return defect
has invertible derivative in $(t,z)$ with diagonal blocks $1$ and
$P_{\gamma}-I$; $s$ parametrizes the orbit. Changing variables in
the approximate identity thus gives the Jacobian $|\det(I-P_{\gamma})|^{-1}$.
On the diagonal the density factors cancel. Integration in $s$ over
the primitive period gives the numerator of \eqref{eq:dl_trace_flat_b}.
Outside the periodic orbits the limit vanishes by transversality and
compactness on the fixed time interval. The constants in this limit
need not be uniform as the time interval moves: uniformity has already
been obtained in \eqref{eq:dl_trace_spectral_remainder}. Finally
take the trace norm limit on the left of \eqref{eq:dl_trace_strip}.
\end{proof}

\begin{proof}[Proof of Proposition~\ref{prop:dl_trace_local}]
First test against translates and modulations of $\kappa$. By \eqref{eq:dl_trace_filter}
and \eqref{eq:dl_trace_transport}, the corresponding exterior operator
is $e^{-i\omega T}U^{n}F^{2}P$ at $T=n\tau+2l$; the phase factor
does not change the estimates. Lemma \ref{lem:dl_trace_flat_identification}
and \eqref{eq:dl_trace_spectral_remainder} give the estimate $C\langle\omega\rangle^{d}e^{an\tau}$
for this test. As $l$ ranges in an interval of length $\tau/2$,
the centers $n\tau+2l$ cover all sufficiently large times. The factor
$e^{-2al}$ is bounded on this interval.

Choose an interval about zero on which $\kappa>0$. For a test $\psi$
supported in a smaller compact interval, the function $v=\psi/\kappa$,
extended by zero, is smooth. By Fourier inversion the test is a superposition
of modulations of $\kappa$, with frequencies $\omega-\xi$ and coefficients
proportional to $\widehat{v}(\xi)$. The triangle inequality and $\langle\omega-\xi\rangle^{d}\le C_{d}\langle\omega\rangle^{d}\langle\xi\rangle^{d}$
reduce the bound to 
\[
\begin{aligned}\int\langle\xi\rangle^{d}|\widehat{v}(\xi)|\,d\xi & \ineq{\text{Cauchy--Schwarz}}\|\langle\xi\rangle^{-1}\|_{L^{2}}\|\langle\xi\rangle^{d+1}\widehat{v}\|_{L^{2}}\\
 & \ineq{\text{Plancherel}}C_{I}\|\psi\|_{H^{d+1}}.
\end{aligned}
\]
 The same argument in trace norm, with \eqref{eq:dl_trace_spectral_remainder}
and a bounded group translation on the exterior range, proves the
trace class assertion in the definition of $Z_{b,P}$. A finite partition
of unity on an arbitrary fixed $I$ gives \eqref{eq:dl_trace_local}.
The threshold for $T$ depends on $I$ but not on $\omega$.
\end{proof}

\subsection{The orbital weight of the wave trace}\label{subsec:dl_trace_weights}

We now construct smooth auxiliary transports which correct the weight
of the scalar flat trace $\Phi$ to the weight in \eqref{eq:dl_gutzwiller}.
We will only need a finite number of tensor products. The essential
spectral radius of each auxiliary transport will lie below the first
band.

Write $E=\ker\mathcal{A}$ with its compatible metric of Section~\ref{sec:dl_band},
$L_{t}(p)=d_{p}\phi^{t}|_{E(p)}$, $J_{t}(p)=d_{p}\phi^{t}|_{E_{u}(p)}$,
and 
\[
\Delta_{t}(p)=|\det J_{t}(p)|,\qquad u_{t}(p)=\|J_{t}(p)^{-1}\|.
\]
 The determinants between fibers use their metric densities. The symplecticity
of $L_{t}$ gives $|\det L_{t}|=1$. There are constants $C,\lambda>0$
with $u_{t}\le Ce^{-\lambda t}$. The product of $\Delta_{t}$ and
$\Delta_{s}$ along an orbit is $\Delta_{t+s}$.

At a return of period $t=T_{\gamma}$ let $J=J_{t}(p)$, $D_{\gamma}=|\det(I-P_{\gamma})|$
and $c_{\gamma}=\det(I-J^{-1})$. The invariant Lagrangian splitting
identifies the stable return with $(J^{-1})^{*}$, and gives 
\begin{equation}
D_{\gamma}=|\det J|c^{2}_{\gamma},\qquad\frac{|\det J|^{-1/2}}{\sqrt{D_{\gamma}}}=\frac{c_{\gamma}}{D_{\gamma}}.\label{eq:dl_trace_det}
\end{equation}
 Here $c_{\gamma}>0$: the eigenvalues of $J^{-1}$ have modulus strictly
less than one, and $\det(I-zJ^{-1})$ is real and nonzero on $0\le z\le1$.
Thus we have to multiply the scalar orbital weight by $c_{\gamma}$.
The unstable subbundle is only Hölder continuous, so we first construct
a transport on the smooth bundle $E$.

\begin{cBoxB}[breakable]{}

\begin{lem}[A trace class transport on the contact fibers]
\label{lem:dl_trace_vertical}There is a transport $K_{t}(p)$ of
trace class operators from the fiber over $\phi^{t}(p)$ to the fiber
over $p$, for $t\ge2$, with the composition rule \eqref{eq:dl_trace_transport},
such that 
\begin{equation}
\|K_{t}(p)\|_{1}\le C\Delta_{t}(p)^{-1},\qquad\operatorname{Tr}K_{T_{\gamma}}(p)=D^{-1}_{\gamma}\quad(p\in\gamma,\ T_{\gamma}\ge2).\label{eq:dl_trace_vertical}
\end{equation}
 In pairs of smooth local frames its kernels are smooth, with Schwartz
bounds for all jets on compact admissible time intervals. After the
fixed-space embedding below, the blocks are smooth in trace norm.
\end{lem}

\end{cBoxB}

\begin{proof}
We use the linear cotangent lift of $L_{t}$ in the fibers, a Gaussian
transform at fixed scale and a quadratic escape weight. This avoids
differentiating the invariant Hölder bundles.

Put $\widetilde{L}_{t}=L_{t}\oplus(L^{-1}_{t})^{*}$ on $E\oplus E^{*}$.
For a large fixed $b_{0}>0$ let 
\[
Q_{p}(z)=\int^{b_{0}}_{0}(|\widetilde{L}_{s}(p)z|^{2}-|\widetilde{L}_{-s}(p)z|^{2})\,ds.
\]
 This is a smooth quadratic form. The hyperbolic splitting and uniform
transversality give, for $b_{0}$ large, $|\widetilde{L}_{b_{0}}z|^{2}+|\widetilde{L}_{-b_{0}}z|^{2}\ge3|z|^{2}$:
the two expanding components in the positive and negative directions
control the whole vector. Differentiating along the cocycle subtracts
$2|z|^{2}$ from this sum. Integrating the resulting bound along the
orbit, using bounded distortion on the first and last half units of
time, yields 
\begin{equation}
Q_{\phi^{t}(p)}(\widetilde{L}_{t}z)-Q_{p}(z)\ge c(|z|^{2}+|\widetilde{L}_{t}z|^{2}),\qquad t\ge1.\label{eq:dl_trace_vertical_escape}
\end{equation}

Write $n_{E}=2d$. In each contact fiber use the normalized packets
\[
g_{z}(v)=\pi^{-n_{E}/4}e^{-|v-a|^{2}/2+i\xi(v-a)},\qquad z=(a,\xi),\qquad d\nu_{E}(z)=(2\pi)^{-n_{E}}da\,d\xi.
\]
 They satisfy the usual resolution of identity on $L^{2}(E_{p})$.
On the ambient Hilbert fibers $L^{2}(E_{p}\oplus E^{*}_{p},d\nu_{E})$,
define directly the kernel 
\begin{equation}
\langle\delta_{z}|K_{t}(p)\delta_{z'}\rangle=e^{\alpha(Q_{p}(z)-Q_{y}(z'))}\langle g_{z}|L^{\circ}_{t}g_{z'}\rangle,\qquad y=\phi^{t}(p).\label{eq:dl_trace_vertical_kernel}
\end{equation}
 We use a small fixed $\alpha>0$. No unbounded conjugation is assumed
to act on all of $L^{2}$.

For a linear map $L$ of determinant of modulus one, completing the
square gives 
\begin{equation}
|\langle g_{z}|L^{\circ}g_{z'}\rangle|=\frac{2^{n_{E}/2}}{\sqrt{\det(I+L^{\dagger}L)}}e^{-\frac{1}{2}\operatorname{dist}((z,z'),\operatorname{Graph}(L\oplus(L^{-1})^{*}))^{2}}.\label{eq:dl_trace_vertical_gaussian}
\end{equation}
 In fact the position part of the exponent is $\min_{v}(|v-a|^{2}+|Lv-a'|^{2})$;
the frequency part is $\langle\xi-L^{*}\xi'|(I+L^{\dagger}L)^{-1}(\xi-L^{*}\xi')\rangle$.
They are the squared distances to the two graphs in orthogonal position
and frequency coordinates. The prefactor is the Gaussian integral
with quadratic form $I+L^{\dagger}L$. On the graph of $\widetilde{L}_{t}$
the exponent of the escape weight is negative by \eqref{eq:dl_trace_vertical_escape}.
Decompose $(z,z')$ orthogonally into its graph and normal components.
The forms $Q_{p}$ have uniformly bounded norm; Young's inequality
bounds the mixed terms by half the negative graph term plus a constant
times the squared normal distance. Choose $\alpha$ small compared
with the latter constant. Equations \eqref{eq:dl_trace_vertical_kernel}
and \eqref{eq:dl_trace_vertical_gaussian} then give the bound 
\[
C\,\frac{e^{-c'(|z|^{2}+|z'|^{2})}}{\sqrt{\det(I+L^{\dagger}_{t}L_{t})}}
\]
 uniformly for $t\ge1$. Since the product of the $d$ largest singular
values of $L_{t}$ dominates $\Delta_{t}$, integration gives $\|K_{t}(p)\|_{2}\le C\Delta_{t}(p)^{-1}$.
The weights cancel at the intermediate fiber in a product of two such
kernels, and the Gaussian resolution of identity gives the exact composition
rule. For $t,s\ge1$ it is justified by the integrable Gaussian bounds
just proved. Consequently 
\[
\begin{aligned}\|K_{t}(p)\|_{1} & \ineq{\text{Schatten}}\|K_{t/2}(p)\|_{2}\|K_{t/2}(\phi^{t/2}(p))\|_{2}\\
 & \le C\Delta_{t/2}(p)^{-1}\Delta_{t/2}(\phi^{t/2}(p))^{-1}=C\Delta_{t}(p)^{-1},\qquad t\ge2.
\end{aligned}
\]
 On a compact time interval, derivatives in smooth local frames of
the Gaussian kernel have polynomial factors times a Gaussian with
strictly positive decay. Thus the kernels are smooth in Hilbert--Schmidt
norm; the half-time factorization makes them smooth in trace norm.

At a return, the trace of this product of two Hilbert--Schmidt operators
is the integral of its diagonal kernel. In \eqref{eq:dl_trace_vertical_kernel}
the weights cancel on the diagonal. Insert $e^{-\eta|\xi|^{2}/2}$,
$\eta\downarrow0$, in this integral and use Fubini, which is justified
since $P_{\gamma}-I$ is invertible. Integration in $\xi$ with density
$(2\pi)^{-n_{E}}d\xi$ gives an approximate identity of mass one at
$(P_{\gamma}-I)v$; integration of the packet amplitudes in $a$ gives
$e^{-|(P_{\gamma}-I)v|^{2}/4}$. The change of variable $(P_{\gamma}-I)v$
yields $|\det(I-P_{\gamma})|^{-1}$ in the limit. The removal of the
regularization on the diagonal is justified by \eqref{eq:dl_trace_vertical_gaussian}
and the Gaussian bound. This proves the trace identity in \eqref{eq:dl_trace_vertical}.
\end{proof}

Let $\mathfrak{o}$ be the complexified orientation line of $E_{u}$,
with its flat transport $o_{t}(p)$ from $\phi^{t}(p)$ to $p$. This
is a smooth flat line bundle: the signs of changes of continuous local
frames are locally constant. Its holonomy at a return is $\operatorname{sgn}\det J$.
For $1\le k\le d$ set 
\begin{equation}
B_{k,t}(p):=o_{t}(p)\otimes\Lambda^{d-k}L_{t}(p)^{*}\otimes K_{t}(p).\label{eq:dl_trace_cocycle}
\end{equation}
 They obey \eqref{eq:dl_trace_transport}. In a metric making the
two invariant subspaces orthogonal, for large $t$ the $d-k$ largest
singular values of $L_{t}$ come from the unstable block. Their product
is bounded by $\Delta_{t}u^{k}_{t}$. The passage to the smooth metric
costs only a uniform factor, by transversality. Using \eqref{eq:dl_trace_vertical}
and the finite dimension of the exterior powers, we obtain 
\begin{equation}
\|B_{k,t}(p)\|_{1}\le Cu_{t}(p)^{k}.\label{eq:dl_trace_cocycle_bound}
\end{equation}
 These operators can be regarded as coefficients on a fixed Hilbert
space: take local orthonormal frames in a finite cover, and embed
each fiber isometrically by a quadratic partition of unity into the
direct sum of the coordinate Hilbert spaces. The embeddings and their
adjoints cancel in the intermediate fiber of a product. Trace norms
and return traces are preserved. Smoothness in trace norm follows
by writing each block of the kernel in its two local frames and differentiating
the Gaussian formula, as in the proof of Lemma~\ref{lem:dl_trace_vertical}.
This does not require differentiability in operator norm of the unitary
coordinate changes on all of $L^{2}$.

At a return, put $s_{k}=\operatorname{Tr}\Lambda^{k}J^{-1}$, $s_{0}=1$,
and $r_{k}=\operatorname{Tr}B_{k,T_{\gamma}}(p)$. By \eqref{eq:dl_trace_cocycle}
and \eqref{eq:dl_trace_vertical}, $r_{k}$ is independent of $p\in\gamma$.
The symplectic decomposition of the return gives 
\begin{equation}
c_{\gamma}=\sum^{d}_{k=0}(-1)^{k}s_{k},\qquad r_{k}=\frac{\sum^{d-k}_{j=0}s_{k+j}s_{j}}{c^{2}_{\gamma}},\qquad1\le k\le d.\label{eq:dl_trace_inversion}
\end{equation}
 Indeed, the trace of the exterior power of degree $d-k$ of $J\oplus(J^{-1})^{*}$
is $\det J\sum^{d-k}_{j=0}s_{k+j}s_{j}$ by duality of complementary
exterior powers. The orientation factor cancels the sign of $\det J$,
and \eqref{eq:dl_trace_det} gives the denominator.

The map $s\mapsto r$ in \eqref{eq:dl_trace_inversion} is analytic
near zero with derivative the identity. Its inverse therefore expresses
$c_{\gamma}$ as an analytic function of $r$: 
\begin{equation}
c_{\gamma}=1+\sum_{|\beta|\ge1}a_{\beta}r^{\beta},\qquad a_{\beta}\in\mathbb{Z}.\label{eq:dl_trace_analytic_series}
\end{equation}
 The integrality follows by solving $s_{k}=r_{k}c^{2}_{\gamma}-\sum_{j\ge1}s_{k+j}s_{j}$
degree by degree, with $s_{k}$ of zero constant term for $k>0$.
At each degree the right-hand side depends on the lower degrees already
found, and has integer coefficients. Convergence holds near zero.
Since $|s_{k}|\le\binom{d}{k}u^{k}_{t}$ at a return, hyperbolicity
selects this local inverse for all sufficiently long returns. In particular
the coefficients have an exponential majorant by Cauchy's estimates.

For a multi-index $\beta$ let 
\[
B_{\beta,t}=\bigotimes^{d}_{k=1}B^{\otimes\beta_{k}}_{k,t},\qquad m(\beta)=\sum^{d}_{k=1}k\beta_{k}.
\]
 Its return trace is $r^{\beta}$, and its trace norm is bounded by
$C_{\beta}u^{m(\beta)}_{t}$. For each integer $N_{0}\ge1$ keep the
terms with $1\le m(\beta)\le N_{0}$. The tail of \eqref{eq:dl_trace_analytic_series}
is bounded by $C_{N_{0}}e^{-(N_{0}+1)\lambda t}$ at every sufficiently
long return: choose a small $v_{0}$ so that the series majorized
by $\sum|a_{\beta}|C^{|\beta|}v^{m(\beta)}_{0}$ converges, and extract
$(u_{t}/v_{0})^{N_{0}+1}$ from the tail. Thus the difference of the
wave orbital distribution $G_{0}$ in \eqref{eq:dl_gutzwiller} and
\begin{equation}
\Phi+\sum_{1\le m(\beta)\le N_{0}}a_{\beta}\Phi_{B_{\beta}}\label{eq:dl_trace_corrected_orbits}
\end{equation}
 is, at large times, a signed measure bounded in total variation by
$C_{N_{0}}e^{-(N_{0}+1)\lambda t}\Phi$. We will use the bounded local
mass of $\Phi$ below.

\begin{cBoxB}[breakable]{}

\begin{lem}[Essential radius of an auxiliary transport]
\label{lem:dl_trace_aux_radius}Suppose $b_{t}$ is a smooth trace
class coefficient as in \eqref{eq:dl_trace_transport} with $\|b_{t}(p)\|\le Cu_{t}(p)$
for all sufficiently large $t$. For the escape order sufficiently
large, 
\begin{equation}
r_{\mathrm{ess}}(V(\tau))\le e^{\gamma^{+}_{1}\tau}\label{eq:dl_trace_aux_radius}
\end{equation}
 on $\mathcal{H}^{0}_{W}(M;\mathcal{V})$ for every admissible large
integer $\tau$. The same bound holds for its ambient lift $U(\tau)$.
In particular its exterior projection above a regular cut $a>\gamma^{+}_{1}$
has finite rank.
\end{lem}

\end{cBoxB}

\begin{proof}
The principal normal transport has norm comparable to the inverse
square root of the unstable Jacobian. Multiplying it by the coefficient
$b_{t}$ at the same base point gives the rate of the first excited
normal band, rather than a product of two separate maximal rates.

We first record the essential norm estimate for a smooth finite matrix
coefficient: 
\begin{equation}
\begin{split}\|[V(t)]\|\le{} & C\sup_{p}\big(\Delta_{t}(p)^{-1/2}\|b_{t}(p)\|\big)\\
 & +C_{\nu}e^{(\gamma^{+}_{1}+\nu)t}\sup_{p}\|b_{t}(p)\|,\qquad\nu>0.
\end{split}
\label{eq:dl_trace_aux_essential}
\end{equation}
 Here brackets denote the class modulo compact operators, in the norm
induced by the weighted magnetic realization. We give details of the
multiplication by a variable coefficient, which is important for the
first supremum.

For a smooth multiplier $c$, its magnetic lift, modulo compact operators,
is multiplication by $c$ evaluated at the base point of the packet,
followed by the magnetic range projection. Indeed the difference of
these two multiplications before the inverse Gram contains $c(p)-c(\pi_{M}(\rho'))$
on the output packet. In centered position coordinates $p=p'+v/q_{\rho'}$,
$p'=\pi_{M}(\rho')$, the function $q_{\rho'}(c(p)-c(p'))$ is bounded
by $C|v|$. Its derivatives of order $j\ge1$ are bounded by $C_{j}q^{1-j}_{\rho'}\|c\|_{C^{j}}$.
With the packet moments of Lemma~\ref{lem:dl_packet_derivatives},
these bounds control the differentiated envelope in every fixed Schwartz
seminorm. The mixed Gram estimate (MVF, Lemma~5.6.5)
then gives $C_{L}q^{-1}_{\rho'}(1+d_{g}(\rho',\rho))^{-L}$ after
restoring the inverse Gram and the weights. Truncating $q_{\rho'}$
at a large radius gives a Hilbert--Schmidt operator in finite dimension
and the tail tends to zero in norm by Schur's test. The same calculation
gives compactness of the commutator of magnetic multiplication by
$c$ with the range projector. The argument applies to finite matrix
coefficients as well. In particular the essential norm of physical
multiplication is at most $\sup\|c\|$: on the weighted magnetic range
use the orthogonal projection onto that closed subspace to compare
approximations by compact operators, not the possibly nonorthogonal
conjugated range projection.

Apply the degree-zero global Taylor estimate of CAV (Theorem~8.5.22)
to the scalar propagator. Its error, multiplied by $b_{t}$, has essential
norm bounded by the second term of \eqref{eq:dl_trace_aux_essential}.
For its principal term, first let $c(p)>0$ be a smooth scalar majorant
of $\|b_{t}(p)\|$ within an arbitrary positive margin and factor
$b_{t}=(b_{t}/c)c$. The first multiplier has essential norm at most
one by the preceding argument. For the second, in the normal quantization
with radius $B$ fixed and frequency cutoff $\Omega$, replace $c$
at the output by $c$ at the base of the normal foot. Modulo compact
operators, the error is $O_{c,B,t}(\Omega^{-1/2})$ in norm, since
the base displacement in a fixed scaled normal ball is $O(B/\sqrt{\Omega})$.
Here the continuity of the truncated quantization and its elementary
factors are those of CAV, Proposition~8.5.2
and Theorem~8.5.10. The commutator
with the magnetic projector is compact as proved above. At fixed $B,t$
take $\Omega\to\infty$ first. The resulting normal symbol is the
degree-zero transport multiplied by $c(p)$. Its norm is at most a
constant times $\sup_{p}c(p)\Delta_{t}(p)^{-1/2}$, by the half-density
factor (8.4.2) of CAV and the uniform weighted
norms in the proof of Proposition~8.4.5
there. In fact the output is over $p$, the input is over $\phi^{t}(p)$,
and symplectic duality between the stable and unstable subspaces identifies
the expanding normal map with $J_{t}(p)^{*}$, with uniformly equivalent
norms at the endpoints. At fixed $t$, the output multiplier on the
normal foot is continuous and homogeneous on the compact unit-frequency
slice, so the multiplied symbol satisfies CAV, (8.5.15).
The normal quantization bound of CAV, (8.5.16),
has a constant independent of $B,t$ and of the continuity modulus
of the truncated symbol. Now remove the normal truncation by the approximation
of CAV, (8.5.38); its error is multiplied
by $\sup c$. Let the margin of the smooth majorant tend to zero.
This proves \eqref{eq:dl_trace_aux_essential} for a finite matrix
coefficient. No bound on its derivatives uniform in $t$ is needed,
since the microlocal limits are taken at fixed $t$.

For a general trace class coefficient take constant finite rank orthogonal
projections $Q_{j}$ increasing strongly to the identity of $\mathcal{V}$.
For fixed $t$, the coefficients $Q_{j}b_{t}Q_{j}$ and their derivatives
converge uniformly in operator norm on the compact base: the sets
of values of each jet and their adjoints are compact sets of compact
operators. The bounded-time kernel estimates and Schur's test imply
convergence in the anisotropic operator norm. These bounds are independent
of the matrix size, by taking operator norms in the kernel estimates.
The same is true of \eqref{eq:dl_trace_aux_essential} for the finite
dimensional compressions. Passing to the limit proves \eqref{eq:dl_trace_aux_essential}
in the infinite dimensional case. In particular we have not tensorized
a scalar compact error with an infinite dimensional identity.

By the definition of the band exponents \eqref{eq:dl_band_exponents}
and the degree-one normal transport norm, $\sup_{p}\Delta_{t}(p)^{-1/2}u_{t}(p)$
grows at most as $C_{\nu}e^{(\gamma^{+}_{1}+\nu)t}$. In the second
term of \eqref{eq:dl_trace_aux_essential} use $\sup_{p}u_{t}(p)\le Ce^{-\lambda t}$.
The composition rule at times $n\tau$ and the spectral radius formula
in the Calkin algebra give 
\[
r_{\mathrm{ess}}(V(\tau))\ineq{\ref{eq:dl_trace_aux_essential}}e^{(\gamma^{+}_{1}+\nu)\tau}.
\]
 Let $\nu\downarrow0$. The ambient lift adds a zero operator on the
complementary range, hence has the same essential spectral radius.
Outside the essential disk the spectrum consists of isolated eigenvalues
of finite algebraic multiplicity, by analytic Fredholm theory (the
index is zero by continuation from infinity). This gives the last
assertion.
\end{proof}

\subsection{The trace of the wave group $e^{tA}$}\label{subsec:dl_trace_wave}

We finish by identifying the exterior scalar trace with the wave trace
and applying the local trace formula to the finitely many auxiliary
coefficients.
\begin{proof}[Proof of Theorem~\ref{thm:dl_gutzwiller}]
Fix $\varepsilon>0$, reducing it if necessary so that $\gamma^{+}_{1}+\varepsilon<c_{-}$
and $\gamma^{+}_{1}+\varepsilon<0$, where $c_{-}$ is the lower cut
of the first band in \eqref{eq:dl_cuts} for the fixed realization
of $A$. Choose $\gamma^{+}_{1}<a_{0}<\gamma^{+}_{1}+\varepsilon$.
Take $N_{0}$ large enough that $-(N_{0}+1)\lambda<a_{0}$. Use the
finite list of coefficients from \eqref{eq:dl_trace_corrected_orbits}.
Choose the magnetic metric, a sufficiently large fixed integer $\tau$,
the time filter, $\delta$, and then the escape order $R$ and scale
$S_{0}$ as in Section~\ref{subsec:dl_local_trace}, for this finite
list and the scalar transport. Increasing the escape order does not
change the given realization of the signed band spaces, by Proposition~\ref{prop:dl_band_input}.
There exists a common regular cut 
\begin{equation}
-(N_{0}+1)\lambda<a_{0}<a<\gamma^{+}_{1}+\varepsilon\label{eq:dl_trace_final_cut}
\end{equation}
 for the scalar and all auxiliary time-$\tau$ operators: the scalar
gap contains at most finitely many exceptional radii on a compact
subinterval by Proposition~\ref{prop:dl_band_input}, and the auxiliary
radii have the same property by Lemma~\ref{lem:dl_trace_aux_radius}.
We apply Proposition~\ref{prop:dl_trace_local} with this cut. For
the scalar exterior projection $P$, both signed bands are included;
the remaining exterior space has finite dimension. The cutoff $b$
used to define $A$ stays fixed.

\emph{The exterior scalar trace.} On the positive-frequency band,
the exact conjugation \eqref{eq:dl_wave_group} identifies the time
group with $e^{tA}$ on $(\ker C)^{\perp}$. At radial order zero
on $M$ the isomorphism \eqref{eq:dl_state_space} uses $\mathcal{H}^{-d/4}(\mathcal{N})$.
For a compactly supported smooth time test, integration by parts in
the group shows that its integral maps to the domain of every power
of $A$, which is the corresponding Sobolev space by Proposition~\ref{prop:dl_wave_group}
and its domain assertions. The resulting Sobolev inclusions of sufficiently
large gain are trace class on the compact $\mathcal{N}$. Factoring
the smoothed operator through a common higher Sobolev order and using
cyclicity of trace with the inclusions shows that the trace is independent
of the initial Sobolev order. In particular it is the trace on $L^{2}(\mathcal{N})\cap(\ker C)^{\perp}$.
The artificial extension of $A$ on $\ker C$ is not used.

By time reversal \eqref{eq:dl_time_reversal} and the duality of Proposition~\ref{prop:dl_band_input},
the negative-frequency contribution is the conjugate of this distribution
(on a complex test $f$, it is $\overline{\langle Z_{A},\overline{f}\rangle}$).
Thus, writing $X_{\mathrm{fin}}$ for the generator on the finite
scalar exterior block, we have 
\begin{equation}
Z_{1,P}=2\operatorname{Re}Z_{A}+\operatorname{Tr}e^{tX_{\mathrm{fin}}},\qquad Z_{A}(t)=\operatorname{Tr}_{(\ker C)^{\perp}}(e^{tA}).\label{eq:dl_trace_scalar_exterior}
\end{equation}

\emph{Local mass of the scalar flat trace.} We need to control the
error of the finite orbital expansion. The measure $\Phi$ is positive,
and has bounded mass on translates of any fixed compact interval.
To see this, first the two band groups decay by Proposition~\ref{prop:dl_band_input}
and the interior powers decay by \eqref{eq:dl_trace_spectral_split}.
The finite remaining exterior group is bounded forward in time: its
only nondecaying resonance is the simple equilibrium resonance, by
Theorem~\ref{thm:dl_exponential_mixing}, as in the proof of Theorem~\ref{thm:dl_mean}.
It follows that $\sup_{n\ge0}\|U^{n}\|<\infty$ in the scalar realization.
Apply \eqref{eq:dl_trace_spectral_remainder} and \eqref{eq:dl_trace_flat_identification}
at $\omega=0$. We obtain a uniform bound on $\langle\Phi,\kappa(\cdot-T)\rangle$
for all large $T$. Since $\kappa$ is positive on an interval about
zero, a finite covering gives the asserted local mass bound. This
argument uses only the scalar trace formula and precedes the orbital
correction.

\emph{Correction of the orbital weight and the spectrum.} By \eqref{eq:dl_trace_corrected_orbits}
and the preceding mass bound, 
\begin{equation}
G_{0}=\Phi+\sum_{1\le m(\beta)\le N_{0}}a_{\beta}\Phi_{B_{\beta}}+\mathcal{E}_{N_{0}},\qquad|\mathcal{E}_{N_{0}}|(T+I)\le C_{N_{0},I}e^{-(N_{0}+1)\lambda T}.\label{eq:dl_trace_orbit_error}
\end{equation}
 The identity is at sufficiently large times; the error distribution
can be defined by difference at the other positive times. Each auxiliary
transport has a finite exterior block by \eqref{eq:dl_trace_cocycle_bound}
and Lemma~\ref{lem:dl_trace_aux_radius}. Denote by $X_{\beta,a}$
the generator of its exterior finite dimensional group, constructed
after \eqref{eq:dl_trace_spectral_split}. Apply \eqref{eq:dl_trace_local}
to each term of \eqref{eq:dl_trace_orbit_error}, and to the scalar
trace use \eqref{eq:dl_trace_scalar_exterior}. We get 
\begin{equation}
G_{0}=2\operatorname{Re}Z_{A}+E_{\varepsilon}+R_{\varepsilon},\qquad E_{\varepsilon}(t)=\operatorname{Tr}e^{tX_{\mathrm{fin}}}+\sum_{1\le m(\beta)\le N_{0}}a_{\beta}\operatorname{Tr}e^{tX_{\beta,a}}.\label{eq:dl_trace_E}
\end{equation}
 The trace of the exponential of a finite matrix is the sum of $e^{tz_{j}}$
with algebraic multiplicities, since all positive powers of the nilpotent
part of a Jordan block have zero trace. The coefficients $a_{\beta}$
are integers by \eqref{eq:dl_trace_analytic_series}; hence $E_{\varepsilon}$
has the form announced in Theorem~\ref{thm:dl_gutzwiller}. Every
eigenvalue appearing in this finite sum has real part greater than
$a$. The correction is made for this fixed margin, and may depend
on it.

The sum of the finitely many local remainders in \eqref{eq:dl_trace_local},
together with \eqref{eq:dl_trace_orbit_error} (use the Sobolev bound
on $\|\psi\|_{\infty}$), gives 
\[
\begin{aligned}|\langle R_{\varepsilon},\psi(\cdot-T)e^{-i\omega\,\cdot}\rangle| & \ineq{\ref{eq:dl_trace_local},\ref{eq:dl_trace_orbit_error}}C_{\varepsilon,I}\|\psi\|_{H^{d+1}}\left(\langle\omega\rangle^{d}e^{aT}+e^{-(N_{0}+1)\lambda T}\right)\\
 & \ineq{\ref{eq:dl_trace_final_cut}}C'_{\varepsilon,I}\|\psi\|_{H^{d+1}}\langle\omega\rangle^{d}e^{(\gamma^{+}_{1}+\varepsilon)T}.
\end{aligned}
\]
 This proves \eqref{eq:dl_gutzwiller_remainder}, in fact with the
indicated Sobolev norm of the test on each fixed support interval.
The identity on $(0,+\infty)$ is obtained by defining the remainder
by difference there. No estimate at small times is required.
\end{proof}

\begin{rem}[Time-frequency representation of the remainder]
Let $\theta$ be a fixed smooth function vanishing near $t=0$ and
equal to one at large positive times. Extend $\theta R_{\varepsilon}$
by zero to $\mathbb{R}$. Its temporal Gaussian transform, with the
Euclidean metric on $T^{*}\mathbb{R}$, satisfies 
\[
\left|\left\langle \theta R_{\varepsilon},e^{-(t-T)^{2}/2}e^{-i\omega(t-T)}\right\rangle \right|\le C_{\varepsilon}\langle\omega\rangle^{d}e^{(\gamma^{+}_{1}+\varepsilon)T},\qquad T\ge0.
\]
 Indeed a partition into translates of a fixed compact time interval
reduces this to \eqref{eq:dl_gutzwiller_remainder} and the Sobolev
estimate just proved. The local norms of the translated Gaussian amplitudes
decrease as $Ce^{-c(T_{j}-T)^{2}}$; the sum of these factors multiplied
by $e^{(\gamma^{+}_{1}+\varepsilon)T_{j}}$ is bounded by a constant
times $e^{(\gamma^{+}_{1}+\varepsilon)T}$. On the finitely many small
positive time intervals the trace class filter estimates on the exterior
group and the locally finite orbital measures give the same frequency
cost. Conversely, for a compact time test one divides its amplitude
by the centered Gaussian and uses Fourier inversion. Thus the two
formulations give the same independent large-time and frequency estimate.
\end{rem}

\section{The case of constant curvature}\label{sec:dl_discussion}

In this section we study the case of constant sectional curvature
$-\kappa^{2}$, $\kappa>0$. We compute the expansion rate $k$, the
wave generator $A$, the damping operator $D=-(A+A^{\dagger})$ and
the dynamical Laplacian $\Delta_{\mathrm{dyn}}=A^{\dagger}A$ above
a sufficiently large frequency cutoff, and we compare them with Theorem~\ref{thm:dl_generator}.
It will be used as a test of the general formula \eqref{eq:dl_generator}
for $A$.

For constant curvature $-\kappa^{2}$, the unstable Jacobi evolution
expands the projected density by $J_{u}(t,p)=e^{d\kappa t}$, hence
$k(p)=d\kappa$. The normal coefficient \eqref{eq:dl_geometric_amplitude}
on the positive branch is $c_{d}(4\pi\kappa/r)^{d/2}e^{-i\pi d/4}$,
and the term of order zero in $A$ is $-d\kappa/2$. The corresponding
high-frequency model is 
\[
A=-\frac{d\kappa}{2}+i\sqrt{\Delta_{\mathcal{N}}-\frac{d^{2}\kappa^{2}}{4}},\qquad D=d\kappa I,\qquad\Delta_{\mathrm{dyn}}=A^{\dagger}A=\Delta_{\mathcal{N}}
\]
on the high-frequency subspace. On a Laplace eigenspace with eigenvalue
$\lambda>d^{2}\kappa^{2}/4$, the positive frequency is $\nu=\sqrt{\lambda-d^{2}\kappa^{2}/4}$.
The condition $\nu>b$ therefore reads $\lambda>b^{2}+d^{2}\kappa^{2}/4$.
The radial spherical mean equation is 
\[
\partial^{2}_{t}\mathcal{L}_{t}+d\kappa\coth(\kappa t)\partial_{t}\mathcal{L}_{t}+\Delta_{\mathcal{N}}\mathcal{L}_{t}=0,\qquad t>0,\quad\mathcal{L}_{0}=I,\quad\partial_{t}\mathcal{L}_{0}=0.
\]
It follows by integrating the Laplacian in geodesic polar coordinates
on the universal covering, with angular divergence integrating to
zero. On each Laplace eigenfunction the limiting constant-coefficient
ODE has exponents $-d\kappa/2\pm i\sqrt{\lambda-d^{2}\kappa^{2}/4}$.
The exceptional low frequencies and the double root at the threshold
require separate treatment. The high-frequency expansion of this expression
agrees with the order-zero term in \eqref{eq:dl_generator}.

To see why the model is exact above a sufficiently large cutoff, let
$\lambda$ be a Laplace eigenvalue. The operator equation gives a
scalar equation for $\mathcal{L}_{t}u$ whenever $\Delta_{\mathcal{N}}u=\lambda u$,
since the spherical means are self-adjoint and we may take the adjoint
of the equation. Uniqueness of the regular solution at $t=0$ gives
$\mathcal{L}_{t}u=f_{\lambda}(t)u$. Hence every unitary acting on
one eigenspace and equal to the identity on the others commutes with
the spherical means and preserves all Sobolev norms. Applying fixed-cutoff
uniqueness to the conjugated expansion shows that $C$ commutes with
these unitaries, as does $A$ on $(\ker C)^{\perp}$. Thus $C$ is
scalar on each Laplace eigenspace, and $A$ is scalar on those eigenspaces
on which $C$ is nonzero.

Write $\nu=\sqrt{\lambda-d^{2}\kappa^{2}/4}>0$. In the variable $x=e^{-2\kappa t}$
the radial equation has a regular singular point at zero with exponents
$d/4\pm i\nu/(2\kappa)$. The two Frobenius solutions give the leading
exponentials $e^{(-d\kappa/2\pm i\nu)t}$ with relative corrections
$O(e^{-2\kappa t})$. Both coefficients are nonzero since $f_{\lambda}$
is real and $f_{\lambda}(0)=1$. For $\nu>b$, its Laplace transform
therefore has a pole at $-d\kappa/2+i\nu$. The finite terms have
smaller heights, the reflected branch has negative frequency and the
remainder transform is holomorphic there since $\gamma^{+}_{1}+\varepsilon<-d\kappa/2$.
Consequently $C$ cannot vanish on this eigenspace: otherwise both
wave terms of \eqref{eq:dl_mean} vanish there. The pole is precisely
the eigenvalue of $A$ on this eigenspace. Taking minus twice its
real part and its squared modulus gives the asserted formulas for
$D$ and $\Delta_{\mathrm{dyn}}$.

For a closed oriented surface of curvature $-1$, the return determinant
identity \eqref{eq:dl_trace_det} reduces the orbital distribution
of \eqref{eq:dl_gutzwiller} to $(1-e^{-t})\Phi(t)$ at large positive
times, with $\Phi$ as in \eqref{eq:dl_trace_flat_b} and $\gamma^{+}_{1}=-3/2$.
This is the case compared with Selberg's formula in Section~\ref{subsec:dl_trace_intro}.

\appendix

\section{Proofs of the microlocal estimates}\label{app:dl_mixed_estimates}

In this appendix we prove the six lemmas on wave packets and kernels
stated in Sections~\ref{sec:dl_band} and~\ref{sec:dl_mixed_observation}.
They are used in the proofs of Propositions~\ref{prop:dl_observation_orders},
\ref{prop:dl_mixed_composition}, \ref{prop:dl_mixed} and \ref{prop:dl_transverse_comparison}.
We work at fixed time with the isotropic packets of Section \ref{sec:dl_band}.
Differentiated packet bounds give the Sobolev norm comparison and
the overlap estimate for a submersion. For the mixed products of Section
\ref{sec:dl_mixed_observation} we then control the volume of graph
neighborhoods, truncate the normal profiles and compare the remaining
kernels in a common magnetic gauge. The last step balances the truncation
error against the error of freezing the coefficients.

\subsection{Differentiated packets}
\begin{proof}[Proof of Lemma~\ref{lem:dl_packet_derivatives}]
Interpolate the small $L^{2}$ tail of the Gaussian approximation
against uniform higher moments of the whole packet. For smooth fields
$V_{a}$ spanning the tangent bundle, the MVF intrinsic packet lemma
(Lemma 5.6.4) bounds 
\[
\left\Vert \langle\sqrt{Q}\,d(\cdot,\pi_{i}\rho)\rangle^{N}\prod^{j}_{l=1}Q^{-1/2}(D_{V_{a_{l}}}-\rho(V_{a_{l}}))e_{\rho}\right\Vert _{2}\ineq{5.6.4}C_{N,j},\qquad Q=Q_{i}(\rho),\quad D_{V}=-iV.
\]
After the indicated dilation these are weighted $L^{2}$ bounds for
coordinate derivatives since the coefficients of a local frame and
its inverse have bounded scaled derivatives, and their centered phase
errors are $O(1+|z|)$ by Taylor's formula. Leibniz's rule, with an
increased moment order, gives $\|\langle z\rangle^{N}\varphi_{\rho}\|_{H^{j}}\le C_{N,j}$.
The localized Gaussian approximation in the same resolution theorem
has the same bounds and differs from the frozen Gaussian by $O(Q^{-1/2})$
in Schwartz seminorms. Denote by $w$ the difference of the full localized
packet and this local approximation. The remaining estimate is $\|w\|_{2}\le Ce^{-c\sqrt{Q}}$,
with bounded weighted Sobolev seminorms of all fixed orders. For each
fixed $N,j$, choose $l>j+n_{i}/2$. 
\begin{align*}
\|\langle z\rangle^{N}w\|_{2} & \ineq{\text{Cauchy--Schwarz}}\|w\|^{1/2}_{2}\|\langle z\rangle^{2N}w\|^{1/2}_{2}\\
 & \ineq{\text{tail}}C_{N}e^{-c\sqrt{Q}/2},\\
\|\langle z\rangle^{N}w\|_{H^{l}} & \ineq{\text{interpolation}}C\|\langle z\rangle^{N}w\|^{1/2}_{2}\|\langle z\rangle^{N}w\|^{1/2}_{H^{2l}}\\
 & \ineq{\text{moments}}C_{N,l}e^{-c\sqrt{Q}/4}.
\end{align*}
Sobolev embedding gives the claimed differentiated error. On the complement
of the fixed chart, $\sqrt{Q}\,d$ is bounded below by a positive
multiple of $\sqrt{Q}$. The intrinsic packet estimates with arbitrarily
large $N$ give the last assertion. 
\end{proof}

\begin{rem}
Let us also check the orders of the Wick operators in the introduction.
In a coordinate patch, with a smooth cutoff on both sides, the Weyl
symbol of a packet projector is the Wigner distribution of the localized
packet. By dilation, for $\rho=(q,\eta)$, this is the Wigner distribution
of the envelope evaluated at $(\sqrt{Q}(x-q),(\xi-\eta)/\sqrt{Q})$.
The Wigner transform is continuous from two Schwartz spaces into the
Schwartz space by a linear change of variables and partial Fourier
transformation. Consequently
\[
|\partial^{\alpha}_{x}\partial^{\beta}_{\xi}w_{\rho}(x,\xi)|\ineq{\ref{eq:dl_packet_derivatives}}C_{N}Q^{(|\alpha|-|\beta|)/2}\left\langle \sqrt{Q}(x-q),(\xi-\eta)/\sqrt{Q}\right\rangle ^{-N}.
\]
For a symbol of size $O(Q^{m})$ at infinity, integrate this estimate
against the symbol and the normalized Liouville density. Where $Q\asymp\langle\xi\rangle$,
the two localization volumes cancel. Elsewhere at high frequency,
$|\xi-\eta|\geq c\max(Q,\langle\xi\rangle)$, so increasing $N$ gives
arbitrary decay. Thus the bound is $O(\langle\xi\rangle^{m+(|\alpha|-|\beta|)/2})$.
Centers outside a larger patch and kernels off the diagonal give smooth
terms by the differentiated tails, since one endpoint stays away from
the center. At bounded frequency the singularity of $c$ is integrable
in dimension $d+1$. This gives the two asserted classes for $m=0,-d/2$.
\end{rem}

\subsection{Magnetic Sobolev norms}
\begin{proof}[Proof of Lemma~\ref{lem:dl_magnetic_sobolev}]
Only dyadic shells of comparable radii contribute substantially.
Let $r=|\eta|$, $\Lambda_{1}=(1+\Delta_{\mathcal{N}})^{1/2}$ and
$e_{\eta}=\mathcal{T}^{\dagger}_{\mathcal{N}}\delta_{\eta}$. After
removing the central phase and dilating by $r^{-1/2}$, $(\Delta_{\mathcal{N}}-r^{2})/\langle r\rangle^{3/2}$
is a differential operator of order two with polynomially bounded
coefficients and scaled derivatives on the fixed physical chart. Indeed
the constant principal symbol cancels $r^{2}$, its position variation
costs $r^{3/2}|z|$, one centered momentum costs $r^{1/2}$, and a
product of two costs $r$. Iterate this bound on weighted packet seminorms,
using the tail part of Lemma~\ref{lem:dl_packet_derivatives} to
absorb derivatives of cutoffs. For $l\in\mathbb{N}_{0}$, 
\begin{equation}
\|(\Delta_{\mathcal{N}}-r^{2})^{l}e_{\eta}\|_{2}\ineq{\ref{eq:dl_packet_derivatives}}C_{l}\langle r\rangle^{3l/2}.\label{eq:dl_centered_laplacian}
\end{equation}
Let $E_{k}$ be the spectral projections of $\Lambda_{1}$ on $[2^{k},2^{k+1})$
and $F_{j}$ the indicators of the corresponding shells for $\langle r\rangle$.
For $|j-k|\ge3$, the spectral separation is at least $c2^{2\max(j,k)}$
for the squared frequencies. Thus, for $\eta\in F_{j}$, 
\begin{align*}
\|E_{k}e_{\eta}\|_{2} & \ineq{\text{spectral theorem}}C_{l}2^{-2l\max(j,k)}\|(\Delta_{\mathcal{N}}-r^{2})^{l}e_{\eta}\|_{2}\\
 & \ineq{\ref{eq:dl_centered_laplacian}}C_{l}2^{3lj/2-2l\max(j,k)},\\
\|F_{j}\mathcal{T}_{\mathcal{N}}E_{k}\| & \ineq{\text{Hilbert--Schmidt}}C_{l}2^{nj/2+3lj/2-2l\max(j,k)}.
\end{align*}
Here the shell volume is $O(2^{nj})$, $n=\dim\mathcal{N}$. By increasing
$l$ the last bound is $O_{N}(2^{-N\max(j,k)})$. For $|j-k|<3$ use
the unweighted resolution bound. The scalar matrix $(2^{(j-k)s}\|F_{j}\mathcal{T}_{\mathcal{N}}E_{k}\|)_{j,k}$
is bounded on $\ell^{2}$ by Schur's test, proving the upper estimate.
Duality gives $\mathcal{T}^{\dagger}_{\mathcal{N}}$ bounded from
radial order $s$ to $H^{s}$. Write $G=\mathcal{T}_{\mathcal{N}}\mathcal{T}^{\dagger}_{\mathcal{N}}$
on the magnetic range for this proof. Its inverse, extended by $P_{T^{*}\mathcal{N}}$,
is bounded at each radial order by its distance moments. Thus 
\begin{align*}
\|u\|_{H^{s}} & \eq{\text{resolution}}\|\mathcal{T}^{\dagger}_{\mathcal{N}}G^{-1}P_{T^{*}\mathcal{N}}\mathcal{T}_{\mathcal{N}}u\|_{H^{s}}\\
 & \ineq{\text{dual bound}}C_{s}\|Q^{s}_{\mathcal{N}}\mathcal{T}_{\mathcal{N}}u\|_{2}.
\end{align*}
The same inverse formula gives surjectivity on the weighted range,
by density of radial truncations followed by $P_{T^{*}\mathcal{N}}$. 
\end{proof}

\subsection{Submersion kernels}
\begin{proof}[Proof of Lemma~\ref{lem:dl_overlap}]
Localize the two positions by packet moments and the two momenta
by integration by parts. Use local submersion coordinates $(q',z')$
with $F(q',z')=q'$, remove the linear central phases of both packets,
and rescale positions by $r^{-1/2}$. The normalized amplitudes have
uniformly bounded centered seminorms by Section~\ref{sec:dl_band}.
A smooth change of physical coordinates preserves these seminorms,
since the Taylor remainder of the central phase after rescaling has
polynomially bounded derivatives. Their two amplitudes have sizes
$r^{(2d+1)/4}$ and $r^{(d+1)/4}$. Integration in $2d+1$ variables
gives the factor $r^{-d/4}$. Spatial moments of the two envelopes
give arbitrary inverse powers of the scaled separation of the base
centers. Integration by parts with respect to the scaled total position
gives arbitrary inverse powers of the normalized mismatch of the two
central momenta. The covector in the base phase pulls back by $(d_{p}F)^{*}$.
Expressing the two center covectors in common coordinates changes
the mismatch by at most a constant times the scaled position separation.
Combining the two estimates proves \eqref{eq:dl_mixed_overlap}. Outside
comparable scales the two central momenta differ by a fixed fraction
of the larger one, since $(d_{p}F)^{*}$ is uniformly bounded and
injective with uniformly bounded inverse on its image. The same integrations
by parts then give arbitrary radial decay, absorbing the polynomial
normalization factors. For separated base points at comparable scales
the spatial moments give that decay directly. A finite submersion
atlas and smooth cutoffs suffice by compactness. 
\end{proof}

\subsection{Graph volumes}
\begin{proof}[Proof of Lemma~\ref{lem:dl_graph_volume}]
At distances small compared with the square root of the radius, use
normalized coordinates. At larger distances, the whole ball lies in
a bounded radial region whose volume is polynomial in the distance.
Write $Q_{i}\asymp\langle\rho\rangle$ for the radial profile. Its
square root is uniformly Lipschitz for the corresponding metric, since
$|d\sqrt{Q_{i}}|_{g^{-1}_{T^{*}i}}\le C$ in the homogeneous horizontal
splitting. Thus a path of length $L$ starting at radius $r$ satisfies
\begin{equation}
|\sqrt{Q_{i}(y)}-\sqrt{Q_{i}(x)}|\ineq{\text{path length}}CL.\label{eq:dl_scale_lip}
\end{equation}
If $L<c\sqrt{Q_{i}(x)}$ with $c$ small, the path stays at comparable
radius. Its projection to position has length $O(L/\sqrt{Q_{i}(x)})$
and its covector displacement in a common chart is $O(L\sqrt{Q_{i}(x)})$
(the connection coefficients are linear in the covector). Hence the
ball is contained in a normalized box of side $CL$. Liouville volume
of such a box in physical dimension $n_{i}$ is $O(L^{2n_{i}})$.
If $L\ge c\sqrt{Q_{i}(x)}$, \eqref{eq:dl_scale_lip} gives $Q_{i}(y)\le C'(1+L)^{2}$,
so the volume is bounded by $C''(1+L)^{2n_{i}}$. This proves the
diagonal and first graph estimates.

For the second graph estimate, first take $x,y$ on the same signed
cone. If the ambient distance is small compared with $\sqrt{Q_{M}(x)}$,
use the homogeneous smooth embedding $\Phi_{\sigma}$ with uniformly
bounded inverse in normalized coordinates. The preimages have normalized
separation at most a constant times the ambient separation (use the
preceding box estimate and the inverse of the embedding in a common
chart). Otherwise \eqref{eq:dl_scale_lip} and the path through bounded
covectors on the base give 
\begin{align*}
d_{g_{T^{*}\mathcal{N}}}(\Phi^{-1}_{\sigma}x,\Phi^{-1}_{\sigma}y) & \ineq{\text{radial path}}C(1+\sqrt{Q_{M}(x)}+\sqrt{Q_{M}(y)})\\
 & \ineq{\ref{eq:dl_scale_lip}}C'(1+d_{g}(x,y)).
\end{align*}
The bi-Lipschitz bound for $\Psi_{t}$ at fixed time follows from
the cotangent lift estimate in the chapter Microlocal analysis of
vector fields of \cite{faure_2026_ruelle_book} (proof of Corollary
5.6.7; the off-diagonal block
of its differential is linear in the covector). The same inverse-distance
bound holds for $\iota_{t}$. If the section of a graph ball at $y$
is nonempty, choose one $\eta_{0}$ in it. All other preimages are
in a base ball of radius $C(1+2L)$ about $\eta_{0}$, by the triangle
inequality and the inverse-distance bound. Its volume has the diagonal
bound just proved. This proves \eqref{eq:dl_graph_volume}. 
\end{proof}

\subsection{Truncated graph kernels}
\begin{proof}[Proof of Lemma~\ref{lem:dl_truncated_graph}]
The Gaussian compression of a compact normal cutoff has arbitrary
moments at the cutoff scale. Graph convolution then proves the assertion.
In the magnetic representation the column kernel is exactly 
\begin{multline}
\langle\delta_{y}|\mathcal{T}_{M}J_{\sigma}(a)\mathcal{T}^{-1}_{\mathcal{N}}P_{T^{*}\mathcal{N}}\delta_{\eta}\rangle\\
\eq{\ref{eq:dl_mixed_quantization}}\int_{\Sigma_{\sigma}}\int_{N_{\rho}}p_{T^{*}M}(y,\mathfrak{e}_{N}(\rho,v))\chi_{N}(\rho,v)a_{\rho}(v)p_{T^{*}\mathcal{N}}(\Phi^{-1}_{\sigma}\rho,\eta)\operatorname{Jac}_{N}(\rho,v)\,d\nu_{N}(v)d\nu_{\Sigma}(\rho),\label{eq:dl_column_kernel}
\end{multline}
where $p_{T^{*}i}(x,y)=\langle\delta_{x}|P_{T^{*}i}\delta_{y}\rangle$.
The row is the transposed formula with $\ell_{\rho}(v)$ and no Jacobian.
For the normal operator insert both ambient projector kernels around
$T_{0,\Lambda}$ and use the same change of variables.

Uniform boundedness and Gaussian transverse decay of the normal states
on $|w|\le2\Lambda$, and Gaussian compression, give for each fixed
$N$ 
\begin{align*}
|u_{\Lambda}(v)|W_{N}(v) & \ineq{\text{Gaussian compression}}C\int_{|w|\le2\Lambda}e^{-c|v-w|^{2}}W_{N}(v)\,dw\\
 & \ineq{\text{moderation}}C\Lambda^{p_{0}}\int_{|w|\le2\Lambda}e^{-c'|v-w|^{2}}\,dw\\
 & \ineq{\text{Gaussian tail}}C_{N}\Lambda^{p_{0}}(1+|v|/\Lambda)^{-N}.
\end{align*}
The same estimate holds for $\lambda_{\Lambda}$ in the inverse weight.
Polynomial normalizations of the homogeneous profiles merely increase
the fixed power. All the remaining projector kernels have arbitrary
distance moments after conjugation by the moderate weights. For a
point in the integration of \eqref{eq:dl_column_kernel}, let $x_{0}=\Phi^{-1}_{\sigma}\rho$.
The triangle inequality and \eqref{eq:dl_metric_match}, in the normal
chart and along the cone, give 
\[
d_{g}(y,\Phi_{\sigma}(\eta))\ineq{\ref{eq:dl_metric_match},\text{triangle}}d_{g}(y,\mathfrak{e}_{N}(\rho,v))+C|v|+C(1+d_{g_{T^{*}\mathcal{N}}}(x_{0},\eta)).
\]
For large distances the same inequality follows by the radial path
and \eqref{eq:dl_scale_lip}. The normal chart has uniformly bounded
first derivative in normalized units on its support. Use the inequality
$(1+\sum d_{j}/\Lambda)^{N}\le C_{N}\prod_{j}(1+d_{j}/\Lambda)^{N}$
to extract the desired power of graph distance. The remaining factors
have integrable moments by Lemma~\ref{lem:dl_graph_volume}. Normal
integration costs at most a fixed power of $\Lambda$. This gives
\eqref{eq:dl_scaled_graph} and its row and normal counterparts. For
a scalar kernel use only the diagonal projector estimates. The same
calculation with the fixed-time graph of $e^{tX}$ uses its rapid
graph bound and the bi-Lipschitz constant of $\Psi_{t}$.

In each convolution the distance of the resulting graph is bounded
by the sum of the constituent distances, up to fixed constants. If
a constituent or an intermediate graph distance exceeds $L$, one
constituent distance exceeds $cL$ for a constant $c>0$ depending
only on the number of factors and the fixed-time maps. Extract $(1+cL/\Lambda)^{-N}$
from that factor. For example, with $M$ from \eqref{eq:dl_graph_volume}
and $k>M$, 
\begin{align*}
\sup_{x}\int_{D(y,x)>L}|\langle\delta_{y}|K\delta_{x}\rangle|\,dy & \ineq{\ref{eq:dl_scaled_graph}}C_{N,k}\Lambda^{p}(1+L/\Lambda)^{-N}\sup_{x}\int(1+D(y,x)/\Lambda)^{-k}\,dy\\
 & \ineq{\ref{eq:dl_graph_volume}}C_{N,k}'\Lambda^{p+M}(1+L/\Lambda)^{-N}.
\end{align*}
The transposed estimate is identical, and Schur gives \eqref{eq:dl_graph_tail}.
Convolution with the other factors costs fixed additional powers of
$\Lambda$.

For the raw transported map, write $L_{{\rm mix}}$ for its mismatch
in \eqref{eq:dl_mixed_overlap}. Its full relation contains the signed
cone but is larger than its graph. The additional geometry needed
for a composition with a normal projector is 
\begin{equation}
d_{g}(x,\iota_{t}(\eta))\ineq{\text{normal projection}}C(1+d_{g}(x,\Sigma_{\sigma})+L_{{\rm mix}})\label{eq:dl_graph_relation}
\end{equation}
in the comparable-frequency and position-close region. To prove this
at time zero, first take $x_{c}=(d_{p}\pi)^{*}\eta_{p}$ on the relation.
For large $r$ the distance has the lower bound 
\begin{equation}
d_{g}(x_{c},\Sigma_{\sigma})\ge c\sqrt{r}\,|p-\sigma\eta_{p}/r|_{g^{-1}_{\mathcal{N}}}.\label{eq:dl_signed_distance}
\end{equation}
To see this, use the normal coordinate of the lifted sphere near the
pole. Its differential in the sphere variable, projected onto $N_{\rho}$
along $T_{\rho}\Sigma$, is injective by \eqref{eq:dl_vertical_normal}.
On the compact unit slice its least singular value has a positive
lower bound. Taylor's formula gives a uniform lower bound proportional
to the angular displacement near the pole. Away from this neighborhood
compactness and the unique intersection \eqref{eq:dl_sphere_intersection}
give a positive lower bound, including at the opposite pole. Distances
less than $c\sqrt{r}$ are comparable to normalized coordinate distances
by the box argument in Lemma~\ref{lem:dl_graph_volume}. Larger distances
already bound the angular displacement. The path along the sphere
from $p$ to the corresponding pole, followed by parallel transport
from $\pi(p)$ to $q$, has length at most $C(\sqrt{r}\,|p-\sigma\eta_{p}/r|+L_{{\rm mix}})$.
Moreover $d_{g}(x,x_{c})\le CL_{{\rm mix}}$ by the same normalized-coordinate
comparison. This proves \eqref{eq:dl_graph_relation}. Apply the fixed-time
bi-Lipschitz maps for general $t$. Noncomparable radii or separated
positions have arbitrary radial decay in the raw kernel.

Now for the product with the truncated projector use \eqref{eq:dl_graph_relation}
to bound the external graph distance by $C(1+D_{P}+L_{{\rm mix}})$,
where $D_{P}$ is the diagonal and two normal distances of the projector.
Extract the additional distance moments from $\Pi_{\Lambda}$ and
the raw mismatch, retaining the integrable angular factor in the raw
estimate. More explicitly the weighted raw majorant is $C_{k}(1+L_{{\rm mix}})^{-k}\langle\sqrt{r}\sin\vartheta\rangle^{-R/2+j}$
with $j=0$ for the pull-back and $j=2$ for the transverse insertion.
The same calculation works for any fixed angular power $j$ with the
margin below. Both Schur integrals are bounded as in Proposition~\ref{prop:dl_observation_orders}
if $R/2-j>d$. The extraction of powers of $L_{{\rm mix}}/\Lambda$
only increases $k$, and does not change $j$. For any intermediate
or exterior distance larger than $L$, either $D_{P}$ or $L_{{\rm mix}}$
is larger than $cL$. The product of the two Schur bounds gives \eqref{eq:dl_graph_tail},
with a fixed polynomial cost from the truncated projector. This also
proves the tail bound with the insertion, once its raw majorant is
established in Section~\ref{sec:dl_dynamical_laplacian}. 
\end{proof}

\subsection{Comparison on growing balls}
\begin{proof}[Proof of Lemma~\ref{lem:dl_growing_balls}]
First remove the exterior and intermediate tails. Then compare a
finite number of factors in a common normalized chart by a telescoping
product identity. The magnetic gauges must be compared before the
subtraction of kernels.

Fix the center on the signed cone determined by the input base point
(for a normal input use its normal foot, and for a row the output
base point). Every remaining point of integration is in a ball of
radius $CL$ in the appropriate normalized chart, by graph separation
and Lemma~\ref{lem:dl_graph_volume}. For a normal operator the endpoint
normal arguments are included in this assertion. The coordinate change
in the tangent-normal charts has the form of its derivative at the
center plus an error $O(r^{-1/2}(1+L)^{2})$, with first derivative
error $O(r^{-1/2}(1+L))$: divide ordinary position and covector coordinates
by their homogeneous scales and use Taylor's formula on the compact
unit slice. The normalized density and metric errors are therefore
$O(r^{-1/2}(1+L)^{C})$. The same bounds hold for the fixed-time cotangent
map. For two magnetic paths in these coordinates, the deviation in
piecewise $C^{1}$ norm from the frozen paths is $O(r^{-1/2}(1+L)^{2})$.
Close the two paths by the recentering segments at their endpoints.
The straight homotopy between them sweeps a strip with flux at most
$Cr^{-1/2}(1+L)^{3}$. Stokes' formula and $|e^{i\theta}-e^{i\theta'}|\le|\theta-\theta'|$
give this bound on the phase difference. The base and cone gauges
agree by \eqref{eq:dl_exact_symplecto}, and the normal radial gauge
vanishes. At intermediate variables the endpoint gauge factors cancel.
This is the fixed-time recentering argument of the contact Anosov
chapter (Lemma 8.5.12), applied also to the
base chart. For growing $L$ one must start with the graph-centered
row of the uniform metaplectic propagator estimate in MVF, not the
fixed-radius consequence alone. The argument and matrix errors are
$O_{t}(r^{-1/2}(1+L)^{2})$ and $O_{t}(r^{-1/2}(1+L))$; the flux
bound above controls the phase. Differentiation of the Gaussian in
its arguments and matrices costs only fixed polynomial powers. This
is the growing-radius estimate used in CAV, (8.10.13).

The coefficients of the Gaussian normal states and their polarizations
vary by $O(r^{-\beta/2}(1+L)^{\beta})$ on these balls. The difference
of the corresponding Gaussian kernels is bounded by this difference
times a fixed polynomial in $L$: the real quadratic decay is nonnegative
and differentiation with respect to the matrix coefficients multiplies
by a polynomial in the arguments. Use the uniform transversality of
the Lagrangians to bound their matrix coordinates and inverse matrices
on a finite cover. The same bound holds for cutoff factors $h_{\Lambda}$,
since $\Lambda\ge1$ and their first derivatives are bounded, and
for homogeneous scalar symbols after removal of their radial power.
The normalized Landau projector errors and the fixed-time propagator
errors have this bound by the magnetic local model and metaplectic
approximation theorems recalled in Section~\ref{sec:dl_band}. The
latter includes the graph-centered row and the holonomy flux just
estimated. Thus each retained factor $K_{i}$ and its flat model $K^{0}_{i}$,
in the same gauge, satisfy 
\begin{align*}
|K_{i}|+|K^{0}_{i}| & \ineq{\text{local bounds}}C(1+L)^{p_{i}},\\
|K_{i}-K^{0}_{i}| & \ineq{\text{freezing}}Cr^{-\beta/2}(1+L)^{p_{i}}+C_{N}L^{-N}.
\end{align*}
For a raw map these are precisely the hypothesis. They are verified
in the proof of Proposition~\ref{prop:dl_mixed} for the pull-back,
and in the proof of Proposition~\ref{prop:dl_transverse_comparison}
for the transverse Hessian. Polynomial weight ratios on the retained
balls cost fixed powers of $L$ (the normal escape weights are bounded
by $C(1+L)^{R}$ there). For a product of $m$ factors we obtain 
\begin{align*}
\left|\prod^{m}_{i=1}K_{i}-\prod^{m}_{i=1}K^{0}_{i}\right| & \ineq{\text{telescoping}}\sum^{m}_{j=1}|K_{j}-K^{0}_{j}|\prod_{i<j}|K_{i}|\prod_{i>j}|K^{0}_{i}|\\
 & \ineq{\text{factor bounds}}Cr^{-\beta/2}(1+L)^{\sum p_{i}}+C_{N}L^{-N},
\end{align*}
where the arbitrary tail exponent has been increased in advance. The
differences of Jacobians are included by taking them as factors. Every
retained integration and both graph sections in the Schur test have
volume bounded by fixed powers of $1+L$, by \eqref{eq:dl_graph_volume}
and the Euclidean normal volume bound. They increase the finite exponent
in the last display. Applying Schur, and restoring the exterior and
intermediate tails of both actual and flat integrals by \eqref{eq:dl_graph_tail},
gives \eqref{eq:dl_frozen_error}. In this comparison the flat kernel
is evaluated in the chart of the chosen center for each pair of endpoints,
with its endpoint phases restored. The estimate concerns this kernel
on the shell. No quantization of an isolated unbounded raw state is
involved.

For a product of normal symbols the comparison operator is the quantization
of their fiber product. Freeze it at the very same centers. Its tangent
kernel agrees with the product of the tangent kernels because the
flat Landau projector is idempotent. Keep the same truncated exterior
row and column in both products. The intermediate contraction differs
from its full scalar value by $O(e^{-c\Lambda^{2}})$. Indeed, the
sum of the squared distances to the two transverse Lagrangians and
of the squared intermediate separation is a positive definite quadratic
form. On the discarded region at least one normal variable has norm
greater than $\Lambda$. Inserting a Gaussian projector adds squares
of intermediate separations and preserves this property. The exterior
tails are removed in the weighted norm before freezing, at cost $O(\Lambda^{-\kappa})$
by \eqref{eq:dl_normal_tail}; no growing volume multiplies this error.
For a transported map one instead compares two products with the same
tangent propagator and estimates their residual scalar contraction
in the proof of Lemma~\ref{lem:dl_column_rule}. In both cases the
extra $L^{-N}$ tails are absorbed in the second term of \eqref{eq:dl_frozen_error}.

The remaining defect on the shell is then bounded by 
\begin{equation}
C\Lambda^{-\kappa}+Cr^{-\beta/2}(1+L)^{p}+C_{N}\Lambda^{p}(1+L/\Lambda)^{-N}.\label{eq:dl_shell_error}
\end{equation}
Choose $\Lambda=r^{\delta}$, $L=\Lambda^{2}$, with $\delta>0$ so
small that $CL$ is inside both the normal and fixed-time chart cutoffs
and $2\delta p<\beta/4$. The last condition is imposed after fixing
all finite polynomial costs, not the tail exponent $N$. Choose $N>p$.
Then \eqref{eq:dl_shell_error} is $O(r^{-\alpha_{0}})$, with $0<\alpha_{0}\le\min(\delta\kappa,\beta/4,\delta(N-p))$.
Let $D$ be the defect of nominal order $m$ and $F_{j}$ the input
shell indicators on the full magnetic space, before compression. The
estimate just obtained holds at every input order in the enlarged
interval. Applying it at $s+\alpha$ for $0<\alpha<\alpha_{0}$ gives
\begin{align*}
\|DF_{j}f\|_{s+\alpha-m} & \ineq{\ref{eq:dl_shell_error}}C2^{-j\alpha_{0}}\|F_{j}f\|_{s+\alpha}\\
 & \ineq{\text{shell}}C'2^{-j(\alpha_{0}-\alpha)}\|F_{j}f\|_{s}.
\end{align*}
The indicators need not preserve Landau ranges. The series converges
in the desired target by 
\begin{align*}
\sum_{j}C2^{-j(\alpha_{0}-\alpha)}\|F_{j}f\|_{s} & \ineq{\text{Cauchy--Schwarz}}C'\Big(\sum_{j}\|F_{j}f\|^{2}_{s}\Big)^{1/2}\\
 & \eq{\text{disjoint shells}}C'\|f\|_{s}.
\end{align*}
The estimates are made on the enlarged radial interval. Bounded input
frequencies obey the same norm bound with a larger constant by the
rapid graph estimates and the fixed cutoffs. This proves the claimed
radial gain. 
\end{proof}

\end{document}